\documentclass[10pt,a4paper]{article}
\usepackage[utf8]{inputenc}
\usepackage[T1]{fontenc}
\usepackage[margin=23mm]{geometry}
\usepackage{indentfirst}
\usepackage{amsmath,amssymb,amsthm,bm,enumitem,mathrsfs}
\usepackage[colorlinks=true,linkcolor=blue,citecolor=blue,urlcolor=blue]{hyperref}

\newcommand{\R}{\mathbb{R}}
\newcommand{\C}{\mathbb{C}}
\newcommand{\eps}{\varepsilon}
\newcommand{\Em}{\mathcal{E}_m}
\newcommand{\UU}{\mathcal{U}}
\DeclareMathOperator{\sech}{sech}
\DeclareMathOperator{\supp}{supp}
\DeclareMathOperator{\Res}{Res}

\numberwithin{equation}{section}
\allowdisplaybreaks[2]

\newtheorem{theorem}{Theorem}[section]
\newtheorem{lemma}[theorem]{Lemma}
\newtheorem{proposition}[theorem]{Proposition}
\newtheorem{corollary}[theorem]{Corollary}
\theoremstyle{remark}
\newtheorem{remark}[theorem]{Remark}

\title{\vspace{-\baselineskip}Orbital Stability and an Explicit Asymptotic Shift Formula\\
for Isentropic Navier--Stokes Shocks\\
of Arbitrary Strength under Large Perturbations}

\author{Xiaochun Wu\thanks{School of Mathematics and Statistics, HNP-LAMA, Central South University, Changsha 410083, China. E-mail: \texttt{xcwu22@csu.edu.cn}.}
\and
Qian Yuan\thanks{Academy of Mathematics and Systems Science, Chinese Academy of Sciences, Beijing 100190, China. E-mail: \texttt{qyuan@amss.ac.cn}.}}

\date{}

\begin{document}
\maketitle
\begin{abstract}
We study the stability and long-time position of viscous shocks of arbitrary strength for the one-dimensional isentropic Navier--Stokes equations. We prove global orbital stability for $H^1$ perturbations with sufficiently small relative mechanical energy modulo translations. The initial specific volume is bounded above and away from zero. Once the shock and the upper bound are fixed, the energy threshold is independent of the peak density and the initial gradients. We allow perturbations that are large both pointwise and in $H^1$. Compression across the shock produces a destabilizing pressure term that can be arbitrarily large even at small energy. We control this term by a localized effective velocity estimate and combine finite-time observability with weighted estimates for incoming waves to control the low frequencies.

We also determine the long-time behavior of the shock phase directly from the initial data, even when the total excess mass is undefined. By comparing mass increments on the two half-lines with viscous Burgers potentials, we derive an explicit formula that tracks the time-dependent shift with vanishing absolute error. This formula gives a necessary and sufficient condition for the shift to converge to a constant and identifies all its subsequential limits. We show that changing only the outgoing component of the initial perturbation on the right can turn convergence to zero into unbounded oscillations.
\end{abstract}

\noindent\textbf{Keywords:} isentropic Navier--Stokes equations; viscous shock wave; orbital stability; asymptotic shock position; nonintegrable perturbation; observability.

\medskip
\noindent\textbf{2020 Mathematics Subject Classification.} Primary 35Q30. Secondary 35L67, 35B35.

\tableofcontents
\medskip

\section{Introduction}\label{sec:intro}

We consider the Cauchy problem for the one-dimensional isentropic compressible Navier--Stokes equations in Lagrangian mass coordinates,
\begin{equation}\label{eq:ns-system}
\left\{
\begin{aligned}
v_t - u_x &= 0, \\
u_t + p(v)_x &= (b(v) u_x)_x,
\end{aligned}
\right.
\qquad (t,x) \in (0,\infty) \times \R,
\end{equation}
where $v > 0$ is the specific volume, $u$ is the velocity, and $1/v$ is the density. Throughout this paper, $p(v) = A_0 v^{-\gamma}$ and $b(v) = \mu/v$ with fixed constants $A_0, \mu > 0$ and $\gamma > 1$. The initial datum $\UU_0 = (v_0, u_0)^\top$ satisfies $\lim_{x\to\pm\infty}\UU_0(x)=S_\pm$ for constant states $S_\pm = (v_\pm, u_\pm)^\top$.

Matsumura and Nishihara~\cite{MN85} proved stability of weak shocks under a zero-mass condition and smallness assumptions on the initial primitives. For density-dependent viscosity, Vasseur and Yao~\cite{VY16} used the effective velocity to obtain a parabolic equation for the specific volume and treated shocks of arbitrary strength. He and Huang~\cite[Theorem~2, preprint version]{HH20} allowed more general pressure and viscosity laws. Relative to a suitable translate, they required zero integrals and small $H^3$ primitives for the perturbations of the specific volume and effective velocity.

Wang, Zhao, and Zou~\cite{WZZ13} allowed large density oscillations around weak shocks. For viscosity proportional to pressure, Kang and Vasseur~\cite{KV21} proved weighted contraction up to a shift for large perturbations. Kang, Vasseur, and Wang~\cite{KVW23} used $a$-contraction with shifts for small $H^1$ perturbations of a weak shock, possibly combined with a rarefaction. For \eqref{eq:ns-system}, Zhang and Zhao~\cite[Theorem~1.1]{ZZ26} allowed large $H^1$ perturbations when the shock strength is small relative to the data.

Orbital stability leaves open the long-time position of the shock. For localized data, the excess mass splits into a translation and outgoing waves~\cite[(3.1)]{HRZ06}. See also the Green function estimates of Mascia and Zumbrun~\cite{MZ03} and the diffusion wave expansions of Raoofi~\cite{R05}. Zumbrun and Howard~\cite[Definition~9.1]{ZH98} and Zumbrun~\cite{Z00} tracked displacement by integrating the data over intervals determined by incoming characteristics.

For scalar viscous shocks, Engelberg and Schochet~\cite{ES06} studied nonintegrable perturbations and Gallay and Scheel~\cite{GS24} analyzed drift for monotone data. Persistent oscillations also occur for bistable fronts~\cite{RR09}. For a large shock of \eqref{eq:ns-system}, Huang and Yuan~\cite{HY21} obtained a constant shift depending on small periodic oscillations at both ends under a zero-mass-type condition.

Here we fix a shock of arbitrary strength and allow perturbations large both pointwise and in $H^1$. For a prescribed upper bound on $v_0$, the energy threshold is uniform in the peak density and the initial gradients. We recover the shift from the data without assuming integrability or zero mass.

Before stating our main results, we fix the viscous shock profile and the relative mechanical energy. For any quantity $g$, write $[g] = g_+ - g_-$. Let $c(v) = \sqrt{-p'(v)}$ be the Lagrangian sound speed and set $c_\pm = c(v_\pm)$. We assume that $(S_-, S_+)$ is a first-family shock wave with speed $s$ satisfying the Rankine--Hugoniot and Lax entropy conditions
\begin{equation}\label{eq:shock-cond}
v_- > v_+ > 0, \qquad -s[v] - [u] = 0, \qquad -s[u] + [p] = 0, \qquad -c_+ < s < -c_- < 0.
\end{equation}
Under \eqref{eq:shock-cond}, a smooth viscous shock profile $S(y)=(V(y),U(y))^\top$, $y=x-st$, connects $S_-$ to $S_+$. We fix its translation by $V(0)=(v_-+v_+)/2$. The second family follows by reflection, as noted in Remark~\ref{rmk:symmetry-density}.

Write $S_\xi(x) = S(x - \xi) = (V_\xi(x),U_\xi(x))^\top$ for $\xi \in \R$, $\UU = (v,u)^\top$, and $f = \UU_0 - S$. Let $e(v) = A_0 v^{1-\gamma}/(\gamma - 1)$ be the internal energy satisfying $e'(v) = -p(v)$. For $a>0$ and a reference state $\widetilde{\UU} = (\widetilde v, \widetilde u)^\top$ with $\widetilde v > 0$, define the relative potential and relative mechanical energy by
\begin{align}
Q(v \mid a) &= e(v) - e(a) + p(a)(v - a), \label{eq:rel-potential} \\
\Em(\UU \mid \widetilde{\UU}) &= \int_\R \Bigl(\frac{1}{2}|u - \widetilde u|^2 + Q(v \mid \widetilde v)\Bigr) \,dx. \label{eq:rel-energy}
\end{align}
Since $e''(v) = -p'(v) > 0$, we have $Q(v \mid a) \ge 0$ with equality only at $v = a$. We measure the initial perturbation by $\delta^2 = \inf_{\xi \in \R} \Em(\UU_0 \mid S_\xi)$ with $\delta \ge 0$. We write $\|\cdot\|_p$ for the $L^p(\R)$ norm and use the sum norm on intersections. We suppress the target space in $L^p$ and $H^k$ when it is clear from the context.

\begin{theorem}\label{thm:orbital-stability}
Fix a shock satisfying \eqref{eq:shock-cond} and a constant $V_{\max}\ge v_-$. There are constants $\delta_*,C,R_b>0$, depending only on the endstates, $A_0,\mu,\gamma$ and $V_{\max}$, with the following property. If
\begin{equation}\label{eq:thm1-hyp}
f \in H^1(\R;\R^2), \qquad m_0 := \inf_{x \in \R} v_0(x) > 0, \qquad \sup_{x \in \R} v_0(x) \le V_{\max}, \qquad \delta \le \delta_*,
\end{equation}
then \eqref{eq:ns-system} has a unique global strong solution with initial datum $\UU_0$. Let $\xi_0$ minimize $\Em(\UU_0\mid S_\xi)$ over $\xi\in\R$. With the weight fixed as in \eqref{eq:param-order}, the initial calibration in Lemma~\ref{lem:initial-calibration} and the evolution law \eqref{eq:phase-ode} determine a unique shift $X=X_f\in C^1([0,\infty))$, independent of the choice of $\xi_0$. Set $W(t,y)=(z(t,y),w(t,y))^\top=\UU(t,y+st+X(t))-S(y)$. For some $m_{\mathrm{data}},C_{\mathrm{data}}>0$ we have
\begin{align}
&W \in C_{\mathrm{loc}}([0,\infty); H^1(\R;\R^2)), \qquad w \in L^2_{\mathrm{loc}}([0,\infty); H^2(\R)), \notag \\
&0 < m_{\mathrm{data}} \le v(t,x) \le R_b \qquad \text{for all } (t,x) \in [0,\infty) \times \R, \notag \\
&\sup_{t \ge 0} \|W(t)\|_{H^1}^2 + \int_0^\infty \bigl(\|W_y(t)\|_2^2 + \|w_{yy}(t)\|_2^2 + \|W_t(t)\|_2^2\bigr) \,dt \le C_{\mathrm{data}}, \notag \\
&\sup_{t \ge 0} \Em\bigl(\UU(t) \mid S_{st + X(t)}\bigr) + \int_0^\infty \Bigl(|\dot X(t)|^2 + \int_\R |V'(y)|\,|W(t,y)|^2 \,dy\Bigr) \,dt \le C\delta^2. \label{eq:thm1-bounds}
\end{align}
The shift satisfies
\begin{equation}\label{eq:thm1-decay}
\begin{aligned}
&|X(0) - \xi_0| \le C\delta, \qquad |X(t) - X(0)| \le C\delta\sqrt{t} \quad \text{for } t \ge 0, \\
&X(t)=o(\sqrt t) \quad \text{as } t\to\infty,\qquad \lim_{t \to \infty} \bigl(\|W(t)\|_{L^2 \cap L^\infty} + |\dot X(t)|\bigr) = 0.
\end{aligned}
\end{equation}
Only $m_{\mathrm{data}}$ and $C_{\mathrm{data}}$ may depend on the full initial datum $\UU_0$.
\end{theorem}

Even though $\lim_{t\to\infty}\dot X(t)=0$, the shift can oscillate without bound. We integrate the incoming components $(u_0-U)+c_+(v_0-V)$ on the right and $(u_0-U)\pm c_-(v_0-V)$ on the left over intervals adjoining the origin. Their lengths are the distances traveled in the shock frame, corrected for interactions with the other family.

To account for diffusion, we average the exponential of each scaled integral against a Gaussian of fixed width in $\sqrt t$. Denote the right average by $\overline H_+$ and the slow and fast left averages by $\overline H_1,\overline H_2$, respectively. See \eqref{eq:fw-prim}--\eqref{eq:fw-ratio} for these averages and the constants $C_{\mathrm{sh}}>0$ and $0<\theta_{\mathrm{sh}}<1$.

\begin{theorem}\label{thm:asymptotic-phase}
Assume the hypotheses of Theorem~\ref{thm:orbital-stability}.
\begin{enumerate}[label=\textup{(\alph*)},leftmargin=2.2em,itemsep=2pt,topsep=3pt]
\item The shift is given asymptotically by
\begin{equation}\label{eq:phase-limit}
\mathcal{X}_f(t)=C_{\mathrm{sh}}\log
\frac{\overline H_1(\sqrt t)}
{\overline H_+(\sqrt t)^{\theta_{\mathrm{sh}}}\,\overline H_2(\sqrt t)^{1-\theta_{\mathrm{sh}}}},\qquad X(t)=\mathcal{X}_f(t)+o(1) \quad \text{as } t\to\infty.
\end{equation}
\item The shift $X(t)$ converges to a finite limit if and only if $\mathcal X_f(t)$ does, and their limits coincide. The subsequential limits of $X$ fill the closed interval between the lower and upper limits of $\mathcal X_f$ in $\overline\R=[-\infty,+\infty]$. The shift attains every finite interior value at arbitrarily large times.
\item The solution approaches $S_{st+\mathcal X_f(t)}$ in $L^2\cap L^\infty$. For large $t$ the level set $v(t,x)=V(0)$ is nonempty and lies within $o(1)$ of $st+\mathcal X_f(t)$. For $b\in\R$, convergence in the same norm to $S_{st+b}$ holds if and only if $\lim_{t\to\infty}\mathcal X_f(t)=b$. Such a $b$ is unique.
\end{enumerate}
\end{theorem}

\begin{remark}\label{rmk:symmetry-density}
The reflection $(x,u)\mapsto(-x,-u)$ extends both theorems to the second family. The upper bound on $v_0$ keeps the initial density away from zero, whereas narrow layers of small relative energy can carry arbitrarily large peak density, gradients, and velocity amplitude, as shown by the construction in Appendix~\ref{app:aux}. Accordingly, the lower bound on $v$ and the $H^1$ bound may depend on the full initial datum.
\end{remark}

\begin{remark}\label{rmk:literature-comparison}
For $f\in L^1$, Theorem~\ref{thm:asymptotic-phase} recovers the classical projection of the total excess mass without any smallness condition on $\|f\|_1$ by Corollary~\ref{cor:fixed-and-drift}. Corollary~\ref{cor:integrable-change} gives the phase shift induced by adding an integrable perturbation to a nonintegrable background. We refer to Section~\ref{sec:drift-examples} for explicit profiles producing finite limits, logarithmic drift, and persistent oscillations.

For nonintegrable perturbations, the outgoing component on the right alters the sampling endpoint of $\overline H_+$. Corollary~\ref{cor:identical-incoming} constructs arbitrarily small $H^1$ perturbations with identical incoming primitives whose shifts converge to zero in one case and oscillate without bound in both directions in the other. Proposition~\ref{prop:prescribed-growth} and the examples in Section~\ref{subsec:sustained-growth} realize every nonempty closed interval in $\overline{\R}$ as the set of subsequential limits. Corollary~\ref{cor:passage-times} predicts the arrival time at a receding material point with error tending to zero.
\end{remark}

\subsection{Main difficulties and strategy of the proof}\label{subsec:strategy}

The main difficulty in the orbital estimate comes from compression inside the shock layer. The relative mechanical energy identity \eqref{eq:mech-exact} reads
\begin{equation*}
\frac{d}{dt}\Em + \int_\R b(v)w_y^2\,dy = -\int_\R U' R_p\,dy - \int_\R [b(v)-b(V)]U'w_y\,dy + a\int_\R(wU'+AzV')\,dy.
\end{equation*}
As $v$ approaches zero, the nonlinear pressure remainder $R_p = p(v)-p(V)-p'(V)z$ grows like $v^{-\gamma}$, one power faster than the relative potential $Q(v\mid V)\sim v^{1-\gamma}$. Consequently, $-\int_\R U' R_p\,dy$ can diverge at arbitrarily small energy $\delta$, as shown in Appendix~\ref{app:aux}. To overcome this divergence, we impose the weighted orthogonality $\int_\R\chi z\,dy=0$ and introduce localized effective-velocity primitives $(\Phi,K_0)$. Their energy identity generates the singular dissipation $\mu\int_\R\chi^2(-rP/A)\,dy$, which controls $R_p$ uniformly in the peak density.

After this compensated energy estimate in Proposition~\ref{prop:compensated-energy}, only a localized smoothed observation $O_2$ remains on the right-hand side. We absorb it by introducing the observability Gramian $\mathcal{G}_\Theta(W)$ associated with the linearized evolution over a fixed time horizon $\Theta$. In Proposition~\ref{prop:terminal-obs}, resolvent inversion bounds the terminal term of $\mathcal{G}_\Theta(W)$ by three incoming-wave packets $I_\Theta(Z)$ plus a remainder of order $\Theta^{-1/2}$. Because viscosity acts only on the velocity and couples the characteristic modes, Lemma~\ref{lem:square-decomp} and Proposition~\ref{prop:incoming-energy} construct a derivative-corrected incoming energy that controls $I_\Theta(Z)$ with a nonlinear defect proportional to $(1+\Theta)\delta_b$. Fixing $\Theta$ before taking $\delta_b$ sufficiently small closes the orbital estimate.

Global continuation and whole-line decay are established in three steps. First, flux balances on unit intervals yield a uniform upper bound on $v$ independent of the peak density and initial gradients. Second, an effective-velocity estimate provides a datum-dependent lower bound on $v$ together with the global $H^1$ control. Third, because the initial perturbation need not belong to $L^1$, whole-line $L^2$ decay is derived through truncated hyperbolic entropies $\eta_A$ that agree with the mechanical energy at small amplitudes; letting the truncation threshold tend to zero along a sequence of times with small uniform amplitude forces $\|W(t)\|_2$ to vanish as $t$ tends to infinity.

To determine the asymptotic shock position without global integrability, we track the mass increments $M_j(T)$ along the two half-lines and relate them to the shift through the two pivot identities
\begin{equation*}
X(T) - X(0) = \sum_{j\in\{+,1,2\}} k_j M_j(T), \qquad M_j(T) = -Y_j(T,s_T) - dE_d + o(1)(1+E_d), \quad d\in\{-1,1\},
\end{equation*}
established in \eqref{eq:shift-sum} and \eqref{eq:two-ids}--\eqref{eq:key-comp}. The half-line increments $M_j(T)$ remain well defined even when the total excess mass is undefined. Passing to interaction-corrected coordinates cancels the leading cross-diffusion term; we then compare each $M_j(T)$ with a viscous Burgers potential $Y_j$ under two adjoint drifts of opposite quadratic signs. The difference of the resulting identities cancels the common terms and forces $E_\pm$ to vanish, after which the Cole--Hopf formula yields \eqref{eq:phase-limit}.

\subsection*{Notation and organization}

We write $a\asymp b$ for two-sided bounds by positive constant multiples. Spatial integrals without limits are over $\R$ or the half-line under consideration. Brackets $\langle\cdot,\cdot\rangle$ denote the $L^2$ inner product unless specified otherwise. The constant $C$ may depend on the shock, $A_0,\mu,\gamma,V_{\max}$ and previously fixed parameters. We write $C_{\mathrm{data}}$ when dependence on the full initial datum is allowed. In Sections~\ref{sec:compensated}--\ref{sec:global-decay}, $t_1$ denotes a variable endpoint of the solution interval. In Section~\ref{sec:asymptotic-phase}, $T$ denotes the terminal time.

Section~\ref{sec:prelim} fixes the phase and formulates the perturbation equations. Sections~\ref{sec:compensated} and~\ref{sec:observability} establish the uniform orbital estimate. Section~\ref{sec:global-decay} completes the proof of Theorem~\ref{thm:orbital-stability}. Section~\ref{sec:asymptotic-phase} proves Theorem~\ref{thm:asymptotic-phase}, and Section~\ref{sec:drift-examples} studies passage times, drift and oscillations. Appendix~\ref{app:aux} contains auxiliary estimates and examples.
\section{Preliminaries, phase calibration, and reformulation}\label{sec:prelim}

We use two translations of the profile. A minimizer of the initial energy measures the size of the data, while a weighted mean of the volume perturbation fixes the phase during the evolution.

\subsection{Viscous shock profile and basic properties}\label{subsec:profile}

By \cite[Theorem~1, preprint version]{HH20}, system \eqref{eq:ns-system} admits a smooth traveling wave $S(y) = (V(y), U(y))^\top$, unique up to translation, solving
\begin{equation}\label{eq:profile-ode}
\left\{\begin{aligned}
-s V' - U' &= 0, \\
-s U' + p(V)' &= \bigl(b(V) U'\bigr)', \\
S(\pm\infty) &= S_\pm,
\end{aligned}\right.
\end{equation}
where primes denote $\partial_y$. Integrating \eqref{eq:profile-ode} from $-\infty$ to $y$ gives $U - u_- = -s(V - v_-)$, $U' = -s V'$, and
\begin{equation*}
H(v):=s^2(v-v_-)+p(v)-p(v_-),\qquad g(v):=-\frac{v}{\mu s}H(v),\qquad V'=g(V).
\end{equation*}
By \eqref{eq:shock-cond}, $H(v_\pm)=0$. Strict convexity gives $H<0$ on $(v_+,v_-)$ and $H'(v_+)<0<H'(v_-)$. Thus $V'<0$, $U'=-sV'<0$, and $A:=-p'(V)$ satisfies $A'=-p''(V)V'>0$.

Fix $0<\theta_S<\min\{g'(v_-),-g'(v_+)\}$. Since
\begin{equation*}
\partial_y\log|V(y)-v_\pm| = \frac{g(V(y))}{V(y)-v_\pm},
\qquad
\lim_{y\to\pm\infty}\frac{g(V(y))}{V(y)-v_\pm} = g'(v_\pm),
\end{equation*}
integration gives exponential decay at rate $\theta_S$. Differentiating $V'=g(V)$ and using $U-u_\pm=-s(V-v_\pm)$ yields, for each integer $j\ge1$,
\begin{equation}\label{eq:profile-decay}
|S(y) - S_\pm| + |\partial_y^j S(y)| \le C_j e^{-\theta_S |y|} \qquad \text{for } \pm y \ge 0.
\end{equation}
Write $J=S_+-S_-=[v](1,-s)^\top=\int_\R S'(y)\,dy$.

For $a \in \R$, we have $S_a(y) = S(y) - \int_0^a S'(y - r)\,dr$. Since $S' \in L^1 \cap H^j$ for all $j \ge 0$ by \eqref{eq:profile-decay}, Fubini and Minkowski give $S_a - S \in L^1(\R) \cap H^j(\R)$ and
\begin{equation}\label{eq:translation-mass}
\int_\R \bigl(S_a(y) - S(y)\bigr)\,dy = -a J, \qquad \|S_a - S\|_{H^j} \le |a|\,\|S'\|_{H^j}.
\end{equation}

Since $e''(v)=A_0\gamma v^{-\gamma-1}$, Taylor's theorem gives, for $0<v\le R$ and $a\in[v_+,v_-]$,
\begin{equation}\label{eq:energy-lower}
Q(v \mid a) \ge \frac{1}{2} A_0 \gamma \max\{R, v_-\}^{-\gamma-1} |v - a|^2.
\end{equation}
Direct rearrangement also yields the three-point identity
\begin{equation}\label{eq:three-potential}
Q(v \mid b) = Q(v \mid a) + Q(a \mid b) + \bigl[p(b) - p(a)\bigr](v - a), \qquad v, a, b > 0.
\end{equation}

\subsection{Minimizing translate and initial phase calibration}\label{subsec:calibration}

\begin{lemma}\label{lem:minimizing-translate}
Let $\UU_0 = (v_0, u_0)^\top$ satisfy $f\in H^1(\R)$, $m_0 := \inf_\R v_0 > 0$, and $\sup_\R v_0 \le V_{\max}$. Then $a \mapsto \Em(\UU_0 \mid S_a)$ is continuous on $\R$ and diverges to $+\infty$ as $|a|$ tends to infinity, hence attains a global minimum at some $\xi_0 \in \R$.
\end{lemma}

\begin{proof}
By \eqref{eq:translation-mass}, $\UU_0 - S_a \in H^1(\R) \subset L^2(\R)$. Since $v_0$ takes values in $[m_0, V_{\max}]$ and $V_a$ takes values in $[v_+, v_-]$, the second derivative $e''$ is bounded on $[\min\{m_0, v_+\}, \max\{V_{\max}, v_-\}]$, so that $Q(v_0 \mid V_a) \le C_{\mathrm{data}}|v_0 - V_a|^2$ and $\Em(\UU_0 \mid S_a) < \infty$.

Applying \eqref{eq:three-potential} with $(v, a, b) = (v_0, V_a, V_{a+h})$ and expanding the kinetic energy yields
\begin{align*}
\Em(\UU_0 \mid S_{a+h}) - \Em(\UU_0 \mid S_a)
&= \int_\R \Bigl(Q(V_a \mid V_{a+h}) + \frac{1}{2}|U_a - U_{a+h}|^2\Bigr)\,dx \\
&\quad + \int_\R \bigl[p(V_{a+h}) - p(V_a)\bigr](v_0 - V_a)\,dx
 + \int_\R (U_a - U_{a+h})(u_0 - U_a)\,dx.
\end{align*}
Since $p'$ and $e''$ are bounded on $[v_+, v_-]$, Cauchy--Schwarz and \eqref{eq:translation-mass} imply
\begin{equation}\label{eq:shift-comp}
\bigl|\Em(\UU_0 \mid S_{a+h}) - \Em(\UU_0 \mid S_a)\bigr| \le C\bigl(h^2 + |h|\,\|\UU_0 - S_a\|_{L^2}\bigr),
\end{equation}
with a constant $C$ depending only on $S$ and the physical parameters. In particular, $a \mapsto \Em(\UU_0 \mid S_a)$ is continuous on $\R$.

Next, choose $R_0 > 0$ so that $|S(y) - S_\pm| \le |J|/4$ for $\pm y \ge R_0$. If $|a| > 2R_0$, then $|S_a(y) - S(y)| \ge |J|/2$ for all $y$ between $0$ and $a$ lying at distance at least $R_0$ from both endpoints, an interval of length $|a| - 2R_0$. Consequently,
\begin{equation*}
\|S_a - S\|_{L^2}^2 \ge \frac{|J|^2}{4}(|a| - 2R_0),
\end{equation*}
and by the reverse triangle inequality, $\|\UU_0 - S_a\|_{L^2} \ge \|S_a - S\|_{L^2} - \|\UU_0 - S\|_{L^2}$ diverges to $+\infty$ as $|a|$ tends to infinity. With $c_V := \tfrac{1}{2}\min\{1, A_0\gamma V_{\max}^{-\gamma-1}\}$, the lower bound \eqref{eq:energy-lower} gives
\begin{equation*}
\Em(\UU_0 \mid S_a) \ge c_V \|\UU_0 - S_a\|_{L^2}^2,
\end{equation*}
so $\Em(\UU_0 \mid S_a)$ also diverges to $+\infty$ as $|a|$ tends to infinity. Continuity and coercivity now ensure the existence of a global minimizer $\xi_0 \in \R$.
\end{proof}

Choose any minimizer $\xi_0$ from Lemma~\ref{lem:minimizing-translate}, so $\Em(\UU_0\mid S_{\xi_0})=\delta^2$. For a fixed $L>0$, to be chosen in \eqref{eq:param-order}, put $\chi(y)=\sech(y/L)$ and define
\begin{equation*}
J_\chi := \int_\R \chi V'\,dy < 0, \qquad W_\beta(y) := \UU_0(y + \xi_0 + \beta) - S(y), \qquad \mathcal{F}(\beta) := \int_\R \chi (W_\beta)_1\,dy,
\end{equation*}
where $(W_\beta)_1(y) = v_0(y + \xi_0 + \beta) - V(y)$. Since $\chi \in L^1 \cap L^\infty$ and $v_0, V \in L^\infty$, $\mathcal{F}$ is finite on $\R$; also $J_\chi < 0$ because $\chi > 0 > V'$.

\begin{lemma}\label{lem:initial-calibration}
Under the hypotheses of Lemma~\ref{lem:minimizing-translate}, for each $L>0$ there exist $c_{\mathrm{cal}}, C_{\mathrm{cal}}, \delta_{\mathrm{cal}} > 0$, depending only on $L$, $V_{\max}$, $S$, and the physical parameters, and independent of $\|\UU_0 - S\|_{H^1}$ and $m_0$, such that if $0 \le \delta \le \delta_{\mathrm{cal}}$, then $\mathcal{F}$ has a unique zero $\alpha_0$ in $[-c_{\mathrm{cal}}\delta, c_{\mathrm{cal}}\delta]$. Moreover,
\begin{equation}\label{eq:cal-energy}
|\alpha_0| \le c_{\mathrm{cal}}\delta, \qquad \Em\bigl(\UU_0(\cdot + \xi_0 + \alpha_0) \mid S\bigr) \le C_{\mathrm{cal}}\delta^2,
\end{equation}
and $\xi_0 + \alpha_0$ does not depend on the choice of minimizer $\xi_0$.
\end{lemma}

\begin{proof}
By translation invariance, $\Em(\UU_0(\cdot + \xi_0 + \beta) \mid S) = \Em(\UU_0 \mid S_{\xi_0 + \beta})$, and \eqref{eq:energy-lower} with $R = V_{\max}$ gives $\|\UU_0 - S_{\xi_0}\|_{L^2} \le c_V^{-1/2}\delta$. Applying \eqref{eq:shift-comp} with $a = \xi_0$ and $h = \beta$, together with Young's inequality, yields
\begin{equation*}
\Em\bigl(\UU_0(\cdot + \xi_0 + \beta) \mid S\bigr)
\le \delta^2 + C\bigl(\beta^2 + c_V^{-1/2}|\beta|\delta\bigr)
\le C_1(\delta^2 + \beta^2)
\end{equation*}
for a constant $C_1 > 0$ depending only on $V_{\max}$, $S$, and the physical parameters. Applying \eqref{eq:energy-lower} once more yields
\begin{equation*}
\|W_\beta\|_{L^2}
\le c_V^{-1/2}\Em\bigl(\UU_0(\cdot + \xi_0 + \beta) \mid S\bigr)^{1/2}
\le C_2(\delta + |\beta|),
\end{equation*}
where $C_2 := (C_1/c_V)^{1/2}$.

Writing
\begin{equation*}
\mathcal{F}(\beta) = \int_\R \chi(x - \xi_0 - \beta) v_0(x)\,dx - \int_\R \chi(y) V(y)\,dy
\end{equation*}
and using $\chi' \in L^1(\R)$ and $v_0 \in L^\infty(\R)$, we apply dominated convergence to obtain $\mathcal{F} \in C^1(\R)$ and to differentiate under the integral sign. The substitution $y = x - \xi_0 - \beta$ yields the first equality below; since $\lim_{y\to\pm\infty}\chi(y) = 0$ and $V \in L^\infty(\R)$, integration by parts on the profile term yields the second:
\begin{equation}\label{eq:phase-deriv}
\mathcal{F}'(\beta) = -\int_\R \chi'(y) v_0(y + \xi_0 + \beta)\,dy = J_\chi - \int_\R \chi'(y)(W_\beta)_1(y)\,dy.
\end{equation}

By Cauchy--Schwarz, $|\mathcal{F}(0)| \le C_F\delta$ with $C_F := C_2\|\chi\|_{L^2} > 0$. Set $c_{\mathrm{cal}} := 4C_F/|J_\chi|$. The continuous function $\psi(d) := \|S_d - S\|_{L^2}$ satisfies $\psi(d) > 0$ for all $d \ne 0$, since $V$ is strictly decreasing. From $S_d(y) - S(y) = -\int_0^d S'(y - r)\,dr$, the substitution $r = \theta d$ gives
\begin{equation*}
\frac{S_d(y) - S(y)}{d} = -\int_0^1 S'(y - \theta d)\,d\theta \qquad \text{for } d \ne 0.
\end{equation*}
By Minkowski's inequality and \eqref{eq:profile-decay}, this difference quotient converges to $-S'$ in $L^2(\R)$ as $d$ tends to zero, and therefore
\begin{equation*}
\lim_{d \to 0} \frac{\psi(d)}{|d|} = \|S'\|_{L^2} > 0.
\end{equation*}
Moreover, as shown in the proof of Lemma~\ref{lem:minimizing-translate}, $\psi(d)$ diverges to $+\infty$ as $|d|$ tends to infinity. Hence there exists a constant $c_S > 0$, depending only on $S$, such that
\begin{equation*}
\psi(d) \ge c_S|d| \quad \text{for } |d| \le 1, \qquad \psi(d) \ge c_S \quad \text{for } |d| \ge 1.
\end{equation*}

Set $c_d := 2/(c_S c_V^{1/2})$ and $M_{\mathrm{cal}} := c_{\mathrm{cal}} + c_d$, and choose $\delta_{\mathrm{cal}} > 0$ so that
\begin{equation*}
2 c_V^{-1/2}\delta_{\mathrm{cal}} < c_S, \qquad C_2\|\chi'\|_{L^2}(1 + M_{\mathrm{cal}})\delta_{\mathrm{cal}} \le \frac{|J_\chi|}{2}.
\end{equation*}
All constants depend only on $L$, $V_{\max}$, $S$, and the physical parameters. For $0 \le \delta \le \delta_{\mathrm{cal}}$ and $|\beta| \le M_{\mathrm{cal}}\delta$, \eqref{eq:phase-deriv} and Cauchy--Schwarz yield
\begin{equation*}
|\mathcal{F}'(\beta) - J_\chi|
\le \|\chi'\|_{L^2}\|(W_\beta)_1\|_{L^2}
\le C_2\|\chi'\|_{L^2}(1 + M_{\mathrm{cal}})\delta
\le \frac{|J_\chi|}{2}.
\end{equation*}
Since $J_\chi < 0$, it follows that $\mathcal{F}'(\beta) \le -|J_\chi|/2 < 0$ for all $|\beta| \le M_{\mathrm{cal}}\delta$.

If $\delta = 0$, then $\|W_0\|_{L^2} = 0$ gives $\mathcal{F}(0) = 0$, so $\alpha_0 = 0$ is unique on $\{0\}$. If $0 < \delta \le \delta_{\mathrm{cal}}$, the mean value theorem yields
\begin{align*}
\mathcal{F}(c_{\mathrm{cal}}\delta)
&\le \mathcal{F}(0) - \frac{|J_\chi|}{2}c_{\mathrm{cal}}\delta \le -C_F\delta < 0, \\
\mathcal{F}(-c_{\mathrm{cal}}\delta)
&\ge \mathcal{F}(0) + \frac{|J_\chi|}{2}c_{\mathrm{cal}}\delta \ge C_F\delta > 0,
\end{align*}
so strict monotonicity and the intermediate value theorem give a unique zero $\alpha_0 \in [-c_{\mathrm{cal}}\delta, c_{\mathrm{cal}}\delta]$. Setting $C_{\mathrm{cal}} := C_1(1 + c_{\mathrm{cal}}^2)$ yields \eqref{eq:cal-energy}.

Finally, let $\tilde\xi_0$ be another minimizer with calibrated shift $\tilde\alpha_0 \in [-c_{\mathrm{cal}}\delta, c_{\mathrm{cal}}\delta]$ and put $d := \tilde\xi_0 - \xi_0$. By translation invariance, the triangle inequality, and \eqref{eq:energy-lower},
\begin{equation*}
\psi(d) = \|S_{\tilde\xi_0} - S_{\xi_0}\|_{L^2}
\le \|\UU_0 - S_{\tilde\xi_0}\|_{L^2} + \|\UU_0 - S_{\xi_0}\|_{L^2}
\le 2 c_V^{-1/2}\delta < c_S.
\end{equation*}
By the lower bound on $\psi$, this estimate forces $|d| < 1$ and hence $c_S |d| \le \psi(d) \le 2 c_V^{-1/2}\delta$, so that $|d| \le c_d\delta$. Both $\alpha_0$ and $d + \tilde\alpha_0$ therefore lie in $[-M_{\mathrm{cal}}\delta, M_{\mathrm{cal}}\delta]$, where $\mathcal{F}' < 0$. Since both points are zeros of $\mathcal{F}$ by the two calibrations, we conclude that $\xi_0 + \alpha_0 = \tilde\xi_0 + \tilde\alpha_0$.
\end{proof}

\subsection{Perturbation system, shift modulation, and local well-posedness}\label{subsec:reformulation}

Given $\xi_0, \alpha_0$ from Lemmas~\ref{lem:minimizing-translate}--\ref{lem:initial-calibration} and a $C^1$ shift $\alpha(t)$ with $\alpha(0) = \alpha_0$, put $X(t) := \xi_0 + \alpha(t)$ and
\begin{equation}\label{eq:moving-coords}
y=x-st-X(t),\qquad W(t,y)=(z(t,y),w(t,y))^\top=\UU(t,y+st+X(t))-S(y).
\end{equation}
In this frame we write $v=V+z$ and $u=U+w$. Set $a=\dot X=\alpha'$, $\sigma=s+a$, $\Em(t)=\Em(\UU(t)\mid S_{st+X(t)})$, $b_0=b(V)$ and $Q=Q(v\mid V)$. Define
\begin{equation*}
P=p(v)-p(V),\qquad R_p=P+Az,\qquad \mathcal V=b(v)w_y+[b(v)-b_0]U'.
\end{equation*}
As $\partial_t|_y = \partial_t|_x + \sigma\partial_x$, subtracting \eqref{eq:profile-ode} from \eqref{eq:ns-system} and using $U' = -sV'$ yields
\begin{equation}\label{eq:pert-system}
\left\{\begin{aligned}
z_t &= \sigma z_y + w_y + a V', \\
w_t &= \sigma w_y - P_y + \mathcal{V}_y + a U'.
\end{aligned}\right.
\end{equation}
Testing the first equation of \eqref{eq:pert-system} by $\chi$ and integrating by parts gives
\begin{equation*}
\frac{d}{dt}\int_\R \chi z\,dy
= -\int_\R \chi'(s z + w)\,dy + a\biggl(J_\chi - \int_\R \chi' z\,dy\biggr).
\end{equation*}
To enforce
\begin{equation}\label{eq:orthogonality}
\ell W(t) := \int_\R \chi(y) z(t,y)\,dy = 0,
\end{equation}
we prescribe
\begin{equation}\label{eq:phase-ode}
\left\{\begin{aligned}
a(t) = \alpha'(t) &= \frac{\int_\R \chi'(y)\bigl(w(t,y) + s z(t,y)\bigr)\,dy}{J_\chi - \int_\R \chi'(y) z(t,y)\,dy}, \\
\alpha(0) &= \alpha_0.
\end{aligned}\right.
\end{equation}
Since $\ell W(0) = \mathcal{F}(\alpha_0) = 0$ by Lemma~\ref{lem:initial-calibration}, \eqref{eq:phase-ode} preserves \eqref{eq:orthogonality} while both $\UU$ and $\alpha$ exist. If $0 < v(t,y) < R$ for a fixed $R > 0$, then \eqref{eq:energy-lower} and Cauchy--Schwarz give
\begin{equation*}
\biggl|\int_\R \chi' z\,dy\biggr| + \biggl|\int_\R \chi'(w + s z)\,dy\biggr| \le C\sqrt{\Em(t)}.
\end{equation*}
Whenever $\bigl|\int_\R \chi' z\,dy\bigr| \le |J_\chi|/2$, the denominator satisfies $\bigl|J_\chi - \int_\R \chi' z\,dy\bigr| \ge |J_\chi|/2$, and hence $|a(t)| \le C\sqrt{\Em(t)}$ with $C = C(L, R, S, \text{physical parameters})$.

Since $U + sV = u_- + sv_-$ and $-\int_\R \chi' V\,dy = J_\chi$, the change of variables $x = y + st + \xi_0 + \alpha(t)$ rewrites the right-hand side of \eqref{eq:phase-ode} as
\begin{equation*}
-\frac{\int_\R \chi'(x - st - \xi_0 - \alpha(t))\bigl(u(t,x) + s v(t,x)\bigr)\,dx}{\int_\R \chi'(x - st - \xi_0 - \alpha(t)) v(t,x)\,dx}.
\end{equation*}
Because $\chi', \chi'' \in L^1(\R)$ and $v,u$ are continuous in time with values in $L^\infty(\R)$ on each local existence interval, this ratio is continuous in $(t, \alpha)$ and locally Lipschitz in $\alpha$ where the denominator is nonzero. By Picard--Lindel\"of, \eqref{eq:phase-ode} has a unique $C^1$ solution while the flow exists and the denominator stays nonzero.

Put $A_{\mathrm{lin}} := A - sb_0'$. As $b'(V)U' = -sb_0'$, we have $-P + \mathcal{V} = A_{\mathrm{lin}} z + b_0 w_y + N(W)$ with
\begin{equation}\label{eq:nonlin-flux}
N(W) := -R_p + \bigl[b(v) - b_0\bigr]w_y + \bigl[b(v) - b_0 - b'(V)z\bigr]U'.
\end{equation}
With $e_2=(0,1)^\top$ and the linearized operator
\begin{equation}\label{eq:lin-op}
\mathcal{L}W := \begin{pmatrix} s z_y + w_y \\ \partial_y(s w + A_{\mathrm{lin}} z + b_0 w_y) \end{pmatrix},
\end{equation}
we write \eqref{eq:pert-system} as
\begin{equation}\label{eq:vector-form}
W_t = \mathcal{L}W + e_2 \partial_y N(W) + a(S' + W_y).
\end{equation}
We keep $R_p = p(v) - p(V) - p'(V)z$ exact inside $N(W)$ instead of bounding it by $Cz^2$, since no uniform positive lower bound on $v$ is assumed in Sections~\ref{sec:compensated}--\ref{sec:observability}.

\begin{lemma}\label{lem:local-existence}
Suppose $\UU_0 = (v_0, u_0)^\top$ satisfies $\UU_0 - S \in H^1(\R)$ and $0 < m_0 \le v_0(x) \le M_0$ on $\R$. Then there exists $T_0 > 0$ such that \eqref{eq:ns-system} with initial data $\UU_0$ admits a unique strong solution $\UU = (v, u)^\top$ on $[0, T_0]$ satisfying
\begin{equation}\label{eq:local-class}
\UU - S \in C([0, T_0]; H^1(\R)), \qquad u - U \in L^2(0, T_0; H^2(\R)), \qquad \frac{m_0}{2} \le v(t,x) \le 2M_0
\end{equation}
for all $(t,x) \in [0, T_0] \times \R$. For fixed $S_\pm$ and physical parameters, $T_0 > 0$ is uniform over all data satisfying $m \le v_0 \le M$ and $\|\UU_0 - S\|_{H^1} \le K$ for any given $0 < m \le M$ and $K > 0$.
\end{lemma}

\begin{proof}
Rescaling the variables and unknowns by
\begin{equation*}
\widehat t = \frac{A_0}{\mu}t, \qquad \widehat x = \frac{\sqrt{A_0}}{\mu}x, \qquad \widehat v = v, \qquad \widehat u = \frac{u}{\sqrt{A_0}}
\end{equation*}
sets $A_0 = \mu = 1$ in \eqref{eq:ns-system} and maps $S$ to the profile
\begin{equation*}
\widehat S(\widehat x) = \biggl(V\Bigl(\frac{\mu\widehat x}{\sqrt{A_0}}\Bigr),\, \frac{1}{\sqrt{A_0}}U\Bigl(\frac{\mu\widehat x}{\sqrt{A_0}}\Bigr)\biggr)^\top
\end{equation*}
with endstates $\widehat S_\pm$. Fix a smooth monotone function $\bar S \in C^\infty(\R; \R^2)$ equal to $\widehat S_-$ for $\widehat x \le -1$ and to $\widehat S_+$ for $\widehat x \ge 1$. By \eqref{eq:profile-decay}, $\bar S - \widehat S \in H^2(\R)$, so the initial perturbation relative to $\bar S$ is bounded in $H^1(\R)$ in terms of $\|\UU_0 - S\|_{H^1}$ and $S$.

Applying \cite[Proposition~3.1, p.~14, preprint version]{KVW23} around $\bar S$ with outer bounds $m_0/2$ and $2M_0$ and an inner interval containing $[m_0, M_0]$ yields a unique solution satisfying (3.4) of \cite{KVW23} relative to $\bar S(\cdot - h)$ for a uniformly bounded shift $h$; in the uniform case, one takes outer bounds $m/2$ and $2M$ and an inner interval containing $[m, M]$. Since $\bar S' \in C_c^\infty(\R; \R^2)$, the same estimate as in \eqref{eq:translation-mass} gives
\begin{equation*}
\|\bar S(\cdot - h) - \bar S\|_{H^j} \le |h|\,\|\bar S'\|_{H^j} \qquad \text{for } j = 1, 2.
\end{equation*}
Combined with $\bar S - \widehat S \in H^2(\R)$, this bound removes the shift $h$ and transfers the regularity to $\widehat S$. Scaling back gives \eqref{eq:local-class} and a uniform existence time $T_0$.

Moreover, if $\UU - S \in C([0, T]; H^1(\R))$ and $v > 0$ on $[0, T] \times \R$, then $\{\UU(t) - S : t \in [0, T]\}$ is compact in $H^1(\R) \hookrightarrow C_0(\R)$, so $v(t,x) - V(x)$ tends to zero as $|x|$ tends to infinity, uniformly in $t \in [0, T]$. This uniform decay bounds $v$ away from zero outside some $[-R_T, R_T]$, and continuity together with positivity does so on $[0, T] \times [-R_T, R_T]$. Hence $v$ is uniformly bounded above and away from zero on $[0, T] \times \R$, so local uniqueness iterates across $[0, T]$.
\end{proof}

We now justify the distributional identities used below. On any compact $[0, T]$ where the strong solution from Lemma~\ref{lem:local-existence} and the $C^1$ shift $\alpha$ from \eqref{eq:phase-ode} exist with $0 < m_T \le v \le M_T$, \eqref{eq:translation-mass} and $\alpha \in C^1([0, T])$ give $W \in C([0, T]; H^1)$ and $w \in L^2(0, T; H^2)$. By the $H^1$ algebra property, the bounds on $v$, and \eqref{eq:profile-decay}, we have $r := \log(v/V) \in C([0, T]; H^1)$, $P \in C([0, T]; H^1)$, and $\mathcal{V} \in L^2(0, T; H^1)$. Then \eqref{eq:pert-system} gives $W_t \in L^2(0, T; L^2)$, justifying the chain rule for $\Em(t)$ and bounded or smoothly weighted quadratic forms of $W$. For $h>0$ and $R_h=(I-h^2\partial_y^2)^{-1}$ in Section~\ref{sec:compensated}, second derivatives of $L^2(0, T; H^1)$ fluxes are interpreted via $R_h\partial_y^2 = h^{-2}(R_h - I)$. In the subsequent heat convolution we may put all further derivatives on the Gaussian kernel.

For the effective velocity, set $D_\sigma := \partial_t - \sigma\partial_y$, $\xi := w - \mu r_y$, and $H_s := U - \mu(\log V)'$. In the moving frame, $D_\sigma(\log v)=u_y/v\in L^2(0,T;H^1)$. Subtracting $D_\sigma(\log V) = -\sigma(\log V)' = U'/V - a(\log V)'$, since $U' = -sV'$, gives
\begin{equation*}
D_\sigma r = \frac{u_y}{v} - \frac{U'}{V} + a(\log V)' = \frac{1}{\mu}\mathcal{V} + a(\log V)'
\end{equation*}
in distributions. Since $[\partial_y, D_\sigma] = 0$, applying $\mu\partial_y$ to this identity and subtracting the result from the second equation of \eqref{eq:pert-system} yields the distributional system
\begin{equation*}
\left\{\begin{aligned}
D_\sigma z &= w_y + a V', \\
D_\sigma \xi &= -P_y + a H_s'.
\end{aligned}\right.
\end{equation*}
As $-P_y + a H_s' \in C([0, T]; L^2)$, the pullback $\widetilde\xi(t,x) := \xi(t, x - st - \xi_0 - \alpha(t))$ satisfies $\partial_t\widetilde\xi(t,x)=(D_\sigma\xi)(t,x-st-X(t))$, so $\widetilde\xi \in H^1(0, T; L^2)$. Integrations by parts with $\xi_y = w_y - \mu r_{yy} \in C([0, T]; H^{-1})$ hold by $H^{-1}$--$H^1$ duality, and commutators with localized anti-derivatives hold in distributions. Note that $m_T > 0$ serves only to justify these identities on $[0, T]$ and never enters any low-order constant in Sections~\ref{sec:compensated}--\ref{sec:observability}.

Let $R_b\ge V_{\max}$ be the upper bound supplied by Lemma~\ref{lem:upper-bound} when the mechanical energy is at most one. Set $R=2R_b$. On an interval $[0, t_1]$ where the strong solution from Lemma~\ref{lem:local-existence} and the $C^1$ shift $\alpha$ from \eqref{eq:phase-ode} exist, we impose the bootstrap assumption
\begin{equation}\label{eq:bootstrap}
0 < v(t,y) < R, \qquad \Em(t) \le \delta_b^2 \le 1, \qquad \alpha(0) = \alpha_0, \qquad \ell W(t) = 0
\end{equation}
for all $(t,y) \in [0, t_1] \times \R$, with an auxiliary smallness parameter $\delta_b \in (0, 1]$. No bound on $\|\UU_0 - S\|_{H^1}$ and no common positive lower bound on $v$ are assumed in \eqref{eq:bootstrap}.
\section{Compensated orbital energy and filtered nonlinear flux}\label{sec:compensated}

We derive a compensated energy inequality for \eqref{eq:pert-system}--\eqref{eq:phase-ode}. The only term left to control is a localized observation of the smoothed perturbation. We also estimate the filtered flux and the commutators needed in Section~\ref{sec:observability}.

\subsection{Filtering, pressure comparisons, and localized anti-derivative variables}\label{subsec:filters-localized}

Fix smoothing scales $0<h\le1$ and $\eps>0$ and define the nonnegative, unit-mass Bessel and heat kernels
\begin{equation*}
B_h(y) = \frac{1}{2h}e^{-|y|/h}, \qquad
G_t(y) = \frac{1}{\sqrt{4\pi t}}e^{-y^2/(4t)} \quad \text{for } t>0.
\end{equation*}
Put $R_h g = B_h * g$; since $B_h''$ carries a jump mass $-h^{-2}\delta_0$, we have $(1 - h^2\partial_y^2)R_h g = g$. For $W = (z,w)^\top$, set $Z_1 = R_h W = (q,k)^\top$, $Z_2 = G_{\eps^2}*Z_1$, and $v_h = V + q$. With the same $L$ and $\chi$ as in Section~\ref{subsec:calibration}, put $\rho(y)=\sech(y/(2L))$, so that $\chi\le\rho$. Define
\begin{align}
D_\chi &= \int_\R \chi^2 \frac{-rP}{A}\,dy, &
W_\chi &= \int_\R \chi^2 w^2\,dy, &
D_u &= \int_\R b(v) w_y^2\,dy, \notag \\
m_h &= (v_h - v)\bigl[p(v) - p(v_h)\bigr], &
D_h &= h^{-2}\int_\R m_h\,dy + \int_\R [-p'(v_h)] q_y^2\,dy, \notag \\
O_2 &= \int_\R \rho |Z_2|^2\,dy, &
\mathcal{D} &= D_\chi + W_\chi + D_u + h^2 D_h. \label{eq:dissipations}
\end{align}
Since $\|B_h\|_{L^2}=(2\sqrt{h})^{-1}$, Cauchy--Schwarz gives $\|q\|_{L^\infty}\le(2\sqrt{h})^{-1}\|z\|_{L^2}$. Thus, for $\delta_b$ small relative to $h$, $v_h$ stays in a fixed compact subinterval of $(0,\infty)$, and monotonicity of $p$ ensures all terms in \eqref{eq:dissipations} are nonnegative. We work inside the a priori window
\begin{equation}\label{eq:window}
0 < v(t,y) \le R, \qquad \Em(t) \le \delta_b^2,
\end{equation}
where $R=2R_b$ as in \eqref{eq:bootstrap}. Write $d_0=-rP/A$.

\begin{lemma}\label{lem:pressure-comparisons}
Assume \eqref{eq:window}. There exists $C>0$, depending only on the shock profile, physical parameters and $R$, such that
\begin{equation}\label{eq:pw-a}
z^2 + r^2 \le C Q(v\mid V), \qquad z^2 + r^2 + R_p \le C d_0,
\end{equation}
and the logarithmic remainder $N_r := r - z/V$ satisfies
\begin{equation}\label{eq:pw-b}
|N_r| \le C Q(v\mid V), \qquad |N_r| \le C R_p.
\end{equation}
If moreover $v_h \in [a_*, a^*] \subset (0,\infty)$, then there exist $c,C>0$, depending also on $a_*$ and $a^*$, such that
\begin{equation}\label{eq:three-state}
m_h \ge c(v_h - v)^2, \qquad b(v)(v_h - v)^2 \le C m_h, \qquad R_p \le C m_h + C q^2.
\end{equation}
The viscosity $b(v) = \mu/v$ satisfies
\begin{equation}\label{eq:visc-comp}
b(v) - b(V) - b'(V)z = \frac{[b(v)-b(V)]^2}{b(v)} = \frac{\mu z^2}{v V^2} \le C R_p.
\end{equation}
Finally, for any fixed $v_b \in (0, v_+/2]$,
\begin{equation}\label{eq:aux-comp}
|zP| + b(v)z^2 + |z[b(v)-b(V)]| \le C d_0, \qquad \mathbf{1}_{\{v<v_b\}} b(v) \le C d_0.
\end{equation}
\end{lemma}

\begin{proof}
On $[v_+/2,R]$, uniformly in $V\in[v_+,v_-]$, the quantities $Q(v\mid V)$, $R_p$, and $d_0$ vanish quadratically at $v=V$ with strictly positive second derivatives. Therefore, on $[v_+/2,R]$,
\begin{equation*}
Q(v\mid V) \asymp R_p \asymp d_0 \asymp z^2, \qquad |r| \le C|z|, \qquad |N_r| \le Cz^2.
\end{equation*}
On $0<v<v_+/2$, since $p(v)=A_0v^{-\gamma}$ with $\gamma>1$, we have
\begin{equation*}
Q(v\mid V) \asymp v^{1-\gamma}, \qquad R_p \asymp v^{-\gamma}, \qquad d_0 \asymp v^{-\gamma}(1+|\log v|),
\end{equation*}
together with $z^2\le C$ and $|N_r|+|r|\le C(1+|\log v|)$. Because $\sup_{(0,v_+/2]}v^\alpha|\log v|^2<\infty$ for all $\alpha>0$, the bounds \eqref{eq:pw-a}--\eqref{eq:pw-b} follow on $(0,R]$.

For \eqref{eq:three-state}, let $a_*\le v_h\le a^*$ and set $\Delta=v_h-v$. Choose $0<\nu<\min\{a_*,v_+\}/2$ so that $p(\nu)\ge 2p(a_*)$. Since $0<v+\theta\Delta\le\max(R,a^*)$ for all $\theta\in[0,1]$ and $-p'$ has a positive lower bound on $(0,\max(R,a^*)]$,
\begin{equation*}
m_h = \Delta^2\int_0^1 [-p'(v+\theta\Delta)]\,d\theta \ge c\Delta^2.
\end{equation*}
For $v\ge \nu$, we have $b(v)\le\mu/\nu$ and, since $z=q-\Delta$,
\begin{equation*}
R_p \le Cz^2 \le 2C(\Delta^2+q^2).
\end{equation*}
For $0<v<\nu$, we have $\Delta\ge a_*-\nu>a_*/2$ and $p(v)-p(v_h)\ge p(v)/2$, which yields
\begin{equation*}
m_h \ge \frac{a_*}{4}p(v), \qquad b(v)\Delta^2 + R_p \le C(v^{-1}+v^{-\gamma}) \le Cp(v) \le Cm_h.
\end{equation*}
Combining both regimes establishes \eqref{eq:three-state}.

Direct substitution of $b(v)=\mu/v$ and $b'(V)=-\mu/V^2$ yields the identities in \eqref{eq:visc-comp}. The upper bound holds on $[v_+/2,R]$ since $R_p\asymp z^2$, and on $(0,v_+/2)$ since $v^{-1}\le Cv^{-\gamma}\le CR_p$. Finally, for any $0<v_b\le v_+/2$, the mean value theorem gives $|z|\le\max(v,V)|r|$ and hence
\begin{equation*}
|zP| \le \max(R,v_-)|rP| \le Cd_0,
\end{equation*}
while the remaining terms in \eqref{eq:aux-comp} are $O(z^2)\le Cd_0$ on $[v_+/2,R]$ and $O(v^{-1}+1)\le Cv^{-\gamma}\le Cd_0$ on $(0,v_+/2)$.
\end{proof}

Take $L>1$ with $2/L<\theta_S$, where $\theta_S$ is given in \eqref{eq:profile-decay}. Then $|S^{(j)}|\le C_j\chi^2$ for all $j\ge 1$, $S'/\chi\in L^2(\R)$, and $|\chi^{(j)}|\le C_j L^{-j}\chi$ for all $j\ge 0$, with $|\chi'|\le L^{-1}\chi$. Fix nonnegative $\psi\in C_c^\infty(\R)$ with $\int_\R\psi\,dy=1$ and $\supp\psi\subset[-R_\psi,R_\psi]$, and set $B_\psi(y)=\int_{-\infty}^y\psi(\zeta)\,d\zeta$. For a smooth weight $\varphi$ satisfying $|\varphi|,|\varphi'|\le C\chi$, define
\begin{equation}\label{eq:kernel-T}
\mathscr{T}_\varphi g(y) = \int_{-\infty}^y \varphi(\zeta)g(\zeta)\,d\zeta - B_\psi(y)\int_\R \varphi(\zeta)g(\zeta)\,d\zeta, \qquad
\ell_\varphi(g) = \int_\R \varphi(\zeta)g(\zeta)\,d\zeta,
\end{equation}
and write $T_\chi=\mathscr{T}_\chi$ and $C_\chi=\mathscr{T}_{\chi'}$. The kernel $K_\varphi(y,\zeta)=\varphi(\zeta)\{\mathbf{1}_{\{\zeta\le y\}}-B_\psi(y)\}$ vanishes in $y$ outside the interval spanned by $\zeta$ and $\pm R_\psi$ and has modulus at most $|\varphi(\zeta)|$, so its $L^1_y$, $L^2_y$, and $L^\infty_y$ norms are at most $C(1+|\zeta|)|\varphi(\zeta)|$, $C(1+|\zeta|)^{1/2}|\varphi(\zeta)|$, and $|\varphi(\zeta)|$, respectively. Since $|\varphi(\zeta)|^2/\rho(\zeta)\le Ce^{-3|\zeta|/(2L)}$, we have $\iint_{\R^2}|K_\varphi(y,\zeta)|^2\rho(\zeta)^{-1}\,d\zeta\,dy<\infty$. By Cauchy--Schwarz and Fubini's theorem, there exists $C_\varphi>0$, possibly depending on $L$, such that
\begin{align}
\|\mathscr{T}_\varphi g\|_{L^2} &\le C_\varphi \|g\|_{L^2(\rho\,dy)}, \label{eq:op-l2} \\
\|\mathscr{T}_\varphi g\|_{L^j} &\le C_\varphi \int_\R \rho|g|\,dy \qquad \text{for } j=1,2,\infty, \label{eq:op-l1}
\end{align}
and integration by parts gives
\begin{equation}\label{eq:op-deriv}
\mathscr{T}_\varphi \partial_y g = \varphi g - \mathscr{T}_{\varphi'} g.
\end{equation}
The same bounds \eqref{eq:op-l2}--\eqref{eq:op-l1} hold for $|\ell_\varphi(g)|$, with $\ell_\varphi(\partial_y g)=-\ell_{\varphi'}(g)$.

Put $O_1 = \int_\R\rho|Z_1|^2\,dy$. Since $I-R_h=-h^2\partial_y^2 R_h$, we have $\ell_\varphi(I-R_h)g=h^2\ell_{\varphi'}(\partial_y R_h g)$ and, by \eqref{eq:op-deriv}, $\mathscr{T}_\varphi z=\mathscr{T}_\varphi q-h^2(\varphi q_y-\mathscr{T}_{\varphi'}q_y)$, and similarly for $(w,k)$. Note that $\|q_y\|_{L^2}^2\le CD_h$, and since $b(v)\ge\mu/R$, we also have $\|k_y\|_{L^2}^2\le\|w_y\|_{L^2}^2\le CD_u$. Summing \eqref{eq:op-l2} over any fixed finite family of operators $\mathscr{T}=\mathscr{T}_\varphi$ gives
\begin{equation}\label{eq:op-highpass}
\sum_{\mathscr{T}}\bigl(\|\mathscr{T}z\|_{L^2}^2 + \|\mathscr{T}w\|_{L^2}^2\bigr) \le C O_1 + C h^4(D_h + D_u).
\end{equation}
Below, $C$ may depend on the shock profile, $R$, and the already chosen $L$, unless stated otherwise. Reduce $\delta_b$ so that $|a|\le C\delta_b$ in \eqref{eq:phase-ode} and $\sigma=s+a<s/2<0$. Moving the self-adjoint operator $1-h^2\partial_y^2$ onto $\chi'$ and noting that $(\chi'-h^2\chi''')/\sqrt{\rho}\in L^2(\R)$, we obtain from \eqref{eq:phase-ode} and \eqref{eq:orthogonality}
\begin{equation}\label{eq:phase-obs}
a^2 \le C O_1, \qquad
\int_\R \chi'(w + sz)\,dy = \int_\R (\chi' - h^2\chi''')(k + sq)\,dy.
\end{equation}

Recall $\xi=w-\mu r_y$ and $D_\sigma=\partial_t-\sigma\partial_y$. Define
\begin{equation*}
\Phi = T_\chi z, \quad \Psi = T_\chi w, \quad n = \int_\R \chi w\,dy + \mu\int_\R \chi' r\,dy, \quad
L_0 = \Psi + \mu C_\chi r, \quad K_0 = L_0 - \mu\chi r.
\end{equation*}
Applying $D_\sigma$ to \eqref{eq:kernel-T} yields
\begin{equation}\label{eq:trans-comm}
D_\sigma(\mathscr{T}_\varphi g) = \mathscr{T}_\varphi(D_\sigma g) + \sigma\psi\,\ell_\varphi(g) - \sigma\mathscr{T}_{\varphi'}g.
\end{equation}
Since $T_\chi r_y=\chi r-C_\chi r$, $T_\chi\xi=K_0$, $\ell_\chi(\xi)=n$, and $C_\chi r_y=\chi' r-\mathscr{T}_{\chi''}r$ by \eqref{eq:op-deriv}, applying $T_\chi$ to the effective velocity system for $(z,\xi)$ at the end of Section~\ref{subsec:reformulation} and using \eqref{eq:trans-comm} and $\ell W=0$ yields
\begin{equation}\label{eq:integrated-system}
\left\{
\begin{aligned}
D_\sigma \Phi &= (K_0)_y + \mu(\chi r)_y + F, \\
D_\sigma K_0 &= -\chi P + G,
\end{aligned}
\right.
\end{equation}
where $H_s$ is the shift-induced source coefficient in the $\xi$-equation and
\begin{align*}
F &= \psi n - \mu\chi' r - C_\chi w - \sigma C_\chi z + a T_\chi V', \\
G &= C_\chi P + \sigma\psi n - \sigma C_\chi w + \sigma\mu\chi' r - \sigma\mu\mathscr{T}_{\chi''}r + a T_\chi H_s'.
\end{align*}
Since $(K_0)_y=\chi w-\mu\chi r_y-\psi n$, the terms $\psi n$ and $\mu\chi' r$ cancel in the first line of \eqref{eq:integrated-system}, giving
\begin{equation}\label{eq:phi-phys}
D_\sigma \Phi = \chi w - C_\chi w - \sigma C_\chi z + a T_\chi V'.
\end{equation}
From $\Phi_y=\chi z$, $\lim_{y\to\pm\infty}\Phi(y)=0$, and the estimate $\int_y^\infty\chi^2\,d\zeta=L(1-\tanh(y/L))\le L\chi(y)^2$ for $y>0$, together with the symmetric bound on $(-\infty,y)$ for $y<0$, Cauchy--Schwarz gives
\begin{equation}\label{eq:phi-ptwise}
|\Phi(y)| \le C\sqrt{L}\,\delta_b \chi(y) \qquad \text{for all } y\in\R.
\end{equation}
By \eqref{eq:op-l2}--\eqref{eq:op-l1}, Lemma~\ref{lem:pressure-comparisons}, and \eqref{eq:window}, we obtain
\begin{equation*}
\|\Phi\|_{L^2}+\|\Psi\|_{L^2}+\|K_0\|_{L^2}+\|L_0\|_{L^\infty}+\|K_0\|_{L^1}\le C\delta_b.
\end{equation*}
No $L^\infty$ bound on $K_0$ is required.

\subsection{Compensated energy estimate}\label{subsec:compensated-energy}

\begin{proposition}\label{prop:compensated-energy}
For $L$ sufficiently large there are $h,\eps,\delta_0,c,C>0$ and an energy functional $\mathcal E_c$ with the following property. Every strong solution of \eqref{eq:pert-system}--\eqref{eq:phase-ode} satisfying \eqref{eq:window} with $\delta_b\le\delta_0$ obeys
\begin{equation*}
c\Em(t) \le \mathcal{E}_c(t) \le C\Em(t), \qquad \mathcal{E}_c'(t) + c\mathcal{D}(t) \le C O_2(t).
\end{equation*}
The differential inequality holds almost everywhere. In particular, on any such interval $[0,T]$,
\begin{equation*}
\sup_{0\le t\le T} \Em(t) + \int_0^T \mathcal{D}(t)\,dt \le C\Bigl\{\Em(0) + \int_0^T O_2(t)\,dt\Bigr\}.
\end{equation*}
\end{proposition}

\begin{proof}
We estimate the localized effective velocity first, then combine the mechanical energy with two cross terms to recover dissipation of the velocity and specific volume. The last step replaces $O_1$ by $O_2$ and fixes the parameters.

We first estimate the weighted effective energy
\begin{equation*}
E_I = \frac{1}{2}\int_\R \Bigl(\Phi^2 + \frac{K_0^2}{A}\Bigr)\,dy.
\end{equation*}
Testing \eqref{eq:integrated-system} against $(\Phi, K_0/A)$ and integrating by parts gives
\begin{equation*}
E_I' = \frac{\sigma}{2}\int_\R \frac{A'}{A^2}K_0^2\,dy - \int_\R \chi z K_0\,dy - \mu\int_\R \chi^2 z r\,dy - \int_\R \frac{\chi P K_0}{A}\,dy + \int_\R \Phi F\,dy + \int_\R \frac{K_0}{A}G\,dy.
\end{equation*}
Because $\sigma < 0$ and $A' = -p''(V)V' > 0$, the first term on the right-hand side is nonpositive. To cancel the singular pressure contribution, substitute $P = -Az + R_p$ and then $K_0 = L_0 - \mu\chi r$:
\begin{align}
-\int_\R \chi z K_0\,dy - \mu\int_\R \chi^2 z r\,dy - \int_\R \frac{\chi P K_0}{A}\,dy
&= -\int_\R \frac{\chi R_p L_0}{A}\,dy + \mu\int_\R \chi^2 r\Bigl(\frac{R_p}{A} - z\Bigr)\,dy \notag \\
&= -\int_\R \frac{\chi R_p L_0}{A}\,dy - \mu D_\chi, \label{eq:eff-cancel}
\end{align}
where we used $R_p/A - z = P/A$. Substituting \eqref{eq:eff-cancel} into the identity for $E_I'$ yields
\begin{equation}\label{eq:EI-exact}
E_I' + \mu D_\chi = \frac{\sigma}{2}\int_\R \frac{A'}{A^2}K_0^2\,dy - \int_\R \frac{\chi L_0 R_p}{A}\,dy + \int_\R \Phi F\,dy + \int_\R \frac{K_0}{A}G\,dy.
\end{equation}

To control the remainders in \eqref{eq:EI-exact}, we split $r = z/V + N_r$. By \eqref{eq:op-l1} and \eqref{eq:pw-a}--\eqref{eq:pw-b} in Lemma~\ref{lem:pressure-comparisons},
\begin{equation}\label{eq:log-rem}
\|\mathscr{T}_\varphi N_r\|_{L^2} + |\ell_\varphi(N_r)| \le C\min\Bigl\{\Em, \int_\R \rho R_p\,dy\Bigr\}.
\end{equation}
In particular, the square of the left-hand side is bounded by $C\delta_b^2 \int_\R \rho R_p\,dy$, and its product with any factor of size $C\delta_b$ is bounded by $C\delta_b \int_\R \rho R_p\,dy$. Moreover, \eqref{eq:three-state} implies the three-state pressure bound
\begin{equation}\label{eq:press-filter}
\int_\R \rho R_p\,dy \le C\int_\R m_h\,dy + C\int_\R \rho q^2\,dy \le C h^2 D_h + C O_1.
\end{equation}
Write $n = \int_\R \chi w\,dy + \mu\int_\R \chi'(z/V)\,dy + \mu\int_\R \chi' N_r\,dy$ and set
\begin{equation*}
\mathfrak{X} = O_1 + h^4(D_h + D_u) + \delta_b h^2 D_h, \qquad
B_1 = -C_\chi(Az) - \sigma C_\chi w - \sigma\mu\mathscr{T}_{\chi''}r + a T_\chi H_s'.
\end{equation*}
Combining \eqref{eq:op-highpass}, \eqref{eq:phase-obs}, \eqref{eq:log-rem}, and \eqref{eq:press-filter} with $\delta_b \le 1$, we obtain
\begin{equation}\label{eq:low-budget}
\|\Phi\|_{L^2}^2 + \|L_0\|_{L^2}^2 + |n|^2 + \|B_1\|_{L^2}^2 + \|C_\chi w\|_{L^2}^2 + \|C_\chi z\|_{L^2}^2 + a^2 \le C\mathfrak{X}.
\end{equation}
We now bound each error term on the right-hand side of \eqref{eq:EI-exact}, writing $C_\chi P = -C_\chi(Az) + C_\chi R_p$. First, since $\|L_0\|_{L^\infty} + \|K_0\|_{L^1} \le C\delta_b$ and $\|C_\chi R_p\|_{L^\infty} \le C\int_\R \rho R_p\,dy$ by \eqref{eq:op-l1}, estimate \eqref{eq:press-filter} gives
\begin{equation*}
\Bigl|-\int_\R \frac{\chi L_0 R_p}{A}\,dy + \int_\R \frac{K_0}{A}C_\chi R_p\,dy\Bigr| \le C\delta_b(h^2 D_h + O_1).
\end{equation*}
Second, by Cauchy--Schwarz and \eqref{eq:low-budget},
\begin{equation*}
\Bigl|\int_\R \Phi\bigl(\psi n - C_\chi w - \sigma C_\chi z + a T_\chi V'\bigr)\,dy\Bigr| \le C\mathfrak{X}.
\end{equation*}
Third, using $|\chi'| \le L^{-1}\chi$ and $\|\chi r\|_{L^2}^2 \le C D_\chi$ from \eqref{eq:pw-a}, we apply Young's inequality to obtain, for any $\eta > 0$,
\begin{equation*}
\Bigl|\mu\int_\R \Phi\chi' r\,dy\Bigr| \le \eta D_\chi + C_\eta \|\Phi\|_{L^2}^2 \le \eta D_\chi + C_\eta \mathfrak{X}.
\end{equation*}
Fourth, splitting $K_0 = L_0 - \mu\chi r$ and applying Young's inequality together with \eqref{eq:low-budget}, we get
\begin{equation*}
\Bigl|\int_\R \frac{K_0}{A}(B_1 + \sigma\psi n)\,dy\Bigr| \le \eta D_\chi + C_\eta\bigl(\|L_0\|_{L^2}^2 + \|B_1\|_{L^2}^2 + |n|^2\bigr) \le \eta D_\chi + C_\eta \mathfrak{X}.
\end{equation*}
Fifth, splitting $K_0 = L_0 - \mu\chi r$ once more and using $|\chi'| \le L^{-1}\chi$ together with $r^2 \le C d_0$ from \eqref{eq:pw-a}, we find
\begin{align*}
\Bigl|\sigma\mu\int_\R \frac{K_0\chi' r}{A}\,dy\Bigr|
&\le \Bigl|\sigma\mu\int_\R \frac{L_0\chi' r}{A}\,dy\Bigr| + \Bigl|\sigma\mu^2\int_\R \frac{\chi\chi' r^2}{A}\,dy\Bigr| \\
&\le \Bigl(\eta + \frac{C}{L}\Bigr)D_\chi + C_\eta \mathfrak{X},
\end{align*}
where the constant $C$ in $C/L$ is independent of $L,\eta,h,\eps,\delta_b$. Substituting these five estimates into \eqref{eq:EI-exact} gives
\begin{equation*}
E_I' + \Bigl(\mu - 3\eta - \frac{C}{L}\Bigr)D_\chi \le C_\eta \mathfrak{X}.
\end{equation*}
Fix $L$ large enough so that $2/L < \theta_S$ and $C/L \le \mu/8$, independently of $\eta,h,\eps,\delta_b$, and require $3\eta \le \mu/8$. Then, with $c_I = 3\mu/4$, there exists $C_\eta > 0$ such that
\begin{equation}\label{eq:EI-bound}
E_I' + c_I D_\chi \le C_\eta O_1 + C_\eta h^4(D_h + D_u) + C_\eta \delta_b h^2 D_h.
\end{equation}

We next recover the velocity dissipations $W_\chi$ and $D_u$. Define the cross functional
\begin{equation*}
I_v = \int_\R \Phi\chi w\,dy.
\end{equation*}
Differentiating $I_v$ using \eqref{eq:phi-phys} and the $w$-equation $D_\sigma w = -P_y + \mathcal{V}_y + a U'$ from \eqref{eq:pert-system}, where $\mathcal{V} = b(v)w_y + [b(v)-b(V)]U'$, and integrating by parts using $(\Phi\chi)_y = \chi^2 z + \Phi\chi'$, we obtain
\begin{align}
I_v' &= W_\chi + \int_\R (\chi^2 z + \Phi\chi')P\,dy - \int_\R (\chi^2 z + \Phi\chi')\mathcal{V}\,dy \notag \\
&\quad - \int_\R \chi w C_\chi w\,dy - \sigma\int_\R \chi w C_\chi z\,dy - \sigma\int_\R \Phi\chi' w\,dy + a\Bigl\{\int_\R \chi w T_\chi V'\,dy + \int_\R \Phi\chi U'\,dy\Bigr\}. \label{eq:Iv-exact}
\end{align}
We estimate each integral on the right-hand side of \eqref{eq:Iv-exact} with the same small parameter $\eta > 0$. By Cauchy--Schwarz, Young's inequality, and \eqref{eq:aux-comp}, which gives $b(v)z^2 \le C d_0$,
\begin{equation*}
\Bigl|\int_\R \chi^2 z b(v) w_y\,dy\Bigr| \le \frac{\eta}{2} D_u + C_\eta D_\chi.
\end{equation*}
For $\int_\R \Phi\chi' b(v) w_y\,dy$, split the integral at $v = v_b$ with $v_b = v_+/2$. On $\{v \ge v_b\}$, we have $b(v) \le \mu/v_b$ and $|\Phi\chi'| \le C|\Phi|$, so
\begin{equation*}
\Bigl|\int_{\{v\ge v_b\}} \Phi\chi' b(v) w_y\,dy\Bigr| \le \frac{\eta}{4}D_u + C_\eta\|\Phi\|_{L^2}^2.
\end{equation*}
On $\{v < v_b\}$, the pointwise bound \eqref{eq:phi-ptwise} and \eqref{eq:aux-comp} give
\begin{equation*}
|\Phi\chi'|b(v)^{1/2} \le C\sqrt{L}\,\delta_b \chi^2 b(v)^{1/2} \le C_L\delta_b \chi d_0^{1/2},
\end{equation*}
so
\begin{equation*}
\Bigl|\int_{\{v< v_b\}} \Phi\chi' b(v) w_y\,dy\Bigr| \le \frac{\eta}{4}D_u + C_\eta \delta_b^2 D_\chi.
\end{equation*}
Adding these two contributions gives
\begin{equation*}
\Bigl|\int_\R \Phi\chi' b(v) w_y\,dy\Bigr| \le \frac{\eta}{2}D_u + C_\eta \|\Phi\|_{L^2}^2 + C_\eta \delta_b^2 D_\chi.
\end{equation*}
Next, \eqref{eq:aux-comp} gives $|zP| + |z[b(v)-b(V)]| \le C d_0$, so
\begin{equation*}
\Bigl|\int_\R \chi^2 z P\,dy - \int_\R \chi^2 z[b(v)-b(V)]U'\,dy\Bigr| \le C D_\chi.
\end{equation*}
To estimate $\int_\R \Phi\chi' P\,dy$, split $P = -Az + R_p$. By Young's inequality, \eqref{eq:phi-ptwise}, and \eqref{eq:pw-a},
\begin{align*}
\Bigl|\int_\R \Phi\chi' P\,dy\Bigr|
&\le \Bigl|\int_\R \Phi\chi' A z\,dy\Bigr| + \Bigl|\int_\R \Phi\chi' R_p\,dy\Bigr| \\
&\le \eta D_\chi + C_\eta \|\Phi\|_{L^2}^2 + C\delta_b \int_\R \chi^2 R_p\,dy
\le (\eta + C\delta_b) D_\chi + C_\eta \|\Phi\|_{L^2}^2.
\end{align*}
Similarly, using \eqref{eq:visc-comp} to split $b(v) - b(V) = b'(V)z + O(R_p)$, we obtain
\begin{equation*}
\Bigl|\int_\R \Phi\chi'[b(v)-b(V)]U'\,dy\Bigr| \le \eta D_\chi + C_\eta \|\Phi\|_{L^2}^2 + C\delta_b D_\chi.
\end{equation*}
By Young's inequality, allocating weight $1/24$ on $W_\chi$ to each of the three terms,
\begin{equation*}
\Bigl|\int_\R \chi w C_\chi w\,dy + \sigma\int_\R \chi w C_\chi z\,dy + \sigma\int_\R \Phi\chi' w\,dy\Bigr| \le \frac{1}{8}W_\chi + C\mathfrak{X},
\end{equation*}
and likewise, since $|T_\chi V'| \le C\chi$ and $|U'| \le C\chi$,
\begin{equation*}
|a|\Bigl|\int_\R \chi w T_\chi V'\,dy + \int_\R \Phi\chi U'\,dy\Bigr| \le \frac{1}{8}W_\chi + C(a^2 + \|\Phi\|_{L^2}^2).
\end{equation*}
Substituting all these bounds into \eqref{eq:Iv-exact} and applying \eqref{eq:low-budget} with $\delta_b \le 1$, we arrive at
\begin{equation}\label{eq:Iv-bound}
I_v' \ge \frac{3}{4}W_\chi - C_v D_\chi - \eta D_u - C_\eta O_1 - C_\eta h^4(D_h + D_u) - C_\eta \delta_b h^2 D_h,
\end{equation}
for a constant $C_v = C_v(\eta) > 0$.

To pair with $I_v$, we compute the derivative of the modulated mechanical energy $\Em$. Recall that $Q_v(v\mid V) = -P$ and $Q_y(v\mid V) = -P v_y - A z V' = -P z_y - R_p V'$. We test the perturbation equations $z_t = \sigma z_y + w_y + a V'$ and $w_t = \sigma w_y - P_y + \mathcal{V}_y + a U'$ against $(-P, w)$ and integrate over $\R$. The terms $-P w_y$ and $-w P_y$ cancel. Using $\sigma = s + a$, $sV' = -U'$, and $R_p - P = Az$, we obtain
\begin{equation*}
\sigma\int_\R (-P z_y)\,dy - a\int_\R P V'\,dy = \sigma\int_\R R_p V'\,dy - a\int_\R P V'\,dy = -\int_\R U' R_p\,dy + a\int_\R A z V'\,dy.
\end{equation*}
Hence
\begin{equation}\label{eq:mech-exact}
\Em' + D_u = -\int_\R U' R_p\,dy - \int_\R [b(v)-b(V)]U' w_y\,dy + a\int_\R (w U' + A z V')\,dy.
\end{equation}
Using $|U'| + |V'| \le C\chi^2$ together with \eqref{eq:pw-a} and \eqref{eq:visc-comp}--\eqref{eq:aux-comp}, we estimate the three terms on the right-hand side of \eqref{eq:mech-exact} as follows. First,
\begin{equation*}
\Bigl|\int_\R U' R_p\,dy\Bigr| \le C D_\chi.
\end{equation*}
Second, by \eqref{eq:visc-comp}, $[b(v)-b(V)]^2/b(v) \le C R_p \le C d_0$, so Young's inequality gives
\begin{equation*}
\Bigl|\int_\R [b(v)-b(V)]U' w_y\,dy\Bigr| \le \frac{1}{4}D_u + C\int_\R |U'|^2 \frac{[b(v)-b(V)]^2}{b(v)}\,dy \le \frac{1}{4}D_u + C D_\chi.
\end{equation*}
Third, by Young's inequality and \eqref{eq:phase-obs},
\begin{equation*}
|a|\Bigl|\int_\R (w U' + A z V')\,dy\Bigr| \le \frac{1}{8}W_\chi + C D_\chi + C a^2 \le \frac{1}{8}W_\chi + C D_\chi + C O_1.
\end{equation*}
Substituting these three bounds into \eqref{eq:mech-exact} yields
\begin{equation}\label{eq:mech-bound}
\Em' + \frac{3}{4}D_u \le C_m D_\chi + \frac{1}{8}W_\chi + C O_1,
\end{equation}
with a constant $C_m > 0$ independent of $\eta,h,\eps,\delta_b$.

Now require $\eta < 1/8$, so that $3/4 - \eta > 5/8$. Combining \eqref{eq:EI-bound}, \eqref{eq:Iv-bound}, and \eqref{eq:mech-bound} with a small weight $\tau > 0$ such that $\tau(C_v + C_m) \le c_I/4$, we obtain
\begin{equation}\label{eq:Fc-bound}
\bigl[E_I + \tau(\Em - I_v)\bigr]' + \frac{3c_I}{4}D_\chi + \frac{5\tau}{8}(W_\chi + D_u) \le C_\eta O_1 + C_\eta h^4(D_h + D_u) + C_\eta \delta_b h^2 D_h,
\end{equation}
where we used $\tau \le 1$ to absorb $\tau$ into $C_\eta$ on the right-hand side.

We next recover the specific-volume dissipation $D_h$. Consider the filtered pairing
\begin{equation*}
J_h = \langle z, R_h w_y\rangle = \int_\R z (R_h w_y)\,dy.
\end{equation*}
When we differentiate $J_h$ along \eqref{eq:pert-system}, the transport terms $\sigma\langle z_y, R_h w_y\rangle + \sigma\langle z, R_h w_{yy}\rangle$ cancel because $R_h$ is self-adjoint and commutes with $\partial_y$. Using $q = R_h z$ and $q_{yy} = h^{-2}(q - z)$, we integrate by parts to write $\langle z, R_h P_{yy}\rangle = \langle q_{yy}, P\rangle = h^{-2}\langle q - z, P\rangle$, and similarly for $\mathcal{V}$. Thus
\begin{equation}\label{eq:Jh-exact}
J_h' + h^{-2}\int_\R (q - z)P\,dy = \langle w_y,R_h w_y\rangle + h^{-2}\int_\R (q - z)\mathcal{V}\,dy + a\bigl\{\langle V', R_h w_y\rangle + \langle z, R_h U''\rangle\bigr\}.
\end{equation}
To evaluate the pressure integral on the left-hand side, split $P = [p(v) - p(v_h)] + [p(v_h) - p(V)]$, note that $q - z = v_h - v$, and use $q - z = h^2 q_{yy}$ on the second part:
\begin{align*}
h^{-2}\int_\R (q - z)P\,dy
&= h^{-2}\int_\R m_h\,dy - \int_\R q_y\,\partial_y\bigl[p(v_h) - p(V)\bigr]\,dy \\
&= h^{-2}\int_\R m_h\,dy + \int_\R [-p'(v_h)]q_y^2\,dy + \int_\R [p'(V) - p'(v_h)]V' q_y\,dy \\
&= D_h + \int_\R [p'(V) - p'(v_h)]V' q_y\,dy.
\end{align*}
Since $|V'|^2 \le C\rho$ and $v_h$ lies in a compact subinterval of $(0,\infty)$, Young's inequality gives
\begin{equation*}
\Bigl|\int_\R [p'(V) - p'(v_h)]V' q_y\,dy\Bigr| \le C\|\sqrt{\rho}q\|_{L^2}\|q_y\|_{L^2} \le \eta D_h + C_\eta O_1.
\end{equation*}
For the right-hand side of \eqref{eq:Jh-exact}, since $b(v) \ge \mu/R$, we have
\begin{equation*}
\langle w_y, R_h w_y\rangle \le \|w_y\|_{L^2}^2 \le C D_u.
\end{equation*}
Integrating by parts in the phase term and applying \eqref{eq:phase-obs} gives
\begin{equation*}
\bigl|a\bigl\{\langle V', R_h w_y\rangle + \langle z, R_h U''\rangle\bigr\}\bigr|
= |a|\Bigl|-\int_\R V'' k\,dy + \int_\R U'' q\,dy\Bigr|
\le C|a|O_1^{1/2} \le C O_1.
\end{equation*}
For the viscous term $h^{-2}\int_\R (q-z)\mathcal{V}\,dy$, recall $\mathcal{V} = b(v)w_y + [b(v)-b(V)]U'$. Using $b(v)(v_h-v)^2 \le C m_h$ from \eqref{eq:three-state} and Cauchy--Schwarz, we obtain
\begin{equation*}
h^{-2}\int_\R |q - z|\,b(v)|w_y|\,dy \le C h^{-1} D_h^{1/2} D_u^{1/2} \le \eta D_h + C_\eta h^{-2} D_u.
\end{equation*}
For the remaining part, Cauchy--Schwarz, \eqref{eq:three-state}, and \eqref{eq:visc-comp}, which implies $[b(v)-b(V)]^2/b(v) \le C d_0$, yield
\begin{equation*}
h^{-2}\int_\R |q - z|\,|b(v)-b(V)|\,|U'|\,dy \le C h^{-1} D_h^{1/2} D_\chi^{1/2} \le \eta D_h + C_\eta h^{-2} D_\chi.
\end{equation*}
Collecting these estimates in \eqref{eq:Jh-exact} and imposing $3\eta \le 1/2$, we retain $c_J = 1/2$ on $D_h$ and obtain, for $0 < h \le 1$,
\begin{equation}\label{eq:Jh-bound}
J_h' + c_J D_h \le C_\eta h^{-2}(D_u + D_\chi) + C_\eta O_1.
\end{equation}

Finally, we form the compensated orbital energy functional
\begin{equation*}
\mathcal{E}_c = E_I + \tau(\Em - I_v) + \kappa h^2 J_h,
\end{equation*}
with a small constant $\kappa > 0$. To replace the intermediate observation $O_1$ by $O_2$, note that $\rho \le 1$ and, by Plancherel's theorem with the elementary inequality $(1 - e^{-\eps^2\xi^2})^2 \le \eps^2\xi^2$,
\begin{equation*}
O_1 \le 2 O_2 + 2\|Z_1 - Z_2\|_{L^2}^2 \le 2 O_2 + 2\eps^2 \|\partial_y Z_1\|_{L^2}^2.
\end{equation*}
Since $\|\partial_y Z_1\|_{L^2}^2 = \|q_y\|_{L^2}^2 + \|k_y\|_{L^2}^2 \le C(D_h + D_u) \le C h^{-2}(D_u + h^2 D_h)$ for $0 < h \le 1$, we arrive at
\begin{equation}\label{eq:obs-replace}
O_1 \le 2 O_2 + C(\eps/h)^2 (D_u + h^2 D_h).
\end{equation}
For each $\kappa>0$, let $c_c = \min\{5\tau/16, c_J\kappa/2\}$ be the retained coefficient of $D_u + h^2 D_h$ after adding \eqref{eq:Fc-bound} and $\kappa h^2$ times \eqref{eq:Jh-bound} before replacing $O_1$. We fix the parameters sequentially in the order $L>1$, $\eta>0$, $\tau\in(0,1]$, $\kappa\in(0,1]$, $h\in(0,1]$, $\eps>0$, and $\delta_0\in(0,1]$, where each generic constant $C>0$ depends only on the shock profile, $R$, and the parameters fixed strictly earlier. Specifically, choosing $L$ sufficiently large, then $\eta$, $\tau$, $\kappa$, $h$, $\eps$, and finally $\delta_0$ sufficiently small in turn, we enforce
\begin{equation}\label{eq:param-order}
\begin{aligned}
&\frac{2}{L}<\theta_S, \quad \frac{C}{L}\le \frac{\mu}{8}, \quad \eta<\frac{1}{8}, \quad 3\eta\le\min\Bigl\{\frac{\mu}{8},\frac{1}{2}\Bigr\}, \quad \tau(C_v+C_m)\le\frac{c_I}{4}, \quad C\tau\le\frac{1}{4}, \\
&C\kappa\le\frac{1}{4}\min\{c_I,\tau\}, \quad Ch^2\le\frac{c_J\kappa}{4}, \quad Ch^4\le\frac{\tau}{16}, \quad C\kappa h\le\frac{\tau}{8}, \quad C\Bigl(\frac{\eps}{h}\Bigr)^2\le\frac{c_c}{4}, \\
&C\delta_0\le\frac{c_J\kappa}{4}, \quad Ch^{-1/2}\delta_0\le\frac{v_+}{4}, \quad C\delta_0\le\frac{|J_\chi|}{2}, \quad \sup_{\delta_b\le\delta_0}|a|\le\frac{|s|}{2},
\end{aligned}
\end{equation}
where the supremum is taken over all states satisfying \eqref{eq:window} with $\delta_b\le\delta_0$. In particular, the last four inequalities ensure that $C\delta_b\le c_J\kappa/4$, $Ch^{-1/2}\delta_b\le v_+/4$, $C\delta_b\le |J_\chi|/2$, and $|a|\le |s|/2$ for all $\delta_b\le\delta_0$. Under \eqref{eq:param-order}, adding \eqref{eq:Fc-bound} and $\kappa h^2$ times \eqref{eq:Jh-bound} yields
\begin{equation*}
\mathcal{E}_c' + \frac{c_I}{2}D_\chi + \frac{5\tau}{8}W_\chi + c_c(D_u + h^2 D_h) \le C O_1.
\end{equation*}
Substituting \eqref{eq:obs-replace} and using the choice of $\eps$ in \eqref{eq:param-order} to absorb the term $C(\eps/h)^2(D_u + h^2 D_h)$ into $c_c(D_u + h^2 D_h)$, we obtain $\mathcal{E}_c' + c\mathcal{D} \le C O_2$.

To verify equivalence of $\mathcal{E}_c$ and $\Em$, observe first that $E_I \le C\Em$ by \eqref{eq:op-l2} and \eqref{eq:pw-a}. Next, $|I_v| \le \|\Phi\|_{L^2}\|\chi w\|_{L^2} \le C E_I^{1/2}\Em^{1/2}$, so Young's inequality and $C\tau \le 1/4$ give
\begin{equation*}
\tau|I_v| \le \frac{1}{4}E_I + \frac{\tau}{4}\Em.
\end{equation*}
Finally, integrating by parts gives $|J_h| = |-\langle q_y, w\rangle| \le \|q_y\|_{L^2}\|w\|_{L^2}$. Since $|\xi|/(1+h^2\xi^2) \le (2h)^{-1}$, we have $\|q_y\|_{L^2} \le (2h)^{-1}\|z\|_{L^2}$, whence, by the choice of $h$ in \eqref{eq:param-order},
\begin{equation*}
\kappa h^2|J_h| \le C\kappa h\Em \le \frac{\tau}{8}\Em.
\end{equation*}
Consequently,
\begin{equation*}
\frac{5\tau}{8}\Em \le \frac{3}{4}E_I + \frac{5\tau}{8}\Em \le \mathcal{E}_c \le \frac{5}{4}E_I + \frac{11\tau}{8}\Em \le C\Em.
\end{equation*}
Integrating $\mathcal{E}_c' + c\mathcal{D} \le C O_2$ over $[0,t]$ and applying this equivalence yields the integrated inequality. In Section~\ref{sec:observability}, the parameters $L,\eta,\tau,\kappa,h,\eps$ remain fixed as in \eqref{eq:param-order}, while the energy threshold $\delta_b \le \delta_0$ is reduced further after fixing the observability parameters. This completes the proof.
\end{proof}

\subsection{Smoothing bounds and filtered nonlinear flux}\label{subsec:filtered-flux}

\begin{lemma}\label{lem:smoothing-bounds}
Assume \eqref{eq:window} and \eqref{eq:param-order}. For each integer $j\ge 1$, there exists $C_{h,\eps,j}>0$, independent of $\inf v$ and $t$, such that
\begin{equation}\label{eq:smooth-bounds}
\|W - Z_2\|_{L^2}^2 + \|\partial_y^j Z_2\|_{L^2}^2 \le C_{h,\eps,j}\mathcal{D}, \qquad
\|Z_2\|_{H^j} \le C_{h,\eps,j}\sqrt{\Em}.
\end{equation}
\end{lemma}

\begin{proof}
By \eqref{eq:three-state} and the identity $z-q=-(v_h-v)$, we have
\begin{equation*}
\|z-q\|_{L^2}^2 + h^2\|q_y\|_{L^2}^2 \le Ch^2 D_h.
\end{equation*}
For $k=R_h w$, Plancherel's theorem and the lower bound $b(v)\ge\mu/R$ give
\begin{equation*}
\|w-k\|_{L^2}^2 \le h^2\|w_y\|_{L^2}^2 \le Ch^2 D_u, \qquad \|k_y\|_{L^2}^2 \le \|w_y\|_{L^2}^2 \le CD_u,
\end{equation*}
so $\|W-Z_1\|_{L^2}^2+\|\partial_y Z_1\|_{L^2}^2\le C_h\mathcal{D}$. From the elementary inequality $(1-e^{-\eps^2\xi^2})^2\le\eps^2\xi^2$, we obtain
\begin{equation*}
\|Z_1-Z_2\|_{L^2}^2 \le \eps^2\|\partial_y Z_1\|_{L^2}^2 \le C_h\eps^2\mathcal{D},
\end{equation*}
whence $\|W-Z_2\|_{L^2}^2\le C_{h,\eps}\mathcal{D}$. For every integer $j\ge 1$, Young's convolution inequality yields
\begin{equation*}
\|\partial_y^j Z_2\|_{L^2} \le \|\partial_y^{j-1}G_{\eps^2}\|_{L^1}\|\partial_y Z_1\|_{L^2} \le C_{h,\eps,j}\sqrt{\mathcal{D}}.
\end{equation*}
Finally, for every integer $0\le m\le j$, Young's inequality and \eqref{eq:pw-a} give
\begin{equation*}
\|\partial_y^m Z_2\|_{L^2} \le \|\partial_y^m G_{\eps^2}\|_{L^1}\|B_h\|_{L^1}\|W\|_{L^2} \le C_{\eps,m}\sqrt{\Em}.
\end{equation*}
Combining these bounds proves \eqref{eq:smooth-bounds}.
\end{proof}

Set $K=G_{\eps^2}*B_h$, and denote convolution with $K$ by the same symbol. Write $Z=Z_2=KW=(Q_2,k_2)^\top$, $q=R_h z$, and $[K,d]g=K(dg)-dKg$. In $N(Z)$ we use \eqref{eq:nonlin-flux} with $(z,w,v)$ replaced by $(Q_2,k_2,V+Q_2)$. Define $F_{\mathrm{lin}}=[K,A_{\mathrm{lin}}]z+[K,b_0]w_y$ and $H_2=KN(W)-N(Z)$. Applying $K$ to \eqref{eq:vector-form} gives
\begin{equation}\label{eq:filtered-vector}
Z_t = \mathcal{L}Z + e_2 \partial_y\bigl\{F_{\mathrm{lin}} + N(Z) + H_2\bigr\} + a(KS' + Z_y).
\end{equation}

\begin{proposition}\label{prop:filtered-flux}
Assume \eqref{eq:window} and \eqref{eq:param-order}. For each integer $m\ge 0$, there exists $C_m > 0$, possibly depending on $h$ and $\eps$ but independent of $\inf v$ and $t$, such that
\begin{equation}\label{eq:flux-w-m1}
\|H_2(t)\|_{W^{m,1}} \le C_m\bigl(\mathcal{D}(t) + O_2(t)\bigr).
\end{equation}
\end{proposition}

\begin{proof}
Since $e^{-|u|/h}\le B_h(r-u)/B_h(r)\le e^{|u|/h}$, the derivatives $K^{(j)}(r)=\int_\R G_{\eps^2}^{(j)}(u)B_h(r-u)\,du$ satisfy
\begin{equation}\label{eq:kernel-equiv}
K(r) \ge c B_h(r), \qquad |K^{(j)}(r)| \le C_j B_h(r) \le C_j' K(r) \qquad \text{for all } j\ge 0,
\end{equation}
with $c=\int_\R G_{\eps^2}(u)e^{-|u|/h}\,du>0$. Put $d(x,y)=z(y)-Q_2(x)$. Because $K\ge 0$, $\int_\R K\,dy=1$, and $K*z=Q_2$, Fubini's theorem gives
\begin{equation*}
\iint_{\R^2}K(x-y)d(x,y)^2\,dy\,dx = \|z\|_{L^2}^2 - \|Q_2\|_{L^2}^2.
\end{equation*}
The identity $z-q=-h^2 q_{yy}$ yields $\|z\|_{L^2}^2-\|q\|_{L^2}^2=\|z-q\|_{L^2}^2+2h^2\|q_y\|_{L^2}^2$, while the inequality $1-e^{-2\eps^2\xi^2}\le 2\eps^2\xi^2$ yields $\|q\|_{L^2}^2-\|Q_2\|_{L^2}^2\le 2\eps^2\|q_y\|_{L^2}^2$. By \eqref{eq:three-state}, it follows that
\begin{equation}\label{eq:variance}
\iint_{\R^2} K(x-y)d(x,y)^2\,dy\,dx = \|z\|_{L^2}^2 - \|Q_2\|_{L^2}^2 \le \|z - q\|_{L^2}^2 + 2(h^2 + \eps^2)\|q_y\|_{L^2}^2 \le C\mathcal{D}.
\end{equation}
For $\Omega(x,y)=|V(y)-V(x)|+|U'(y)-U'(x)|$, pick $\lambda\in(1/(2L),\min\{\theta_S,1/(2h)\})$, which is possible because $2/L<\theta_S$ and $h<L$. By \eqref{eq:profile-decay}, $\Omega(x,y)\le C|x-y|e^{-\lambda|x|+\lambda|x-y|}$. Integrating against $K(x-y)\le C_0(2h)^{-1}e^{-|x-y|/h}$ gives
\begin{equation}\label{eq:moment}
\int_\R K(x-y)\bigl(\Omega(x,y) + \Omega(x,y)^2\bigr)\,dy \le C\bigl(e^{-\lambda|x|} + e^{-2\lambda|x|}\bigr) \le C\rho(x).
\end{equation}
Set $\mathfrak{B}=\{y\in\R:v(y)<v_b\}$, with $0<v_b<v_+/4$ and $p(v_b)\ge 2p(v_+/2)$. By \eqref{eq:param-order}, we have $\|Q_2\|_{L^\infty}\le\|q\|_{L^\infty}\le v_+/4\le v_+/2$, so $v_h\ge v_+/2$ and $m_h\ge cp(v)$ on $\mathfrak{B}$, giving
\begin{equation*}
\int_{\mathfrak{B}}p(v)\,dy \le Ch^2 D_h \le C\mathcal{D}.
\end{equation*}

For the pressure and profile-viscosity terms, let $\mathfrak{R}_\varphi(a_0,r_0)=\varphi(a_0+r_0)-\varphi(a_0)-\varphi'(a_0)r_0$ for $\varphi\in\{p,b\}$, and let $F(x,r_0)$ denote either $\mathfrak{R}_p(V(x),r_0)$ or $U'(x)\mathfrak{R}_b(V(x),r_0)$. Then $F(x,0)=F_r(x,0)=0$ and $V+Q_2\ge v_+/2$. Keeping $V(y)$ fixed in the Taylor expansion, write
\begin{align*}
F(y,z(y))-F(x,Q_2(x))-F_r(x,Q_2(x))d(x,y)
&= \bigl[F(y,z(y))-F(y,Q_2(x))-F_r(y,Q_2(x))d(x,y)\bigr] \\
&\quad + \bigl[F_r(y,Q_2(x))-F_r(x,Q_2(x))\bigr]d(x,y) \\
&\quad + \bigl[F(y,Q_2(x))-F(x,Q_2(x))\bigr].
\end{align*}
For $y\notin\mathfrak{B}$, both $V(y)+z(y)\ge v_b$ and $V(y)+Q_2(x)\ge v_+/2$, so the left-hand side satisfies
\begin{equation*}
\bigl|F(y,z(y))-F(x,Q_2(x))-F_r(x,Q_2(x))d(x,y)\bigr| \le C(d^2+\Omega|Q_2||d|+\Omega Q_2^2) \le C\{d^2+(\Omega+\Omega^2)Q_2^2\}.
\end{equation*}
For $y\in\mathfrak{B}$, since $v(y)\le R$, $b(v(y))\le Cp(v(y))$, $|Q_2|\le v_+/2$, and $|d|\le C$, the same left-hand side is bounded by $Cp(v(y))$. For $0\le j\le m$, using $\int_\R K^{(j)}\,dy=\delta_{j0}$ and $\int_\R K^{(j)}d\,dy=\mathbf{1}_{\{j\ge 1\}}\partial_x^j Q_2$, we obtain
\begin{align*}
\partial_x^j\bigl[K*F(\cdot,z)-F(\cdot,Q_2)\bigr](x)
&= \int_\R K^{(j)}(x-y)\bigl[F(y,z(y))-F(x,Q_2(x))-F_r(x,Q_2(x))d(x,y)\bigr]\,dy \\
&\quad + \mathbf{1}_{\{j\ge 1\}}\Bigl\{F_r(x,Q_2(x))\partial_x^j Q_2(x)-\partial_x^j\bigl[F(x,Q_2(x))\bigr]\Bigr\}.
\end{align*}
By \eqref{eq:kernel-equiv}--\eqref{eq:moment} and $\int_{\mathfrak{B}}p(v)\,dy\le C\mathcal{D}$, the integral on the right-hand side has $L^1$ norm at most $C_j(\mathcal{D}+O_2)$. For $j\ge 1$, the chain rule cancels $F_r(x,Q_2)\partial_x^j Q_2$. The remaining terms fall into three classes. Terms containing no derivative of $Q_2$ are bounded by $C_j\rho Q_2^2$ and therefore have $L^1$ norm at most $C_j O_2$. Terms containing a single derivative $\partial_x^i Q_2$ with $1\le i<j$ are bounded by $C_j\rho|Q_2||\partial_x^i Q_2|$ and have $L^1$ norm at most $C_j(\mathcal{D}+O_2)$ by Lemma~\ref{lem:smoothing-bounds}. Terms containing at least two differentiated factors of $Q_2$ are estimated by placing two factors in $L^2$ and the remaining factors in $L^\infty$ via Sobolev embedding; Lemma~\ref{lem:smoothing-bounds} and $\Em\le 1$ then yield an $L^1$ bound of $C_j\mathcal{D}$.

For the velocity-gradient term, put $c(x,r_0)=b(V(x)+r_0)-b(V(x))$ and $B(x,y)=c(y,z(y))-c(x,Q_2(x))$. On $y\notin\mathfrak{B}$, we have $b(v(y))\ge\mu/R$ and $|B|^2/b(v(y))\le C(d^2+\Omega^2 Q_2^2)$, whereas on $y\in\mathfrak{B}$ we have $|B|^2/b(v(y))\le C(b(v(y))+1)\le Cp(v(y))$. By \eqref{eq:variance}, \eqref{eq:moment}, and $\int_{\mathfrak{B}}p(v)\,dy\le C\mathcal{D}$,
\begin{equation*}
\iint_{\R^2}K(x-y)\frac{|B(x,y)|^2}{b(v(y))}\,dy\,dx \le C(\mathcal{D}+O_2).
\end{equation*}
For $0\le j\le m$, the Leibniz rule and the identity $K*w_y=\partial_x k_2$ give
\begin{align*}
\partial_x^j\bigl[K*(c(\cdot,z)w_y)-c(\cdot,Q_2)\partial_x k_2\bigr](x)
&= \int_\R K^{(j)}(x-y)B(x,y)w_y(y)\,dy \\
&\quad - \sum_{i=1}^j \binom{j}{i}\partial_x^i\bigl[c(x,Q_2(x))\bigr]\,\partial_x^{j-i+1}k_2(x).
\end{align*}
By \eqref{eq:kernel-equiv}, Cauchy--Schwarz, and $\int_\R K\,dx=1$, the integral has $L^1$ norm at most $C_j(\mathcal{D}+O_2)^{1/2}D_u^{1/2}$. For $1\le i\le j$, since $c(x,0)=0$ and $|Q_2|\le v_+/2$, the chain rule, Sobolev embedding, and Lemma~\ref{lem:smoothing-bounds} yield
\begin{equation*}
\|\partial_x^i[c(\cdot,Q_2)]\|_{L^2} \le C_j\Bigl(\|\sqrt{\rho}Q_2\|_{L^2} + \sum_{\ell=1}^i\|\partial_x^\ell Q_2\|_{L^2}\Bigr) \le C_j(\mathcal{D}+O_2)^{1/2},
\end{equation*}
while $\|\partial_x^{j-i+1}k_2\|_{L^2}\le C_j\mathcal{D}^{1/2}$. Summing over $0\le j\le m$ gives \eqref{eq:flux-w-m1}.
\end{proof}

Finally, we estimate $F_{\mathrm{lin}}$ and $aKS'$ in \eqref{eq:filtered-vector}, since $aZ_y$ remains in the transport part. Pick $\lambda\in(0,\min\{\theta_S,1/h\})$ such that $|d^{(i)}(r)|\le C_i e^{-\lambda|r|}$ for all $i\ge 1$ and $d\in\{A_{\mathrm{lin}},b_0\}$, and choose $\theta>0$ satisfying $2\theta<\lambda$ and $\lambda+\theta<1/h$. For same-sign pairs $x,y\in\R$, we have
\begin{equation*}
|d(y)-d(x)| \le C|x-y|e^{-\lambda\min\{|x|,|y|\}}, \qquad |x|+|y| \le 2\min\{|x|,|y|\}+|x-y|,
\end{equation*}
while for opposite-sign pairs we have $|d(y)-d(x)|\le C$ and $|x|+|y|=|x-y|$. Using also $|x|+|y|\le 2|x|+|x-y|$ to bound the terms containing $d^{(i)}(x)$ for $i\ge 1$, we obtain for every integer $m\ge 0$
\begin{equation*}
e^{\theta(|x|+|y|)}\bigl|\partial_x^m\bigl\{K(x-y)[d(y)-d(x)]\bigr\}\bigr|
\le C_m(1+|x-y|)e^{(\lambda+\theta)|x-y|}\sum_{i=0}^m |K^{(i)}(x-y)|.
\end{equation*}
By \eqref{eq:kernel-equiv} and Young's inequality, it follows that
\begin{equation*}
\|e^{\theta|x|}\partial_x^m[K,d]g\|_{L^2} \le C_m\|e^{-\theta|y|}g\|_{L^2}.
\end{equation*}
Here $\|e^{-\theta|y|}w_y\|_{L^2}^2\le\|w_y\|_{L^2}^2\le(R/\mu)D_u\le C\mathcal{D}$, while $\|z-Q_2\|_{L^2}^2\le C\mathcal{D}$ by Lemma~\ref{lem:smoothing-bounds}. Averaging $Q_2(y)=Q_2(s_0)+\int_{s_0}^y\partial_x Q_2\,dx$ over $s_0\in[-1,1]$ gives
\begin{equation*}
|Q_2(y)|^2 \le C(1+|y|)\bigl(O_2 + \|\partial_y Q_2\|_{L^2}^2\bigr),
\end{equation*}
so $\|e^{-\theta|y|}Q_2\|_{L^2}^2\le C(\mathcal{D}+O_2)$ and $\|e^{-\theta|y|}z\|_{L^2}^2\le C(\mathcal{D}+O_2)$. Since $|S'(y)|\le Ce^{-\theta_S|y|}$ and $\theta<\theta_S$, estimates \eqref{eq:kernel-equiv}, \eqref{eq:phase-obs}, and \eqref{eq:obs-replace} yield $\|e^{\theta|y|}\partial_y^m(KS')\|_{L^2}\le C_m$ and $|a|^2\le C(\mathcal{D}+O_2)$. Thus, for every integer $m\ge 0$,
\begin{equation}\label{eq:lin-loc}
\|e^{\theta|y|}\partial_y^m(F_{\mathrm{lin}}, aKS')\|_{L^2} \le C_m(\mathcal{D} + O_2)^{1/2}.
\end{equation}
\section{Finite-time observability and closure of the orbital estimate}\label{sec:observability}

To control the time integral of $O_2$ in Proposition~\ref{prop:compensated-energy} on any bootstrap interval $[0,t_1]$, we augment $\mathcal{E}_c$ with an observability Gramian and a weighted incoming-wave energy. We allow complex-valued functions in the spectral arguments, using $\langle f,g\rangle = \int_\R f(y)\cdot\overline{g(y)}\,dy$ on $L^2(\R;\C^2)$ and $\langle y\rangle = (1+y^2)^{1/2}$.

\subsection{Linearized semigroup, spectral stability, and observability Gramian}\label{subsec:semigroup-gramian}

Let $\mathcal L$ from~\eqref{eq:lin-op} act on $L^2(\R;\C^2)$ with maximal domain $D(\mathcal{L}) = \{W\in L^2 : \mathcal{L}W\in L^2\}$, and let
\begin{equation}\label{eq:L-adjoint}
\mathcal{L}^*(p,q) = \begin{pmatrix} -sp_y - A_{\mathrm{lin}}q_y \\ -p_y - sq_y + (b_0 q_y)_y \end{pmatrix}
\end{equation}
act on its maximal domain $D(\mathcal{L}^*)$. Boundedness of $b_0, A_{\mathrm{lin}}$ and their first derivatives gives $H^1\times H^2 \subset D(\mathcal{L})\cap D(\mathcal{L}^*)$. Conversely, if $W\in D(\mathcal{L})$, then $F = sw + A_{\mathrm{lin}}z + b_0 w_y \in H^{-1}$ satisfies $F_y = (\mathcal{L}W)_2 \in L^2$, and the inequality
\begin{equation*}
(1+|\xi|^2)|\hat F|^2 \le C(1+|\xi|^2)^{-1}|\hat F|^2 + C|\xi|^2|\hat F|^2
\end{equation*}
yields $F\in H^1$. Since $\inf b_0 = \mu/v_- > 0$ and $s\ne 0$, we obtain
\begin{equation*}
w_y = b_0^{-1}(F-sw-A_{\mathrm{lin}}z)\in L^2,
\qquad
z_y = s^{-1}\bigl((\mathcal{L}W)_1 - w_y\bigr)\in L^2,
\end{equation*}
and then $w_y\in H^1$, so $W\in H^1\times H^2$. The same argument with $F = -p-sq+b_0 q_y$ yields $D(\mathcal{L}^*) = H^1\times H^2$. Hence $\mathcal{L}$ and $\mathcal{L}^*$ are closed and densely defined, and integration by parts shows that they are Hilbert-space adjoints.

Let $K_{\mathrm{sg}} = \|1-A_{\mathrm{lin}}\|_\infty^2/\inf b_0$. For $D\in\{\mathcal{L},\mathcal{L}^*\}$ and $Y=(Y_1,Y_2)^\top\in H^1\times H^2$, integration by parts and Young's inequality yield
\begin{align*}
2\Re\langle DY,Y\rangle
&= -2\int_\R b_0|Y_{2,y}|^2\,dy + 2\Re\int_\R (1-A_{\mathrm{lin}})Y_1\overline{Y_{2,y}}\,dy \\
&\le K_{\mathrm{sg}}\|Y\|_2^2 - (\inf b_0)\|Y_{2,y}\|_2^2.
\end{align*}
Thus $D-K_{\mathrm{sg}}/2$ is dissipative. For real $\lambda > K_{\mathrm{sg}}/2$, the lower bound $\|(\lambda-D)Y\|_2 \ge (\lambda-K_{\mathrm{sg}}/2)\|Y\|_2$ shows that $\lambda-D$ is injective with closed range, and $\operatorname{Ran}(\lambda-D)^\perp = \ker(\lambda-D^*) = \{0\}$ yields surjectivity. By the Lumer--Phillips theorem and the Laplace representation~\cite[Theorems~II.3.15 and~II.1.10]{EN00}, $\mathcal{L}$ generates a $C_0$-semigroup $\mathcal{S}(t)$ on $L^2(\R;\C^2)$ satisfying
\begin{equation}\label{eq:sg-bound}
\|\mathcal{S}(t)\|_{2\to 2} \le e^{K_{\mathrm{sg}}t/2}, \qquad t\ge 0,
\end{equation}
and
\begin{equation}\label{eq:laplace}
(\zeta - \mathcal{L})^{-1}f = \int_0^\infty e^{-\zeta t}\mathcal{S}(t)f\,dt, \qquad \Re\zeta > \frac{K_{\mathrm{sg}}}{2}.
\end{equation}
By~\cite[Lemma~II.1.3(ii)]{EN00}, we have $\partial_t\mathcal{S}(t)f = \mathcal{S}(t)\mathcal{L}f$ for $f\in D(\mathcal{L})$, and $\mathcal{L}^*$ generates $\mathcal{S}(t)^*$. For $f\in C_c^\infty(\R;\C^2)$ and $\Re\zeta > K_{\mathrm{sg}}/2$, any decaying solution of $(\zeta-\mathcal{L})W=f$ lies in $D(\mathcal{L})$ and equals~\eqref{eq:laplace}.

\begin{lemma}\label{lem:spectrum-translation}
$\mathcal{L}$ has no nonzero eigenvalue in $\{\lambda\in\C : \Re\lambda \ge 0\}$, and the Evans function of the associated first-order system vanishes to first order at $\lambda = 0$, corresponding to the translation mode $S'$.
\end{lemma}

\begin{proof}
At either endstate $v_\pm$, write $b_\pm = b(v_\pm)$. The Fourier symbol satisfies
\begin{equation*}
(\lambda-is\xi)^2 + b_\pm\xi^2(\lambda-is\xi) + c_\pm^2\xi^2 = 0.
\end{equation*}
Since $b_\pm,c_\pm^2>0$, both roots have $\Re\lambda < 0$ for $\xi\ne 0$. Hence no purely imaginary spatial root occurs for $\Re\lambda\ge 0$ with $\lambda\ne 0$.

With $F_1 = sz+w$ and $F_2 = sw+A_{\mathrm{lin}}z+b_0 w_y$, the equation $\mathcal{L}W = \lambda W$ becomes
\begin{equation*}
\left\{
\begin{aligned}
z_y &= \Bigl(\frac{\lambda}{s} + \frac{A_{\mathrm{lin}}}{sb_0}\Bigr)z + \frac{1}{b_0}(F_1 - sz) - \frac{1}{sb_0}F_2, \\
F_{1,y} &= \lambda z, \\
F_{2,y} &= \lambda(F_1 - sz).
\end{aligned}
\right.
\end{equation*}
Because $s\ne 0$ and $b_0>0$, this analytic system approaches its constant limits exponentially as $y$ tends to $\pm\infty$. For $\Re\lambda\ge 0$ and $\lambda\ne 0$,~\cite[Corollary~2.3]{Z09} gives exponential decay of any $L^2$ eigenfunction $W$. Integrating $\lambda W = \mathcal{L}W$ yields $\int_\R W\,dy = 0$, so $(\Phi,\Psi)(y) = \int_{-\infty}^y W(r)\,dr$ decays as $y$ tends to $\pm\infty$. Integrate $\lambda W = \mathcal{L}W$ from $-\infty$ to $y$ and set $\Psi_{\mathrm{eff}} = \Psi - b_0 z$. Using $A_{\mathrm{lin}}+sb_0'=A$, we obtain
\begin{equation*}
\left\{
\begin{aligned}
\lambda\Phi &= s\Phi_y + (\Psi_{\mathrm{eff}} + b_0\Phi_y)_y, \\
\lambda\Psi_{\mathrm{eff}} &= s\Psi_{\mathrm{eff},y} + A\Phi_y.
\end{aligned}
\right.
\end{equation*}
Testing against $(\overline{\Phi},\,\overline{\Psi_{\mathrm{eff}}}/A)$, integrating by parts so that the cross terms cancel, and taking real parts, we obtain
\begin{equation}\label{eq:spec-energy}
\Re\lambda \int_\R \Bigl(|\Phi|^2 + \frac{|\Psi_{\mathrm{eff}}|^2}{A}\Bigr)\,dy
= -\int_\R b_0 |\Phi_y|^2\,dy + \frac{s}{2}\int_\R A' A^{-2}|\Psi_{\mathrm{eff}}|^2\,dy.
\end{equation}
Since $s<0$, $b_0>0$, and $A' = -p''(V)V' > 0$ along the profile, both terms on the right are nonpositive, forcing $\Phi_y = 0$, $\Psi_{\mathrm{eff}} = 0$, and hence $W = 0$.

At $\lambda=0$, decaying solutions satisfy $F_1=F_2=0$, namely $w=-sz$ and $-sb_0 z_y+(A_{\mathrm{lin}}-s^2)z=0$. As $S'=(V',U')^\top$ solves this equation and decays at $\pm\infty$, we have $\ker\mathcal{L}=\operatorname{span}\{S'\}$.

At either endstate write $c_*=c(v_*)$ and $b_*=b(v_*)$. For the characteristic equation
\begin{equation*}
(\lambda-s\varkappa)(\lambda-s\varkappa-b_*\varkappa^2)-c_*^2\varkappa^2 = 0,
\end{equation*}
setting $\lambda=0$ gives one fast root $\varkappa_f^\pm(0)=(c_\pm^2-s^2)/(sb_\pm)$ and a double root $0$. Setting $\varkappa=\lambda d$ yields $(1-sd)^2-c_*^2 d^2+O(\lambda)=0$, with simple roots $d=-1/(-s\pm c_*)$ at $\lambda=0$; hence the slow branches expand analytically as $\varkappa=-\lambda/(-s\pm c_*)+O(\lambda^2)$. By $c_-<-s<c_+$ and $s<0$, for small $\lambda>0$ there are one fast root with $\Re\varkappa>0$ and two slow roots with $\Re\varkappa<0$ at $-\infty$, and one fast root with $\Re\varkappa<0$, one outgoing slow root with $\Re\varkappa<0$, and one incoming slow root with $\Re\varkappa>0$ at $+\infty$. The stable and unstable dimensions remain the same throughout $\{\Re\lambda\ge 0\}\setminus\{0\}$.

In the coordinates $Y=(z,F_1,F_2)^\top$, the fast modes $Y^\pm$ and the outgoing right mode $Y_o^+$ extend analytically to a neighborhood of $\lambda=0$ by~\cite[Corollary~2.3]{Z09}. Put $r_o=(1,-c_+)^\top$ and $\lambda_o=-s+c_+$. Normalize the modes by
\begin{equation*}
Y^\pm(0,y)=(V'(y),0,0)^\top,
\qquad
\lim_{y\to+\infty}(F_1,F_2)_o^+(0,y) = -\lambda_o r_o.
\end{equation*}
Differentiating the fast-mode flux equations in $\lambda$ at $\lambda=0$ and integrating from $\pm\infty$ gives
\begin{equation*}
\partial_\lambda(F_1,F_2)^\pm(0,y)=S(y)-S_\pm.
\end{equation*}
The Evans determinant $D(\lambda)=\det(Y^-,Y^+,Y_o^+)(\lambda,0)$ therefore satisfies $D(0)=0$ and
\begin{equation*}
D'(0) = V'(0)\lambda_o\det(J,r_o) = -V'(0)\lambda_o(c_+-s)[v]\ne 0.
\end{equation*}
\end{proof}

Define the projection
\begin{equation}\label{eq:proj-Q}
\mathsf{Q}f = f - \frac{\ell f}{J_\chi}S',
\end{equation}
with $\ell$ and $J_\chi=\ell S'\ne 0$ from~\eqref{eq:orthogonality}, and set $\mathcal{B}=\sqrt{\rho}\,K\mathsf{Q}$ using $\rho$ and $K$ from Section~\ref{sec:compensated}. Since $\mathcal{L}S'=0$ and $\ell W=0$, we have $\mathsf{Q}\mathcal{S}(t)\mathsf{Q}=\mathsf{Q}\mathcal{S}(t)$ and $\mathsf{Q}W=W$. For $\Theta>0$, define
\begin{equation}\label{eq:gramian}
\mathsf{P}_\Theta = \int_0^\Theta \mathcal{S}(r)^*\mathcal{B}^*\mathcal{B}\mathcal{S}(r)\,dr,
\qquad
\mathcal{G}_\Theta(W) = \langle W, \mathsf{P}_\Theta W\rangle.
\end{equation}

Choose $\theta>0$ strictly below the exponential decay rates of $\chi$, $\sqrt{\rho}$, and the Bessel kernel of $K$, and set $m_\theta(y)=e^{2\theta\langle y\rangle}$. For a positive weight $\omega$ we set $\|g\|_{H^m(\omega)}^2=\sum_{j=0}^m\int_\R\omega|\partial_y^j g|^2\,dy$. For $Y_0\in C_c^\infty(\R;\C^2)$, the solution $Y(t)=(p,q)^\top=\mathcal{S}(t)^*Y_0$ lies in $D((\mathcal{L}^*)^m)$ for all $m\ge 0$, and hence in $C([0,\Theta];H^m(\R;\C^2))$ by iterating the flux argument. For $R>0$, let $m_R=m_\theta/(1+m_\theta/R)$, which satisfies $|m_R'|\le 2\theta m_R$, and write $(p_j,q_j)=\partial_y^j(p,q)$. Differentiating $\partial_t Y=\mathcal{L}^*Y$ $j$ times in $y$, testing against $m_R(p_j,q_j)^\top$, and integrating by parts yield
\begin{align*}
\frac{1}{2}\frac{d}{dt}\int_\R m_R(|p_j|^2+|q_j|^2)\,dy
&= \frac{s}{2}\int_\R m_R'(|p_j|^2+|q_j|^2)\,dy - \int_\R m_R b_0|q_{j+1}|^2\,dy \\
&\quad - \Re\int_\R m_R' b_0 q_{j+1}\overline{q_j}\,dy
- \Re\int_\R [\partial_y^j,b_0]q_y\,\partial_y(m_R\overline{q_j})\,dy \\
&\quad + \Re\int_\R \bigl[m_R(1-A_{\mathrm{lin}})p_j\overline{q_{j+1}}
+ m_R'p_j\overline{q_j} - m_R[\partial_y^j,A_{\mathrm{lin}}]q_y\overline{p_j}\bigr]\,dy.
\end{align*}
Because $A_{\mathrm{lin}},b_0$ and all their derivatives are bounded, the commutators $[\partial_y^j,A_{\mathrm{lin}}]q_y$ and $[\partial_y^j,b_0]q_y$ are bounded in $L^2(m_R)$ by $C_j\|q\|_{H^j(m_R)}$. Using $|m_R'|\le 2\theta m_R$, we absorb the terms involving $q_{j+1}$ into $\frac{1}{2}(\inf b_0)\int_\R m_R|q_{j+1}|^2\,dy$ via Young's inequality and sum over $0\le j\le m$. Applying Gr\"onwall's inequality on $[0,\Theta]$ and letting $R$ tend to $+\infty$ by monotone convergence, we obtain
\begin{equation}\label{eq:adj-prop}
\sup_{0\le t\le \Theta}\|Y(t)\|_{H^m(m_\theta)}^2 + \int_0^\Theta \|q_y(t)\|_{H^m(m_\theta)}^2\,dt
\le C_{m,\Theta}\|Y_0\|_{H^m(m_\theta)}^2,
\end{equation}
which extends to $Y_0\in H^m(m_\theta)$ by density. Since $e^{\theta\langle y\rangle}\rho\in L^\infty$, $(\chi,0)^\top\in H^{m+1}(m_\theta)$, and the kernel of $\partial_y^j K$ is integrable against $e^{\theta|y|}$, estimate~\eqref{eq:sg-bound} gives
\begin{equation*}
\|\mathcal{B}^*\mathcal{B}\mathcal{S}(r)W\|_{H^{m+1}(m_\theta)} \le C_{m,\Theta}\|W\|_2,
\qquad
r\in[0,\Theta].
\end{equation*}
Applying~\eqref{eq:adj-prop} with $m+1$, integrating over $r\in[0,\Theta]$, and using the embedding $H^{m+1}\hookrightarrow W^{m,\infty}$, we deduce that
\begin{equation}\label{eq:P-theta-bound}
|\partial_y^m(\mathsf{P}_\Theta W)(y)| \le C_{m,\Theta}\|W\|_2\,\omega(y),
\qquad \omega(y) = e^{-\theta\langle y\rangle},
\end{equation}
for all $m\ge 0$, $y\in\R$, and $W\in L^2(\R;\C^2)$. From~\eqref{eq:sg-bound},~\eqref{eq:proj-Q},~\eqref{eq:gramian}, and $\|W\|_2^2\le C\Em$ under~\eqref{eq:bootstrap}, we obtain
\begin{equation}\label{eq:gramian-size}
0 \le \mathcal{G}_\Theta(W) \le C_\Theta\Em,
\qquad
\mathsf{P}_\Theta S' = 0,
\qquad
\mathsf{Q}^*\mathsf{P}_\Theta = \mathsf{P}_\Theta.
\end{equation}

\begin{lemma}\label{lem:weighted-local}
For every $f\in H^1(\R)$ and nonnegative measurable $\omega$ with finite mass and first moment,
\begin{equation}\label{eq:anchor-pt}
|f(y)|^2 \le C(1+|y|)\Bigl(\int_\R \rho|f|^2\,dr + \|f_y\|_2^2\Bigr), \qquad y\in\R,
\end{equation}
and
\begin{equation}\label{eq:anchor-wt}
\int_\R \omega(y)|f(y)|^2\,dy
\le C\Bigl(\int_\R (1+|y|)\omega(y)\,dy\Bigr)\Bigl(\int_\R \rho|f|^2\,dy + \|f_y\|_2^2\Bigr),
\end{equation}
with $C>0$ depending only on $\rho$.
\end{lemma}

\begin{proof}
Since $\inf_{[-1,1]}\rho > 0$, some $y_0\in[-1,1]$ satisfies $|f(y_0)|^2 \le \frac{1}{2}\int_{-1}^1|f|^2\,dr \le C\int_\R \rho|f|^2\,dr$. By the Cauchy--Schwarz inequality, $|f(y)-f(y_0)|^2 \le |y-y_0|\|f_y\|_2^2 \le (1+|y|)\|f_y\|_2^2$. Then $|f(y)|^2 \le 2|f(y_0)|^2+2|f(y)-f(y_0)|^2$ gives~\eqref{eq:anchor-pt}, and integrating against $\omega$ yields~\eqref{eq:anchor-wt}.
\end{proof}

For any nonnegative $\omega$ with $B_\omega=\|\omega\|_\infty<\infty$ and $J_\omega=\int_\R(1+|y|)\omega\,dy<\infty$, we use $R_p\le Cm_h+Cq^2$ from~\eqref{eq:three-state}, where $q=R_hz$ and $\int_\R m_h\,dy\le h^2D_h$. Applying~\eqref{eq:anchor-wt} to $q$ and $Z_1$, and using $|W|^2\le 2|W-Z_1|^2+2|Z_1|^2$, we obtain
\begin{align*}
\int_\R\omega R_p\,dy &\le CB_\omega h^2 D_h + CJ_\omega\bigl(O_1+\|q_y\|_2^2\bigr), \\
\int_\R\omega|W|^2\,dy &\le CB_\omega h^2(D_h+D_u) + CJ_\omega\bigl(O_1+\|\partial_y Z_1\|_2^2\bigr).
\end{align*}
Using $\|\partial_y Z_1\|_2^2\le C(D_h+D_u)$, $O_1\le 2O_2+C_{h,\eps}(D_u+h^2 D_h)$, $D_h\le h^{-2}\mathcal{D}$, and $D_u\le\mathcal{D}$ from Section~\ref{sec:compensated}, we conclude that
\begin{equation}\label{eq:press-anchor}
\int_\R \omega R_p\,dy + \int_\R \omega |W|^2\,dy \le C_{h,\eps}(B_\omega + J_\omega)(\mathcal{D} + O_2).
\end{equation}

We now differentiate $\mathcal{G}_\Theta(W)$ along a real strong solution of~\eqref{eq:vector-form} on $[0,t_1]$, where $W\in D(\mathcal{L})$ almost everywhere and $W\in H^1_t L^2_y$ by Section~\ref{subsec:reformulation}. Write $\Pi=\mathsf{P}_\Theta W$ and $N=N(W)$. By $\langle\Pi,S'\rangle=0$ from~\eqref{eq:gramian-size} and $\partial_r\mathcal{S}(r)W=\mathcal{S}(r)\mathcal{L}W$, we have
\begin{equation*}
\mathcal{G}_\Theta' = 2\langle\Pi,\mathcal{L}W\rangle + 2\langle\Pi,e_2 N_y\rangle + 2a\langle\Pi,W_y\rangle,
\end{equation*}
with
\begin{equation*}
2\langle\Pi,\mathcal{L}W\rangle = \int_0^\Theta \frac{d}{dr}\|\mathcal{B}\mathcal{S}(r)W\|_2^2\,dr = \|\mathcal{B}\mathcal{S}(\Theta)W\|_2^2 - O_2.
\end{equation*}
By~\eqref{eq:P-theta-bound} and $\|W\|_2\le C\delta_b$, we have $|\Pi|+|\Pi_y|\le C_\Theta\delta_b\,\omega$ for $\omega=e^{-\theta\langle y\rangle}$, which satisfies $B_\omega+J_\omega\le C$. By~\eqref{eq:nonlin-flux} and~\eqref{eq:visc-comp},
\begin{equation*}
|N(W)|\le C R_p+|b(v)-b_0|\,|w_y|\le C R_p+C\sqrt{R_p}\,\sqrt{b(v)}\,|w_y|.
\end{equation*}
Integrating by parts and applying the Cauchy--Schwarz inequality with $\omega\le 1$ and~\eqref{eq:press-anchor}, we obtain
\begin{equation}\label{eq:lin-nonlin}
|\langle \Pi, e_2 N_y\rangle|
= |\langle \Pi_{2,y}, N\rangle|
\le C_\Theta\delta_b\Bigl[\int_\R \omega R_p\,dy + \Bigl(\int_\R \omega R_p\,dy\Bigr)^{1/2}D_u^{1/2}\Bigr]
\le C_\Theta\delta_b(\mathcal{D} + O_2),
\end{equation}
and, using $|a|\le C_{h,\eps}(\mathcal{D}+O_2)^{1/2}$ from~\eqref{eq:phase-obs}--\eqref{eq:obs-replace} and absorbing $C_{h,\eps}$ into $C_\Theta$,
\begin{equation}\label{eq:lin-drift}
2|a\langle \Pi, W_y\rangle|
= 2|a\langle \Pi_y, W\rangle|
\le C_\Theta\delta_b |a|\Bigl(\int_\R \omega |W|^2\,dy\Bigr)^{1/2}
\le C_\Theta\delta_b(\mathcal{D} + O_2).
\end{equation}
Combining these identities and bounds gives
\begin{equation}\label{eq:gramian-diff}
\mathcal{G}_\Theta' + O_2 \le \|\mathcal{B}\mathcal{S}(\Theta)W\|_2^2 + C_\Theta\delta_b(\mathcal{D} + O_2).
\end{equation}

\subsection{Terminal observation via resolvent inversion}\label{subsec:terminal-obs}

In this subsection $(q,k)^\top$ denotes the fully smoothed state $Z=KW$. We estimate the terminal observation in~\eqref{eq:gramian-diff} by three incoming packets of $Z$ and a remainder of order $\Theta^{-1/2}$.

At either endstate $v_*\in\{v_-,v_+\}$, write $c_* = c(v_*)$, $b_* = b(v_*)$, $\tau_1 = 1$, $\tau_2 = -1$, and let $\lambda_j = -s - \tau_j c_*$ denote the characteristic speeds of the linearized inviscid system in moving coordinates. The Lax inequalities give the set of incoming channels $\mathcal I=\{+,1,2\}$. The index $+$ denotes family $1$ on the right, with $\tau_+=1$ and $\lambda_+=-s-c_+<0$. The indices $1,2$ denote the two families on the left, with $\lambda_1=-s-c_->0$ and $\lambda_2=-s+c_->0$. A starred coefficient is always evaluated on the corresponding side.

Fix smooth cutoffs $0\le\vartheta_\pm\le 1$ independent of $\Theta$, supported respectively on $(-\infty,-y_*)$ and $(y_*,+\infty)$ for some fixed $y_* > 0$, chosen large enough that the background profile is close to its endstates on $\supp\vartheta_\pm$, with $\vartheta_\pm(y) = 1$ for $\pm y \ge y_* + 1$. For each incoming channel $j\in\mathcal{I}$, let $\vartheta_j$ denote the corresponding cutoff, equal to $\vartheta_+$ or $\vartheta_-$, and set $d_j = \vartheta_j(k + \tau_j c_* q)$. With $L$ as in~\eqref{eq:param-order}, define the packet weights and incoming flux for $\Theta\ge 1$ by
\begin{equation}\label{eq:packet-wt}
\omega_{j,\Theta}(y) = \Theta^{-1/2}\sech\Bigl(\frac{y + \lambda_j\Theta}{L\sqrt{\Theta}}\Bigr),
\qquad
I_\Theta(Z) = \sum_{j\in\mathcal{I}}\int_\R \omega_{j,\Theta}(y)|d_j(y)|^2\,dy.
\end{equation}
For a time-dependent state we write $I_\Theta(t)=I_\Theta(Z(t))$ or simply $I_\Theta$. The change of variables $y+\lambda_j\Theta=\sqrt{\Theta}\,r$ gives $\int_\R\omega_{j,\Theta}\,dy\le C$ and $\int_\R(1+|y|)\omega_{j,\Theta}\,dy\le C(1+\Theta)$.

\begin{proposition}\label{prop:terminal-obs}
For fixed observation weight $\rho$, filter $K$, and cutoffs $\vartheta_\pm$, there exist constants $\Theta_0 \ge 1$, $C_R > 0$, and $C > 0$, independent of $\Theta$, such that for every $\Theta \ge \Theta_0$ and every $W\in L^2(\R;\C^2)$ with $Z = KW$,
\begin{equation}\label{eq:term-obs}
\|\sqrt{\rho}\,K\mathsf{Q}\mathcal{S}(\Theta)W\|_2^2
\le C_R I_\Theta(Z) + C\Theta^{-1/2}\bigl(\|W - Z\|_2^2 + \|Z_y\|_2^2 + \|\sqrt{\rho}\,Z\|_2^2\bigr).
\end{equation}
In particular, along any bootstrap solution satisfying~\eqref{eq:bootstrap}, the remainder term is bounded by $C_{h,\eps}\Theta^{-1/2}(\mathcal{D} + O_2)$.
\end{proposition}

\begin{proof}
Throughout the proof we write $\mathcal{H} = L^2(\R;\C^2)$ and measure operator-valued integral kernels $\mathsf K(\cdot,y) : \C^2\to \mathcal{H}$ in the Hilbert--Schmidt norm $\|\mathsf K(\cdot,y)\|$. By the exponential decay of $\sqrt{\rho}$, $\chi$, and the Bessel kernel of $K$, for every integer $m\ge 0$ there is a constant $C_m$ such that $\|(\mathcal{B}\mathcal{L}^m)(\cdot,y)\| \le C_m e^{-\theta|y|}$, after shrinking $\theta > 0$ slightly if necessary. We write $Y = (z,w,q_f)^\top$ locally for the resolvent state, where $q_f = sw + A_{\mathrm{lin}}z + b_0 w_y$. The proof proceeds in four steps: identifying the low-frequency incoming input directions, bounding the resolvent at intermediate frequencies, establishing high-frequency damping via a Neumann series, and inverting the Laplace transform onto a contour yielding the packet weights~\eqref{eq:packet-wt}.

\noindent\emph{Step 1. Low-frequency input directions.}
For a constant endstate $(v_*, c_*, b_*)$, set $q_f = sw + c_*^2 z + b_* w_y$ and $Y = (z,w,q_f)^\top$. The resolvent equation $(\zeta - \mathcal{L})W = F = (f_1,f_2)^\top$ is equivalent to the first-order ODE system
\begin{equation}\label{eq:res-ode}
Y_y = \mathsf{M}Y + \mathsf{N}F,
\qquad
\mathsf{M} = \begin{pmatrix}
\zeta/s + c_*^2/(sb_*) & 1/b_* & -1/(sb_*) \\
-c_*^2/b_* & -s/b_* & 1/b_* \\
0 & \zeta & 0
\end{pmatrix},
\qquad
\mathsf{N} = \begin{pmatrix}
-1/s & 0 \\ 0 & 0 \\ 0 & -1
\end{pmatrix}.
\end{equation}
The variable-coefficient system replaces $c_*^2$ and $b_*$ by $A_{\mathrm{lin}}(y)$ and $b_0(y)$, respectively. For $\zeta\ne 0$ and a left eigenvector $p = (p_1,p_2,p_3)$ satisfying $p\mathsf{M} = \varkappa p$, the first and third components give
\begin{equation}\label{eq:left-mode}
p_2 = \frac{p_1}{s} + b_*\varkappa p_3,
\qquad
p_1 = \frac{sc_*^2\varkappa}{\zeta - s\varkappa}p_3,
\qquad
p\mathsf{N} = -p_3\Bigl(\frac{c_*^2}{\zeta/\varkappa - s},\, 1\Bigr).
\end{equation}
Substituting~\eqref{eq:left-mode} into the second component of $p\mathsf{M} = \varkappa p$ yields the dispersion relation
\begin{equation}\label{eq:dispersion}
(\zeta - s\varkappa)(\zeta - s\varkappa - b_*\varkappa^2) - c_*^2\varkappa^2 = 0.
\end{equation}
For each slow branch the quotient $\zeta/\varkappa-s$ extends analytically to zero. Solving~\eqref{eq:dispersion} for this quotient gives
\begin{equation*}
\frac{\zeta}{\varkappa}-s
=\frac{b_*\varkappa}{2}+\tau_j\sqrt{c_*^2+\frac{b_*^2\varkappa^2}{4}}
=\tau_j c_*+\frac{b_*}{2}\varkappa+O(\varkappa^2).
\end{equation*}
Thus $\zeta=-\lambda_j\varkappa+\tfrac12 b_*\varkappa^2+O(\varkappa^3)$ on both sides. Since $\lambda_j\ne 0$, inversion gives
\begin{equation*}
\varkappa = -\frac{\zeta}{\lambda_j} + \frac{b_*}{2\lambda_j^3}\zeta^2 + O(\zeta^3).
\end{equation*}
Normalizing $p_3 = -1$ in~\eqref{eq:left-mode}, we have $\zeta/\varkappa - s = -\lambda_j - s + O(\zeta) = \tau_j c_* + O(\zeta)$, so $p\mathsf{N} = (\tau_j c_*,\, 1) + O(\zeta)$. Thus the leading input row at $\zeta = 0$ extracts exactly the characteristic variable $k + \tau_j c_* q$.

Let $r = |y|$ denote the distance to the origin. In the propagator factor $e^{-\varkappa y}$, on the left half-line where $y = -r$ and $\lambda_j > 0$ we obtain $e^{\varkappa r}$, while on the right half-line where $y = r$ and $\lambda_j < 0$ we obtain $e^{-\varkappa r}$. Set $c_j = |\lambda_j| > 0$ and let $\kappa_j(\zeta)$ denote the resulting exponent, equal to $\varkappa$ on the left and $-\varkappa$ on the right. All three incoming channels then share the uniform expansion
\begin{equation}\label{eq:kappa-exp}
\kappa_j(\zeta) = -\frac{\zeta}{c_j} + \frac{b_*}{2c_j^3}\zeta^2 + O(\zeta^3),
\qquad
\Re\kappa_j(i\tau) = -\frac{b_*}{2c_j^3}\tau^2 + O(|\tau|^3).
\end{equation}

We now construct the variable-coefficient resolvent kernel $G_\zeta(x,y)$ near $\zeta = 0$. Let $\Phi_\zeta(x,y)$ be the fundamental matrix of the variable-coefficient version of~\eqref{eq:res-ode}, and let $P_\pm(y,\zeta)$ be the conjugation matrices from~\cite[Corollary~2.3]{Z09}, satisfying $P_\pm(y,\zeta)^{\pm 1} = I + O(e^{-\theta|y|})$ uniformly near $\zeta = 0$ and intertwining the variable-coefficient system with its constant endstate limits $\mathsf{M}_\pm(\zeta)$. Let $X^+(y,\zeta) = [X_{\mathrm{fast}}^+(y,\zeta),\, X_{\mathrm{slow}}^+(y,\zeta)]$ hold the two right-decaying columns, consisting of the fast mode and the outgoing slow mode, and let $X^-(y,\zeta)$ be the single left-decaying column, namely the fast mode. Define the $3\times 3$ matching matrix
\begin{equation*}
M(y,\zeta) = \bigl[X_{\mathrm{fast}}^+(y,\zeta),\, X_{\mathrm{slow}}^+(y,\zeta),\, -X^-(y,\zeta)\bigr] = \Phi_\zeta(y,0)M(0,\zeta).
\end{equation*}
Let $P(z,w,q_f)^\top=(z,w)^\top$. Then the resolvent kernel is given by
\begin{equation*}
G_\zeta(x,y) =
\begin{cases}
P\bigl[X_{\mathrm{fast}}^+(x,\zeta),\, X_{\mathrm{slow}}^+(x,\zeta),\, 0\bigr]M(y,\zeta)^{-1}\mathsf{N}, & x > y, \\
P\bigl[0,\, 0,\, X^-(x,\zeta)\bigr]M(y,\zeta)^{-1}\mathsf{N}, & x < y.
\end{cases}
\end{equation*}

By Lemma~\ref{lem:spectrum-translation}, $\det M(y,\zeta)$ has a simple zero at $\zeta = 0$. Normalize so that $X_{\mathrm{fast}}^+(y,0) = X^-(y,0) = Y_s(y) = (V'(y), U'(y), 0)^\top$ and the right limiting physical vector of $X_{\mathrm{slow}}^+(y,0)$ is $r_o = (1,-c_+)^\top$, so that its two fluxes $(F_1,F_2) = (sz+w, q_f)$ equal $-\lambda_o r_o = (-\lambda_o, \lambda_o c_+)^\top$ with $\lambda_o = -s + c_+$. Set $n = (sc_+,\, c_+,\, 1)$ and $e_0 = (1,0,1)^\top$. Then $M(y,0)e_0 = 0$, and $nM(y,0) = 0$ because $sV'+U'=0$ and $c_+F_1+F_2=0$ on the outgoing mode. Using the fast-mode identity $\partial_\zeta(sz+w, q_f)^\pm(y,0) = S(y) - S_\pm$ from Lemma~\ref{lem:spectrum-translation}, we compute
\begin{equation*}
n\,\partial_\zeta M(y,0)\,e_0
= (c_+, 1)\bigl[(S(y)-S_+) - (S(y)-S_-)\bigr]
= -(c_+, 1)[S]
= -(c_+ - s)[v] \ne 0,
\end{equation*}
and $n\mathsf{N} = -(c_+, 1)$. Therefore,
\begin{equation*}
\Res_{\zeta=0}\bigl(M(y,\zeta)^{-1}\mathsf{N}\bigr)
= \frac{e_0\,n\mathsf{N}}{n\,\partial_\zeta M(y,0)\,e_0}
= e_0\,\bm{\pi},
\qquad
\bm{\pi} = \frac{(c_+,1)}{(c_+-s)[v]}.
\end{equation*}
Both the $x>y$ and $x<y$ branches of $G_\zeta(x,y)$ thus have residue $S'(x)\bm{\pi}$ at $\zeta = 0$. Since $\ell S' = J_\chi$, we have $\mathsf{Q}S' = 0$ and hence $\mathcal{B}S' = 0$. The pure translation residue cancels completely after applying $\mathcal{B}$.

To isolate the incoming modes on each half-line, define the operator-valued row functions
\begin{equation*}
\mathsf{C}_-(\zeta) = \mathcal{B}\bigl[PX_{\mathrm{fast}}^+(\cdot,\zeta),\, PX_{\mathrm{slow}}^+(\cdot,\zeta),\, 0\bigr]M(0,\zeta)^{-1},
\qquad
\mathsf{C}_+(\zeta) = \mathcal{B}\bigl[0,\, 0,\, PX^-(\cdot,\zeta)\bigr]M(0,\zeta)^{-1}.
\end{equation*}
Since each bracket applied to $e_0$ gives $S'$ at zero and $\mathcal B S'=0$, both $\mathsf{C}_-$ and $\mathsf{C}_+$ are analytic across $\zeta = 0$ with bounded values in $\mathcal{L}(\C^3,\mathcal{H})$. Using the identity
\begin{equation*}
\Phi_\zeta(x,y) = \bigl[X_{\mathrm{fast}}^+(x,\zeta),\, X_{\mathrm{slow}}^+(x,\zeta),\, -X^-(x,\zeta)\bigr]M(y,\zeta)^{-1},
\end{equation*}
we rewrite the kernel outward from the origin as
\begin{equation*}
\mathcal{B}G_\zeta(\cdot,y) =
\begin{cases}
\mathsf{C}_-(\zeta)\Phi_\zeta(0,y)\mathsf{N} - \mathcal{B}\bigl(\mathbf{1}_{x<y}P\Phi_\zeta(\cdot,y)\mathsf{N}\bigr), & y < 0, \\
\mathsf{C}_+(\zeta)\Phi_\zeta(0,y)\mathsf{N} + \mathcal{B}\bigl(\mathbf{1}_{x>y}P\Phi_\zeta(\cdot,y)\mathsf{N}\bigr), & y > 0.
\end{cases}
\end{equation*}
Because the kernel of $\mathcal{B}$ decays like $e^{-\theta|x|}$, the outward-tail corrections satisfy
\begin{align*}
\bigl\|\mathcal{B}\bigl(\mathbf{1}_{x<y}P\Phi_\zeta(\cdot,y)\mathsf{N}\bigr)\bigr\| &\le Ce^{-\theta|y|} \quad \text{for } y < 0, \\
\bigl\|\mathcal{B}\bigl(\mathbf{1}_{x>y}P\Phi_\zeta(\cdot,y)\mathsf{N}\bigr)\bigr\| &\le Ce^{-\theta|y|} \quad \text{for } y > 0,
\end{align*}
uniformly on a small disk $|\zeta| \le \rho_1$ chosen so that $C|\zeta|\le\theta/2$. Indeed, in the indicated outward directions the fast mode decays and the slow modes grow at most as $Ce^{C|\zeta||x-y|}$ by conjugation. Here and below we decrease the final localization exponent if needed. On the input half-lines we expand
\begin{equation*}
\mathsf{C}_\pm(\zeta)\Phi_\zeta(0,y)\mathsf{N}
= \mathsf{C}_\pm(\zeta)P_\pm(0,\zeta)e^{-\mathsf{M}_\pm(\zeta)y}P_\pm(y,\zeta)^{-1}\mathsf{N}.
\end{equation*}
For small real $\zeta > 0$, we have $\mathsf{C}_-(\zeta)X^-(0,\zeta) = 0$ and $\mathsf{C}_+(\zeta)X^+(0,\zeta) = 0$ directly from the definitions of $\mathsf{C}_\pm$ and $M(0,\zeta)$. By analytic continuation, every decaying mode at the corresponding input end vanishes identically: on the left where $y = -r$ the fast mode drops out, and on the right where $y = r$ both the fast mode and the outgoing slow mode drop out. Only the three incoming slow modes $j\in\mathcal{I}$ survive. Shrink $\rho_1$ further so that $|\Re\kappa_j(\zeta)| \le \theta/2$ for all $|\zeta|\le\rho_1$. The conjugation error $P_\pm(y,\zeta)^{-1} - I = O(e^{-\theta r})$ then yields the representation
\begin{equation*}
\bigl(\mathcal{B}G_\zeta(\cdot,y)\bigr)\big|_{\pm y > 0}
= \sum_{j\in\mathcal{I}_\pm} A_j(\zeta)e^{\kappa_j(\zeta)r}\bigl\{l_j + \zeta m_j(\zeta) + E_j(r,\zeta)\bigr\}
+ R_{\mathrm{loc}}(y,\zeta),
\end{equation*}
where $\mathcal{I}_+$ and $\mathcal{I}_-$ partition $\mathcal{I}$ by side, $l_j = (\tau_j c_*,\, 1)$, the vector $m_j(\zeta)$ is analytic and bounded, $A_j(\zeta) = \mathsf{C}_\pm(\zeta)P_\pm(0,\zeta)v_j$ is analytic and bounded in $\mathcal{H}$ with $v_j$ denoting the right eigenvector dual to the left eigenvector normalized by $p_3=-1$, $|E_j(r,\zeta)| \le Ce^{-\theta r}$, and $\|R_{\mathrm{loc}}(y,\zeta)\| \le Ce^{-\theta|y|}$.

\noindent\emph{Step 2. Frequencies away from zero.}
Fix $\beta > K_{\mathrm{sg}}/2$, and let $\tau_0 > 0$ and $R_0 > \tau_0$ be chosen below, with $\tau_0 \le \rho_1$ small and $R_0$ large. Consider the compact region $K_{\mathrm{mid}} = \{\zeta\in\C : 0\le\Re\zeta\le\beta,\ \tau_0 \le |\Im\zeta| \le R_0\}$. On $K_{\mathrm{mid}}$, the limiting matrices $\mathsf{M}_\pm(\zeta)$ are uniformly hyperbolic, and by Lemma~\ref{lem:spectrum-translation} the Evans function does not vanish. By compactness and continuity, there exists $\eta > 0$, which we may reduce in later steps, such that the uniform hyperbolicity and absence of zeros of the Evans function extend to the strip $-\eta \le \Re\zeta \le \beta$, $\tau_0 \le |\Im\zeta| \le R_0$.

On the right half-line, conjugate to the constant system for $r\ge R$ with $R$ fixed and large. Denote the stable and unstable restrictions of the limiting matrix by $\mathsf M_s$ and $\mathsf M_u$. For $\ell\ge 0$, both $e^{\mathsf M_s\ell}$ and $e^{-\mathsf M_u\ell}$ are bounded by $Ce^{-a\ell}$, uniformly on this compact strip. For a source at $r'\ge R$, the direct propagator uses the stable evolution for $r>r'$ and the backward unstable evolution for $r<r'$, and hence is bounded by $Ce^{-a|r-r'|}$. At $R$, the subspace decaying at the left end is a graph over the unstable subspace, with uniformly bounded graph map by Evans transversality. The correction therefore propagates first back to $R$ and then forward in the stable subspace, giving $Ce^{-a(r+r'-2R)}$. The same argument applies on the left. Propagation through $[-R,R]$ is uniformly bounded, and for points on opposite tails the two decay factors multiply. Combining these bounds yields
\begin{equation*}
|G_\zeta(x,y)| \le Ce^{-a|x-y|},
\qquad
-\eta \le \Re\zeta \le \beta,\quad \tau_0 \le |\Im\zeta| \le R_0.
\end{equation*}

\noindent\emph{Step 3. High-frequency damping.}
We now consider $|\tau| = |\Im\zeta| \ge R_0$ with $-\eta \le \Re\zeta \le \beta$. Write $b = b_0(y)$ and recall that $A_{\mathrm{lin}} = A - sb_0' > 0$, because $s < 0$, $A > 0$, and $b_0' = -\mu V'/V^2 > 0$. Shrink $\eta$ so that $\eta < \inf_y A_{\mathrm{lin}}/(2b)$ and choose $R_0$ large. The frozen dispersion cubic
\begin{equation*}
(\zeta - s\varkappa)(\zeta - s\varkappa - b\varkappa^2) - A_{\mathrm{lin}}\varkappa^2 = 0
\end{equation*}
admits three distinct smooth roots satisfying
\begin{equation}\label{eq:high-roots}
\varkappa_h = \frac{\zeta}{s} + \frac{A_{\mathrm{lin}}}{sb} + O(|\zeta|^{-1}),
\qquad
\varkappa_\pm = \pm\sqrt{\frac{\zeta}{b}} + O(1),
\end{equation}
where the branch of the square root is chosen with $\Re\sqrt{\zeta} > 0$. Since $s < 0$ and $\eta < \inf_y A_{\mathrm{lin}}/(2b)$, there exists $a_1 > 0$ independent of $y$ and $\zeta$ such that
\begin{equation*}
\Re\varkappa_h \le -a_1,
\qquad
\Re\varkappa_+ \ge a_1\sqrt{|\tau|},
\qquad
\Re\varkappa_- \le -a_1\sqrt{|\tau|}.
\end{equation*}

The corresponding right eigenvectors of the frozen matrix $\mathsf{M}(y,\zeta)$ are
\begin{equation*}
r_h = \Bigl(1,\, \frac{\zeta - s\varkappa_h}{\varkappa_h},\, \frac{\zeta(\zeta - s\varkappa_h)}{\varkappa_h^2}\Bigr)^\top,
\qquad
r_\pm = \Bigl(\frac{\varkappa_\pm}{\zeta - s\varkappa_\pm},\, 1,\, \frac{\zeta}{\varkappa_\pm}\Bigr)^\top.
\end{equation*}
Still using the branch $\Re\sqrt{\zeta} > 0$, set $D_\zeta = \operatorname{diag}(1,1,\sqrt{\zeta})$ and $T_\zeta = D_\zeta^{-1}[r_h, r_+, r_-]$. Using~\eqref{eq:high-roots}, we obtain the uniform asymptotic structure
\begin{equation*}
T_\zeta = \begin{pmatrix}
1 & O(|\zeta|^{-1/2}) & O(|\zeta|^{-1/2}) \\
O(|\zeta|^{-1}) & 1 & 1 \\
O(|\zeta|^{-3/2}) & \sqrt{b} + O(|\zeta|^{-1/2}) & -\sqrt{b} + O(|\zeta|^{-1/2})
\end{pmatrix}.
\end{equation*}
Because the leading block has determinant $-2\sqrt{b}$ bounded away from zero, both $T_\zeta$ and $T_\zeta^{-1}$ are uniformly bounded for $|\tau|\ge R_0$. Differentiating in $y$ annihilates the constant entries $1$, so $(T_\zeta)_y$ has first row $O(|\zeta|^{-1/2})$, second row $O(|\zeta|^{-1})$, and third row $O(1)$. Consequently, the coupling matrix $E_\zeta = -T_\zeta^{-1}(T_\zeta)_y$ has first, or $h$-, row of size $O(|\zeta|^{-1/2})$ and second and third, or fast, rows of size $O(1)$.

The local change of variables $X = T_\zeta^{-1}D_\zeta^{-1}Y$ transforms the variable-coefficient system into
\begin{equation*}
X_y = \operatorname{diag}(\varkappa_h, \varkappa_+, \varkappa_-)X + E_\zeta X + T_\zeta^{-1}D_\zeta^{-1}\mathsf{N}F.
\end{equation*}
Define the diagonal Green kernel $D = \operatorname{diag}(D_h, D_+, D_-)$ by
\begin{align*}
D_i(x,y) &= \mathbf{1}_{x>y}\exp\Bigl(\int_y^x \varkappa_i(r)\,dr\Bigr) \quad \text{for } i = h,-, \\
D_+(x,y) &= -\mathbf{1}_{x<y}\exp\Bigl(\int_y^x \varkappa_+(r)\,dr\Bigr).
\end{align*}
Fix $0 < a_2 < a_1/2$. The kernel $e^{a_2|x-y|}D_i(x,y)$ has $L^1$ norm $O(1)$ for $i=h$ and $O(|\tau|^{-1/2})$ for $i=\pm$. Pairing the $h$-row of $D$ with the $O(|\zeta|^{-1/2})$ $h$-row of $E_\zeta$, and the $O(|\tau|^{-1/2})$ fast rows of $D$ with the $O(1)$ fast rows of $E_\zeta$, we see that the operator $DE_\zeta$ has norm $O(|\tau|^{-1/2})$ in both the weighted supremum norm $\sup_x\int_\R e^{a_2|x-y|}|K(x,y)|\,dy$ and, by Schur's test, the weighted $L^2$ norm. Choose $R_0$ large enough that $\|DE_\zeta\| \le 1/2$ in both norms. The Neumann series
\begin{equation}\label{eq:high-neumann}
\mathcal{H}_\zeta = \sum_{k=0}^\infty (DE_\zeta)^k D
\end{equation}
converges absolutely. Since $\sup_{x,y}e^{a_2|x-y|}|D(x,y)|\le C$, the weighted row integral bound on $DE_\zeta$ gives $|\mathcal{H}_\zeta(x,y)| \le Ce^{-a_2|x-y|}$. For any $F\in C_c^\infty(\R;\C^2)$, the function $Y = D_\zeta T_\zeta \mathcal{H}_\zeta T_\zeta^{-1}D_\zeta^{-1}\mathsf{N}F$ decays exponentially as $|y|$ tends to $\infty$ and therefore yields the unique $D(\mathcal{L})$ solution of $(\zeta - \mathcal{L})W = F$. Because $|D_\zeta| \le C(1+|\zeta|^{1/2})$ and $|D_\zeta^{-1}| \le C$, the resolvent kernel satisfies the coarse high-frequency bound
\begin{equation*}
|G_\zeta(x,y)| \le C(1+|\zeta|)e^{-a_2|x-y|},
\qquad
-\eta \le \Re\zeta \le \beta,\quad |\Im\zeta| \ge R_0.
\end{equation*}

\noindent\emph{Step 4. Absolutely convergent inversion and incoming packets.}
To obtain an absolutely convergent Laplace inversion integral in $\mathcal{H}$, introduce the regularized resolvent
\begin{equation}\label{eq:high-res}
\mathcal{R}_{\mathcal{B}}(\zeta)
= \mathcal{B}(\zeta - \mathcal{L})^{-1} - \frac{1}{1+\zeta}\mathcal{B}
= \frac{\mathcal{B}(I+\mathcal{L})}{\zeta(1+\zeta)}
+ \frac{\mathcal{B}\mathcal{L}(I+\mathcal{L})}{\zeta^2(1+\zeta)}
+ \frac{\mathcal{B}\mathcal{L}^2(I+\mathcal{L})(\zeta-\mathcal{L})^{-1}}{\zeta^2(1+\zeta)}.
\end{equation}
The identity follows by factoring out $\mathcal B(I+\mathcal L)/(1+\zeta)$ on the left and applying $(\zeta-\mathcal L)^{-1}=\zeta^{-1}[I+\mathcal L(\zeta-\mathcal L)^{-1}]$ twice. Using the exponential decay $\|(\mathcal{B}\mathcal{L}^m)(\cdot,y)\| \le C_m e^{-\theta|y|}$ together with the high-frequency bound from Step~3, we obtain
\begin{equation*}
\|\mathcal{R}_{\mathcal{B}}(\zeta)(\cdot,y)\| \le C|\tau|^{-2}e^{-\theta'|y|},
\qquad
-\eta \le \Re\zeta \le \beta,\quad |\tau| \ge R_0,
\end{equation*}
for some $\theta'\in(0,\min(\theta,a_2))$.

Take $f = U + V_0$ with $U,V_0\in C_c^\infty(\R;\C^2)$. By~\eqref{eq:laplace}, the vector $\mathcal{B}\mathcal{S}(\Theta)f - e^{-\Theta}\mathcal{B}f$ equals the inverse Laplace integral of $e^{\zeta\Theta}\mathcal{R}_{\mathcal{B}}(\zeta)f$ along $\Re\zeta = \beta$. Take $0<\eta<1$ small enough that $\eta^2+\tau_0^2<\rho_1^2$ and the bounds in Steps~2 and~3 hold. The subtraction term has its only pole at $-1$, outside the strip. Step~1 removes the translation pole in the observed kernel. For compactly supported $f$ the resulting analytic continuation agrees with the resolvent integral on the right of the imaginary axis. Its $O(|\Im\zeta|^{-2})$ decay at high frequencies therefore permits moving the contour to $\Re\zeta=-\eta$.

The contribution of the intermediate and high frequencies $|\Im\zeta| \ge \tau_0$, as well as the restoration term $e^{-\Theta}\mathcal{B}f$, is bounded in $\mathcal{H}$ by
\begin{equation*}
Ce^{-\eta\Theta}\int_\R e^{-\theta'|y|}|f(y)|\,dy.
\end{equation*}
On the remaining low-frequency segment $\Gamma_0 = \{-\eta + i\tau : |\tau|\le\tau_0\}$, we substitute the representation of $\mathcal{B}G_\zeta(\cdot,y)$ from Step~1. The regularizing term on this segment satisfies the same exponentially small bound as above. Split $f = U + \vartheta_j V_0 + (1-\vartheta_j)V_0$ on each input half-line. The terms involving $U$, $R_{\mathrm{loc}}$, $E_j$, and $(1-\vartheta_j)V_0$ carry either $U$ or an exponential decay factor $e^{-\theta|y|}$, because $1-\vartheta_j$ is compactly supported on its half-line. For the packet term involving $\zeta m_j(\zeta)\vartheta_j V_0$, write $V_0(r)$ and $\vartheta_j(r)$ for the functions evaluated at $y = \pm r$ on the corresponding half-line. Since $\vartheta_j(0) = 0$, integrating by parts once in $r = |y|$ gives
\begin{equation}\label{eq:parts-common}
\int_0^\infty e^{\kappa_j(\zeta)r}\zeta m_j(\zeta)\vartheta_j(r)V_0(r)\,dr
= -\frac{\zeta}{\kappa_j(\zeta)}\int_0^\infty e^{\kappa_j(\zeta)r}m_j(\zeta)(\vartheta_j V_0)'(r)\,dr.
\end{equation}
By~\eqref{eq:kappa-exp}, the quotient $\zeta/\kappa_j(\zeta)$ is analytic on $|\zeta|\le\rho_1$ and equals $-c_j$ at $\zeta = 0$.

Now consider the contour integral
\begin{equation*}
K_j(r,\Theta) = \frac{1}{2\pi i}\int_{\Gamma_0} e^{\zeta\Theta + \kappa_j(\zeta)r}\phi(\zeta)\,d\zeta,
\end{equation*}
where $\phi(\zeta)$ is analytic and bounded, possibly $\mathcal H$-valued, on $|\zeta|\le\rho_1$. Set $D_j = \Theta - r/c_j$. For $\zeta = \sigma + i\tau$ in $|\zeta|\le\rho_1$, expansion~\eqref{eq:kappa-exp} yields positive constants $c,C$, common to all three channels $j\in\mathcal{I}$, such that
\begin{equation*}
\Re\bigl(\zeta\Theta + \kappa_j(\zeta)r\bigr) \le \sigma D_j + Cr\sigma^2 - cr\tau^2.
\end{equation*}
Fix $\tau_0\le\rho_1/2$ as in Step~2. Take $0<b<\tau_0/2$ so small that $b/c_j+Cb^2<c\tau_0^2/2$ and $2Cb<1/(2c_j)$ for each $j$, and reduce $\eta$ so that $0<\eta\le b$. For $r < 1$, we leave the contour on $\Gamma_0$ and obtain $|K_j(r,\Theta)| \le Ce^{-\eta\Theta}$. For $r \ge 1$, we shift the horizontal position of the vertical segment to
\begin{equation*}
\sigma = -\operatorname{sgn}(D_j)\min\Bigl\{b,\, \frac{|D_j|}{2Cr}\Bigr\},
\end{equation*}
joining the endpoints by horizontal segments at $\Im\zeta=\pm\tau_0$. On either horizontal segment, with real part $\sigma'$ between $-\eta$ and $\sigma$, the exponent is bounded above by $\sigma'D_j+(Cb^2-c\tau_0^2)r$. If $D_j>2Cbr$, then $\sigma=-b$ and $\sigma'D_j\le-\eta D_j$. Otherwise $\Theta\le(2Cb+1/c_j)r$ and $\sigma'D_j\le br/c_j$. In both cases the horizontal contributions are $O(e^{-a(\Theta+r)})$ for some $a>0$.

On the shifted vertical segment, integration of $e^{-cr\tau^2}$ gives a factor $Cr^{-1/2}$. For $|D_j|\le 2Cbr$, we have $r\asymp\Theta$ and $\sigma D_j+Cr\sigma^2=-D_j^2/(4Cr)$. For $|D_j|>2Cbr$ this exponent is at most $-b|D_j|/2$, with $|D_j|\ge c'(\Theta+r)$ for some $c'>0$. Together these bounds give
\begin{equation*}
|K_j(r,\Theta)| \le B_j(r) := C\Theta^{-1/2}\exp\Bigl(-\frac{(r - c_j\Theta)^2}{C\Theta}\Bigr) + Ce^{-a(\Theta + r)}
\end{equation*}
for all $r \ge 0$ and $\Theta \ge 1$, after enlarging $C$ and reducing $a > 0$ if needed.

Using the substitution $r - c_j\Theta = \sqrt{\Theta}\,z$ and noting that $|y + \lambda_j\Theta| = |r - c_j\Theta|$ for each incoming channel, we let $G_j(r) = C\Theta^{-1/2}e^{-(r-c_j\Theta)^2/(C\Theta)}$ denote the Gaussian part of $B_j(r)$. Because $e^{-2z^2/C}\cosh(z/L)$ is integrable on $\R$ for every $C,L > 0$, we obtain
\begin{equation*}
\int_0^\infty B_j(r)^2\,dr \le C\Theta^{-1/2},
\qquad
\int_0^\infty \frac{G_j(r)^2}{\omega_{j,\Theta}(\pm r)}\,dr \le C,
\end{equation*}
with the sign matching the half-line of channel $j$. Applying the Cauchy--Schwarz inequality to each contribution yields three bounds. First, the leading term $\int_0^\infty K_j(r,\Theta)l_j\vartheta_j(r)V_0(r)\,dr$ is bounded by
\begin{equation*}
C\Bigl(\int_0^\infty \omega_{j,\Theta}(\pm r)|d_j(\pm r)|^2\,dr\Bigr)^{1/2} + Ce^{-a\Theta}\int_\R e^{-a|y|}|V_0(y)|\,dy.
\end{equation*}
Second, since $\|\vartheta_j' V_0\|_2 \le C\|\sqrt{\rho}\,V_0\|_2$, the derivative term from~\eqref{eq:parts-common} is bounded by
\begin{equation*}
C\Theta^{-1/4}\bigl(\|V_0'\|_2 + \|\sqrt{\rho}\,V_0\|_2\bigr).
\end{equation*}
Third, the error term involving $E_j$, which carries the factor $e^{-\theta r}$ and satisfies $B_j(r)e^{-\theta r} \le Ce^{-a'(\Theta+r)}$ for some $a' > 0$, together with all localized terms, namely those involving $U$, $R_{\mathrm{loc}}$, $(1-\vartheta_j)V_0$, and the intermediate and high frequencies, is bounded by
\begin{equation*}
C\Theta^{-1/4}\|U\|_2 + Ce^{-a''\Theta}\int_\R e^{-a''|y|}|V_0(y)|\,dy
\end{equation*}
for a positive constant $a'' \le \min(a, a', \theta')$. Replacing $a$ by $a''$ keeps the notation uniform.

Applying~\eqref{eq:anchor-wt} in Lemma~\ref{lem:weighted-local} with $\omega(y) = e^{-a|y|}$, we have
\begin{equation*}
\int_\R e^{-a|y|}|V_0|\,dy \le C_a\bigl(\|\sqrt{\rho}\,V_0\|_2 + \|\partial_y V_0\|_2\bigr).
\end{equation*}
Summing over all three incoming channels $j\in\mathcal{I}$, squaring both sides, and absorbing $e^{-2a\Theta}$ into $C\Theta^{-1/2}$ for $\Theta \ge \Theta_0$ yields
\begin{equation*}
\|\mathcal{B}\mathcal{S}(\Theta)(U + V_0)\|_2^2
\le C_R I_\Theta(V_0) + C\Theta^{-1/2}\bigl(\|U\|_2^2 + \|\partial_y V_0\|_2^2 + \|\sqrt{\rho}\,V_0\|_2^2\bigr).
\end{equation*}
By density of $C_c^\infty$ in $L^2$ and $H^1$, this estimate extends to all $U\in L^2(\R;\C^2)$ and $V_0\in H^1(\R;\C^2)$. Setting $U = W - KW$ and $V_0 = KW = Z$ gives~\eqref{eq:term-obs}. Finally, along any bootstrap solution satisfying~\eqref{eq:bootstrap}, the smoothing bounds of Section~\ref{sec:compensated} yield $\|W - Z\|_2^2 + \|Z_y\|_2^2 + \|\sqrt{\rho}\,Z\|_2^2 \le C_{h,\eps}(\mathcal{D} + O_2)$, completing the proof.
\end{proof}

\subsection{Incoming-wave energy via rank-one square decomposition}\label{subsec:incoming-energy}

Viscosity acts on only one component. In characteristic coordinates it couples the two families, so we add a derivative correction to the weighted energy for each incoming wave.

Fix an endstate $v_*\in\{v_-,v_+\}$ with sound speed $c_* = c(v_*)$ and viscosity $b_* = b(v_*)$. Set $d_* = b_*/2$, $\tau_1 = 1$, $\tau_2 = -1$, $\lambda_i = -s - \tau_i c_*$, $\Delta = \lambda_1 - \lambda_2 = -2c_*$, and $\beta = d_*/\Delta$. For $T>0$ and a shift rate $a\in L^\infty(0,T)$, write $\mu_i(t) = \lambda_i - a(t)$. With $e=(1,1)^\top$ and the characteristic vector $d = (d_1,d_2)^\top = (k + c_* q,\, k - c_* q)^\top$, the uncut endstate linearized system reads
\begin{equation*}
d_t + \operatorname{diag}(\mu_1,\mu_2)d_y = d_* ee^\top d_{yy}.
\end{equation*}
Here $A$ will denote a spatial weight, and $u,v$ will denote scalar combinations of the two characteristic components.

\begin{lemma}\label{lem:square-decomp}
Let $a\in L^\infty(0,T)$ and let $A\in W^{1,\infty}(\R)$ be nonnegative. Suppose $d\in L^2(0,T;H^2(\R;\R^2))$ satisfies
\begin{equation*}
d_t+\operatorname{diag}(\mu_1,\mu_2)d_y=d_*ee^\top d_{yy}+(g_1,g_2)^\top,\qquad
g_1,g_2,\partial_y(g_1-g_2)\in L^2(0,T;L^2(\R)).
\end{equation*}
For $j\in\{1,2\}$ put $u=d_j$, $v=d_1-d_2$ and define
\begin{equation}\label{eq:sq-energy}
E_{j,A}^{(2)}(t)
= \int_\R A\Bigl(\frac{u^2}{2} + \beta u v_y + \beta^2 v_y^2\Bigr)\,dy
= \frac{1}{2}\int_\R A\bigl\{(u + \beta v_y)^2 + \beta^2 v_y^2\bigr\}\,dy.
\end{equation}
Then $E_{j,A}^{(2)}$ has an absolutely continuous representative on $[0,T]$ and satisfies, for almost every $t\in(0,T)$,
\begin{align}
\frac{d}{dt}E_{j,A}^{(2)}
&= \frac{\mu_j}{2}\int_\R A'u^2\,dy - d_*\int_\R Au_y^2\,dy - d_*\int_\R A'uu_y\,dy \notag \\
&\quad + \beta\mu_j\int_\R A'uv_y\,dy + \frac{\beta^2(\mu_1+\mu_2)}{2}\int_\R A'v_y^2\,dy \notag \\
&\quad + \int_\R A(u+\beta v_y)g_j\,dy + \int_\R A(\beta u + 2\beta^2 v_y)\partial_y(g_1-g_2)\,dy. \label{eq:sq-id}
\end{align}
If $\mu_j(t)A'(y)\le-a_{\mathrm{in}}|A'(y)|$ almost everywhere for some $a_{\mathrm{in}}>0$, then with $c=a_{\mathrm{in}}/4$ and $C$ independent of the location of the weight we have
\begin{align}
\frac{d}{dt}E_{j,A}^{(2)} + c\int_\R |A'|u^2\,dy + d_*\int_\R Au_y^2\,dy
&\le C\int_\R |A'||d_y|^2\,dy + \int_\R A(u+\beta v_y)g_j\,dy \notag \\
&\quad + \int_\R A(\beta u + 2\beta^2 v_y)\partial_y(g_1-g_2)\,dy. \label{eq:sq-bound}
\end{align}
\end{lemma}

\begin{proof}
Let $k\in\{1,2\}\setminus\{j\}$ denote the complementary index. Since $d_1 + d_2 = 2u - \tau_j v$, the equations become
\begin{equation*}
\left\{
\begin{aligned}
u_t &= -\mu_j u_y + d_*(2u_{yy} - \tau_j v_{yy}) + g_j, \\
v_t &= -\Delta u_y - \mu_k v_y + (g_1 - g_2),
\end{aligned}
\right.
\end{equation*}
where the viscous term cancels identically in the equation for $v = d_1 - d_2$. Note that $u, v_y\in H^1(0,T;L^2(\R))$ by our regularity assumptions on $d$ and $g_1, g_2$. Differentiating~\eqref{eq:sq-energy} in time therefore gives
\begin{equation*}
\frac{d}{dt}E_{j,A}^{(2)}
= \int_\R A\bigl[(u + \beta v_y)u_t + (\beta u + 2\beta^2 v_y)(v_t)_y\bigr]\,dy.
\end{equation*}
We substitute the system for $(u_t, v_t)$ into the integrand and apply the relations $\beta\Delta = d_*$ and $\beta(\mu_j - \mu_k) = \tau_j\beta\Delta = \tau_j d_*$. The homogeneous part of $(u + \beta v_y)u_t + (\beta u + 2\beta^2 v_y)(v_t)_y$ then expands as
\begin{align*}
&(u + \beta v_y)\bigl[-\mu_j u_y + d_*(2u_{yy} - \tau_j v_{yy})\bigr]
+ (\beta u + 2\beta^2 v_y)(-\Delta u_{yy} - \mu_k v_{yy}) \\
&\quad = (2d_* - \beta\Delta)u u_{yy}
+ (2\beta d_* - 2\beta^2\Delta)v_y u_{yy}
- (\tau_j d_* + \beta\mu_k)u v_{yy} \\
&\qquad - (\tau_j\beta d_* + 2\beta^2\mu_k)v_y v_{yy}
- \mu_j u u_y - \beta\mu_j v_y u_y \\
&\quad = d_* u u_{yy}
- \mu_j u u_y - \beta\mu_j(v_y u_y + u v_{yy})
- \beta^2(\mu_1 + \mu_2)v_y v_{yy} \\
&\quad = d_* u u_{yy}
- \partial_y\Bigl(\frac{\mu_j}{2}u^2 + \beta\mu_j u v_y + \frac{\beta^2(\mu_1 + \mu_2)}{2}v_y^2\Bigr).
\end{align*}
In particular, the cross-diffusion term $v_y u_{yy}$ cancels identically. Multiplying by $A$, integrating by parts on $\R$, and retaining the source terms $g_j$ and $\partial_y(g_1 - g_2)$ yields~\eqref{eq:sq-id}.

To deduce~\eqref{eq:sq-bound}, denote the nonnegative energy density by $Q_2 = \frac{u^2}{2} + \beta uv_y + \beta^2 v_y^2$. The transport terms in~\eqref{eq:sq-id} sum to $\int_\R \mu_j A' Q_2\,dy + \frac{\beta^2}{2}\int_\R (\mu_k - \mu_j)A'v_y^2\,dy$. By Young's inequality, $|\beta uv_y| \le \frac{1}{8}u^2 + 2\beta^2 v_y^2$, so $Q_2 \ge \frac{3}{8}u^2 - \beta^2 v_y^2$. Under the hypothesis $\mu_j A' \le -a_{\mathrm{in}}|A'|$, we obtain
\begin{equation*}
\int_\R \mu_j A' Q_2\,dy \le -\frac{3a_{\mathrm{in}}}{8}\int_\R |A'|u^2\,dy + a_{\mathrm{in}}\beta^2\int_\R |A'|v_y^2\,dy.
\end{equation*}
We also bound the remaining term $-d_* A'uu_y$ by Young's inequality as
\begin{equation*}
d_*|A'uu_y| \le \frac{a_{\mathrm{in}}}{8}|A'|u^2 + C|A'|u_y^2.
\end{equation*}
Substituting these two estimates into~\eqref{eq:sq-id} and noting $|u_y| + |v_y| \le C|d_y|$ gives~\eqref{eq:sq-bound} with $c = a_{\mathrm{in}}/4$.
\end{proof}

We apply Lemma~\ref{lem:square-decomp} to each incoming channel $j\in\mathcal{I}$ using the cumulative weights
\begin{equation}\label{eq:cum-wt}
A_{j,\Theta}(y) =
\begin{cases}
\displaystyle\int_y^\infty \omega_{j,\Theta}(r)\,dr, & \lambda_j > 0, \\[10pt]
\displaystyle\int_{-\infty}^y \omega_{j,\Theta}(r)\,dr, & \lambda_j < 0,
\end{cases}
\end{equation}
where $\omega_{j,\Theta}$ is given by~\eqref{eq:packet-wt}. We have $\|A_{j,\Theta}\|_\infty \le C$, $\|A_{j,\Theta}'\|_\infty = \Theta^{-1/2}$, and $|A_{j,\Theta}'| = \omega_{j,\Theta}$. Because the packet center $-\lambda_j\Theta$ moves into the interior of the corresponding half-line at rate $|\lambda_j|\Theta$, the definition of $\sech$ yields the separation bound
\begin{equation}\label{eq:wt-sep}
A_{j,\Theta}(y) + |A_{j,\Theta}'(y)| \le C e^{-c\sqrt{\Theta} + C|y|/\sqrt{\Theta}},
\end{equation}
valid for all $y\in\R$. In particular, on any fixed compact set the left-hand side of~\eqref{eq:wt-sep} decays exponentially in $\sqrt{\Theta}$. Set $a_{\mathrm{in}} = \frac{1}{2}\min_{j\in\mathcal{I}}|\lambda_j| > 0$. Reducing $\delta_b$ so that $\|a\|_\infty \le a_{\mathrm{in}}$ on the bootstrap interval, we obtain $(\lambda_j - a)A_{j,\Theta}' \le -a_{\mathrm{in}}\omega_{j,\Theta}$ for all $j\in\mathcal{I}$, verifying the sign condition of Lemma~\ref{lem:square-decomp}.

For the estimates preceding Proposition~\ref{prop:incoming-energy} we fix one incoming channel $j\in\mathcal{I}$, using family $1$ in Lemma~\ref{lem:square-decomp} when $j=+$, and write $A = A_{j,\Theta}$, $\vartheta = \vartheta_j$, $Z = (\bar q, \bar k)^\top = KW$, and $Y = (q,k)^\top = \vartheta Z$ locally. We also write $u = d_j = k + \tau_j c_* q$ and $v = d_1 - d_2 = 2c_* q$, so that $u$ and $v$ carry the cutoff $\vartheta$.

We first record the bounds on the cutoff derivatives. Fix a compact set $K_0 \supset \supp\vartheta'$. By the smoothing bounds of Section~\ref{sec:compensated} and Lemma~\ref{lem:weighted-local}, we have
\begin{equation*}
\|Y_y\|_2^2 + \|Y_{yy}\|_2^2 \le C_{h,\eps}(\mathcal{D} + O_2).
\end{equation*}
For the gradient term on the right-hand side of~\eqref{eq:sq-bound}, splitting $d_y$ into $\vartheta Z_y$ and $\vartheta' Z$ and using $\|A'\|_\infty = \Theta^{-1/2}$ together with~\eqref{eq:wt-sep} on $K_0$ gives
\begin{equation*}
\int_\R |A'||d_y|^2\,dy \le C_{h,\eps}\Theta^{-1/2}\mathcal{D} + Ce^{-c\sqrt{\Theta}}O_2.
\end{equation*}
Moreover, for any fixed $\theta > 0$ and $\Theta$ sufficiently large such that $C/\sqrt{\Theta} < \theta/2$, estimate~\eqref{eq:wt-sep} yields
\begin{equation*}
\|e^{-\theta|y|}(A + |A'|)(Y, Y_y, Y_{yy})\|_2
\le C_{h,\eps,\theta}e^{-c\sqrt{\Theta}}(\mathcal{D} + O_2)^{1/2}.
\end{equation*}

Next we incorporate the nonlinear pressure and viscosity terms at the endstate $v_*$. Reducing $\delta_b$ so that $v_* + \bar q$ and $v_* + q$ stay in a fixed compact subset of $(0,\infty)$, we use the local notation
\begin{equation*}
P(q) = p(v_* + q) - p(v_*),
\qquad
R_p(q) = P(q) + c_*^2 q,
\qquad
B(q) = \frac{\mu}{v_* + q},
\end{equation*}
and set $N_* = -R_p(q) + (B(q) - b_*)k_y$. The endstate nonlinear flux $e\partial_y N_*$ cancels identically from $v = d_1 - d_2$, so in the identity~\eqref{eq:sq-id} it contributes only the term
\begin{equation}\label{eq:common-src}
\int_\R A(u + \beta v_y)\partial_y N_*\,dy.
\end{equation}
To control $-\int_\R Au\,\partial_y R_p(q)\,dy$, introduce the entropy correction $\mathcal{R}(q) = \int_0^q R_p(r)\,dr$, which satisfies the algebraic identity
\begin{equation}\label{eq:ent-corr}
\frac{k^2}{2} + Q(v_* + q\mid v_*) \pm c_* qk
= \frac{(k \pm c_* q)^2}{2} - \mathcal{R}(q),
\end{equation}
where $Q(v_*+q\mid v_*) = -\int_0^q P(r)\,dr = \frac{1}{2}c_*^2 q^2 - \mathcal{R}(q)$. Subtracting $\int_\R AR_p(q)(\sigma q_y + k_y)\,dy$, which arises from differentiating $-\int_\R A\mathcal{R}(q)\,dy$ in time, and integrating by parts gives the cancellation
\begin{equation}\label{eq:press-cancel}
-\int_\R Au\,\partial_y R_p(q)\,dy - \int_\R AR_p(q)(\sigma q_y + k_y)\,dy
= \int_\R A'\bigl\{uR_p(q) - (\tau_j c_* - \sigma)\mathcal{R}(q)\bigr\}\,dy,
\end{equation}
because $u_y - (\sigma q_y + k_y) = (\tau_j c_* - \sigma)q_y$ and $R_p(q)q_y = \partial_y\mathcal{R}(q)$.

To bound the right-hand side of~\eqref{eq:press-cancel}, recall that $\int_\R (1+|y|)|A'(y)|\,dy \le C(1+\Theta)$. Applying Lemma~\ref{lem:weighted-local} via~\eqref{eq:anchor-wt} to $Z$ and using the smoothing bounds of Section~\ref{sec:compensated} gives
\begin{equation}\label{eq:cubic-anchor}
\int_\R |A'||d|^2\,dy \le C(1+\Theta)(O_2 + \|Z_y\|_2^2) \le C_{h,\eps}(1+\Theta)(O_2 + \mathcal{D}).
\end{equation}
Since $|R_p(q)| \le C|q|^2$, $|\mathcal{R}(q)| \le C|q|^3$, and $\|q\|_\infty + \|q_y\|_\infty + \|k\|_\infty \le C_{h,\eps}\delta_b$, estimate~\eqref{eq:cubic-anchor} yields
\begin{equation*}
\Bigl|\int_\R A'\bigl\{uR_p(q) - (\tau_j c_* - \sigma)\mathcal{R}(q)\bigr\}\,dy\Bigr|
\le C_{h,\eps}(1+\Theta)\delta_b(\mathcal{D} + O_2).
\end{equation*}
For the regular viscosity term in~\eqref{eq:common-src}, integrating by parts and using $|B(q) - b_*| \le C|q|$ together with~\eqref{eq:cubic-anchor} yields
\begin{equation}\label{eq:normal-src}
\Bigl|\int_\R (Au_y + A'u)(B(q) - b_*)k_y\,dy\Bigr|
\le C_{h,\eps}(1+\Theta)\delta_b(\mathcal{D} + O_2).
\end{equation}
Moreover, using $\|q\|_\infty + \|q_y\|_\infty + \|k_y\|_\infty \le C_{h,\eps}\delta_b$, we have
\begin{equation*}
\|\partial_y N_*\|_2 \le C_{h,\eps}\delta_b\bigl(\|q_y\|_2 + \|k_y\|_2 + \|k_{yy}\|_2\bigr),
\end{equation*}
and hence the compensation term obeys
\begin{equation*}
\Bigl|\beta\int_\R Av_y\,\partial_y N_*\,dy\Bigr|
\le C\|v_y\|_2\|\partial_y N_*\|_2
\le C_{h,\eps}\delta_b(\mathcal{D} + O_2).
\end{equation*}
Combining these three estimates controls the full endstate nonlinear defect:
\begin{equation}\label{eq:end-defect}
\int_\R A(u+\beta v_y)\partial_y N_*\,dy - \int_\R AR_p(q)(\sigma q_y + k_y)\,dy
\le C_{h,\eps}(1+\Theta)\delta_b(\mathcal{D} + O_2).
\end{equation}

We now write out the exact evolution equation for the cut-off state $Y = \vartheta Z$. Set $F_*(q,k) = (-sq - k,\, -sk + P(q))^\top$, $L_* = aKS'$, and collect the profile-mismatch and filtered-flux terms into
\begin{equation*}
J_* = [b(V+\bar q) - B(\bar q)]\bar k_y + [b(V+\bar q) - b(V)]U' + P(\bar q) - p(V+\bar q) + p(V) + F_{\mathrm{lin}} + H_2,
\end{equation*}
where $F_{\mathrm{lin}}$ denotes the remaining linear profile-localization error and $H_2$ is the filtered nonlinear flux covariance from Proposition~\ref{prop:filtered-flux}. Multiplying the filtered system for $Z$ by $\vartheta$ yields
\begin{equation}\label{eq:cutoff-eq}
Y_t + \partial_y\bigl(F_*(Y) - aY\bigr) = e_2\partial_y\bigl[B(q)k_y + \vartheta J_* + C_\vartheta\bigr] + g_\vartheta,
\end{equation}
where the commutator terms are
\begin{align*}
C_\vartheta &= \vartheta[B(\bar q) - B(q)]\bar k_y - B(q)\vartheta'\bar k + R_p(q) - \vartheta R_p(\bar q), \\
g_\vartheta &= \vartheta L_* + \vartheta'[F_*(Z) - aZ] - e_2\vartheta'[B(\bar q)\bar k_y + J_*].
\end{align*}
Set $F = \vartheta(J_* - H_2) + C_\vartheta$ and $g = (g_q, g_k)^\top = g_\vartheta + e_2\vartheta'H_2$, so that $g_q = \vartheta(L_*)_1 - \vartheta'(\sigma\bar q + \bar k)$. In characteristic coordinates,~\eqref{eq:cutoff-eq} becomes
\begin{equation}\label{eq:cutoff-flux}
(d_i)_t + \mu_i(d_i)_y = d_*(d_1 + d_2)_{yy} + (N_* + F)_y + \vartheta(H_2)_y + g_k + \tau_i c_* g_q
\end{equation}
for $i=1,2$. In particular, the difference $v = d_1 - d_2$ carries the source $2c_* g_q$. Since $W\in C_tH^1_y$ and $W_t\in L^2_tL^2_y$ on this finite interval, convolution with $K$ gives $Y\in C_tH^m_y$ and $Y_t\in L^2_tH^m_y$ for every $m\ge 0$. Thus the two sources in~\eqref{eq:cutoff-flux} lie in $L^2_{t,y}$, as does the derivative of their difference, so Lemma~\ref{lem:square-decomp} applies.

To bound the contributions of $F$ and $g$, we split them into their linear profile-localized parts and their nonlinear remainders. Define
\begin{equation}\label{eq:cutoff-src}
\begin{aligned}
J_{\mathrm{lin}} &= (b_0 - b_*)\bar k_y + (A_{\mathrm{lin}} - c_*^2)\bar q + F_{\mathrm{lin}}, \\
F^{(1)} &= \vartheta J_{\mathrm{lin}} - b_*\vartheta'\bar k, \\
g^{(1)} &= \vartheta L_* + \vartheta'\bigl(-\sigma\bar q - \bar k,\; -\sigma\bar k - c_*^2\bar q - b_*\bar k_y - J_{\mathrm{lin}}\bigr)^\top.
\end{aligned}
\end{equation}
Because $b_0 - b_*$, $A_{\mathrm{lin}} - c_*^2$, $S'$, and $\vartheta'$ all decay exponentially on $\supp\vartheta$, or have compact support in $K_0$, the smoothing bounds and Lemma~\ref{lem:weighted-local} yield the weighted linear estimate and pointwise nonlinear remainder bound
\begin{equation}\label{eq:loc-src}
\begin{aligned}
\sum_{m=0}^2 \|e^{\theta|y|}\partial_y^m F^{(1)}\|_2 + \sum_{m=0}^1 \|e^{\theta|y|}\partial_y^m g^{(1)}\|_2
&\le C_{h,\eps}(\mathcal{D} + O_2)^{1/2}, \\
|F - F^{(1)}| + |g_k - (g^{(1)})_2|
&\le Ce^{-\lambda|y|}\bigl(|\bar q|^2 + |\bar q||\bar k| + |\bar q||\bar k_y|\bigr),
\end{aligned}
\end{equation}
for some fixed $\theta > 0$ and $\lambda > 0$ chosen below the relevant profile and filter decay rates.

Set $\Phi_j=A(u+\beta v_y)$. We estimate the source terms in~\eqref{eq:sq-id} for~\eqref{eq:cutoff-flux} together with the correction $-\int_\R AR_p(q)g_q\,dy$. In the nonlinear part of $\int_\R\Phi_j F_y\,dy$ we integrate by parts, so that only the undifferentiated remainder in~\eqref{eq:loc-src} is needed. By~\eqref{eq:wt-sep} and~\eqref{eq:loc-src}, every linear localized pairing carries a factor $e^{-c\sqrt{\Theta}}$ and is bounded by $C_{h,\eps}e^{-c\sqrt{\Theta}}(\mathcal{D} + O_2)$ for large $\Theta$. Every nonlinear remainder pairing carries an extra amplitude factor $\|Z\|_\infty + \|Z_y\|_\infty \le C_{h,\eps}\delta_b$ and is bounded via~\eqref{eq:loc-src} and Lemma~\ref{lem:weighted-local} by $C_{h,\eps}\delta_b(\mathcal{D} + O_2)$. Similarly, the cubic entropy source $-\int_\R AR_p(q)g_q\,dy$ is bounded by $C_{h,\eps}\delta_b(\mathcal{D}+O_2)$, since $g_q$ is supported on $K_0$ or weighted by $S'$. Combining these bounds gives
\begin{align}
&\int_\R \Phi_j F_y\,dy + \int_\R \Phi_j(g_k + \tau_j c_* g_q)\,dy
+ 2c_*\int_\R A(\beta u + 2\beta^2 v_y)(g_q)_y\,dy - \int_\R AR_p(q)g_q\,dy \notag \\
&\quad \le C_{h,\eps}\bigl(e^{-c\sqrt{\Theta}} + \delta_b\bigr)(\mathcal{D} + O_2). \label{eq:loc-pair}
\end{align}

Finally, the covariance terms involving $H_2$ combine upon integration by parts as
\begin{equation}\label{eq:H2-src}
\int_\R \Phi_j(\vartheta H_2)_y\,dy - \int_\R \Phi_j\vartheta' H_2\,dy
= -\int_\R (\vartheta\Phi_j)_y H_2\,dy.
\end{equation}
Since $\|(\vartheta\Phi_j)_y\|_\infty \le C_{h,\eps}\delta_b$ under~\eqref{eq:bootstrap}, applying Proposition~\ref{prop:filtered-flux} with $m=0$ bounds the absolute value of~\eqref{eq:H2-src} by $C_{h,\eps}\delta_b\|H_2\|_{L^1} \le C_{h,\eps}\delta_b(\mathcal{D} + O_2)$.

Collecting~\eqref{eq:sq-bound},~\eqref{eq:end-defect},~\eqref{eq:loc-pair}, and~\eqref{eq:H2-src} and summing over $j\in\mathcal{I}$, we arrive at the following proposition.

\begin{proposition}\label{prop:incoming-energy}
Let a strong solution of~\eqref{eq:pert-system}--\eqref{eq:phase-ode} satisfy~\eqref{eq:bootstrap} on $[0,t_1]$, and fix the filter parameters from Proposition~\ref{prop:compensated-energy}. For $\Theta$ sufficiently large and $\delta_b$ sufficiently small, depending on the fixed filter parameters, write $Z=(\bar q,\bar k)^\top$ and $q_j=\vartheta_j\bar q$. Using the endstate and family of each channel in~\eqref{eq:sq-energy}, define
\begin{equation*}
\mathcal{E}_{\mathrm{in},\Theta}
= \sum_{j\in\mathcal{I}}\Bigl(E_{j,A_{j,\Theta}}^{(2)} - \int_\R A_{j,\Theta}\mathcal{R}(q_j)\,dy\Bigr),
\end{equation*}
where $\mathcal{R}$ is the entropy correction associated with the endstate of channel $j$. Then, with $c_{\mathrm{in}} = a_{\mathrm{in}}/4 = \frac{1}{8}\min_{j\in\mathcal{I}}|\lambda_j|$ and $\eps_\Theta = C_{h,\eps}(\Theta^{-1/2} + e^{-c\sqrt{\Theta}})$, we have
\begin{equation}\label{eq:in-final}
\mathcal{E}_{\mathrm{in},\Theta}' + c_{\mathrm{in}} I_\Theta
\le \bigl[\eps_\Theta + C_{h,\eps}(1+\Theta)\delta_b\bigr](\mathcal{D} + O_2)
\end{equation}
for almost every $t\in(0,t_1)$. Moreover, the quadratic part $E_{j,A_{j,\Theta}}^{(2)}$ is nonnegative, and there is a constant $C_{h,\eps}$ independent of $\Theta$ and $\delta_b$ such that
\begin{equation}\label{eq:in-size}
|\mathcal{E}_{\mathrm{in},\Theta}| \le C_{h,\eps}\Em,
\qquad
\mathcal{E}_{\mathrm{in},\Theta} \ge -C_{h,\eps}\delta_b\Em.
\end{equation}
\end{proposition}

\begin{proof}
Differential inequality~\eqref{eq:in-final} follows directly by summing the estimates derived above over the three channels $j\in\mathcal{I}$ and noting that $A_{j,\Theta}' = \pm\omega_{j,\Theta}$ gives $\sum_{j\in\mathcal{I}}\int_\R |A_{j,\Theta}'|d_j^2\,dy = I_\Theta$. Nonnegativity of $E_{j,A_{j,\Theta}}^{(2)}$ is immediate from~\eqref{eq:sq-energy} and $A_{j,\Theta} \ge 0$. Since $\|A_{j,\Theta}\|_\infty \le C$ uniformly in $\Theta$, the smoothing bounds of Lemma~\ref{lem:smoothing-bounds} yield $\sum_{j\in\mathcal{I}} E_{j,A_{j,\Theta}}^{(2)} \le C_{h,\eps}\|Z\|_{H^1}^2 \le C_{h,\eps}\Em$. For the cubic entropy term, $|\mathcal{R}(q_j)| \le C|q_j|^3 \le C\|q_j\|_\infty|q_j|^2 \le C_{h,\eps}\delta_b|q_j|^2$, so $\bigl|\int_\R A_{j,\Theta}\mathcal{R}(q_j)\,dy\bigr| \le C_{h,\eps}\delta_b\Em$. Both bounds in~\eqref{eq:in-size} follow immediately.
\end{proof}

\subsection{Closure of the uniform orbital energy estimate}\label{subsec:orbital-closure}

Increasing $\Theta$ reduces the linear error in~\eqref{eq:term-obs} but increases the coefficient of $\delta_b$ in~\eqref{eq:in-final}. We therefore fix $\Theta$ before choosing $\delta_b$.

\begin{proposition}\label{prop:orbital-closure}
Fix the shock, the physical parameters and $V_{\max}\ge v_-$. One can choose the weights, filter scales, $\Theta>0$ and $\delta_b\in(0,1]$ in terms of these parameters alone. Suppose $f\in H^1$, $0<m_0\le v_0\le V_{\max}$ and $\delta\le\delta_{\mathrm{cal}}$. With the initial phase of Lemma~\ref{lem:initial-calibration}, every local strong solution of~\eqref{eq:pert-system}--\eqref{eq:phase-ode} satisfying~\eqref{eq:bootstrap} on $[0,t_1]$ obeys
\begin{equation}\label{eq:apriori-budget}
\sup_{0\le t\le t_1}\Em(t) + \int_0^{t_1}\bigl(\mathcal{D}(t) + O_2(t) + I_\Theta(t) + a(t)^2\bigr)\,dt
\le C_{\mathrm{ap}}\Em(0) \le C\delta^2.
\end{equation}
The constants $C_{\mathrm{ap}},C$ are independent of $t_1$, $m_0$ and the initial derivative norms. No bound on the initial primitive or on the outgoing mass is required.
\end{proposition}

\begin{proof}
To avoid circularity between the observation time $\Theta$ and the bootstrap radius $\delta_b$, we fix the parameters sequentially. First, set $R = 2R_b$ as in~\eqref{eq:bootstrap}, and use Proposition~\ref{prop:compensated-energy} to fix the filter and compensation scales $L,\eta,\tau,\kappa,h,\eps$ in the order~\eqref{eq:param-order}, leaving the smallness radius $\delta_b \le \delta_0$ free. This choice of scales determines constants $c_0, C_0, C_c > 0$ such that $\frac{\tau}{2}\Em \le \mathcal{E}_c \le C_c\Em$ and $\mathcal{E}_c' + c_0\mathcal{D} \le C_0 O_2$. It also determines the constant $C_R$ in~\eqref{eq:term-obs}, the coercivity constant $c_{\mathrm{in}}$ in~\eqref{eq:in-final}, and the size constant $C_{h,\eps}$ in~\eqref{eq:in-size}, all of which are independent of $\Theta$ and $\delta_b$. With these filter scales fixed, write $\eta_\Theta = C_{h,\eps}\Theta^{-1/2}$ for the coefficient of the bootstrap remainder in Proposition~\ref{prop:terminal-obs}, and for each $\Theta \ge \Theta_0$ choose $C_\Theta$ large enough to dominate the constants in both~\eqref{eq:gramian-size} and~\eqref{eq:gramian-diff}.

Second, because $C_0$, $C_R$, and $c_{\mathrm{in}}$ do not depend on $\Theta$ or $\delta_b$, we choose positive Lyapunov multipliers $B$ and $D_*$, also independent of $\Theta$ and $\delta_b$, such that
\begin{equation*}
B \ge 2(C_0 + 1),
\qquad
D_* c_{\mathrm{in}} \ge 2(B C_R + 1),
\end{equation*}
ensuring that the observation term $O_2$ and the incoming-wave flux $I_\Theta$ dominate the leading coupling terms. Third, since $\eta_\Theta = C_{h,\eps}\Theta^{-1/2}$ and $\eps_\Theta = C_{h,\eps}(\Theta^{-1/2} + e^{-c\sqrt{\Theta}})$ both tend to zero as $\Theta$ tends to $+\infty$, we fix $\Theta$ above the thresholds required by Propositions~\ref{prop:terminal-obs} and~\ref{prop:incoming-energy} so that
\begin{equation*}
B\eta_\Theta + D_*\eps_\Theta \le \frac{1}{4}\min(c_0,\, B - C_0).
\end{equation*}

Fourth, only after $\Theta$ has been fixed do we select the bootstrap radius $\delta_b\in(0,1]$, because the nonlinear error coefficients $C_\Theta$ in~\eqref{eq:gramian-diff} and $C_{h,\eps}(1+\Theta)$ in~\eqref{eq:in-final} grow with $\Theta$. We choose $\delta_b$ small enough that~\eqref{eq:param-order} and the drift and state assumptions of Proposition~\ref{prop:incoming-energy} hold, and that
\begin{equation*}
\bigl[BC_\Theta + D_* C_{h,\eps}(1+\Theta)\bigr]\delta_b \le \frac{1}{4}\min(c_0,\, B - C_0),
\qquad
D_* C_{h,\eps}\delta_b \le \frac{\tau}{4}.
\end{equation*}
These two smallness conditions control the nonlinear defect and the negative cubic term of $\mathcal{E}_{\mathrm{in},\Theta}$, respectively.

Define the combined orbital Lyapunov functional
\begin{equation}\label{eq:E-all}
\mathcal{E}_{\mathrm{all}} = \mathcal{E}_c + B\mathcal{G}_\Theta + D_*\mathcal{E}_{\mathrm{in},\Theta}.
\end{equation}
Set $C_E = C_c + BC_\Theta + D_* C_{h,\eps}$. By the bounds on $\mathcal{E}_c$,~\eqref{eq:gramian-size},~\eqref{eq:in-size}, and the choice $D_* C_{h,\eps}\delta_b \le \tau/4$, we obtain the uniform equivalence
\begin{equation*}
\frac{\tau}{4}\Em \le \Bigl(\frac{\tau}{2} - D_* C_{h,\eps}\delta_b\Bigr)\Em \le \mathcal{E}_{\mathrm{all}} \le C_E\Em.
\end{equation*}

Now substitute~\eqref{eq:term-obs} into~\eqref{eq:gramian-diff} to get
\begin{equation*}
\mathcal{G}_\Theta' + O_2 \le C_R I_\Theta + (\eta_\Theta + C_\Theta\delta_b)(\mathcal{D} + O_2).
\end{equation*}
To bound the combined errors, set
\begin{equation*}
\Lambda = (B\eta_\Theta + D_*\eps_\Theta) + \bigl[BC_\Theta + D_* C_{h,\eps}(1+\Theta)\bigr]\delta_b.
\end{equation*}
Adding $B$ times the Gramian inequality and $D_*$ times~\eqref{eq:in-final} to the differential inequality of Proposition~\ref{prop:compensated-energy} gives
\begin{equation*}
\mathcal{E}_{\mathrm{all}}'
+ (c_0 - \Lambda)\mathcal{D}
+ (B - C_0 - \Lambda)O_2
+ (D_* c_{\mathrm{in}} - B C_R)I_\Theta
\le 0.
\end{equation*}
By the choices of $\Theta$ and $\delta_b$, we have $\Lambda\le\tfrac12\min\{c_0,B-C_0\}$. By the choice of $D_*$, we have $D_*c_{\mathrm{in}}-BC_R\ge D_*c_{\mathrm{in}}/2$. Thus for $c=\tfrac12\min\{c_0,B-C_0,D_*c_{\mathrm{in}}\}>0$ we obtain
\begin{equation}\label{eq:E-all-diff}
\mathcal{E}_{\mathrm{all}}' + c(\mathcal{D} + O_2 + I_\Theta) \le 0
\end{equation}
for almost every $t\in(0,t_1)$.

Integrating~\eqref{eq:E-all-diff} over $[0,t]$ for any $t\in[0,t_1]$ and using the equivalence of $\mathcal{E}_{\mathrm{all}}$ and $\Em$ yields
\begin{equation*}
\sup_{0\le t\le t_1}\Em(t) + \int_0^{t_1}(\mathcal{D} + O_2 + I_\Theta)\,dt
\le C_E\Bigl(\frac{4}{\tau} + \frac{1}{c}\Bigr)\Em(0).
\end{equation*}
Recall from~\eqref{eq:phase-obs} and~\eqref{eq:obs-replace} that $a(t)^2 \le C_{h,\eps}(\mathcal{D}(t) + O_2(t))$. Adding $\int_0^{t_1} a(t)^2\,dt$ to the inequality above yields~\eqref{eq:apriori-budget} with $C_{\mathrm{ap}} = C_E\bigl[4/\tau + (1+C_{h,\eps})/c\bigr]$. Finally, Lemma~\ref{lem:initial-calibration} gives $\Em(0) \le C_{\mathrm{cal}}\delta^2$, which completes the proof.
\end{proof}

We conclude by specifying the final smallness threshold $\delta_* > 0$ for Theorem~\ref{thm:orbital-stability}. Choose $\delta_* > 0$ small enough to satisfy the initial calibration condition of Lemma~\ref{lem:initial-calibration} and
\begin{equation}\label{eq:delta-star}
\delta_*^2 \le \frac{\delta_b^2}{4C_{\mathrm{cal}}\max(1, C_{\mathrm{ap}})},
\qquad
\delta_b \le 1.
\end{equation}
By~\eqref{eq:cal-energy} and~\eqref{eq:apriori-budget}, $\delta\le\delta_*$ improves the energy bound in~\eqref{eq:bootstrap} to $\sup_{0\le t\le t_1}\Em(t)\le\delta_b^2/4$. The remaining continuation argument is given in Section~\ref{sec:global-decay}.
\section{Global continuation, higher-order estimates, and whole-line decay}\label{sec:global-decay}

To continue the solution we need bounds on $v$ and $1/v$. Only the upper bound on $v$ must be uniform in the peak initial density and the initial gradients.

\subsection{Upper and lower bounds on the specific volume}\label{subsec:volume-bounds}

The upper bound follows by subtracting the average of the momentum flux on each unit interval.

\begin{lemma}\label{lem:upper-bound}
Let $(v,u)$ be a strong solution of \eqref{eq:ns-system} on $[0,t_1]$ with $v>0$ and the regularity in \eqref{eq:local-class}. Suppose that for some continuous shift $X$ and some $E_*\ge0$, $v_0\le V_{\max}$ on $\R$ and $\sup_{0\le t\le t_1}\Em(t)\le E_*$. With $q=\gamma-1$, $M_{E_*}=\frac{qE_*}{A_0}+\gamma v_+^{-q}$, and $C_v=\frac{v_-^\gamma M_{E_*}}{q}$, we have for all $(t,x)\in [0,t_1]\times\R$,
\begin{equation*}
v(t,x)\le R_*(V_{\max},E_*)
:=\max(V_{\max},C_v)\,C_v M_{E_*}^{1/q}\exp\!\left(\frac{2(|[u]|+\sqrt{2E_*})}{\mu}\right).
\end{equation*}
Since $|[u]|^2=-[p][v]$, $R_*(V_{\max},E_*)$ depends only on $V_{\max}$, $E_*$, $(A_0,\mu,\gamma)$, and $[v_+,v_-]$.
\end{lemma}

\begin{proof}
Fix a closed unit interval $I\subset\R$ in $x$ and write $(V,U)(t,x)=S(x-st-X(t))$. By \eqref{eq:rel-potential} and $p(v)=A_0 v^{-\gamma}$, we have
\begin{equation*}
\frac{q}{A_0}Q(v\mid V)=v^{-q}+qV^{-\gamma}v-\gamma V^{-q}.
\end{equation*}
Since $v_+\le V\le v_-$, it follows that $v^{-q}+qv_-^{-\gamma}v\le \frac{q}{A_0}Q(v\mid V)+\gamma v_+^{-q}$. Integrating over $I$ and using $\int_I Q(v\mid V)\,dx\le E_*$ gives
\begin{equation*}
\int_I v^{-q}\,dx+qv_-^{-\gamma}\int_I v\,dx\le M_{E_*},
\end{equation*}
hence $\int_I v^{-q}\,dx\le M_{E_*}$ and $\int_I v\,dx\le C_v$. Set $\ell_I(t)=\int_I \log v\,dx$. Applying Jensen's inequality on $I$ with $|I|=1$ to the convex functions $r\mapsto e^{-qr}$ and $r\mapsto e^r$, we obtain
\begin{equation*}
e^{-q\ell_I(t)}\le \int_I v^{-q}\,dx\le M_{E_*}
\qquad\text{and}\qquad
e^{\ell_I(t)}\le \int_I v\,dx\le C_v,
\end{equation*}
so that
\begin{equation*}
-\frac{1}{q}\log M_{E_*}\le \ell_I(t)\le \log C_v
\qquad\text{and}\qquad
C_v M_{E_*}^{1/q}\ge 1.
\end{equation*}
Since $p$ is convex and decreasing on $(0,\infty)$, Jensen's inequality also gives
\begin{equation*}
\int_I p(v)\,dx\ge p\!\left(\int_I v\,dx\right)\ge p(C_v).
\end{equation*}

Define $H_I(t,x)=\int_I\int_\xi^x (u(t,z)-u_-)\,dz\,d\xi$. Then $\partial_x H_I=u-u_-$, and $\int_I H_I\,dx=0$ by Fubini's theorem and antisymmetry. Since $\|U-u_-\|_\infty=|[u]|$, Cauchy--Schwarz and the bound $\frac{1}{2}\int_I(u-U)^2\,dx\le E_*$ yield
\begin{equation*}
|H_I(t,x)|
\le \int_I\bigl(|U-u_-|+|u-U|\bigr)\,dz
\le |[u]|+\sqrt{2E_*}
\qquad\text{for all } x\in I.
\end{equation*}
From \eqref{eq:ns-system}, we have $(\log v)_t=u_x/v$ and $u_t=\partial_x(\mu(\log v)_t-p(v))$, so $\partial_x[(H_I)_t-\mu(\log v)_t+p(v)]=0$ on $I$. Averaging over $I$ and using $\int_I H_I\,dx=0$ gives
\begin{equation}\label{eq:unit-flux}
\partial_t\bigl\{\mu(\log v-\ell_I)-H_I\bigr\}=p(v)-\int_I p(v(t,z))\,dz.
\end{equation}
Because $v\in C([0,t_1];H^1(I))$ has a positive minimum on $[0,t_1]\times I$, we have $1/v,p(v)\in C([0,t_1];H^1(I))$. Combined with $u_x/v\in L^2(0,t_1;H^1(I))$ and $u_t\in L^2(0,t_1;L^2(I))$ from \eqref{eq:local-class}, these regularity properties yield $\log v,H_I\in H^1(0,t_1;H^1(I))$, so \eqref{eq:unit-flux} may be integrated pointwise in time at each $x\in I$ by Sobolev continuity of point evaluation.

Fix $(t,x)\in [0,t_1]\times I$. If $v(t,x)\le C_v$, the bound holds since $C_v M_{E_*}^{1/q}\ge 1$. Otherwise let $t_0\in[0,t]$ be the last time with $v(t_0,x)=C_v$, or $t_0=0$ if $v(r,x)>C_v$ on $[0,t]$. Then $v(t_0,x)\le \max(C_v,V_{\max})$, and on $(t_0,t]$ we have $v(r,x)\ge C_v$, so
\begin{equation*}
p(v(r,x))\le p(C_v)\le \int_I p(v(r,z))\,dz.
\end{equation*}
Thus the right-hand side of \eqref{eq:unit-flux} is nonpositive on $(t_0,t]$. Integrating \eqref{eq:unit-flux} over $[t_0,t]$ and dividing by $\mu$ gives
\begin{equation*}
\log\frac{v(t,x)}{v(t_0,x)}
\le \ell_I(t)-\ell_I(t_0)+\frac{H_I(t,x)-H_I(t_0,x)}{\mu}
\le \log C_v+\frac{1}{q}\log M_{E_*}+\frac{2(|[u]|+\sqrt{2E_*})}{\mu}.
\end{equation*}
Exponentiating yields $v(t,x)\le R_*(V_{\max},E_*)$. Since $I$ is arbitrary, this completes the proof.
\end{proof}

Taking $E_*=1$ gives $R_b=R_*(V_{\max},1)$ in \eqref{eq:bootstrap}. Thus $v\le R_b$ on every bootstrap interval. With the effective velocity perturbation $\xi$ from Section~\ref{subsec:reformulation}, set
\begin{equation*}
E_B(t)=\int_{\R}\Bigl(\frac{1}{2}\xi^2+Q(v\mid V)\Bigr)\,dy
\qquad\text{and}\qquad
D_B(t)=\int_{\R}p(v)r_y^2\,dy.
\end{equation*}

\begin{lemma}\label{lem:lower-bound}
Under the hypotheses of Proposition~\ref{prop:orbital-closure}, there is a constant $C$ depending only on its fixed parameters such that
\begin{equation*}
\sup_{0\le t\le t_1}E_B(t)+\frac{\mu\gamma}{2}\int_0^{t_1}D_B(t)\,dt\le C\bigl(E_B(0)+\delta^2\bigr)
\end{equation*}
and $v(t,y)\ge m_{\mathrm{data}}:=v_+\exp[-C\delta^{1/2}(E_B(0)+\delta^2)^{1/4}]$ on $[0,t_1]\times\R$. The initial energy satisfies $E_B(0)\le C[\delta^2+m_0^{-2}(\|z_y(0)\|_2^2+\delta^2)]$ and $\|z_y(0)\|_2\le \|\partial_x v_0\|_2+\|V'\|_2$.
\end{lemma}

\begin{proof}
The effective velocity equation derived in Section~\ref{subsec:reformulation} is $D_\sigma\xi=-P_y+aH_s'$. Since $\partial_v Q=-P$, $\partial_V Q=p'(V)z$, $D_\sigma v=w_y+(a-\sigma)V'$, and $D_\sigma V=-\sigma V'$, we also have $D_\sigma Q=-P(w_y+aV')+\sigma R_p V'$.

In the original coordinates the pullback $\widetilde\xi$ belongs to $H^1(0,t_1;L^2)$ by Section~\ref{subsec:reformulation}. Translation invariance of the norm and the Hilbert space chain rule give
\begin{equation*}
\frac{1}{2}\frac{d}{dt}\|\xi(t)\|_2^2
=\langle\widetilde\xi,\partial_t\widetilde\xi\rangle
=\int_\R\xi D_\sigma\xi\,dy.
\end{equation*}
Write $A=-p'(V)$, so that $\sigma R_p-aP=sR_p+aAz$. Integrating the $Q$-equation over $\R$, since $Q,wP\in W^{1,1}(\R)$, we obtain
\begin{align*}
E_B'(t)
&=-\int_{\R}(\xi P_y+Pw_y)\,dy+\int_{\R}(\sigma R_p-aP)V'\,dy+a\int_{\R}\xi H_s'\,dy \\
&=\mu\int_{\R}r_y P_y\,dy+s\int_{\R}R_p V'\,dy+a\int_{\R}(\xi H_s'+AzV')\,dy.
\end{align*}
Substituting $P_y=-\gamma p(v)r_y-\gamma(V'/V)P$ and $sV'=-U'$ gives
\begin{equation}\label{eq:BD-id}
E_B'(t)+\mu\gamma D_B(t)
=-\mu\gamma\int_{\R}\frac{V'}{V}Pr_y\,dy-\int_{\R}U'R_p\,dy+a\int_{\R}(\xi H_s'+AzV')\,dy.
\end{equation}

For $v\in(0,R_b]$ and $V\in[v_+,v_-]$, we have
\begin{equation*}
z^2+\frac{P^2}{p(v)}\le C R_p
\end{equation*}
with $C$ depending only on $R_b$, $v_+$, $v_-$, $A_0$, and $\gamma$. Indeed, $p''(r)=A_0\gamma(\gamma+1)r^{-\gamma-2}\ge c>0$ on $(0,\max(R_b,v_-)]$ gives
\begin{equation*}
R_p=\int_V^v(v-r)p''(r)\,dr\ge \frac{c}{2}z^2,
\end{equation*}
while the ratio $P^2/(p(v)R_p)$ is continuous for $v\ne V$ and satisfies
\begin{equation*}
\lim_{v\to V}\frac{P^2}{p(v)R_p}=\frac{2\gamma}{\gamma+1}
\qquad\text{and}\qquad
\lim_{v\to 0^+}\frac{P^2}{p(v)R_p}=1,
\end{equation*}
by Taylor expansion around $v=V$ and because $\lim_{v\to 0^+}p(v)=\infty$. Hence $P^2/(p(v)R_p)$ is bounded on $[0,R_b]\times[v_+,v_-]$.

Set $\Pi_\chi(t)=\int_{\R}\chi^2 R_p\,dy\le C D_\chi$. Since $|V'|,|U'|\le C\chi^2$ and $H_s'=U'-\mu(\log V)''$ satisfies $|H_s'|\le C\chi$ with $H_s'\in L^2(\R)$, Young's inequality yields
\begin{equation*}
\mu\gamma\left|\int_{\R}\frac{V'}{V}Pr_y\,dy\right|
\le \frac{\mu\gamma}{4}D_B+\mu\gamma\int_{\R}\frac{(V')^2}{V^2}\frac{P^2}{p(v)}\,dy
\le \frac{\mu\gamma}{4}D_B+C\Pi_\chi.
\end{equation*}
The profile satisfies $U'<0$, so
\begin{equation*}
0\le -\int_{\R}U'R_p\,dy\le C\Pi_\chi.
\end{equation*}
Using $\xi=w-\mu r_y$, $p(v)\ge p(R_b)>0$, Cauchy--Schwarz, and Young's inequality, we find
\begin{align*}
\left|a\int_{\R}\bigl(wH_s'+AzV'\bigr)\,dy\right|
&\le C\bigl(a^2+W_\chi+\Pi_\chi\bigr), \\
\mu|a|\left|\int_{\R}r_y H_s'\,dy\right|
&\le \frac{\mu\gamma}{4}D_B+\frac{\mu}{\gamma p(R_b)}\|H_s'\|_2^2 a^2
\le \frac{\mu\gamma}{4}D_B+Ca^2.
\end{align*}
Substituting these bounds into \eqref{eq:BD-id} yields
\begin{equation*}
E_B'(t)+\frac{\mu\gamma}{2}D_B(t)
\le C\bigl(D_\chi(t)+W_\chi(t)+a(t)^2\bigr).
\end{equation*}
Integrate this differential inequality over $[0,t]$ for any $t\in[0,t_1]$, and separately over $[0,t_1]$. Applying \eqref{eq:apriori-budget} then bounds the supremum of $E_B$ and the integral of $D_B$ separately by $C(E_B(0)+\delta^2)$.

By \eqref{eq:pw-a}, we have $\|r\|_2^2\le C\Em$, while $\mu r_y=w-\xi$ yields
\begin{equation*}
\|r_y\|_2^2
\le \frac{2}{\mu^2}\bigl(\|w\|_2^2+\|\xi\|_2^2\bigr)
\le C\bigl(\Em+E_B\bigr).
\end{equation*}
By the Gagliardo--Nirenberg inequality and \eqref{eq:apriori-budget},
\begin{equation*}
\|r(t)\|_\infty^2
\le 2\|r(t)\|_2\|r_y(t)\|_2
\le C\delta\bigl(E_B(0)+\delta^2\bigr)^{1/2},
\end{equation*}
so that
\begin{equation*}
v(t,y)=V(y)e^{r(t,y)}\ge v_+e^{-\|r(t)\|_\infty}\ge m_{\mathrm{data}}.
\end{equation*}
Finally, using $r_y(0)=[z_y(0)-(V'/V)z(0)]/v(0)$, $v(0)\ge m_0$, $\Em(0)\le C\delta^2$, and $\|V'/V\|_\infty\le C$, we obtain
\begin{equation*}
E_B(0)
\le C\Em(0)+\mu^2\|r_y(0)\|_2^2
\le C\bigl[\delta^2+m_0^{-2}\bigl(\|z_y(0)\|_2^2+\delta^2\bigr)\bigr],
\end{equation*}
and moreover
\begin{equation*}
\|z_y(0)\|_2
=\|\partial_x v_0(\cdot+X(0))-V'\|_2
\le \|\partial_x v_0\|_2+\|V'\|_2.
\end{equation*}
This completes the proof.
\end{proof}

\subsection{First-order energy estimates}\label{subsec:higher-order}

We continue under the hypotheses of Proposition~\ref{prop:orbital-closure} on $[0,t_1]$, so $m_{\mathrm{data}}\le v\le R_b$ by Lemmas~\ref{lem:upper-bound} and~\ref{lem:lower-bound}. Below, $C_{\mathrm{data}}>0$ depends only on the fixed parameters of Proposition~\ref{prop:orbital-closure}, $\delta$, $E_B(0)$, and $\|w_y(0)\|_2^2$, and is independent of $t_1$.

From $z_y=vr_y+(z/V)V'$, $m_{\mathrm{data}}\le v\le R_b$, and $p(v)\ge p(R_b)>0$, we obtain
\begin{equation*}
\|z_y\|_2^2\le C\bigl(D_B+\Pi_\chi\bigr)
\qquad\text{and}\qquad
\|z_y\|_2^2\le C\bigl(E_B+\Em\bigr).
\end{equation*}
Applying Lemma~\ref{lem:lower-bound} and \eqref{eq:apriori-budget} gives
\begin{equation}\label{eq:zy-bound}
\sup_{0\le t\le t_1}\|z_y(t)\|_2^2+\int_0^{t_1}\|z_y(t)\|_2^2\,dt
\le C\bigl(E_B(0)+\delta^2\bigr).
\end{equation}

Put $Y(t)=\|w_y(t)\|_2^2$ and $D(t)=\|w_{yy}(t)\|_2$. By \eqref{eq:local-class}, $w\in C([0,t_1];H^1)\cap L^2(0,t_1;H^2)$, so $w_y\in L^2(0,t_1;L^\infty)$. Since $v_y=V'+z_y\in L^\infty(0,t_1;L^2)$ and $m_{\mathrm{data}}\le v\le R_b$, the momentum equation in \eqref{eq:pert-system} implies $w_t\in L^2((0,t_1)\times\R)$. Spatial mollification gives
\begin{equation*}
\frac{1}{2}\bigl(Y(t)-Y(t_0)\bigr)=-\int_{t_0}^t\int_{\R}w_t w_{yy}\,dy\,dr,
\end{equation*}
so $Y$ is absolutely continuous on $[0,t_1]$. Testing the momentum equation against $-w_{yy}$ with $b(v)=\mu/v$ and $b_0=b(V)$, we obtain
\begin{equation*}
\frac{1}{2}Y'+\int_{\R}b(v)w_{yy}^2\,dy
=\int_{\R}\bigl(P_y-\partial_y([b(v)-b_0]U')-aU'\bigr)w_{yy}\,dy-\int_{\R}b'(v)v_y w_y w_{yy}\,dy.
\end{equation*}
Here the transport term vanishes because $\sigma(t)$ is independent of $y$ and $w_y^2\in W^{1,1}(\R)$.

We expand
\begin{align*}
P_y&=p'(v)z_y+\bigl[p'(v)-p'(V)\bigr]V', \\
\partial_y\bigl([b(v)-b_0]U'\bigr)&=b'(v)U'z_y+\bigl[b'(v)-b'(V)\bigr]V'U'+\bigl[b(v)-b_0\bigr]U''.
\end{align*}
By smoothness of $p$ and $b$ on $[m_{\mathrm{data}},R_b]$, the bounds $|V'|,|U'|,|U''|\le C\chi$, and $U'\in L^2(\R)$, we have
\begin{equation*}
\|P_y\|_2^2+\bigl\|\partial_y\bigl([b(v)-b_0]U'\bigr)\bigr\|_2^2
\le C_{\mathrm{data}}\bigl(\|z_y\|_2^2+\Pi_\chi\bigr).
\end{equation*}
Thus Cauchy--Schwarz and Young's inequality yield
\begin{equation*}
\left|\int_{\R}\bigl(P_y-\partial_y([b(v)-b_0]U')-aU'\bigr)w_{yy}\,dy\right|
\le \frac{\mu}{4R_b}D^2+C_{\mathrm{data}}\bigl(\|z_y\|_2^2+\Pi_\chi+a^2\bigr).
\end{equation*}
For the remaining integral, \eqref{eq:zy-bound} gives $\|v_y\|_2\le \|V'\|_2+\|z_y\|_2\le C_{\mathrm{data}}$ and the Gagliardo--Nirenberg inequality gives $\|w_y\|_\infty^2\le 2Y^{1/2}D$. Applying Young's inequality with conjugate exponents $4/3$ and $4$, we obtain
\begin{equation*}
\left|\int_{\R}b'(v)v_y w_y w_{yy}\,dy\right|
\le \|b'(v)\|_\infty\|v_y\|_2\|w_y\|_\infty D
\le C_{\mathrm{data}}Y^{1/4}D^{3/2}
\le \frac{\mu}{4R_b}D^2+C_{\mathrm{data}}Y.
\end{equation*}
Using $b(v)\ge \mu/R_b$, absorbing $\frac{\mu}{2R_b}D^2$ into the left-hand side, and multiplying by $2$, we find
\begin{equation}\label{eq:wy-diff}
Y'(t)+\frac{\mu}{R_b}D(t)^2
\le C_{\mathrm{data}}\bigl(Y(t)+\|z_y(t)\|_2^2+\Pi_\chi(t)+a(t)^2\bigr).
\end{equation}

Since $Y\le (R_b/\mu)D_u$, \eqref{eq:apriori-budget} gives $\int_0^{t_1}Y\,dt\le C\delta^2$. Integrating \eqref{eq:wy-diff} over $[0,t]$ and applying \eqref{eq:zy-bound} and \eqref{eq:apriori-budget} yields
\begin{equation*}
Y(t)+\frac{\mu}{R_b}\int_0^t D(r)^2\,dr
\le Y(0)+C_{\mathrm{data}}\bigl(E_B(0)+\delta^2\bigr),
\end{equation*}
where $Y(0)=\|\partial_x u_0(\cdot+X(0))-U'\|_2^2$. By the Gagliardo--Nirenberg inequality and Cauchy--Schwarz,
\begin{equation*}
\int_0^{t_1}\|v_yw_y\|_2^2\,dt
\le 2\Bigl(\sup_{0\le t\le t_1}\|v_y(t)\|_2^2\Bigr)\left(\int_0^{t_1}Y\,dt\right)^{1/2}\left(\int_0^{t_1}D^2\,dt\right)^{1/2}
\le C_{\mathrm{data}}.
\end{equation*}
Since $|\sigma|\le |s|+|a|\le |s|+C\delta$ on $[0,t_1]$, \eqref{eq:pert-system} implies
\begin{equation*}
\|W_t\|_2
\le C_{\mathrm{data}}\bigl(\|W_y\|_2+D+\|v_yw_y\|_2+\Pi_\chi^{1/2}+|a|\bigr).
\end{equation*}
Squaring, integrating over $[0,t_1]$, and combining with \eqref{eq:zy-bound}, \eqref{eq:apriori-budget}, and the bounds on $Y$ and $D$ yields
\begin{equation}\label{eq:h1-global}
\sup_{0\le t\le t_1}\|W(t)\|_{H^1}^2
+\int_0^{t_1}\bigl(\|W_y(t)\|_2^2+\|w_{yy}(t)\|_2^2+\|W_t(t)\|_2^2\bigr)\,dt
\le C_{\mathrm{data}}.
\end{equation}

\subsection{Whole-line \texorpdfstring{$L^2$}{L2} decay via truncated hyperbolic entropies}\label{subsec:whole-line-decay}

We next prove a general whole-line $L^2$ decay lemma that requires no smallness or spectral assumptions on the shift; it will also be invoked in Lemma~\ref{lem:orbital-transfer}. In this subsection, the symbols $A$ and $b$ are reused locally: $A>0$ denotes the truncation parameter in the entropy construction, and $b$ denotes an independent base-state variable.

Let $S=(V,U)^\top$ be a smooth profile with speed $s$ satisfying $U'=-sV'$ and $V'\in L^1(\R)\cap L^\infty(\R)$. Let $X:[0,\infty)\to\R$ be locally absolutely continuous with $a=\dot X$ and $\sigma=s+a$. For a perturbation $W=(z,w)^\top=(v-V,u-U)^\top$, write $\mathcal{V}=\mu\bigl(\frac{U'+w_y}{V+z}-\frac{U'}{V}\bigr)$ and consider the system
\begin{equation}\label{eq:ge-system}
\left\{
\begin{aligned}
&z_t-\sigma z_y-w_y=aV', \\
&w_t-\sigma w_y+p'(V+z)z_y=\partial_y\mathcal{V}+aU'-\bigl[p'(V+z)-p'(V)\bigr]V'.
\end{aligned}
\right.
\end{equation}

\begin{lemma}\label{lem:whole-line-decay}
Let $p$ be smooth on $(0,\infty)$ with $p'<0$. In this lemma $Q$ is given by \eqref{eq:rel-potential} with any primitive $e$ of $-p$. Suppose that $W$ solves \eqref{eq:ge-system} on $[0,\infty)\times\R$ with $W\in C_{\mathrm{loc}}([0,\infty);H^1(\R))$ and $w\in L^2_{\mathrm{loc}}([0,\infty);H^2(\R))$, and that $V(y)$ and $V(y)+z(t,y)$ take values in a fixed compact interval $I\subset(0,\infty)$ for all $(t,y)\in[0,\infty)\times\R$. Set
\begin{equation*}
D_{\mathrm{loc}}(t)=\int_\R |V'(y)|\,|W(t,y)|^2\,dy,\qquad
B(t)=\|W_y(t)\|_2^2+|a(t)|^2+D_{\mathrm{loc}}(t).
\end{equation*}
If
\begin{equation}\label{eq:ge-input}
\sup_{t\ge 0}\|W(t)\|_2<\infty
\qquad\text{and}\qquad
\int_0^\infty B(t)\,dt<\infty,
\end{equation}
then there exists a constant $C>0$, depending only on $p$, $I$, $s$, $\mu$, $\|V'\|_{L^1\cap L^\infty}$, and $\sup_{t\ge 0}\|W(t)\|_2$, such that
\begin{equation*}
\|W(t)\|_2^2\le C\int_t^\infty B(r)\,dr
\qquad\text{for all } t\ge 0.
\end{equation*}
In particular, $\lim_{t\to\infty}\|W(t)\|_2=0$.
\end{lemma}

\begin{proof}
We construct a family of truncated hyperbolic entropies $\eta_A$ for the inviscid $p$-system, derive a uniform entropy-balance estimate in time, and pass to the limit first as $A$ tends to infinity and then along a positive sequence $A_n$ tending to zero. Throughout the proof, $C>0$ is independent of the truncation parameter $A>0$ and of the time endpoints.

Here $A>0$ denotes the truncation level. Fix a smooth even cutoff function $\vartheta:\R\to[0,1]$ such that $\vartheta(r)=1$ for $|r|\le 1$ and $\vartheta(r)=0$ for $|r|\ge 2$. For each $A>0$, define $\psi_A\in C^\infty(\R)$ by
\begin{equation*}
\psi_A''(w)=\vartheta(w/A),
\qquad
\psi_A(0)=\psi_A'(0)=0.
\end{equation*}
Then $\psi_A$ is even, $|\psi_A'(w)|\le 2A$, $|\psi_A''(w)|\le 1$, and $\psi_A(w)=w^2/2$ for $|w|\le A$. Let $I_1\subset(0,\infty)$ be a compact interval containing $I$ in its interior, and set
\begin{equation*}
c(b,z)=\sqrt{-p'(b+z)},
\qquad
c_*=\sup_{b+z\in I_1}c(b,z),
\qquad
d(b,z)=\frac{c_z(b,z)}{2c(b,z)}.
\end{equation*}
For each fixed base state $b$ and all $z$ such that $b,b+z\in I_1$, we solve the linear wave Cauchy problem
\begin{equation}\label{eq:ge-wave}
\left\{
\begin{aligned}
&\eta_{zz}=c(b,z)^2\eta_{ww}, && w\in\R, \\
&\eta(b,0,w)=\psi_A(w), \quad \eta_z(b,0,w)=0, && w\in\R.
\end{aligned}
\right.
\end{equation}
Introduce the Riemann invariants $R_\pm=\eta_z/c\pm\eta_w$ and the characteristic curves
\begin{equation*}
r_\pm(\zeta)=w\pm\int_\zeta^z c(b,r)\,dr.
\end{equation*}
Then $(\partial_z\mp c\partial_w)R_\pm=-d(R_++R_-)$ with initial data $R_\pm(0,w)=\pm\psi_A'(w)$. Integrating along characteristics yields the integral system
\begin{equation}\label{eq:ge-iter}
R_\pm(z,w)=\pm\psi_A'(r_\pm(0))-\int_0^z d(b,\zeta)(R_++R_-)(\zeta,r_\pm(\zeta))\,d\zeta.
\end{equation}
Write \eqref{eq:ge-iter} as $R=R^0+KR$, where $R^0=(\psi_A'(r_+(0)),-\psi_A'(r_-(0)))^\top$. Since $|R^0_\pm|\le 2A$, induction over the simplex volume $|z|^n/n!$ shows that
\begin{equation*}
|(K^n R^0)_\pm(z,w)|\le 2A\,\frac{(2\|d\|_\infty|z|)^n}{n!}.
\end{equation*}
Because $\partial_w r_\pm(\zeta)=1$ and $|\psi_A''|\le 1$, differentiating the iteration in $w$ yields
\begin{equation*}
|(\partial_w K^n R^0)_\pm(z,w)|\le \frac{(2\|d\|_\infty|z|)^n}{n!}.
\end{equation*}
Hence the Neumann series $\sum_{n=0}^\infty K^n R^0$ converges uniformly to the unique bounded solution $R=(R_+,R_-)$ of \eqref{eq:ge-iter}, and satisfies $\|R_\pm\|_\infty\le CA$ and $\|\partial_w R_\pm\|_\infty\le C$ uniformly in $A$ and $b,b+z\in I_1$. Set $P=(R_++R_-)/2$ and $L=(R_+-R_-)/2$. Then $L_z=cP_w$ and $P_z=cL_w-(c_z/c)P$, so
\begin{equation*}
\eta_A(b,z,w)=\psi_A(w)+\int_0^z c(b,\zeta)P(\zeta,w)\,d\zeta
\end{equation*}
solves \eqref{eq:ge-wave} with $\partial_z\eta_A=cP$ and $\partial_w\eta_A=L$. Moreover, all mixed derivatives in $(b,z,w)$ exist for each fixed $A$. By uniqueness and the evenness of $\psi_A$, $\eta_A$ is even in $w$, so $\eta_{A,w}(b,z,0)=0$.

We record the uniform bounds on $\eta_A$ and its derivatives, writing $\nabla=(\partial_z,\partial_w)$. From $\|R_\pm\|_\infty\le CA$, $\|\partial_w R_\pm\|_\infty\le C$, and $\eta_{A,zz}=c^2\eta_{A,ww}$, we have $|\nabla\eta_A|\le CA$ and $|\nabla^2\eta_A|\le C$. Since $\eta_{A,z}(b,0,w)=0$ and $\eta_{A,w}(b,z,0)=0$, integration in $z$ and $w$ gives $|\nabla\eta_A|\le C|W|$. Using $\eta_A(b,0,0)=0$, we deduce
\begin{equation}\label{eq:ge-eta}
|\nabla\eta_A(b,z,w)|\le C|W|,
\qquad
|\eta_A(b,z,w)|\le C\min\{|W|^2,A|W|\},
\end{equation}
uniformly in $A$ and $b,b+z\in I$. Next, $\zeta=\partial_b\eta_A$ solves $\zeta_{zz}-c^2\zeta_{ww}=(c^2)_b\eta_{A,ww}$ with zero data $\zeta(b,0,w)=\zeta_z(b,0,w)=0$. Since $(c^2)_b=-p''(b+z)$ is bounded on $I_1$ and $|\eta_{A,ww}|\le C$ uniformly in $A$, applying the same characteristic representation to $T_\pm=\zeta_z/c\pm\zeta_w$ gives
\begin{equation*}
T_\pm(z,w)=\int_0^z\Bigl[-d(T_++T_-)+c^{-1}(c^2)_b\eta_{A,ww}\Bigr](r,r_\pm(r))\,dr.
\end{equation*}
Iterating this integral equation or applying Gr\"onwall's inequality gives $|T_\pm(z,w)|\le C|z|$ uniformly in $A$, and integrating $\eta_{A,bz}$ from $z=0$ yields
\begin{equation}\label{eq:ge-base}
|\eta_{A,bz}(b,z,w)|+|\eta_{A,bw}(b,z,w)|\le C|z|,
\qquad
|\eta_{A,b}(b,z,w)|\le Cz^2,
\end{equation}
uniformly in $A$ and $b,b+z\in I$.

We next derive the entropy balance for \eqref{eq:ge-system}. Define the entropy flux
\begin{equation*}
q(b,z,w)=-\int_0^w \eta_{A,z}(b,z,r)\,dr.
\end{equation*}
Then $q_w=-\eta_{A,z}$, and since $\eta_{A,zz}=c^2\eta_{A,ww}=-p'(b+z)\eta_{A,ww}$ and $\eta_{A,w}(b,z,0)=0$, we have $q_z=p'(b+z)\eta_{A,w}$. By \eqref{eq:ge-eta} and \eqref{eq:ge-base}, $|q(b,z,w)|\le C|zw|$ and $|q_b(b,z,w)|\le C|zw|$ uniformly in $A$. Setting $b=V(y)$, multiplying the first equation of \eqref{eq:ge-system} by $\eta_{A,z}$ and the second by $\eta_{A,w}$, and adding the two equations, we obtain
\begin{align}
&\partial_t\eta_A+\partial_y\bigl(q-\sigma\eta_A-\eta_{A,w}\mathcal{V}\bigr) \notag \\
&\quad=\bigl\{q_b-\sigma\eta_{A,b}-\eta_{A,w}[p'(V+z)-p'(V)]\bigr\}V' \notag \\
&\qquad-(\eta_{A,wz}z_y+\eta_{A,ww}w_y+\eta_{A,wb}V')\mathcal{V}
+a(\eta_{A,z}V'+\eta_{A,w}U'). \label{eq:ge-id}
\end{align}
Since $W_y\in L^\infty_{\mathrm{loc},t}L^2_y$, $w_y\in L^2_{\mathrm{loc},t}H^1_y\subset L^2_{\mathrm{loc},t}L^\infty_y$, and $\mathcal{V}_y,\sigma W_y,W_t\in L^2_{\mathrm{loc},t}L^2_y$, the identity \eqref{eq:ge-id} holds in the sense of distributions.

We bound the $L^1(\R)$ norm of each term on the right-hand side of \eqref{eq:ge-id} uniformly in $A$. By \eqref{eq:ge-eta}, \eqref{eq:ge-base}, and the mean value theorem for $p'$, the first term is bounded pointwise by $C(1+|a|)|V'||W|^2$. Using \eqref{eq:ge-input}, we have
\begin{equation*}
|a|D_{\mathrm{loc}}
\le \frac{1}{2}|a|^2+\frac{1}{2}D_{\mathrm{loc}}^2
\le \frac{1}{2}|a|^2+\frac{1}{2}\|V'\|_\infty\Bigl(\sup_{t\ge 0}\|W(t)\|_2^2\Bigr)D_{\mathrm{loc}},
\end{equation*}
so the $L^1(\R)$ norm of the first term is bounded by $C(|a|^2+D_{\mathrm{loc}})$. For the second term, we have $|\mathcal{V}|\le C(|w_y|+|V'||z|)$ and $|\nabla^2\eta_A|+|\eta_{A,wb}|\le C$; more sharply, $|\eta_{A,wb}|\le C|z|$. Hence
\begin{equation*}
\bigl|(\eta_{A,wz}z_y+\eta_{A,ww}w_y+\eta_{A,wb}V')\mathcal{V}\bigr|
\le C\bigl(|W_y|+|V'||z|\bigr)\bigl(|w_y|+|V'||z|\bigr)
\le C\bigl(|W_y|^2+|V'|^2|z|^2\bigr),
\end{equation*}
and its $L^1(\R)$ norm is bounded by $C(\|W_y\|_2^2+\|V'\|_\infty D_{\mathrm{loc}})$. For the third term, $|\nabla\eta_A|\le C|W|$ and $|U'|=|s||V'|$ give
\begin{equation*}
|a(\eta_{A,z}V'+\eta_{A,w}U')|
\le C|a||V'||W|
\le C\bigl(|a|^2|V'|+|V'||W|^2\bigr),
\end{equation*}
whose $L^1(\R)$ norm is bounded by $C(|a|^2+D_{\mathrm{loc}})$ since $V'\in L^1(\R)$. Hence the entire right-hand side of \eqref{eq:ge-id} belongs to $L^1(\R)$ with norm at most $CB(t)$. Meanwhile, the flux inside $\partial_y$ satisfies
\begin{equation*}
\bigl\|q-\sigma\eta_A-\eta_{A,w}\mathcal{V}\bigr\|_1
\le C(1+|a|)\|W\|_2^2+C\|W\|_2\|\mathcal{V}\|_2,
\end{equation*}
which is locally integrable in time. By \eqref{eq:ge-eta} and Cauchy--Schwarz, continuity of $W$ in $L^2$ implies continuity of $\eta_A(V,W)$ in $L^1$ up to $t=0$. Test \eqref{eq:ge-id} with a smooth spatial cutoff $\phi_R(y)$ equal to $1$ on $[-R,R]$, supported in $[-2R,2R]$, and satisfying $|\phi_R'|\le C/R$, and integrate over $[T,t]\times\R$. Letting $R$ tend to infinity yields
\begin{equation}\label{eq:ge-diff}
\left|\int_{\R}\eta_A(V,W(t))\,dy-\int_{\R}\eta_A(V,W(T))\,dy\right|
\le C\int_T^t B(r)\,dr
\end{equation}
for every $A>0$ and all $0\le T\le t<\infty$.

We now pass to the limit to prove decay of the full relative energy. Let
\begin{equation*}
E(b,z,w)=\frac{1}{2}w^2+Q(b+z\mid b),
\qquad
\mathscr{E}(t)=\int_{\R}E(V(y),W(t,y))\,dy.
\end{equation*}
Since $p$ is smooth with $p'<0$ on the compact interval $I$, there exist constants $c_1,c_2>0$ such that $c_1|W|^2\le E(b,z,w)\le c_2|W|^2$ for all $b,b+z\in I$ and $w\in\R$. Moreover, $E$ solves the wave equation \eqref{eq:ge-wave} with initial data $(w^2/2,0)$, so its Riemann invariants $R_\pm^E=E_z/c\pm E_w$ satisfy \eqref{eq:ge-iter} with $\psi_A'$ replaced by the identity function. Whenever $|w_0|+c_*|z_0|\le A$, every point $(\zeta,\omega)$ in the backward dependence cone $\{(\zeta,\omega):\zeta\text{ between }0\text{ and }z_0,\,|\omega-w_0|\le c_*|z_0-\zeta|\}$ projects onto $[-A,A]$ at $\zeta=0$, where $\psi_A'(r)=r$. On this cone, the difference $R_\pm-R_\pm^E$ satisfies the homogeneous counterpart of \eqref{eq:ge-iter}, and iterating it shows that $R_\pm=R_\pm^E$ there. Reconstructing $\eta_A$ from $P=(R_++R_-)/2$ and using $\psi_A(w)=w^2/2$ for $|w|\le A$, we conclude that
\begin{equation*}
\eta_A(b,z,w)=E(b,z,w)
\qquad\text{whenever } b,b+z\in I\text{ and } |w|+c_*|z|\le A.
\end{equation*}

For fixed $0\le T\le t<\infty$, we have $\lim_{A\to\infty}\eta_A(V,W)=E(V,W)$ pointwise, and $|\eta_A(V,W)|\le C|W|^2\in L^1(\R)$ by \eqref{eq:ge-eta}. Letting $A$ tend to infinity in \eqref{eq:ge-diff} and applying the dominated convergence theorem gives
\begin{equation*}
|\mathscr{E}(t)-\mathscr{E}(T)|\le C\int_T^t B(r)\,dr
\qquad\text{for all } 0\le T\le t<\infty.
\end{equation*}
Next, since $\int_0^\infty \|W_y(r)\|_2^2\,dr<\infty$, for each integer $n\ge 1$ we may choose $t_n\in[n,n+1]$ such that
\begin{equation*}
\|W_y(t_n)\|_2^2\le \int_n^{n+1}\|W_y(r)\|_2^2\,dr,
\end{equation*}
so that $\lim_{n\to\infty}\|W_y(t_n)\|_2=0$. Because $\sup_{t\ge 0}\|W(t)\|_2<\infty$, the Gagliardo--Nirenberg inequality implies $\lim_{n\to\infty}\|W(t_n)\|_\infty=0$. Define
\begin{equation*}
A_n=(1+c_*)\|W(t_n)\|_\infty+\frac{1}{n},
\end{equation*}
which satisfies $\lim_{n\to\infty}A_n=0$. Then $|w(t_n,y)|+c_*|z(t_n,y)|<A_n$ for every $y\in\R$, and therefore $\eta_{A_n}(V,W(t_n))=E(V,W(t_n))$ everywhere on $\R$. For any fixed $T\ge 0$ and all $n$ sufficiently large that $t_n\ge T$, applying \eqref{eq:ge-diff} with $A=A_n$ yields
\begin{equation*}
0\le \mathscr{E}(t_n)=\int_{\R}\eta_{A_n}(V,W(t_n))\,dy
\le \int_{\R}|\eta_{A_n}(V,W(T))|\,dy+C\int_T^\infty B(r)\,dr.
\end{equation*}
By \eqref{eq:ge-eta}, we have
\begin{equation*}
|\eta_{A_n}(V,W(T))|\le C\min\bigl\{|W(T)|^2,A_n|W(T)|\bigr\}\le C|W(T)|^2\in L^1(\R),
\end{equation*}
and $\lim_{n\to\infty}\eta_{A_n}(V,W(T))=0$ pointwise. Letting $n$ tend to infinity and applying the dominated convergence theorem, we obtain
\begin{equation*}
\limsup_{n\to\infty}\mathscr{E}(t_n)\le C\int_T^\infty B(r)\,dr.
\end{equation*}
Letting $T$ tend to infinity then yields $\lim_{n\to\infty}\mathscr{E}(t_n)=0$. Finally, for any $t\ge 0$ and all $n$ with $t_n\ge t$, we have
\begin{equation*}
c_1\|W(t)\|_2^2\le \mathscr{E}(t)\le \mathscr{E}(t_n)+C\int_t^{t_n} B(r)\,dr.
\end{equation*}
Letting $n$ tend to infinity gives $c_1\|W(t)\|_2^2\le C\int_t^\infty B(r)\,dr$ for all $t\ge 0$. Dividing by $c_1$ and relabeling the constant completes the proof.
\end{proof}

\subsection{Proof of Theorem~\ref{thm:orbital-stability}}\label{subsec:proof-thm1}

\begin{proof}[Proof of Theorem~\ref{thm:orbital-stability}]
Assume \eqref{eq:thm1-hyp} with $\delta_*$ chosen in \eqref{eq:delta-star}. Choose a minimizing translate $\xi_0$ from Lemma~\ref{lem:minimizing-translate} and calibrate $X(0)=\xi_0+\alpha_0$ by Lemma~\ref{lem:initial-calibration}, so $|X(0)-\xi_0|\le c_{\mathrm{cal}}\delta$, a bound independent of the choice of minimizer. Lemma~\ref{lem:local-existence} provides a local strong solution $(v,u)$ satisfying \eqref{eq:local-class}.

For $h\in\R$, let $(z_h,w_h)(t,y)=\UU(t,y+st+h)-S(y)$ and $G(t,h)=\int_{\R}\chi(y)z_h(t,y)\,dy$. By \eqref{eq:ns-system}, $U'=-sV'$, and integration by parts,
\begin{equation*}
G_h(t,h)=J_\chi-\int_{\R}\chi'(y)z_h(t,y)\,dy,
\qquad
G_t(t,h)=-\int_{\R}\chi'(y)\bigl(w_h(t,y)+sz_h(t,y)\bigr)\,dy.
\end{equation*}
By continuity of $\UU-S$ in $H^1$, continuity of translations, and \eqref{eq:translation-mass}, both $G_h$ and $G_t$ are continuous in $(t,h)$. Where $G_h\ne 0$, the implicit function theorem applied to $G(t,X(t))=0$ yields a local $C^1$ shift $X$ satisfying \eqref{eq:phase-ode}.

Let $t_b\in(0,\infty]$ be the maximal time on which a strong solution with $v>0$ and the regularity in \eqref{eq:local-class}, and a $C^1$ shift $X$ with the calibrated initial value satisfying \eqref{eq:orthogonality}, coexist and obey $\sup_{y\in\R}v(t,y)<2R_b$, $\Em(t)<\delta_b^2$, and $G_h(t,X(t))\ne 0$. At $t=0$, we have $v_0\le R_b$, $\Em(0)\le\delta_b^2/4$, and $|G_h(0,X(0))|\ge |J_\chi|/2$, so $t_b>0$. On every $[0,t_1]\subset[0,t_b)$, Proposition~\ref{prop:orbital-closure} and Lemma~\ref{lem:upper-bound} improve the bootstrap inequalities to $\Em(t)\le\delta_b^2/4$, $v(t,y)\le R_b$, and $|G_h(t,X(t))|\ge |J_\chi|/2$.

If $t_b<\infty$, letting $t_1$ increase to $t_b$ in Lemma~\ref{lem:lower-bound} and \eqref{eq:h1-global} gives $m_{\mathrm{data}}\le v\le R_b$ and $\|W(t)\|_{H^1}\le C_{\mathrm{data}}$ on $[0,t_b)$. Applied to the translate of $(v,u)(t_0,\cdot)$ by $st_0+X(t_0)$, Lemma~\ref{lem:local-existence} yields a uniform restart lifespan $T_0>0$ depending only on $m_{\mathrm{data}}$, $R_b$, and $C_{\mathrm{data}}$. Choosing $t_0\in[0,t_b)$ with $t_b-t_0<T_0$ extends $(v,u)$ to $[0,t_0+T_0]$ by translation invariance and local uniqueness. By \eqref{eq:apriori-budget} and Cauchy--Schwarz,
\begin{equation*}
|X(t)-X(r)|\le |t-r|^{1/2}\|a\|_{L^2(0,t_b)}\le C\delta|t-r|^{1/2}
\qquad\text{for all } t,r\in[0,t_b),
\end{equation*}
so $X_b=\lim_{t\uparrow t_b}X(t)$ exists and is finite. By continuity, $G(t_b,X_b)=0$ and $|G_h(t_b,X_b)|\ge |J_\chi|/2>0$. The implicit function theorem extends the $C^1$ shift to $[0,t_b+\eta]$ for some $\eta\in(0,t_0+T_0-t_b]$, and the extended shift agrees with $X$ on $[0,t_b)$ by uniqueness. By continuity of translations in $H^1(\R)$ and \eqref{eq:translation-mass}, the extension satisfies $W\in C([0,t_b+\eta];H^1)$ and $w\in L^2(0,t_b+\eta;H^2)$, and shrinking $\eta>0$ keeps the strict bootstrap inequalities, contradicting maximality of $t_b$. Hence $t_b=\infty$, and local uniqueness from Lemma~\ref{lem:local-existence} yields global uniqueness.

Finally, since $2/L<\theta_S$ in \eqref{eq:param-order}, we have $|V'|\le C\chi^2$ and $D_{\mathrm{loc}}\le C(D_\chi+W_\chi)$. Letting $t_1$ tend to infinity in \eqref{eq:apriori-budget} and \eqref{eq:h1-global} yields \eqref{eq:thm1-bounds}, $\sup_{t\ge 0}\|W(t)\|_2^2\le C\delta^2$, and \eqref{eq:ge-input}. Both $V$ and $v$ lie in $[m_{\mathrm{data}},R_b]$, and expanding $P_y$ in \eqref{eq:pert-system} gives \eqref{eq:ge-system}. Lemma~\ref{lem:whole-line-decay} then gives
\begin{equation*}
\|W(t)\|_2^2\le C_{\mathrm{data}}\int_t^\infty B(r)\,dr
\qquad\text{for all } t\ge 0.
\end{equation*}
Since $B\in L^1(0,\infty)$, it follows that $\lim_{t\to\infty}\|W(t)\|_2=0$. By the Gagliardo--Nirenberg inequality,
\begin{equation*}
\|W(t)\|_\infty^2\le 2\|W(t)\|_2\|W_y(t)\|_2,
\end{equation*}
which implies $\lim_{t\to\infty}\|W(t)\|_\infty=0$ because $\sup_{t\ge 0}\|W_y(t)\|_2<\infty$. Moreover, since $\sup_{t\ge 0}\|W(t)\|_2<\infty$ and $W_y\in L^2((0,\infty)\times\R)$, integrating the square of this inequality yields $\|W\|_{L^4(0,\infty;L^\infty(\R))}<\infty$. From \eqref{eq:phase-ode}, $|G_h|\ge |J_\chi|/2$, $\chi'\in L^2(\R)$, and Cauchy--Schwarz,
\begin{equation*}
|\dot X(t)|
=\frac{|G_t(t,X(t))|}{|G_h(t,X(t))|}
\le \frac{2}{|J_\chi|}\|\chi'\|_2\|w(t)+sz(t)\|_2
\le C\|W(t)\|_2,
\end{equation*}
and hence $\lim_{t\to\infty}\dot X(t)=0$. Lastly, \eqref{eq:apriori-budget} and Cauchy--Schwarz give
\begin{equation*}
|X(t)-X(0)|\le t^{1/2}\|a\|_{L^2(0,t)}\le C\delta\sqrt{t}
\qquad\text{for all } t\ge 0,
\end{equation*}
and for any fixed $r\ge 0$ and $t>r$,
\begin{equation*}
|X(t)|\le |X(r)|+\int_r^t|a(\tau)|\,d\tau\le |X(r)|+\sqrt{t}\,\|a\|_{L^2(r,\infty)}.
\end{equation*}
Dividing by $\sqrt{t}$ and taking the limit superior as $t$ tends to infinity gives
\begin{equation*}
\limsup_{t\to\infty}\frac{|X(t)|}{\sqrt{t}}\le \|a\|_{L^2(r,\infty)}
\qquad\text{for every } r\ge 0.
\end{equation*}
Because $a\in L^2(0,\infty)$, letting $r$ tend to infinity yields $\lim_{t\to\infty}|X(t)|/\sqrt{t}=0$, that is, $X(t)=o(\sqrt{t})$ as $t$ tends to infinity. These estimates prove \eqref{eq:thm1-decay}.
\end{proof}
\section{Asymptotic shock position: proof of Theorem~\ref{thm:asymptotic-phase}}\label{sec:asymptotic-phase}

Throughout this section assume \eqref{eq:thm1-hyp}. We take the same threshold $\delta_*$ in both theorems, reducing it if necessary by constants depending only on the parameters in Theorem~\ref{thm:orbital-stability}. Write $f=(z_0,w_0)^\top$ and $F(\UU)=(-u,p(v))^\top$. Recall that the jump across the shock is $J=[v](1,-s)^\top$. In the shock frame both characteristics on the left are incoming. On the right one is incoming and the other is outgoing, with eigenvector $r_o=(1,-c_+)^\top$ of $DF(S_+)$. The residue row $\bm{\pi}$ from Section~\ref{subsec:terminal-obs} extracts the coefficient of $J$ in the basis $(J,r_o)$,
\begin{equation}\label{eq:proj-pi}
\bm{\pi} = (\pi_1, \pi_2) = \frac{(c_+, 1)}{[v](c_+ - s)}, \qquad \bm{\pi} J = 1, \qquad \bm{\pi} r_o = 0.
\end{equation}
In particular $\pi_2<0$. For a pure translation $\UU_0=S_b$, one has $\int_\R f\,dx=-bJ$, so $-\bm{\pi}\int_\R f\,dx=b$.

The incoming wave on the right is indexed by $+$ and those on the left by $1,2$. Their left eigenvectors, weights and absolute speeds in the shock frame are
\begin{equation*}
\begin{aligned}
\ell_+ &= \bm{\pi}, & \ell_1 &= (c_-, 1), & \ell_2 &= (-c_-, 1), \\
k_+ &= 1, & k_1 &= \frac{\pi_2 + \pi_1/c_-}{2}, & k_2 &= \frac{\pi_2 - \pi_1/c_-}{2}, \\
\beta_+ &= c_+ + s > 0, & \beta_1 &= -s - c_- > 0, & \beta_2 &= -s + c_- > 0,
\end{aligned}
\end{equation*}
where $\bm{\pi}=k_1\ell_1+k_2\ell_2$. For $x\in\R$ put $P_f(x)=\int_0^x f(y)\,dy$. Write $F_+(x)=-\bm{\pi}P_f(x)$ and $F_i(x)=k_i\ell_iP_f(-x)$ for $x\ge0$ and $i=1,2$.

Under linear transport, the portion of the $j$th incoming wave that reaches the shock by time $t$ originates within distance $\beta_j t$ of the shock. Following the wave-tracking approach of Zumbrun and Howard~\cite[Definition~9.1]{ZH98} and Zumbrun~\cite{Z00}, we obtain the linear prediction
\begin{equation}\label{eq:linear-pred}
\mathcal{A}_f(t) = \sum_{j=+,1,2} F_j(\beta_j t) = -\bm{\pi} P_f(\beta_+ t) + \sum_{i=1}^2 k_i \ell_i P_f(-\beta_i t), \qquad t \ge 0.
\end{equation}

We now correct the linear prediction for wave interactions and diffusion. Set $a_0=(\gamma+1)/(4\mu)$ and define, for $x\ge0$,
\begin{equation}\label{eq:fw-prim}
\begin{aligned}
b_+(x) &= -a_0 \int_0^x (w_0 + c_+ z_0)(y)\,dy, \\
b_1(x) &= a_0 \int_{-x}^0 (w_0 + c_- z_0)(y)\,dy, \\
b_2(x) &= a_0 \int_{-x}^0 (w_0 - c_- z_0)(y)\,dy,
\end{aligned}
\end{equation}
and extend each $b_j$ by zero to $x<0$. For $t\ge0$ and $d\in\R$, let $p_j=\beta_jt$ and write
\begin{equation*}
K_t(d)=\int_{-p_2}^{-p_1}(w_0+d z_0)(y)\,dy,\qquad
T_t(d)=\int_{-p_1}^{p_+}(w_0+d z_0)(y)\,dy+\frac{1}{2}\Bigl(1-\frac{d}{c_-}\Bigr)K_t(-c_-).
\end{equation*}
Then $\mathcal{A}_f(t)=-\pi_2 T_t(c_+)$. The center corrections are
\begin{equation}\label{eq:fw-centres}
\begin{aligned}
\sigma_+(t) &= \mathcal{A}_f(t) + \frac{(\gamma + 1) T_t(s)}{4 v_+ (c_+ - s)}, \\
\sigma_1(t) &= -\mathcal{A}_f(t) - \frac{(\gamma + 1) K_t(-c_-)}{8 v_- c_-}, \\
\sigma_2(t) &= -\mathcal{A}_f(t) - \frac{(\gamma + 1) K_t(c_-)}{8 v_- c_-}.
\end{aligned}
\end{equation}
The linear prediction \eqref{eq:linear-pred} is insensitive to the outgoing component $w_0-c_+z_0$ on the right. This component enters $T_t(s)$ in \eqref{eq:fw-centres} and changes where the incoming primitive $b_+$ is sampled.

Set $\nu_+=\mu/(2v_+)$, $\nu_1=\nu_2=\mu/(2v_-)$ and $\rho_j=\sqrt{\nu_j}/\beta_j$ for $j\in\{+,1,2\}$. In the variable $r=\sqrt{t}$ the Gaussian averages have fixed widths,
\begin{equation}\label{eq:fw-mean}
\begin{aligned}
H_j(x) &=
\begin{cases}
\exp\bigl(b_j(\beta_j x^2 + \sigma_j(x^2))\bigr), & x \ge 0, \\
1, & x < 0,
\end{cases} \\
\overline H_j(r) &= \pi^{-1/2} \int_\R e^{-u^2} H_j(r + \rho_j u)\,du, \qquad r \in \R.
\end{aligned}
\end{equation}
These averages are finite and positive. Indeed, splitting the integral at a fixed cutoff and applying Cauchy--Schwarz to the tail gives $\int_0^x g(y)\,dy=o(\sqrt{x})$ as $x$ tends to infinity for every $g\in L^2(\R)$. Thus $b_j(x)=o(\sqrt{x})$, $\sigma_j(t)=o(\sqrt{t})$ and $\log H_j(x)=o(x)$ as their arguments tend to infinity. Dominated convergence yields the continuity of $\overline H_j$.

Combining the three averages gives
\begin{equation}\label{eq:fw-ratio}
\begin{aligned}
\theta_{\mathrm{sh}} &= \frac{2c_-}{c_- + c_+} \in (0,1), \qquad
C_{\mathrm{sh}} = \frac{-\pi_2}{a_0 \theta_{\mathrm{sh}}} > 0, \\
R_f(r) &= \frac{\overline H_1(r)}{\overline H_+(r)^{\theta_{\mathrm{sh}}} \overline H_2(r)^{1-\theta_{\mathrm{sh}}}}, \qquad
\mathcal{X}_f(t) = C_{\mathrm{sh}} \log R_f(\sqrt{t}).
\end{aligned}
\end{equation}

We now derive an exact identity for the displacement from the conservation laws on the two half-lines. Comparing the resulting mass increments with viscous Burgers potentials will yield \eqref{eq:phase-limit}.

\subsection{Filtered half-line system and global spacetime bounds}\label{subsec:half-line-setup}

Since $F(S+W)-F(S)=(-w,P)^\top$, the perturbation system \eqref{eq:pert-system} takes the conservative form
\begin{equation}\label{eq:cons-form}
W_t + \partial_y\bigl\{F(S+W)-F(S)-sW-aW-e_2\mathcal{V}\bigr\} = aS'.
\end{equation}
Use the full filter of \eqref{eq:filtered-vector} and write $Z=KW=(q,k)^\top$. In this section $L=aKS'$ denotes the filtered phase source. By \eqref{eq:filtered-vector},
\begin{equation*}
K(\mathcal{V}-P) = b(V+q)k_y + [b(V+q)-b(V)]U' - p(V+q) + p(V) + F_{\mathrm{lin}} + H_2.
\end{equation*}
For $v_*\in\{v_-,v_+\}$, let $F_*(Z)=(-sq-k,\,-sk+p(v_*+q)-p(v_*))^\top$. Then
\begin{equation}\label{eq:hl-end}
Z_t + \partial_y\bigl(F_*(Z)-aZ\bigr)
= e_2\partial_y\bigl[b(v_*+q)k_y+J_{\ell,*}+J_{c,*}\bigr] + L,
\end{equation}
where
\begin{align}
J_{\ell,*} &= F_{\mathrm{lin}} + p(v_*+q) - p(v_*) - p(V+q) + p(V) \notag \\
&\quad + [b(V+q)-b(v_*+q)]k_y + [b(V+q)-b(V)]U', \label{eq:hl-jloc} \\
J_{c,*} &= H_2. \label{eq:hl-jcov}
\end{align}
The total flux $F_*(Z)-aZ-e_2[b(v_*+q)k_y+J_{\ell,*}+J_{c,*}]$ equals $(-\sigma q-k,-\sigma k+K(P-\mathcal{V}))^\top$. Since $P,\mathcal{V}\in L^2_tL^2_y$ on finite time intervals, both sides of $y=0$ share the same flux trace for a.e. $t>0$.

Reflecting the left half-line onto $\R_+=(0,\infty)$ via $y=\epsilon x$ with $x>0$, where $\epsilon=1$ for $v_+$ and $\epsilon=-1$ for $v_-$, multiplies the total flux and $J_{\ell,*},J_{c,*}$ by $\epsilon$, so interface traces cancel when test functions match at $x=0$. Viscosity stays positive since $\epsilon k_y(t,\epsilon x)=\partial_x[k(t,\epsilon x)]$, and the source becomes $L(t,\epsilon x)$.

Write $\R_-=(-\infty,0)$. Choose $\theta>0$ smaller than the localization rate in \eqref{eq:lin-loc} and than the decay rates of $S'$ and $K$. For each integer $m\ge 1$, the following estimates hold on $(0,\infty)$ for sufficiently small $\delta_*$, with $C_m$ independent of the initial gradients and $m_0$,
\begin{equation}\label{eq:phase-unif}
\begin{aligned}
&\|Z\|_{L^\infty_t H^m_y} + \|Z_y\|_{L^2_t H^m_y} + \|e^{-\theta|y|}Z\|_{L^2_{t,y}}
+ \|a\|_{L^2_t} + \|a\|_{L^\infty_t} \le C_m\delta, \\
&\|e^{\theta|y|}(J_{\ell,*},L)\|_{L^2_t H^m_y(\R_\pm)}
+ \sum_{i=0}^m \|\partial_y^i Z(\cdot,0)\|_{L^2_t} \le C_m\delta, \\
&\|J_{c,*}\|_{L^1_t W^{m,1}_y(\R_\pm)} \le C_m\delta^2.
\end{aligned}
\end{equation}
Here $\R_\pm$ corresponds to $v_\pm$. Lemma~\ref{lem:smoothing-bounds}, \eqref{eq:apriori-budget} and \eqref{eq:phase-ode} give the first line; Lemma~\ref{lem:weighted-local} yields the exponentially weighted term and the trace of $Z$. The higher traces follow from $Z_y\in L^2_tH^m_y$. Estimate \eqref{eq:lin-loc} controls $(F_{\mathrm{lin}},L)$. In the remaining terms of $J_{\ell,*}$, we factor out $v_*-V$ or $U'$ and use \eqref{eq:profile-decay} together with the product rule on each half-line. The last line follows by integrating \eqref{eq:flux-w-m1}. Only finitely many orders are needed below.

We also use two bounds whose constants may depend on the datum. First, $Z_t=KW_t\in L^2_tH^m_y$ by \eqref{eq:h1-global}. Second, \eqref{eq:h1-global} and the positive volume bounds give $\sup_t(\mathcal{D}+O_2)<\infty$. Thus \eqref{eq:flux-w-m1} with $m=2$, \eqref{eq:apriori-budget} and the embedding $W^{2,1}(\R)\subset H^1(\R)$ yield $J_{c,*}\in L^2_tH^1_y$.

\subsection{Half-line parabolic adjoint estimates}\label{subsec:adjoint-estimates}

We suppress the channel index throughout this subsection.

\begin{lemma}\label{lem:adjoint}
Let $A,c:(0,\infty)\times\R_+\to\R$ be measurable with
\begin{equation*}
0 < A_* \le A \le A^*, \qquad -C_0 \le c \le -c_0 < 0, \qquad \|A_x(t)\|_{L^\infty(\R_+)} \le \frac{c_0}{4}
\end{equation*}
a.e. in $(0,\infty)\times\R_+$, $A_{xx},c_x\in L^\infty((0,\infty)\times\R_+)$, and
\begin{equation*}
\mathfrak{C} := \int_0^\infty\bigl(\|c_x(t)\|_{L^2(\R_+)}^2 + \|A_x(t)\|_{L^2(\R_+)}^6\bigr)\,dt < \infty.
\end{equation*}
Fix a smooth nondecreasing function $\chi_\partial:[0,\infty)\to[0,1]$ equal to $0$ on $[0,1]$ and $1$ on $[2,\infty)$. Then for every $T>0$, the backward problem
\begin{equation}\label{eq:adj-eq}
\left\{
\begin{aligned}
-\psi_t &= (A\psi_x)_x + c\psi_x, && (t,x)\in(0,T)\times\R_+, \\
\psi(t,0) &= 0, && t\in(0,T), \\
\psi(T,x) &= \chi_\partial(x), && x\in\R_+,
\end{aligned}
\right.
\end{equation}
admits a weak solution $\psi$ with $\phi=\psi_x$ satisfying, for constants $\theta_0,\kappa,C>0$ independent of $T$ and $C_\vartheta>0$ depending on $\vartheta>0$ but not on $T$,
\begin{align}
&0 \le \psi \le 1, \qquad \phi \ge 0, \qquad \int_0^\infty \phi(t,x)\,dx = 1, \label{eq:adj-prob} \\
&\psi(t,x) \le e^{\theta_0 x - \kappa(T-t)}, \label{eq:adj-esc} \\
&\sup_{0\le t\le T}\bigl(\|\phi(t)\|_{L^2(\R_+)} + \|\phi(t)\|_{L^\infty(\R_+)}\bigr)
+ \|\psi_{xx}\|_{L^2((0,T)\times\R_+)} + \|\phi(\cdot,0)\|_{L^2(0,T)} \le C, \label{eq:adj-dual} \\
&\|e^{-\vartheta x}(\psi,\phi)\|_{L^2((0,T)\times\R_+)} \le C_\vartheta, \qquad \vartheta>0. \label{eq:adj-wt}
\end{align}
\end{lemma}

\begin{proof}
Set $\tau=T-t\in(0,T)$, keep $A,c$ for the reversed coefficients, and put $b=A_x+c$. On $V=H^1(\R_+)\hookrightarrow H=L^2(\R_+)$, define the bilinear form
\begin{equation}\label{eq:adj-form}
\mathfrak{a}_\tau(u,v) = \int_0^\infty (Au_x + bu)v_x\,dx, \qquad u,v\in V.
\end{equation}
Then $|\mathfrak{a}_\tau(u,v)|\le C\|u\|_V\|v\|_V$ and $\mathfrak{a}_\tau(u,u)\ge\frac{1}{2}A_*\|u_x\|_{L^2}^2-C\|u\|_{L^2}^2$. By \cite[(1.1)--(1.4)]{ADO14}, there is a unique $\phi\in L^2(0,T;V)\cap H^1(0,T;V')\subset C([0,T];H)$ solving
\begin{equation}\label{eq:adj-weak}
\langle \phi_\tau(\tau), v\rangle_{V',V} = -\mathfrak{a}_\tau(\phi(\tau),v),
\qquad \phi(0) = \chi_\partial',
\end{equation}
for every $v\in V$. With
\begin{equation}\label{eq:adj-flux}
J_\phi = A\phi_x + b\phi \in L^2((0,T)\times\R_+),
\end{equation}
the variational identity \eqref{eq:adj-weak} enforces $J_\phi(\tau,0)=0$ weakly and $\|\phi_\tau\|_{V'}\le\|J_\phi\|_{L^2}$.

For $g\in V$ put $g^+=\max\{g,0\}$. Since $\mathfrak{a}_\tau(g^+,g-g^+)=0$ and $\phi(0)=\chi_\partial'\ge 0$, \cite[Theorem~2.2]{ADO14} gives $\phi\ge 0$ a.e. Fix a smooth nonincreasing cutoff $\vartheta_0$ equal to $1$ on $[0,1]$ and $0$ on $[2,\infty)$, and put $\theta_R(x)=\vartheta_0(x/R)$. Testing \eqref{eq:adj-weak} with $\theta_R$ for $R\ge2$ yields
\begin{equation}\label{eq:adj-mass}
\left|\int_0^\infty \theta_R\phi(\tau)\,dx - 1\right|
= \left|\int_0^\tau\int_0^\infty J_\phi \theta_R'\,dx\,ds\right|
\le C\sqrt{\frac{T}{R}}\,\|J_\phi\|_{L^2((0,T)\times\R_+)}.
\end{equation}
Letting $R$ tend to infinity and applying monotone convergence gives $\int_0^\infty\phi(\tau)\,dx=1$. Setting $\psi(\tau,x)=\int_0^x\phi(\tau,y)\,dy$ gives \eqref{eq:adj-prob} with $\psi(\tau,0)=0$. For $\zeta\in C_c^\infty(\R_+)$, testing \eqref{eq:adj-weak} with $v(x)=\int_x^\infty\zeta(y)\,dy\in V$ and integrating by parts gives
\begin{equation}\label{eq:adj-int}
\frac{d}{d\tau}\int_0^\infty \psi(\tau,x)\zeta(x)\,dx
= \int_0^\infty J_\phi(\tau,x)\zeta(x)\,dx,
\end{equation}
so $\psi_\tau=A\psi_{xx}+b\psi_x=J_\phi\in L^2((0,T)\times\R_+)$ solves \eqref{eq:adj-eq}.

For \eqref{eq:adj-esc}, pick $\theta_0>0$ with $\theta_0A^*\le c_0/4$ and set $\kappa=c_0\theta_0/2$. Since $b\le-3c_0/4$, we have $A\theta_0^2+b\theta_0\le-\kappa$. Let $h=e^{\theta_0 x-\kappa\tau}$ and $w=(\psi-h)_+$. Because $h\ge 1\ge\psi$ for $x\ge\kappa T/\theta_0$, the function $w$ has compact spatial support with $w(\tau,0)=0$ and $w(0,x)=0$. Since $h_\tau-Ah_{xx}-bh_x\ge 0$, testing $\psi_\tau-A\psi_{xx}-b\psi_x=0$ against $w$ gives
\begin{equation}\label{eq:adj-surv}
\frac{1}{2}\frac{d}{d\tau}\|w\|_{L^2}^2 + \int_0^\infty A w_x^2\,dx
\le \int_0^\infty |b-A_x|\,|w_x|\,w\,dx
\le \frac{A_*}{2}\|w_x\|_{L^2}^2 + C\|w\|_{L^2}^2,
\end{equation}
so $w\equiv 0$ by Gronwall's inequality, proving \eqref{eq:adj-esc}.

Testing \eqref{eq:adj-weak} with $v=\phi$ and integrating only the $c$-term by parts gives
\begin{equation}\label{eq:adj-grad}
\frac{1}{2}\frac{d}{d\tau}\|\phi\|_{L^2}^2 + \int_0^\infty A\phi_x^2\,dx
- \frac{c(\tau,0)}{2}\phi(\tau,0)^2
= \frac{1}{2}\int_0^\infty c_x\phi^2\,dx - \int_0^\infty A_x\phi\phi_x\,dx.
\end{equation}
Since $\phi\ge 0$ and $\|\phi\|_{L^1}=1$, we have
\begin{equation*}
\|\phi\|_{L^\infty}^{3/2} \le \frac{3}{2}\int_0^\infty \phi^{1/2}|\phi_x|\,dx \le \frac{3}{2}\|\phi_x\|_{L^2},
\qquad \|\phi\|_{L^4}^4 \le \|\phi\|_{L^\infty}^3,
\end{equation*}
whence $\|\phi\|_{L^\infty}\le C\|\phi_x\|_{L^2}^{2/3}$ and $\|\phi\|_{L^4}^2\le C\|\phi_x\|_{L^2}$. The right-hand side of \eqref{eq:adj-grad} is thus bounded by
\begin{equation*}
C\|c_x\|_{L^2}\|\phi_x\|_{L^2} + C\|A_x\|_{L^2}\|\phi_x\|_{L^2}^{5/3}.
\end{equation*}
Applying Young's inequality with exponents $(2,2)$ and $(6,6/5)$, using $-c(\tau,0)\ge c_0$ and $A\ge A_*$, and integrating on $(0,T)$ gives
\begin{equation}\label{eq:adj-L2}
\sup_{0\le \tau\le T}\|\phi(\tau)\|_{L^2(\R_+)}^2
+ \int_0^T\bigl(\|\phi_x(\tau)\|_{L^2(\R_+)}^2 + \phi(\tau,0)^2\bigr)\,d\tau
\le C(1+\mathfrak{C}).
\end{equation}

For the $L^\infty$ bound, let $K=\|b_x\|_{L^\infty}<\infty$. For $s\in[0,T)$, the rescaled function $\tilde\phi(\tau)=e^{-K(\tau-s)}\phi(\tau)$ solves $\langle\tilde\phi_\tau,v\rangle_{V',V}=-\tilde{\mathfrak{a}}_\tau(\tilde\phi,v)$ on $[s,T]$, where $\tilde{\mathfrak{a}}_\tau(u,v)=\mathfrak{a}_\tau(u,v)+K\int_0^\infty uv\,dx$. For $M>0$, put $Pv=\min(v,M)$ and $h=(v-M)_+$. For every $v\in V$, the function $h$ is integrable since $0\le h\le |v|^2/M$. Integration by parts gives
\begin{equation*}
\tilde{\mathfrak{a}}_\tau(Pv,h) = M\biggl(-b(\tau,0)h(0) + \int_0^\infty (K-b_x)h\,dx\biggr) \ge 0,
\end{equation*}
since $b(\tau,0)\le-3c_0/4<0$ and $K\ge b_x$. By \cite[Theorem~2.2]{ADO14}, the bound $\phi(s)\le M$ implies $\phi(\tau)\le e^{K(\tau-s)}M$ on $[s,T]$. For $\tau\in[0,1]$, we take $s=0$ and $M=\|\chi_\partial'\|_{L^\infty}$. For $\tau\in(1,T]$, we choose $s\in(\tau-1,\tau)$ via \eqref{eq:adj-L2} so that $\|\phi_x(s)\|_{L^2}^2\le 2C(1+\mathfrak{C})$, and then interpolate to obtain $\|\phi(s)\|_{L^\infty}\le C_1$. Since $\tau-s<1$, we conclude that
\begin{equation}\label{eq:adj-Linf}
M_\phi := \sup_{T>0}\sup_{0\le \tau\le T}\|\phi(\tau)\|_{L^\infty(\R_+)} < \infty.
\end{equation}
Combining \eqref{eq:adj-L2} and \eqref{eq:adj-Linf} yields \eqref{eq:adj-dual}.

Finally, fix $\vartheta>0$ and set $\omega(x)=e^{-2\vartheta x}$. By \eqref{eq:adj-esc}, $\int_0^T\psi(\tau,x)\,d\tau\le(\theta_0x+1)/\kappa$. Since $\int_0^\infty\omega\phi\,dx=2\vartheta\int_0^\infty\omega\psi\,dx$, $\psi^2\le\psi$, and $\phi^2\le M_\phi\phi$, we obtain
\begin{equation}\label{eq:adj-wtd}
\int_0^T\int_0^\infty \omega(x)\bigl(\psi^2+\phi^2\bigr)\,dx\,d\tau
\le (1+2\vartheta M_\phi)\int_0^T\int_0^\infty \omega(x)\psi(\tau,x)\,dx\,d\tau \le C_\vartheta,
\end{equation}
proving \eqref{eq:adj-wt}.
\end{proof}

For any $R>0$, the truncated function $u=\theta_R\psi$ satisfies
\begin{equation}\label{eq:adj-reg}
u \in H^1(0,T;L^2(\R_+)) \cap L^2(0,T;H^2(\R_+)) \cap C([0,T];H^1(\R_+)),
\qquad u(t,0)=0.
\end{equation}
Extending $u$ oddly in $x$ and evenly across $t=0,T$, then mollifying with an even-in-$x$ kernel, yields smooth functions $u_n$ supported in a fixed bounded interval in $[0,\infty)$ with $u_n(t,0)=0$,
\begin{equation}\label{eq:adj-smooth}
\|u_n\|_{L^\infty} \le 1, \qquad \|(u_n)_x\|_{L^\infty} \le M_\phi + \frac{C}{R},
\end{equation}
and such that $u_n$ converges to $u$ in all three spaces of \eqref{eq:adj-reg}. For $w_n=(u_n-u)_x$, the one-dimensional trace inequality gives
\begin{equation}\label{eq:adj-trace}
\|w_n(\cdot,0)\|_{L^2(0,T)}^2 \le 2\|w_n\|_{L^2((0,T)\times\R_+)}\|(w_n)_x\|_{L^2((0,T)\times\R_+)},
\end{equation}
which tends to zero as $n$ tends to infinity. Thus integration by parts against $\theta_R\psi$ is justified for conservation laws with terms in $C_tH^1_x$, $L^1_tL^2_x$, $L^2_{t,x}$, $L^2_t$ traces, and $L^1_{t,x}$, the last by dominated convergence and \eqref{eq:adj-smooth}.

\subsection{Half-line mass increments, cross-diffusion cancellation, and viscous Burgers flow}\label{subsec:burgers-setup}

For each incoming channel $j\in\{+,1,2\}$ in \eqref{eq:linear-pred}, we assign an orientation $\epsilon_j$, a family sign $\tau_j$, an endstate $v_*$, a normalization constant $\kappa_j$, and the row vectors $\ell_j=\kappa_j(\tau_j c(v_*),1)$ and $\ell_j^\perp=(-\tau_j c(v_*),1)$ as follows. On the right half-line, for $j=+$ we take $\epsilon_+=1$, $\tau_+=1$, $v_*=v_+$, $\kappa_+=\pi_2$, $\ell_+=\bm{\pi}$, and $\ell_+^\perp=(-c_+,1)$. On the left half-line, we take $\epsilon_1=\epsilon_2=-1$, $v_*=v_-$, and $\kappa_1=\kappa_2=1$, with $\tau_1=1$, $\ell_1=(c_-,1)$, $\ell_1^\perp=(-c_-,1)$ for $j=1$, and $\tau_2=-1$, $\ell_2=(-c_-,1)$, $\ell_2^\perp=(c_-,1)$ for $j=2$.

For $x\ge 0$, define the channel primitives
\begin{equation}\label{eq:ch-BC}
B_j(x) = \int_0^x \ell_j f(\epsilon_j y)\,dy = -\frac{F_j(x)}{k_j},
\qquad
C_j(x) = \int_0^x \ell_j^\perp f(\epsilon_j y)\,dy,
\end{equation}
and extend $B_j$ by zero to $x<0$. Here the weights in \eqref{eq:linear-pred} satisfy $k_+=1$, $k_1+k_2=\pi_2$, and $k_1\ell_1+k_2\ell_2=\bm{\pi}$. For each channel $j\in\{+,1,2\}$, let $c_*=c(v_*)$ and set
\begin{equation}\label{eq:ch-coeff}
\nu_j = \frac{\mu}{2v_*}, \qquad
\alpha_j = \frac{\epsilon_j p''(v_*)}{8\kappa_j c_*^2}, \qquad
v_j^\natural = -\frac{p''(v_*)}{8\tau_j c_*^3}.
\end{equation}
With $p_j=\beta_j t$ and $m_j=-B_j(p_j)$, the linear prediction and the center corrections can be written as
\begin{equation}\label{eq:ch-sigma}
\begin{aligned}
&\mathcal{A}_f(t) = \sum_j k_j m_j, \qquad
D_-^0(t) = \begin{pmatrix} \frac{m_1-m_2}{2c_-} \\ \frac{m_1+m_2}{2} \end{pmatrix}, \qquad
D_+^0(t) = J\mathcal{A}_f(t) - D_-^0(t), \\
&\sigma_j(t) = \epsilon_j\mathcal{A}_f(t)
- v_j^\natural\bigl[\ell_j^\perp D_{\epsilon_j}^0(t) + C_j(p_j)\bigr].
\end{aligned}
\end{equation}
Putting $\mathbf{m}=\int_0^{p_+} f\,dy-D_-^0(t)$ and splitting the left integrals at $-p_1$ gives $(d,1)\mathbf{m}=T_t(d)$, $\mathcal{A}_f=-\pi_2 T_t(c_+)$, $D_+^0+\int_0^{p_+} f\,dy=(I-J\bm{\pi})\mathbf{m}$, $\ell_+^\perp(I-J\bm{\pi})=\frac{2c_+}{c_+-s}(s,1)$, $B_2(p_2)-B_2(p_1)=K_t(-c_-)$, $B_1(p_1)-B_1(p_2)=-K_t(c_-)$, and $v_j^\natural=-(\gamma+1)/(8\tau_j v_*c_*)$, so \eqref{eq:ch-sigma} matches \eqref{eq:fw-centres}.

Fix $j\in\{+,1,2\}$ and suppress its index. On the oriented half-line, write $Z=(q,k)^\top$ and $L$ for the restrictions evaluated at $(t,\epsilon x)$ with $x>0$. In the channel calculation we use $z$ for the incoming projection. Define
\begin{align*}
z &= \ell Z = \kappa(k+\tau c_* q), & n &= \ell^\perp Z = k - \tau c_* q, \\
\lambda &= \epsilon(-s-\tau c_*) = -\beta, & \lambda_m &= \epsilon(-s+\tau c_*), & \Delta &= \lambda-\lambda_m = -2\epsilon\tau c_* \neq 0, \\
A &= \frac{b(v_*+q)}{2}, & \nu &= \frac{b(v_*)}{2}, & \mathcal{J} &= \mathcal{J}_\ell + \mathcal{J}_c,
\end{align*}
with $\mathcal{J}_\ell(t,x)=\epsilon J_{\ell,*}(t,\epsilon x)$ and $\mathcal{J}_c(t,x)=\epsilon J_{c,*}(t,\epsilon x)$. Then $q=\frac{\tau}{2\kappa c_*}(z-\kappa n)$, $k=\frac{1}{2}(z/\kappa+n)$, and projecting \eqref{eq:hl-end} onto $\ell,\ell^\perp$ yields
\begin{equation}\label{eq:ch-flux}
\left\{
\begin{aligned}
z_t + (H_z)_x &= L_z, \\
n_t + (H_n)_x &= L_n,
\end{aligned}
\right.
\end{equation}
where the fluxes are defined by
\begin{equation*}
H_z = (\lambda-\epsilon a)z + N - A(z_x+\kappa n_x) - \kappa\mathcal{J},
\qquad
H_n = (\lambda_m-\epsilon a)n + \frac{N}{\kappa} - A\Bigl(\frac{z_x}{\kappa}+n_x\Bigr) - \mathcal{J},
\end{equation*}
and $L_z=\ell L$, $L_n=\ell^\perp L$, $N=\epsilon\kappa[p(v_*+q)-p(v_*)-p'(v_*)q]$, and $N_2=\alpha(z-\kappa n)^2$. By Taylor expansion and \eqref{eq:phase-unif}, $N-N_2=O(|Z|^3)$ and $(N-N_2)_x=O(|Z|^2|Z_x|)$. For every fixed integer $m\ge1$, \eqref{eq:phase-unif}, the smoothing of $K$ and Theorem~\ref{thm:orbital-stability} give
\begin{equation}\label{eq:ch-budget}
\begin{aligned}
&\sup_{t\ge 0}\|Z(t)\|_{H^m(\R_+)} < \infty, \qquad \lim_{t\to\infty}\|Z(t)\|_{H^m(\R_+)} = 0, \\
&Z_x,Z_t \in L^2_t H^m_x(\R_+), \qquad e^{-\theta x}Z \in L^2_{t,x}(\R_+), \\
&e^{\theta x}(\mathcal{J}_\ell,L) \in L^2_t H^m_x(\R_+), \qquad \mathcal{J}_c \in L^1_t W^{1,1}_x(\R_+)\cap L^2_t H^1_x(\R_+), \\
&Z(\cdot,0),\, Z_x(\cdot,0) \in L^2_t.
\end{aligned}
\end{equation}
Fix $0<a_{\mathrm{cut}}<\frac{1}{8}\min_j\beta_j$ and set $a_c(t)=\max(-a_{\mathrm{cut}},\min(a(t),a_{\mathrm{cut}}))$, so that $|a_c|\le a_{\mathrm{cut}}$ and $\|a-a_c\|_{L^1_t}\le a_{\mathrm{cut}}^{-1}\|a\|_{L^2_t}^2<\infty$.

Return briefly to the full-line notation for $Z$. With the cutoff $\theta_R$ from the proof of Lemma~\ref{lem:adjoint}, define the half-line mass increments
\begin{equation*}
D_\epsilon(t)=\lim_{R\to\infty}\int_0^\infty\theta_R(x)[Z(t,\epsilon x)-Z(0,\epsilon x)]\,dx,\qquad
M_j=\ell_jD_{\epsilon_j},\qquad N_j^{\mathrm{tr}}=\ell_j^\perp D_{\epsilon_j}.
\end{equation*}
Testing \eqref{eq:ch-flux} against $\theta_R$ produces a far-end error of order
\begin{equation*}
O\Bigl(R^{-1/2}\|(H_z,H_n)\|_{L^1(0,t;L^2)} + R^{-1}\|\mathcal{J}_c\|_{L^1_{t,x}}\Bigr),
\end{equation*}
which tends to zero as $R$ tends to infinity, so both projections have limits and hence so does $D_\epsilon$. The flux traces and sources in \eqref{eq:ch-budget} give
\begin{equation*}
M_j' = H_z(t,0) + \int_0^\infty L_z\,dx,
\qquad
(N_j^{\mathrm{tr}})' = H_n(t,0) + \int_0^\infty L_n\,dx,
\end{equation*}
both belonging to $L^2_t+L^1_t$. Summing \eqref{eq:hl-end} against $\theta_R(|y|)$ over both half-lines cancels the interface fluxes. Using $\int_\R KS'\,dy=J$ and then applying $\bm{\pi}=k_1\ell_1+k_2\ell_2$ with $\bm{\pi}J=1$, we obtain
\begin{equation}\label{eq:shift-sum}
D_+(t) + D_-(t) = J\bigl(X(t)-X(0)\bigr), \qquad X(t)-X(0) = \sum_j k_j M_j(t).
\end{equation}
The anchored primitives
\begin{equation}\label{eq:ch-prim}
P_z(t,x) = \int_0^x z(t,r)\,dr - M_j(t),
\qquad P_n(t,x) = \int_0^x n(t,r)\,dr - N_j^{\mathrm{tr}}(t)
\end{equation}
satisfy $(P_z)_t=-H_z-\int_x^\infty L_z\,dr$ and $(P_n)_t=-H_n-\int_x^\infty L_n\,dr$.

Returning to the oriented coordinates, we cancel $-\kappa\nu n_x$ in $H_z$ by setting
\begin{equation}\label{eq:cancel-coeff}
h_\perp = -\frac{\nu\kappa}{\Delta}, \qquad d_\nu = \frac{b'(v_*)}{4\tau\kappa c_*}, \qquad
\gamma_c = -2\kappa\alpha, \qquad v^\natural = -\frac{\gamma_c}{\Delta}, \qquad
u^\natural = \frac{4\alpha h_\perp + \kappa d_\nu}{\nu\kappa},
\end{equation}
so that $v^\natural=v_j^\natural$ and $A=\nu+d_\nu(z-\kappa n)+O(|Z|^2)$. Put $b_{\mathrm{a}}=z+h_\perp n_x$ and
\begin{equation}\label{eq:corr-coord}
y(t,x) = x + \epsilon\bigl[X(t)-X(0)\bigr] + u^\natural P_z(t,x) + v^\natural P_n(t,x).
\end{equation}
For small $\delta_*$, $y_x=1+u^\natural z+v^\natural n\in[1/2,3/2]$. The terminal shift
\begin{equation}\label{eq:term-sT}
s_T := y(T,0) = \epsilon\bigl[X(T)-X(0)\bigr] - u^\natural M_j(T) - v^\natural N_j^{\mathrm{tr}}(T)
\end{equation}
obeys $s_T=o(\sqrt{T})$ as $T$ tends to infinity, since $X',M_j',(N_j^{\mathrm{tr}})'\in L^2_t+L^1_t$. Indeed, for any $g\in L^2_t$ and any $S\in(0,T)$, Cauchy--Schwarz gives $|\int_0^T g(t)\,dt|\le S^{1/2}\|g\|_{L^2_t}+T^{1/2}\|g\|_{L^2(S,\infty)}$, which implies $\int_0^T g(t)\,dt=o(\sqrt{T})$ as $T$ tends to infinity.

Because $h_\perp(\lambda_m-\lambda)=-h_\perp\Delta=\nu\kappa$, combining \eqref{eq:ch-flux} cancels $-\kappa\nu n_x$ and gives
\begin{equation}\label{eq:ba-flux}
(b_{\mathrm{a}})_t + (H_b)_x = L_z,
\qquad H_b = (\lambda-\epsilon a)b_{\mathrm{a}} - A(b_{\mathrm{a}})_x - P_x + \mathcal{F} + \mathcal{J}_b,
\end{equation}
where $P=h_\perp(Az_x/\kappa+\mathcal{J}_\ell)$, $\mathcal{J}_b=-\kappa\mathcal{J}-h_\perp(\mathcal{J}_c)_x-h_\perp L_n$, and
\begin{equation*}
\mathcal{F} = N - \kappa(A-\nu)n_x + \frac{h_\perp}{\kappa}N_x - h_\perp A_x n_x.
\end{equation*}
Substituting $z=b_{\mathrm{a}}-h_\perp n_x$, $N=\alpha(z-\kappa n)^2+O(|Z|^3)$, and $A-\nu=d_\nu(z-\kappa n)+O(|Z|^2)$ gives
\begin{equation}\label{eq:F-expand}
\mathcal{F} = \alpha b_{\mathrm{a}}^2 + b_{\mathrm{a}}\Lambda + \mathcal{R},
\qquad \Lambda = \gamma_c n + K_z z_x + K_n n_x,
\end{equation}
with $K_z=2\alpha h_\perp/\kappa$, $K_n=-4\alpha h_\perp-\kappa d_\nu$, and $|\mathcal{R}|\le C(n^2+|Z_x|^2+|Z|^3)$. From \eqref{eq:cancel-coeff},
\begin{equation}\label{eq:cancel-ids}
v^\natural\Delta = -\gamma_c, \qquad
\frac{\nu v^\natural}{\kappa} = -K_z, \qquad
\nu\kappa u^\natural = -K_n.
\end{equation}

For $j\in\{+,1,2\}$ and any locally absolutely continuous function $B$ on $\R$ with $B'\in L^2(\R_+)$ and $B$ bounded on $(-\infty,0)$, define for $t>0$ and $\zeta\in\R$
\begin{equation}\label{eq:cole-def}
\mathcal{H}_j[B](t,\zeta) = -\frac{\nu_j}{\alpha_j}\log\int_\R
\frac{1}{\sqrt{4\pi\nu_j t}}
\exp\left(-\frac{(y-\beta_j t-\zeta)^2}{4\nu_j t} - \frac{\alpha_j}{\nu_j}B(y)\right)\,dy.
\end{equation}
Since $|B(y)-B(0)|\le\|B'\|_{L^2(\R_+)}\sqrt{y}$ for $y>0$, the integral is finite and positive, and $\exp(-\alpha_j\mathcal{H}_j[B]/\nu_j)$ solves $(\partial_t-\beta_j\partial_\zeta-\nu_j\partial_\zeta^2)u=0$. Set
\begin{equation}\label{eq:P-sharp}
\mathcal{P}_f^\sharp(t) = -\sum_j k_j \mathcal{H}_j[B_j](t,\sigma_j(t)),
\qquad
\mathcal{P}_f(t) = -\sum_j k_j \mathcal{H}_j[B_j](t,0).
\end{equation}
Write $B^0(x)=P_z(0,x)$, $C^0(x)=P_n(0,x)$, and $A_0^\natural(x)=u^\natural B^0(x)+v^\natural C^0(x)$, so that $y(0,x)=x+A_0^\natural(x)$ is a $C^1$ diffeomorphism on $[0,\infty)$ with derivative in $[1/2,3/2]$. Define $D(x+A_0^\natural(x))=B^0(x)$ for $x\ge0$. Extend the defining integrals for $B^0,C^0$ to $x<0$ using the full-line state $Z(0,\epsilon x)$. The same derivative bounds give a diffeomorphism of $\R$. In its image coordinate $\xi$, multiply $D'$ by a smooth cutoff equal to $1$ for $\xi\ge-1$ and $0$ for $\xi\le-2$, then integrate from $D(0)=0$. Then $D'\in H^m(\R)$ for every integer $m\ge0$, $\|D'\|_{L^\infty}\le C\|Z(0)\|_{L^\infty}$, and $D$ is bounded on $(-\infty,0)$. Writing $Y(t,\xi)=\mathcal{H}_j[D](t,\xi)$ and using $w=Y_\xi$ locally for the Burgers solution, we get
\begin{equation}\label{eq:burgers-pde}
Y_t + \lambda Y_\xi + \alpha Y_\xi^2 = \nu Y_{\xi\xi}, \qquad Y(0,\xi) = D(\xi),
\end{equation}
and $w_t+\lambda w_\xi+2\alpha ww_\xi=\nu w_{\xi\xi}$.

\begin{lemma}\label{lem:burgers-bounds}
For $Y$ and $w=Y_\xi$ above,
\begin{equation}\label{eq:burgers-l3}
\begin{aligned}
&\|w(t)\|_{L^\infty(\R)} \le \|D'\|_{L^\infty(\R)}, \qquad
\sup_{t\ge 0}\|w(t)\|_{L^2(\R)} + \|w_\xi\|_{L^2((0,\infty)\times\R)} < \infty, \\
&\sup_{t\ge 0}\|w_\xi(t)\|_{L^\infty(\R)} < \infty, \qquad
\int_0^\infty\bigl(\|w(t)\|_{L^\infty(\R)}^3 + \|w(t)\|_{L^\infty(\R)}\|w_\xi(t)\|_{L^\infty(\R)}\bigr)\,dt < \infty,
\end{aligned}
\end{equation}
and $\|w(t)\|_{L^\infty(\R)}=o(t^{-1/3})$ as $t$ tends to infinity.
\end{lemma}

\begin{proof}
Set $P_0(y)=e^{-\alpha D(y)/\nu}$ and $U(t,r)=2\alpha w(t,r+\lambda t)$. Then $U_t+UU_r=\nu U_{rr}$ with $U_0=2\alpha D'\in H^m(\R)$, and
\begin{equation*}
U(t,r) = \int_\R U_0(y)\,d\mu_{t,r}(y),
\qquad d\mu_{t,r}(y) = \frac{G_{\nu t}(r-y)P_0(y)\,dy}{\int_\R G_{\nu t}(r-z)P_0(z)\,dz},
\end{equation*}
where $G_{\nu t}(s)=(4\pi\nu t)^{-1/2}e^{-s^2/(4\nu t)}$. Thus $M(t):=\|U(t)\|_{L^\infty(\R)}$ is nonincreasing and bounded by $\|U_0\|_{L^\infty}$. Standard regularity gives finite-interval $L^2$ and $L^\infty$ bounds on $U,U_r$ and $U_{rr}\in L^2_{\mathrm{loc}}([0,\infty);L^2)$, while the energy identity gives
\begin{equation*}
\|U(T)\|_{L^2(\R)}^2 + 2\nu\int_0^T \|U_r(t)\|_{L^2(\R)}^2\,dt = \|U_0\|_{L^2(\R)}^2.
\end{equation*}

Differentiating $U(t,r)=t^{-1}(r-\int_\R y\,d\mu_{t,r}(y))$ in $r$ yields
\begin{equation*}
U_r(t,r) = \frac{1}{t} - \frac{1}{2\nu t^2}\operatorname{Var}_{\mu_{t,r}}(y) \le \frac{1}{t}.
\end{equation*}
For $m>0$, smooth $(|u|-m/4)_+$ to $\eta_\delta$ and test $U_t+(\frac{1}{2}U^2)_r=\nu U_{rr}$ against $\eta_\delta'(U)\theta_R(|r|)$. Using $\eta_\delta''\ge 0$ and letting $R$ tend to infinity and then $\delta$ tend to zero from above gives
\begin{equation*}
\int_\R \Bigl(|U(t,r)|-\frac{m}{4}\Bigr)_+\,dr \le \int_\R \Bigl(|U_0(r)|-\frac{m}{4}\Bigr)_+\,dr.
\end{equation*}
If $M(t)>m$, pick $r_0$ with $|U(t,r_0)|>m$. By $U_r\le t^{-1}$, we have $|U(t,r)|\ge m/2$ on either $[r_0-tm/2,r_0]$ or $[r_0,r_0+tm/2]$, so
\begin{equation*}
\frac{1}{8}tm^2 \le \int_\R \Bigl(|U_0(r)|-\frac{m}{4}\Bigr)_+\,dr.
\end{equation*}
Since $M$ is nonincreasing, this inequality bounds the measure of $\{t>0:M(t)>m\}$ by $8m^{-2}\int_\R(|U_0(r)|-m/4)_+\,dr$. Integrating in $m$ yields
\begin{equation*}
\int_0^\infty M(t)^3\,dt = \int_0^\infty\int_0^{M(t)} 3m^2\,dm\,dt
\le 24\int_\R\int_0^{4|U_0(r)|}\Bigl(|U_0(r)|-\frac{m}{4}\Bigr)\,dm\,dr
= 48\|U_0\|_{L^2(\R)}^2.
\end{equation*}
Consequently, $tM(t)^3\le 2\int_{t/2}^t M(s)^3\,ds$, which tends to zero as $t$ tends to infinity, so $\|w(t)\|_{L^\infty(\R)}=o(t^{-1/3})$.

Local regularity bounds $\|U_r\|_{L^\infty}$ on $[0,1]$. For $t\ge 1$, put $H=M(t/2)$. If $H=0$, then $U(t)\equiv 0$; otherwise $H>0$, and we set $\rho=\min(t/2,H^{-2})$. Restart the Cole--Hopf formula at time $t-\rho$ with $P_{t-\rho}(y)=e^{-\alpha Y(t-\rho,y+\lambda(t-\rho))/\nu}$, and let $\mu$ be the probability measure above with $P_0,t$ replaced by $P_{t-\rho},\rho$. Then $|(\log P_{t-\rho})'|\le H/(2\nu)$ and
\begin{equation*}
U_r(t,r) = \frac{1}{2\nu\rho}\int_\R \bigl(U(t-\rho,y)-U(t,r)\bigr)(y-r)\,d\mu(y).
\end{equation*}
Since $e^{-H|z|/(2\nu)}\le P_{t-\rho}(r+z)/P_{t-\rho}(r)\le e^{H|z|/(2\nu)}$ and $H\sqrt{\rho}\le 1$, scaling $z=y-r$ by $\sqrt{\rho}$ gives $\int_\R|y-r|\,d\mu(y)\le C_\nu\sqrt{\rho}$. Hence
\begin{equation*}
\|U_r(t)\|_{L^\infty(\R)} \le \frac{C_\nu H}{\sqrt{\rho}} \le C_\nu\Bigl(\frac{H}{\sqrt{t}} + H^2\Bigr),
\end{equation*}
which is uniformly bounded on $[1,\infty)$. Using $M(t)\le H$ and $H^2/\sqrt{t}\le\frac{2}{3}H^3+\frac{1}{3}t^{-3/2}$ yields
\begin{equation*}
\int_1^\infty M(t)\|U_r(t)\|_{L^\infty(\R)}\,dt
\le C_\nu\int_1^\infty \bigl(M(t/2)^3 + t^{-3/2}\bigr)\,dt < \infty,
\end{equation*}
completing the proof of \eqref{eq:burgers-l3}.
\end{proof}

\subsection{Transverse-family estimate and dual-drift cancellation}\label{subsec:dual-drift}

Fix a channel $j\in\{+,1,2\}$, suppress the subscript $j$, and define
\begin{equation*}
W_0(t,x) = w\bigl(t,y(t,x)\bigr), \qquad W_1(t,x) = w_\xi\bigl(t,y(t,x)\bigr),
\qquad e = b_{\mathrm{a}} - W_0.
\end{equation*}
For each choice of sign $d\in\{-1,1\}$, we introduce the dual drift
\begin{equation}\label{eq:dual-drift}
\omega = \alpha(b_{\mathrm{a}}+W_0) + de,
\qquad \widehat c = \lambda - \epsilon a_c + \omega.
\end{equation}
By \eqref{eq:phase-unif} and Lemma~\ref{lem:burgers-bounds}, reducing $\delta_*$ once if necessary ensures that
\begin{equation*}
|\omega| \le \frac{1}{8}\min(\beta,|\Delta|), \qquad \|A_x\|_{L^\infty} \le \frac{\beta}{8}.
\end{equation*}
Together with $|a_c|\le a_{\mathrm{cut}}<\beta/8$, the bound on $|\omega|$ yields $\widehat c\le -\beta/2$ on $(0,\infty)\times\R_+$. Also $|\widehat c|\le 2\beta$, and $A$ is bounded above and away from zero. Thus the pointwise hypotheses of Lemma~\ref{lem:adjoint} hold with $c=\widehat c$ and $c_0=\beta/2$. Since $y_x\in[1/2,3/2]$, we have
\begin{equation*}
\|\widehat c_x(t)\|_{L^2(\R_+)} \le C\bigl(\|Z_x(t)\|_{H^1(\R_+)} + \|w_\xi(t)\|_{L^2(\R)}\bigr),
\end{equation*}
and
\begin{equation*}
\int_0^\infty \|A_x(t)\|_{L^2(\R_+)}^6\,dt
\le C\sup_{t\ge 0}\|Z_x(t)\|_{L^2(\R_+)}^4 \int_0^\infty \|Z_x(t)\|_{L^2(\R_+)}^2\,dt < \infty,
\end{equation*}
while $A_{xx}$ and $\widehat c_x$ are uniformly bounded by the data-dependent bounds from Section~\ref{sec:global-decay} and Lemma~\ref{lem:burgers-bounds}.

For each $T>0$ and $d\in\{-1,1\}$, let $\psi$ be the weak solution of \eqref{eq:adj-eq} given by Lemma~\ref{lem:adjoint} with drift $c=\widehat c$, and put $\phi=\psi_x$. We denote the weighted spacetime integral by
\begin{equation*}
\langle g\rangle_d = \int_0^T\int_0^\infty g(t,x)\phi(t,x)\,dx\,dt,
\qquad E_d = \langle e^2\rangle_d, \qquad N_d = \langle n^2\rangle_d,
\end{equation*}
and omit the subscript $d$ when a single sign is fixed. We write $E_\pm=E_{\pm1}$. Hereafter $o(1)$ denotes a quantity tending to zero as $T$ tends to infinity, and $o(1)(1+E)$ denotes a quantity bounded in magnitude by $\rho(T)(1+E)$ with $\lim_{T\to\infty}\rho(T)=0$, without assuming an a priori bound on $E$.

We record several consequences of Lemma~\ref{lem:adjoint} as $T$ tends to infinity. By \eqref{eq:adj-esc} and \eqref{eq:adj-dual}, for any fixed $S,R>0$ we have
\begin{equation*}
\int_0^S\int_0^R \phi(t,x)\,dx\,dt = \int_0^S \psi(t,R)\,dt \le \frac{1}{\kappa}e^{\theta_0 R-\kappa(T-S)},
\end{equation*}
which tends to zero as $T$ tends to infinity. Combining this decay with $\|\phi\|_{L^\infty}\le M_\phi$, $\int_0^\infty\phi(t,x)\,dx=1$, and \eqref{eq:adj-wt} yields five vanishing-average properties. First, for any fixed $g\in L^1_{t,x}((0,\infty)\times\R_+)$, we have $\langle|g|\rangle=o(1)$; this follows by splitting the domain into $t>S$, $x>R$, $\{|g|>M\}$, and the remaining bounded region, controlling the tails via the uniform bound on $\phi$ and the compact part via the vanishing integral on $[0,S]\times[0,R]$. Second, for any fixed $g$ satisfying $e^{\theta x}g\in L^2_{t,x}((0,\infty)\times\R_+)$, we have
\begin{equation*}
\int_0^T\int_0^\infty |g|(\psi+\phi)\,dx\,dt = o(1).
\end{equation*}
Indeed, on $t>S$ we apply Cauchy--Schwarz and \eqref{eq:adj-wt} with $\vartheta=\theta$; on $t\in[0,S]$ we split at $x=R$, controlling the tail $x>R$ by \eqref{eq:adj-wt} and the region $[0,S]\times[0,R]$ by \eqref{eq:adj-esc} together with the uniform bound $\|\phi\|_{L^\infty}\le M_\phi$. Third, for any fixed $g\in L^1_tL^2_x((0,\infty)\times\R_+)$, we have $\langle|g|\rangle=o(1)$. To see this, fix $S,R,M>0$ and use $\sup_{0\le t\le T}\|\phi(t)\|_{L^2(\R_+)}\le C$ from \eqref{eq:adj-dual} to make the contributions of $t>S$ and $\{t\le S:\|g(t)\|_{L^2(\R_+)}>M\}$ arbitrarily small; on the remaining set we apply Cauchy--Schwarz, using $\|\phi(t)\|_{L^2(0,R)}^2\le M_\phi\psi(t,R)$ on $[0,R]$ and dominated convergence on $(R,\infty)$ as $R$ tends to infinity. Fourth, for any fixed $g\in L^1_tL^\infty_x((0,\infty)\times\R_+)$ belonging to $L^1((0,S)\times\R_+)$ for every $S>0$, we have $\langle|g|\rangle=o(1)$, using $\int_0^\infty\phi(t,x)\,dx=1$ on $t>S$ and the first property on $t\in[0,S]$. Finally, for any fixed $P\in L^2_{t,x}((0,\infty)\times\R_+)$, we have
\begin{equation*}
\int_0^T\int_0^\infty P\phi_x\,dx\,dt = o(1),
\end{equation*}
which follows by approximating $P$ in $L^2_{t,x}((0,\infty)\times\R_+)$ by a function in $C_c^\infty((0,S)\times(0,R))$, bounding the error by \eqref{eq:adj-dual}, and integrating the smooth part by parts onto $\phi$.

For the boundary terms, choose $\delta_0\in(0,c_0/(2A^*))$ and test \eqref{eq:adj-weak} in reversed time $\tau=T-t$ with $g(x)=e^{-\delta_0 x}$. Integrating the $A\phi_x$ term by parts cancels the $A_x$ term and yields
\begin{equation*}
\frac{d}{d\tau}\int_0^\infty g\phi\,dx
= -\delta_0 A(\tau,0)\phi(\tau,0) + \int_0^\infty (\delta_0^2 A+\delta_0\widehat c)g\phi\,dx
\le -\delta_0 A_*\phi(\tau,0) - \frac{\delta_0 c_0}{2}\int_0^\infty g\phi\,dx.
\end{equation*}
Thus $\int_0^\infty g\phi(\tau)\,dx\le e^{-\delta_0 c_0\tau/2}$ in reversed time. Integrating over $[0,T]$ and $[T-S,T]$ and returning to $t=T-\tau$ gives
\begin{equation}\label{eq:bdry-decay}
\int_0^T \phi(t,0)\,dt \le C, \qquad
\int_0^S \phi(t,0)\,dt \le C e^{-c(T-S)}, \qquad 0<S<T,
\end{equation}
with $c=\delta_0 c_0/2>0$ and $C$ independent of $T$ and $S$. Consequently, any boundary factor $h\in L^\infty_t$ satisfying $\lim_{t\to\infty}h(t)=0$ obeys $\int_0^T |h(t)|\phi(t,0)\,dt=o(1)$. By \eqref{eq:adj-dual}, any $h\in L^2_t$ satisfies $\int_0^T |h(t)|\phi(t,0)\,dt=o(1)$ as well: we apply Cauchy--Schwarz on $(S,T)$ and approximate $h$ on $(0,S)$ in $L^2$ by bounded functions, using \eqref{eq:adj-dual} for the error and \eqref{eq:bdry-decay} for the bounded part.

Applying these properties together with \eqref{eq:ch-budget}, \eqref{eq:burgers-l3}, and $y_x\ge 1/2$, we obtain
\begin{equation}\label{eq:small-pair}
\langle |W_0|^3 + |W_0W_1| + |W_1|^2 + |Z_x|^2\rangle = o(1),
\qquad \langle |e|^3\rangle = o(1)(1+E).
\end{equation}
Indeed, $|W_1|^2$ and $|Z_x|^2$ lie in $L^1_{t,x}$, while $|W_0|^3$ and $|W_0W_1|$ belong to $L^1_tL^\infty_x$ by \eqref{eq:burgers-l3} and to $L^1((0,S)\times\R_+)$ for every $S>0$ since $w\in L^\infty_t(L^2\cap L^\infty)$ and $w_\xi\in L^2_{t,\xi}$. For $|e|^3$, we split at $t=S$. On $t>S$ we bound $|e|^3\le (\sup_{t\ge S}\|e(t)\|_{L^\infty})e^2$, where $\lim_{S\to\infty}\sup_{t\ge S}\|e(t)\|_{L^\infty}=0$ by \eqref{eq:ch-budget} and Lemma~\ref{lem:burgers-bounds}. On $t\in[0,S]$ we have $e\in L^\infty_t(L^2\cap L^\infty)$, so $|e|^3\in L^1((0,S)\times\R_+)$.

We next show that the transverse energy $N_d$ and higher powers of $|Z|$ are controlled by $o(1)(1+E_d)$.

\begin{lemma}\label{lem:transverse}
For either choice of sign $d\in\{-1,1\}$, we have
\begin{equation}\label{eq:trans-est}
N_d = o(1)(1+E_d), \qquad \langle |Z|^3 + |Z|^4\rangle_d = o(1)(1+E_d)
\end{equation}
as $T$ tends to infinity.
\end{lemma}

\begin{proof}
Fix $d\in\{-1,1\}$ and omit the subscript $d$. Define the modified transverse entropy, its flux, and auxiliary coefficients by
\begin{equation*}
H = \frac{n^2}{2} - \frac{1}{\kappa\Delta}\int_0^n N_2(z,r)\,dr,
\qquad Q = \lambda H - \frac{\Delta}{2}n^2 + \frac{nN_2}{\kappa},
\qquad B = H_{,z} + \frac{H_{,n}}{\kappa},
\end{equation*}
and set $\mathcal{V}=A(z_x+\kappa n_x)+\kappa\mathcal{J}$. By \eqref{eq:ch-flux}, $\lambda_m=\lambda-\Delta$, and $H_{,n}=n-N_2/(\kappa\Delta)$, a direct calculation yields
\begin{equation*}
H_t + (Q-\epsilon aH)_x = (B\mathcal{V})_x - B_x\mathcal{V} + \nabla H\cdot(L_z,L_n) + \mathcal{R}_3,
\end{equation*}
where $\mathcal{R}_3=\frac{n}{\kappa}(N_2)_x - BN_x$. Since $|H_{,z}|\le C|n||Z|\le C|Z|^2$ and $|(N_2-N)_x|\le C|Z|^2|Z_x|$, we have
\begin{equation*}
|\mathcal{R}_3| = \left|\frac{n}{\kappa}(N_2-N)_x - \Bigl(H_{,z}-\frac{N_2}{\kappa^2\Delta}\Bigr)N_x\right|
\le C|Z|^3|Z_x|.
\end{equation*}
By one-dimensional Gagliardo--Nirenberg interpolation,
\begin{equation*}
\|Z(t)\|_{L^6}^6 \le \|Z(t)\|_{L^\infty}^4\|Z(t)\|_{L^2}^2 \le 4\|Z(t)\|_{L^2}^4\|Z_x(t)\|_{L^2}^2,
\end{equation*}
so $Z\in L^6_{t,x}$ by \eqref{eq:ch-budget}, and hence $\mathcal{R}_3\in L^1_{t,x}$ by Cauchy--Schwarz.

By the admissibility properties \eqref{eq:adj-reg}--\eqref{eq:adj-trace}, we may multiply the entropy identity by $\theta_R\psi$, integrate over $(0,T)\times\R_+$, and let $R$ tend to infinity. Using $\psi(t,0)=0$ and $-\psi_t=(A\phi)_x+\widehat c\phi$, we obtain
\begin{align*}
\left[\int_0^\infty H\psi\,dx\right]_0^T
&= \langle Q - (\widehat c+\epsilon a)H + AH_x - B\mathcal{V}\rangle \\
&\quad + \int_0^T\int_0^\infty \psi\bigl[-B_x\mathcal{V} + \nabla H\cdot(L_z,L_n) + \mathcal{R}_3\bigr]\,dx\,dt
+ \int_0^T A(t,0)H(t,0)\phi(t,0)\,dt.
\end{align*}
The boundary term at $t=T$ is $o(1)$ since $\lim_{T\to\infty}\|Z(T)\|_{L^2}=0$; at $t=0$ it is $o(1)$ by \eqref{eq:adj-esc} and $H(0)\in L^1(\R_+)$. The trace integral on $x=0$ is $o(1)$ by \eqref{eq:bdry-decay} since $\lim_{t\to\infty}H(t,0)=0$. The integral multiplied by $\psi$ is $o(1)$ because $\mathcal{R}_3\in L^1_{t,x}$, $|B_x\mathcal{V}|\le C(|Z_x|^2+|\mathcal{J}_\ell|^2+|\mathcal{J}_c|^2)\in L^1_{t,x}$, and $|\nabla H\cdot(L_z,L_n)|\le C|Z||L|$ is integrable by weighted Cauchy--Schwarz and \eqref{eq:ch-budget}.

In the main weighted average, write
\begin{equation*}
Q - (\widehat c+\epsilon a)H = -\frac{\Delta}{2}n^2 + \frac{nN_2}{\kappa} - \omega H - \epsilon(a-a_c)H.
\end{equation*}
Because $a-a_c\in L^1_t$ and $H\in L^\infty_t(L^1\cap L^\infty)$, we have $\langle \epsilon(a-a_c)H\rangle=o(1)$. Using $|\omega|\le|\Delta|/8$ and $|H-n^2/2|\le C|n||Z|^2$, we bound
\begin{equation*}
\left|\frac{nN_2}{\kappa} - \omega H\right| \le \frac{|\Delta|}{16}n^2 + \frac{|\Delta|}{16}n^2 + C|Z|^4.
\end{equation*}
Moreover, $|H_x|\le C(|n|+|Z|^2)|Z_x|$ and $|B|\le C(|n|+|Z|^2)$ imply
\begin{equation*}
|AH_x-B\mathcal{V}| \le \frac{|\Delta|}{16}n^2 + C\bigl(|Z|^4 + |Z_x|^2 + |\mathcal{J}|^2\bigr).
\end{equation*}
Since $|\mathcal{J}|^2\in L^1_{t,x}$, isolating $-\frac{\Delta}{2}N$ and absorbing $\frac{3|\Delta|}{16}N$ into the left-hand side gives
\begin{equation*}
N \le o(1) + C\langle |Z|^4\rangle.
\end{equation*}
Finally, from $Z=O(|z|+|n|)$ and $z=b_{\mathrm{a}}-h_\perp n_x=e+W_0-h_\perp n_x$, we have $|Z|\le C(|e|+|W_0|+|n|+|Z_x|)$. Splitting at $t=S$ exactly as for $|e|^3$ yields $\langle |n|^3\rangle=o(1)(1+N)$. Combining these bounds with \eqref{eq:small-pair} and $\|Z\|_{L^\infty}\le C$, we obtain
\begin{equation*}
\langle |Z|^3 + |Z|^4\rangle \le C\langle |Z|^3\rangle
\le C\langle |e|^3 + |W_0|^3 + |n|^3 + |Z_x|^2\rangle
= o(1)(1+E+N).
\end{equation*}
Substituting this bound into $N\le o(1)+C\langle|Z|^4\rangle$ and absorbing $o(1)N$ for large $T$ yields $N=o(1)(1+E)$, which in turn gives $\langle|Z|^3+|Z|^4\rangle=o(1)(1+E)$.
\end{proof}

We now derive two mass identities for the same adjoint solution $\psi$. For the second identity, define the local scalar forward parabolic operator
\begin{equation*}
\mathscr{P} = \partial_t + \widehat c\,\partial_x - A\partial_{xx}.
\end{equation*}

First, we test \eqref{eq:ba-flux} against $\theta_R\psi$ and let $R$ tend to infinity. The integral $\int_0^T\int_0^\infty |\theta_R' H_b\psi|\,dx\,dt$ tends to zero as $R$ tends to infinity because $H_b\in L^2_tL^2_x+L^1_{t,x}$, and the cutoff terms from integrating $A(b_{\mathrm{a}})_x\theta_R\phi$ by parts vanish similarly. Using $\psi(t,0)=0$, $-\psi_t=(A\phi)_x+\widehat c\phi$, and $\widehat c-\lambda+\epsilon a=\omega+\epsilon(a-a_c)$, we arrive at
\begin{align*}
\lim_{R\to\infty}\left[\int_0^\infty\theta_R b_{\mathrm{a}}\psi\,dx\right]_0^T
&= \langle \mathcal{F}-\omega b_{\mathrm{a}}\rangle
+ \langle \mathcal{J}_b - \epsilon(a-a_c)b_{\mathrm{a}}\rangle \\
&\quad + \int_0^T\int_0^\infty \bigl(P\phi_x + L_z\psi\bigr)\,dx\,dt
+ \int_0^T (Ab_{\mathrm{a}}+P)(t,0)\phi(t,0)\,dt.
\end{align*}
The two endpoint integrals need not converge separately. For fixed $T$, we have $\psi(t)-1\in L^2(\R_+)$ since $\psi(T)-1$ has compact support and $\psi_t\in L^2((0,T)\times\R_+)$. By the definition of $M_j$,
\begin{equation*}
\lim_{R\to\infty}\left[\int_0^\infty\theta_R z\psi\,dx\right]_0^T
= M_j(T) + \left[\int_0^\infty z(\psi-1)\,dx\right]_0^T.
\end{equation*}
The last two integrals converge absolutely. Since $1-\psi(t,x)=\int_x^\infty\phi(t,r)\,dr$, Fubini's theorem gives
\begin{equation*}
\int_0^\infty z(t,x)\bigl(\psi(t,x)-1\bigr)\,dx
= -\int_0^\infty\biggl(\int_0^x z(t,r)\,dr\biggr)\phi(t,x)\,dx.
\end{equation*}
At $t=T$, the function $\phi(T)=\chi_\partial'$ is supported on $[1,2]$, and hence
\begin{equation*}
M_j(T) + \int_0^\infty z(T,x)\bigl(\psi(T,x)-1\bigr)\,dx
= M_j(T) - \int_0^\infty\biggl(\int_0^x z(T,r)\,dr\biggr)\chi_\partial'(x)\,dx
= M_j(T) + o(1),
\end{equation*}
because $\lim_{T\to\infty}\|z(T)\|_{L^\infty}=0$. The initial integral of $z(\psi-1)$ equals $-\int_0^\infty B^0(x)\phi(0,x)\,dx$. For the correction $h_\perp n_x$, integration by parts gives $\lim_{R\to\infty}\int_0^\infty\theta_R n_x\psi\,dx=-\int_0^\infty n\phi\,dx$ since $\|\theta_R'\|_{L^2}=O(R^{-1/2})$. At $t=T$ this integral is $o(1)$ by uniform decay of $n$. At $t=0$, setting $R_T=\kappa T/(2\theta_0)$ and using \eqref{eq:adj-esc} and \eqref{eq:adj-dual}, we have
\begin{equation*}
\left|\lim_{R\to\infty}\int_0^\infty\theta_R n_x(0)\psi(0)\,dx\right|
= \left|\int_0^\infty n(0)\phi(0)\,dx\right|
\le \|n(0)\|_{L^\infty}\psi(0,R_T) + \|n(0)\|_{L^2(R_T,\infty)}\|\phi(0)\|_{L^2},
\end{equation*}
which tends to zero as $T$ tends to infinity. Among the remaining terms, $P\in L^2_{t,x}$ gives $\int_0^T\int_0^\infty P\phi_x\,dx\,dt=o(1)$; $\mathcal{J}_b$ decomposes into terms with $e^{\theta x}g\in L^2_{t,x}$ and terms in $L^1_{t,x}$, so $\langle\mathcal{J}_b\rangle=o(1)$; $\epsilon(a-a_c)b_{\mathrm{a}}\in L^1_tL^2_x$ gives $o(1)$; $e^{\theta x}L_z\in L^2_{t,x}$ gives $\int_0^T\int_0^\infty L_z\psi\,dx\,dt=o(1)$; and $(Ab_{\mathrm{a}}+P)(\cdot,0)\in L^2_t$ gives $o(1)$ by \eqref{eq:bdry-decay}. Therefore we obtain the first mass identity
\begin{equation}\label{eq:mass-id1}
M_j(T) = -\int_0^\infty B^0(x)\phi(0,x)\,dx + \langle\mathcal{F}-\omega b_{\mathrm{a}}\rangle + o(1).
\end{equation}

For the second identity put $u_R(t,x)=\theta_R(x)Y(t,y(t,x))$. On $(0,T)\times(0,2R)$, we have $y_t,y_{xx}\in L^2$ by \eqref{eq:ch-flux} and \eqref{eq:ch-budget}, while $y_x,w,w_\xi,Y_t$ are bounded. Thus $u_R\in H^1(0,T;L^2(\R_+))\cap L^2(0,T;H^2(\R_+))$. Testing \eqref{eq:adj-weak} with $u_R$ in the original time variable and integrating by parts yields
\begin{equation*}
\left[\int_0^\infty u_R\phi\,dx\right]_0^T
= \int_0^T\int_0^\infty (\mathscr{P}u_R)\phi\,dx\,dt
- \int_0^T A(t,0)y_x(t,0)W_0(t,0)\phi(t,0)\,dt.
\end{equation*}
For fixed $T$, we have $|Y(t,y(t,x))|\le C_T(1+\sqrt{x})$ on $\R_+$, so the cutoff derivatives satisfy
\begin{equation*}
|\theta_R'Y(t,y)| + |\theta_R''Y(t,y)| + |\theta_R'y_xW_0| \le C_T R^{-1/2}.
\end{equation*}
Since $\int_0^\infty\phi(t,x)\,dx=1$, these error integrals vanish as $R$ tends to infinity. At $t=0$, we have $Y(0,y(0,x))=D(x+A_0^\natural(x))=B^0(x)$. At $t=T$, the function $\phi(T)=\chi_\partial'$ is supported on $[1,2]$, where $|y(T,x)-s_T|\le 3$, so
\begin{equation*}
\left|\int_0^\infty Y(T,y(T,x))\chi_\partial'(x)\,dx - Y(T,s_T)\right|
\le 3\|w(T)\|_{L^\infty(\R)} = o(1).
\end{equation*}
On the boundary $x=0$, the product $A(t,0)y_x(t,0)W_0(t,0)$ is uniformly bounded and vanishes as $t$ tends to infinity, so its integral against $\phi(t,0)$ is $o(1)$ by \eqref{eq:bdry-decay}. Since $\mathscr{P}[Y(t,y)]\phi\in L^1((0,T)\times\R_+)$, letting $R$ tend to infinity by dominated convergence yields the second mass identity
\begin{equation}\label{eq:mass-id2}
Y(T,s_T) - \int_0^\infty B^0(x)\phi(0,x)\,dx = \langle \mathscr{P}[Y(t,y(t,x))]\rangle + o(1).
\end{equation}

We now compute $\mathscr{P}[Y(t,y)]$. Set $r_a=\epsilon(a-a_c)$, $\mathcal{I}_z=\kappa\mathcal{J}-\int_x^\infty L_z(t,r)\,dr$, and $\mathcal{I}_n=\mathcal{J}-\int_x^\infty L_n(t,r)\,dr$. Using $(P_z)_t=-H_z-\int_x^\infty L_z$, $(P_n)_t=-H_n-\int_x^\infty L_n$, and $\widehat c=\lambda-\epsilon a+\omega+r_a$, we obtain
\begin{align*}
\mathscr{P}P_z &= \nu\kappa n_x + (\omega+r_a)z - N + (A-\nu)\kappa n_x + \mathcal{I}_z, \\
\mathscr{P}P_n &= \Delta n + \frac{\nu}{\kappa}z_x + (\omega+r_a)n - \frac{N}{\kappa} + \frac{A-\nu}{\kappa}z_x + \mathcal{I}_n.
\end{align*}
Since $\mathscr{P}(x+\epsilon[X(t)-X(0)])=\widehat c+\epsilon a=\lambda+\omega+r_a$, applying the cancellation identities \eqref{eq:cancel-ids} gives
\begin{equation}\label{eq:Ly-eq}
\mathscr{P}y - \lambda = \omega - \Lambda + R_y + r_a y_x + u^\natural\mathcal{I}_z + v^\natural\mathcal{I}_n,
\end{equation}
where $|R_y|\le C(|Z|^2+|Z||Z_x|+|\omega||Z|)$. By the chain rule and the Hamilton--Jacobi equation \eqref{eq:burgers-pde},
\begin{equation*}
\mathscr{P}\bigl[Y(t,y)\bigr] = (\mathscr{P}y-\lambda)W_0 - \alpha W_0^2 + (\nu - Ay_x^2)W_1.
\end{equation*}

Adding \eqref{eq:mass-id1} and \eqref{eq:mass-id2} eliminates the initial integral $\int_0^\infty B^0\phi(0)\,dx$ and yields
\begin{equation*}
M_j(T) + Y(T,s_T) = \langle \mathcal{F} - \omega b_{\mathrm{a}} + \mathscr{P}[Y(t,y)]\rangle + o(1).
\end{equation*}
By \eqref{eq:F-expand} and \eqref{eq:Ly-eq}, the leading quadratic combination is
\begin{equation*}
\alpha(b_{\mathrm{a}}^2-W_0^2) - \omega(b_{\mathrm{a}}-W_0) + \Lambda(b_{\mathrm{a}}-W_0)
= \bigl[\alpha(b_{\mathrm{a}}+W_0)-\omega\bigr]e + \Lambda e
= -de^2 + \Lambda e,
\end{equation*}
where we used \eqref{eq:dual-drift} in the last equality. We now bound all remaining terms using \eqref{eq:small-pair} and Lemma~\ref{lem:transverse}. First, by Cauchy--Schwarz,
\begin{equation*}
|\langle\Lambda e\rangle| \le C\bigl(N_d+\langle|Z_x|^2\rangle\bigr)^{1/2}E_d^{1/2} = o(1)(1+E_d).
\end{equation*}
Second, since $|\omega|\le C(|e|+|W_0|)$, we have
\begin{equation*}
|\mathcal{R}| + |R_yW_0| \le C\bigl(n^2 + |Z_x|^2 + |Z|^3 + |W_0|^3 + |e|^3\bigr),
\end{equation*}
whose weighted average is $o(1)(1+E_d)$. Third, since $|\nu-Ay_x^2|\le C|Z|\le C(|W_0|+|e|+|n|+|Z_x|)$, Cauchy--Schwarz gives
\begin{equation*}
\langle |(\nu-Ay_x^2)W_1|\rangle
\le C\langle |W_0W_1|\rangle + C\bigl(E_d+N_d+\langle|Z_x|^2\rangle\bigr)^{1/2}\langle W_1^2\rangle^{1/2}
= o(1)(1+E_d).
\end{equation*}
Finally, since $W_0$ is uniformly bounded, the terms $r_a y_x W_0$ and $(u^\natural\mathcal{I}_z+v^\natural\mathcal{I}_n)W_0$ decompose into contributions satisfying the $L^1_tL^2_x$, exponentially weighted $L^2_{t,x}$, or $L^1_{t,x}$ bounds established above, so their weighted averages are $o(1)$. We thus obtain the two signed identities
\begin{equation}\label{eq:two-ids}
M_j(T) = -Y(T,s_T) - dE_d + o(1)(1+E_d), \qquad d\in\{-1,1\}.
\end{equation}
Subtracting the identity for $d=-1$ from the identity for $d=1$ yields
\begin{equation*}
E_+ + E_- \le o(1)(2 + E_+ + E_-).
\end{equation*}
Hence $E_+ + E_- = o(1)$ as $T$ tends to infinity. Substituting $E_+=o(1)$ back into \eqref{eq:two-ids} establishes the comparison
\begin{equation}\label{eq:key-comp}
M_j(T) = -Y(T,s_T) + o(1)
\end{equation}
as $T$ tends to infinity, for every channel $j\in\{+,1,2\}$.

\subsection{Gaussian integral asymptotics and proof of Theorem~\ref{thm:asymptotic-phase}}\label{subsec:proof-thm2}

\begin{lemma}\label{lem:freeze-terminal}
Fix $\beta,\nu>0$, $\alpha\neq 0$, $C_0>0$, and for $T>0$ put $p=\beta T$. Write $\mathcal{H}[B](T,\zeta)$ for \eqref{eq:cole-def} with parameters $(\beta,\nu,\alpha)$. Let $B:\R\to\R$ be locally absolutely continuous on $\R_+$ with $B'\in L^2(\R_+)$, and measurable and bounded on $(-\infty,0)$.
\begin{enumerate}
\item[(a)] Uniformly for $|\zeta|\le C_0\sqrt{T}$, as $T$ tends to infinity,
\begin{equation}\label{eq:gauss-lip}
\mathcal{H}[B](T,\zeta) = B(p) + o(T^{1/3}),
\qquad |\partial_\zeta\mathcal{H}[B](T,\zeta)| = o(T^{-1/3}).
\end{equation}
\item[(b)] Let $\chi(x)=x+E_0(x)\in C^1([0,\infty))$ satisfy $\chi(0)=0$, $\chi'\in[1/2,3/2]$, $E_0'\in L^2(\R_+)$, and $\lim_{x\to+\infty}E_0'(x)=0$. Suppose $D(\chi(x))=B(x)$ for $x\ge 0$ and $D$ is measurable and bounded on $(-\infty,0)$. Then uniformly for $|\zeta|\le C_0\sqrt{T}$, as $T$ tends to infinity,
\begin{equation}\label{eq:gauss-freeze}
\mathcal{H}[D](T,\zeta) = \mathcal{H}[B]\bigl(T,\zeta-E_0(p)\bigr) + o(1).
\end{equation}
\item[(c)] If $\widetilde B$ has the same regularity as $B$, and $\widetilde B-B$ is bounded on $\R$ with $\lim_{x\to+\infty}(\widetilde B(x)-B(x))=c$, then $\mathcal{H}[\widetilde B](T,\zeta)=\mathcal{H}[B](T,\zeta)+c+o(1)$ uniformly for $|\zeta|\le C_0\sqrt{T}$ as $T$ tends to infinity.
\end{enumerate}
\end{lemma}

\begin{proof}
Divide the integral in \eqref{eq:cole-def} by $e^{-\alpha B(p)/\nu}$ to get
\begin{equation*}
I_B(T,\zeta) = \int_\R \frac{1}{\sqrt{4\pi\nu T}}
\exp\left(-\frac{(y-p-\zeta)^2}{4\nu T} - \frac{\alpha}{\nu}\bigl(B(y)-B(p)\bigr)\right)\,dy.
\end{equation*}
On $|y-p|\le 1$, we have $|B(y)-B(p)|\le\|B'\|_{L^2}$ and $(y-p-\zeta)^2/(4\nu T)\le C_1$, so $I_B(T,\zeta)\ge c_1T^{-1/2}$. Since $|B(p)|\le C(1+\sqrt{T})$ and $B$ is bounded on $(-\infty,0)$, the region $y<p/2$ contributes at most $Ce^{-cT}$.

For $y\ge p/2$, put $h=y-p$ and $\varepsilon_T=\|B'\|_{L^2(p/2,\infty)}$, which tends to zero as $T$ tends to infinity, and fix $\eta\in(0,1]$. Young's inequality with exponents $(4,4/3)$ gives
\begin{equation*}
\left|\frac{\alpha}{\nu}\bigl(B(y)-B(p)\bigr)\right| \le \frac{h^2}{16\nu T} + C\varepsilon_T^{4/3}T^{1/3},
\end{equation*}
while $(h-\zeta)^2/(4\nu T)\ge h^2/(8\nu T)-C$. On $\{y\ge p/2,\,|h|\ge\eta T^{2/3}\}$, for large $T$ we have $C\varepsilon_T^{4/3}T^{1/3}\le h^2/(32\nu T)$, leaving an exponent bounded above by $C-h^2/(64\nu T)-c_\eta T^{1/3}$. The Gaussian factor also absorbs a factor $1+|h|/T$ in the integral. Combining this estimate with the bound on $y<p/2$ gives
\begin{equation*}
\frac{1}{I_B(T,\zeta)}\int_{|y-p|\ge \eta T^{2/3}}
\frac{1}{\sqrt{4\pi\nu T}}
\exp\left(-\frac{(y-p-\zeta)^2}{4\nu T} - \frac{\alpha}{\nu}\bigl(B(y)-B(p)\bigr)\right)\,dy
\le C e^{-c_\eta T^{1/3}}.
\end{equation*}
On $|y-p|\le\eta T^{2/3}$, we have $|B(y)-B(p)|\le\varepsilon_T\sqrt{\eta}\,T^{1/3}=o(T^{1/3})$. Taking $\eta=1$ yields $|\log I_B|=o(T^{1/3})$. Next, $\partial_\zeta\mathcal{H}[B](T,\zeta)$ is the normalized expectation of $-(y-p-\zeta)/(2\alpha T)$, bounded by $\frac{\eta}{2|\alpha|}T^{-1/3}+O(T^{-1/2})$ on $|y-p|\le\eta T^{2/3}$ and by $O(e^{-c_\eta' T^{1/3}})$ on the tail. Letting $\eta$ tend to zero from above yields \eqref{eq:gauss-lip}.

For (b), splitting $\int_0^p E_0'(x)\,dx$ at a fixed large point and applying Cauchy--Schwarz on the tail gives $E_0(p)=o(\sqrt{T})$, so $\tilde\zeta:=\zeta-E_0(p)$ obeys $|\tilde\zeta|\le(C_0+1)\sqrt{T}$ for large $T$. Use the same normalizing factor $e^{-\alpha B(p)/\nu}$ for both heat integrals and denote the normalized integral for $D$ by $\widetilde I_D$. Substitute $y=\chi(x)$ on $x\ge0$. Since $\chi'\in[1/2,3/2]$ and $|E_0(x)-E_0(p)|\le\|E_0'\|_{L^2(p/2,\infty)}\sqrt{|x-p|}$ for $x\ge p/2$, the same tail estimate discards $y<0$ and $|x-p|\ge T^{2/3}$ with relative error $O(e^{-cT^{1/3}})$. On $|x-p|\le T^{2/3}$, we have $E_0(x)-E_0(p)=o(T^{1/3})$ and $|x-p-\tilde\zeta|\le 2T^{2/3}$, so
\begin{equation*}
\frac{|(y-p-\zeta)^2-(x-p-\tilde\zeta)^2|}{4\nu T} = o(1), \qquad \chi'(x) = 1 + o(1)
\end{equation*}
uniformly. Thus $\lim_{T\to\infty}\widetilde I_D(T,\zeta)/I_B(T,\tilde\zeta)=1$, proving \eqref{eq:gauss-freeze}.

For (c), on $|y-p|\le T^{2/3}$ the ratio of the integrands equals $\exp(-\frac{\alpha}{\nu}(\widetilde B(y)-B(y)))$, which converges uniformly to $e^{-\alpha c/\nu}$ as $T$ tends to infinity, while the tails vanish relatively as above. Taking $-\frac{\nu}{\alpha}\log$ gives the result.
\end{proof}

\begin{lemma}\label{lem:gaussian-averages}
Fix $\beta,\nu>0$. Let $b:\R\to\R$ be locally absolutely continuous on $[0,\infty)$ with $b(0)=0$, $b'\in L^2(\R_+)$, and $b=0$ on $(-\infty,0)$. Let $\sigma\in C^1([0,\infty))$ satisfy $\sigma(0)=0$, $\sigma'\in L^2(\R_+)$, and $\lim_{t\to\infty}\sigma'(t)=0$. Put $\Phi(x)=\beta x^2+\sigma(x^2)$ for $x\ge 0$, $\rho=\sqrt{\nu}/\beta$, $H(x)=e^{b(\Phi(x))}$ for $x\ge 0$, and $H(x)=1$ for $x<0$. Then
\begin{equation}\label{eq:fw-rel}
\lim_{t\to\infty}
\frac{(4\pi\nu t)^{-1/2}\int_\R \exp\bigl(b(y) - \frac{(y-\Phi(\sqrt{t}))^2}{4\nu t}\bigr)\,dy}
{\pi^{-1/2}\int_\R e^{-u^2} H(\sqrt{t} + \rho u)\,du}
= 1.
\end{equation}
\end{lemma}

\begin{proof}
Put $r=\sqrt{t}$, and let $I_r,J_r$ denote the numerator and denominator of the quotient in \eqref{eq:fw-rel}. Since $b',\sigma'\in L^2(\R_+)$, we have $b(y)=o(\sqrt{y})$ and $\sigma(s)=o(\sqrt{s})$ as their arguments tend to infinity. Because $\lim_{s\to\infty}\sigma'(s)=0$, we may choose $A>0$ so that $\Phi(A)>0$ and $\beta x\le\Phi'(x)\le 3\beta x$ for $x\ge A$. Substitute $y=\Phi(x)$ in $I_r$ for $y\ge\Phi(A)$ and $x=r+\rho u$ in $J_r$ for $x\ge A$, and divide both integrals by $e^{b(\Phi(r))}$. Since $|b(\Phi(r))|=o(r)$ and $\Phi(r)\ge\beta r^2/2$, the discarded regions contribute $O(e^{-cr^2})$. With $h=x-r$ and $E(x)=b(\Phi(x))-b(\Phi(r))$, the main parts are $\int_A^\infty g_r^{(1)}(x)\,dx$ and $\int_A^\infty g_r^{(2)}(x)\,dx$, where
\begin{equation}\label{eq:fw-dens}
g_r^{(1)}(x) = \frac{\Phi'(x)}{2\sqrt{\pi\nu}\,r}\exp\left(E(x)-\frac{(\Phi(x)-\Phi(r))^2}{4\nu r^2}\right),
\qquad
g_r^{(2)}(x) = \frac{\beta}{\sqrt{\pi\nu}}\exp\left(E(x)-\frac{\beta^2 h^2}{\nu}\right).
\end{equation}
For large $r$ and $|h|\le r^{-1}$, we have $|\Phi(x)-\Phi(r)|\le 6\beta$ and $|E(x)|\le C$, so both integrals are bounded below by $c/r$.

Fix $\eta\in(0,1]$ and put $\varepsilon_r=\|b'\|_{L^2(\Phi(r/2),\infty)}$, which tends to zero as $r$ tends to infinity. We split the tail region $\{x\ge A,\,|h|\ge\eta r^{1/3}\}$ into three parts. For $r/2\le x\le 2r$, the bounds $\frac{1}{2}\beta r|h|\le|\Phi(x)-\Phi(r)|\le 6\beta r|h|$ give a Gaussian penalty of at least $c_0h^2$, and
\begin{equation*}
|E(x)| \le \varepsilon_r\sqrt{6\beta r|h|} \le \frac{1}{2}c_0 h^2 + C\varepsilon_r^{4/3}r^{2/3},
\end{equation*}
leaving an exponent bounded above by $-\frac{1}{4}c_0h^2$ for large $r$. For $x>2r$, we have $\Phi(x)-\Phi(r)\ge\frac{3}{8}\beta x^2$, which gives a penalty of at least $cx^4/r^2$ in $g_r^{(1)}$ and at least $cx^2$ in $g_r^{(2)}$, and applying Young's inequality with exponents $(4,4/3)$ to $|E(x)|\le\varepsilon_r\sqrt{\Phi(x)-\Phi(r)}$ leaves an exponent bounded above by $-cx^2/2$. For $A\le x<r/2$, we have $\Phi(r)-\Phi(x)\ge\frac{3}{8}\beta r^2$ and $|E(x)|\le C(1+r)$, giving an exponent bounded above by $-cr^2$. Combining all three parts shows that the tail contribution is $O(e^{-c\eta^2 r^{2/3}})$.

On $|h|\le\eta r^{1/3}$, set $e_r=\|\sigma'\|_{L^2(r^2/4,\infty)}$, which tends to zero as $r$ tends to infinity. Writing $(\Phi(x)-\Phi(r))/(2r)=\beta h+\delta_r(h)$ with
\begin{equation*}
\delta_r(h) = \frac{\beta h^2}{2r} + \frac{1}{2r}\int_{r^2}^{x^2}\sigma'(s)\,ds,
\end{equation*}
we obtain $|\delta_r(h)|\le C(h^2/r+e_r\sqrt{|h|/r})$. Therefore
\begin{equation*}
\left|\frac{(\Phi(x)-\Phi(r))^2}{4\nu r^2} - \frac{\beta^2 h^2}{\nu}\right| \le C\eta^3 + o(1),
\qquad \frac{\Phi'(x)}{2\beta r} = 1 + o(1)
\end{equation*}
uniformly on $|h|\le\eta r^{1/3}$. Hence $\limsup_{r\to\infty}|\log(I_r/J_r)|\le C\eta^3$. Letting $\eta$ tend to zero from above yields \eqref{eq:fw-rel}.
\end{proof}

Applying Lemma~\ref{lem:gaussian-averages} gives
\begin{equation}\label{eq:fw-equiv}
\mathcal{P}_f^\sharp(t) = \mathcal{X}_f(t) + o(1)
\end{equation}
as $t$ tends to infinity. Indeed, \eqref{eq:fw-prim} and \eqref{eq:ch-coeff} give $b_j=-\alpha_j B_j/\nu_j$. By \eqref{eq:fw-centres}, each $\sigma_j'$ is a linear combination of components of $f$ evaluated at $\pm\beta_i t$, so $f\in H^1(\R)$ ensures the required square integrability, continuity, and decay of these derivatives. Put $\omega_j=k_j\nu_j/\alpha_j$. Using $p''(v_*)/c_*^2=(\gamma+1)/v_*$ in \eqref{eq:ch-coeff} gives
\begin{equation*}
(\omega_+,\omega_1,\omega_2) = \frac{4\mu}{\gamma+1}(\pi_2,-k_1,-k_2)
= C_{\mathrm{sh}}\bigl(-\theta_{\mathrm{sh}},\,1,\,-(1-\theta_{\mathrm{sh}})\bigr),
\end{equation*}
with $C_{\mathrm{sh}}=-4\mu k_1/(\gamma+1)$ and $\theta_{\mathrm{sh}}=2c_-/(c_++c_-)$. If $I_j,J_j$ denote the numerator and denominator of the quotient in \eqref{eq:fw-rel} for channel $j$, then $\mathcal{P}_f^\sharp=\sum_j\omega_j\log I_j$ and $\mathcal{X}_f=\sum_j\omega_j\log J_j$, which match \eqref{eq:fw-prim}--\eqref{eq:fw-ratio} since $\rho_j=\sqrt{\nu_j}/\beta_j$. Thus \eqref{eq:fw-rel} yields \eqref{eq:fw-equiv}.

\begin{proof}[Proof of Theorem~\ref{thm:asymptotic-phase}]
Set $P_{\mathrm{rel}}(x)=P_f(x+X(0))+\int_0^{X(0)}[S(x+r)-S_-]\,dr$, so that $\partial_x(K*P_{\mathrm{rel}})=Z(0,x)$. For fixed $r$, the difference $P_f(x+X(0)-r)-P_f(x)$ tends to zero at either end by Cauchy--Schwarz on the tail, and it is bounded by $\sqrt{|X(0)-r|}\,\|f\|_{L^2}$, which is integrable against $K(r)\,dr$. Since $\int_\R K=1$, dominated convergence shows that $K*P_{\mathrm{rel}}-P_f$ is bounded on $\R$ with limits $0$ at $-\infty$ and $X(0)J$ at $+\infty$. Set $P_c=(K*P_{\mathrm{rel}})(0)$. Then
\begin{equation*}
B_j^0(x) = \epsilon_j\ell_j\bigl[(K*P_{\mathrm{rel}})(\epsilon_j x)-P_c\bigr],
\qquad
C_j^0(x) = \epsilon_j\ell_j^\perp\bigl[(K*P_{\mathrm{rel}})(\epsilon_j x)-P_c\bigr],
\qquad x\ge 0,
\end{equation*}
are the initial primitives of the filtered projections. Extend $B_j^0$ by zero to $x<0$. Then $B_j^0-B_j$ is bounded on $\R$ with limit at $+\infty$ given by
\begin{equation}\label{eq:cole-cal}
c_+^0 = X(0) - \bm{\pi}P_c, \qquad
c_i^0 = \ell_i P_c \quad \text{for } i=1,2, \qquad
\sum_j k_j c_j^0 = X(0),
\end{equation}
and $C_j^0-C_j$ is bounded on $\R_+$ with a finite limit at $+\infty$.

By \eqref{eq:key-comp} and Lemma~\ref{lem:freeze-terminal}(b) with $B=B_j^0$, $E_0=A_0^\natural=u^\natural B_j^0+v^\natural C_j^0$, and $s_T=o(\sqrt{T})$, we obtain
\begin{equation}\label{eq:cl-pre}
M_j(T) = -\mathcal{H}_j[B_j^0]\bigl(T,\,s_T - A_0^\natural(p_j)\bigr) + o(1),
\end{equation}
with $p_j=\beta_j T$. Since $s_T-A_0^\natural(p_j)=o(\sqrt{T})$, Lemma~\ref{lem:freeze-terminal}(a) and \eqref{eq:cole-cal} yield $M_j(T)=-B_j^0(p_j)+o(T^{1/3})=m_j(T)+o(T^{1/3})$, whence by \eqref{eq:shift-sum} and \eqref{eq:ch-sigma},
\begin{equation*}
X(T)-X(0) = \mathcal{A}_f(T) + o(T^{1/3}), \qquad
D_\pm(T) = D_\pm^0(T) + o(T^{1/3}), \qquad
N_j^{\mathrm{tr}}(T) = \ell_j^\perp D_{\epsilon_j}^0(T) + o(T^{1/3}).
\end{equation*}
Substituting these expansions into \eqref{eq:term-sT} and subtracting $A_0^\natural(p_j)$ cancels the $u^\natural$ terms and yields
\begin{equation*}
s_T - A_0^\natural(p_j) = \sigma_j(T) + o(T^{1/3}).
\end{equation*}
Both arguments lie in $[-C_0\sqrt{T},C_0\sqrt{T}]$ for some $C_0>0$. By the mean value theorem and the derivative estimate $|\partial_\zeta\mathcal{H}_j[B_j^0](T,\zeta)|=o(T^{-1/3})$ from Lemma~\ref{lem:freeze-terminal}(a), \eqref{eq:cl-pre} gives $M_j(T)=-\mathcal{H}_j[B_j^0](T,\sigma_j(T))+o(1)$, and then Lemma~\ref{lem:freeze-terminal}(c) with \eqref{eq:cole-cal} yields $M_j(T)=-\mathcal{H}_j[B_j](T,\sigma_j(T))-c_j^0+o(1)$. Summing with weights $k_j$ and using $\sum_j k_jc_j^0=X(0)$, \eqref{eq:shift-sum}, and \eqref{eq:P-sharp} gives
\begin{equation}\label{eq:fw-analytic}
X(T) = \mathcal{P}_f^\sharp(T) + o(1)
\end{equation}
as $T$ tends to infinity. Since $|\sigma_j(T)|=o(\sqrt{T})$ and $|B_j(y)-B_j(p_j)|\le C\sqrt{|y-p_j|}$, \eqref{eq:gauss-lip} also gives
\begin{equation}\label{eq:cl-orders}
X(T) - \mathcal{P}_f(T) = o(T^{1/6}), \qquad X(T) - \mathcal{A}_f(T) = o(T^{1/3}).
\end{equation}
Combining \eqref{eq:fw-analytic} with \eqref{eq:fw-equiv} proves \eqref{eq:phase-limit}.

By \eqref{eq:phase-limit}, $X$ and $\mathcal{X}_f$ have the same subsequential limits in $\overline{\R}$. These subsequential limits include the lower and upper limits of $\mathcal{X}_f$. For every finite value strictly between them, $X$ takes values on both sides of it after any prescribed time, so by continuity $X$ attains that value at arbitrarily large times. Consequently,
\begin{equation}\label{eq:cluster-set}
\begin{aligned}
\bigl\{b\in\overline{\R}: \lim_{n\to\infty} X(t_n) = b \text{ for some } t_n\to\infty\bigr\}
&=\left[\liminf_{t\to\infty}\mathcal{X}_f(t),\ \limsup_{t\to\infty}\mathcal{X}_f(t)\right]\\
&=\left[C_{\mathrm{sh}}\log\bigl(\liminf_{r\to\infty}R_f(r)\bigr),\
C_{\mathrm{sh}}\log\bigl(\limsup_{r\to\infty}R_f(r)\bigr)\right],
\end{aligned}
\end{equation}
where we used \eqref{eq:fw-ratio} with the conventions $\log 0=-\infty$ and $\log(+\infty)=+\infty$. In particular, $\lim_{t\to\infty}X(t)=b\in\R$ if and only if $\lim_{r\to\infty}R_f(r)=e^{b/C_{\mathrm{sh}}}$.

For any $a,b\in\R$, we have $\|S_a-S_b\|_{L^2\cap L^\infty}\le |a-b|\,\|S'\|_{L^2\cap L^\infty}$. Thus \eqref{eq:thm1-decay} and \eqref{eq:phase-limit} yield
\begin{equation}\label{eq:shock-position}
\lim_{t\to\infty}\bigl\|\UU(t)-S_{st+\mathcal{X}_f(t)}\bigr\|_{L^2\cap L^\infty}=0.
\end{equation}
Set $b_t=st+\mathcal{X}_f(t)$ and fix $\eta>0$. Since $V$ is strictly decreasing, $V(-\eta)>V(0)>V(\eta)$. By \eqref{eq:shock-position}, for large $t$ we have $v(t,x)>V(0)$ for $x\le b_t-\eta$ and $v(t,x)<V(0)$ for $x\ge b_t+\eta$. Continuity of $v(t,\cdot)$ gives a point with $v(t,x)=V(0)$, and all such points lie in $(b_t-\eta,b_t+\eta)$.

If $\lim_{t\to\infty}\mathcal{X}_f(t)=b\in\R$, the same translation estimate gives \eqref{eq:shock-position} with $\mathcal{X}_f(t)$ replaced by $b$. Conversely, convergence to $S_{st+b}$ in $L^\infty$ and \eqref{eq:shock-position}, evaluated at $x=b_t$, give $\lim_{t\to\infty}V(\mathcal{X}_f(t)-b)=V(0)$. Strict monotonicity forces $\lim_{t\to\infty}\mathcal{X}_f(t)=b$, which also proves uniqueness.
\end{proof}
\section{Passage times, drift criteria, outgoing-wave effects, and sharp examples}\label{sec:drift-examples}

We record consequences of Theorems~\ref{thm:orbital-stability} and~\ref{thm:asymptotic-phase} and construct examples showing the effects of the center correction, the outgoing component, and the growth rate of the phase.

\subsection{Passage times and simplified phase formulas}\label{subsec:simplified-criteria}

Recall that $V(0)=(v_-+v_+)/2$ and $s<0$. Put $r(t)=st+X(t)$.

\begin{corollary}\label{cor:passage-times}
Under the assumptions of Theorem~\ref{thm:asymptotic-phase}, consider for $m<0$ the equations
\begin{equation}\label{eq:arrival}
v(\tau_m,m)=\frac{1}{2}(v_-+v_+),
\qquad
s\widehat\tau_m+\mathcal{X}_f(\widehat\tau_m)=m,
\qquad
\tau_m,\widehat\tau_m\ge 1.
\end{equation}
For all sufficiently negative $m$, both equations admit solutions, and every choice satisfies, as $m\to-\infty$,
\begin{equation*}
\tau_m-\widehat\tau_m=o(1),
\qquad
\tau_m-\frac{m}{s}=\frac{\mathcal{X}_f(\widehat\tau_m)}{|s|}+o(1).
\end{equation*}
In particular, if $\lim_{t\to\infty} X(t)=b\in\R$, then $\tau_m-m/s=b/|s|+o(1)$ as $m\to-\infty$.
\end{corollary}

\begin{proof}
By Theorem~\ref{thm:orbital-stability}, $\lim_{t\to\infty}\dot X(t)=0$ and $\lim_{t\to\infty}\|v(t,\cdot)-V(\cdot-r(t))\|_{L^\infty}=0$. Pick $T_0\ge 1$ such that for all $t\ge T_0$,
\begin{equation*}
r'(t)=s+\dot X(t)\le -\frac{|s|}{2},
\qquad
\|v(t,\cdot)-V(\cdot-r(t))\|_{L^\infty}
<\frac{1}{2}\min\bigl\{|V(-1)-V(0)|,|V(1)-V(0)|\bigr\}.
\end{equation*}
Then $r$ is continuous and strictly decreasing on $[T_0,\infty)$ with $\lim_{t\to\infty} r(t)=-\infty$.

By \eqref{eq:fw-mean}--\eqref{eq:fw-ratio}, the function $t\mapsto st+\mathcal{X}_f(t)$ is continuous on $[1,\infty)$. By \eqref{eq:phase-limit}, $st+\mathcal{X}_f(t)=r(t)+o(1)$ as $t\to\infty$, so $\lim_{t\to\infty}\bigl(st+\mathcal{X}_f(t)\bigr)=-\infty$. By continuity, the second equation in \eqref{eq:arrival} admits a solution $\widehat\tau_m\ge 1$ for all sufficiently negative $m$. For $m<r(T_0)-1$, take $T_0<t_1<t_2$ such that $r(t_1)=m+1$ and $r(t_2)=m-1$. Then $m-r(t_1)=-1$ and $m-r(t_2)=1$, so the choice of $T_0$ places $v(t_1,m)$ and $v(t_2,m)$ on opposite sides of $V(0)$. By continuity, there exists $\tau_m\in(t_1,t_2)$ solving the first equation in \eqref{eq:arrival}.

Fix any $T\ge 1$. On $[1,T]$, the function $r$ is bounded and $v-V(\cdot-r)\in C([1,T];H^1(\R))$ vanishes uniformly at $-\infty$, so $v(t,m)$ converges to $v_-\neq V(0)$ uniformly for $t\in[1,T]$ as $m\to-\infty$, while $st+\mathcal{X}_f(t)$ is bounded below on $[1,T]$. Hence $\tau_m,\widehat\tau_m>T$ for all sufficiently negative $m$. Since $T\ge 1$ is arbitrary, $\lim_{m\to-\infty}\tau_m=\lim_{m\to-\infty}\widehat\tau_m=+\infty$.

In particular, $\tau_m,\widehat\tau_m\ge T_0$ for all sufficiently negative $m$. As $m\to-\infty$, we have $V(m-r(\tau_m))=v(\tau_m,m)+o(1)=V(0)+o(1)$. Since $V$ is strictly monotone and $v_\pm\neq V(0)$, it follows that $|r(\tau_m)-m|=o(1)$. Meanwhile, \eqref{eq:arrival} and \eqref{eq:phase-limit} give
\begin{equation*}
|r(\widehat\tau_m)-m|=|X(\widehat\tau_m)-\mathcal{X}_f(\widehat\tau_m)|=o(1).
\end{equation*}
By the mean value theorem,
\begin{equation*}
\frac{|s|}{2}|\tau_m-\widehat\tau_m|
\le |r(\tau_m)-r(\widehat\tau_m)|
\le |r(\tau_m)-m|+|r(\widehat\tau_m)-m|
=o(1),
\end{equation*}
so $\tau_m-\widehat\tau_m=o(1)$. Since $s=-|s|$, the second equation in \eqref{eq:arrival} yields $\widehat\tau_m-m/s=\mathcal{X}_f(\widehat\tau_m)/|s|$, and both asymptotic identities follow. Finally, if $\lim_{t\to\infty} X(t)=b\in\R$, then \eqref{eq:phase-limit} and $\lim_{m\to-\infty}\widehat\tau_m=+\infty$ imply $\lim_{m\to-\infty}\mathcal{X}_f(\widehat\tau_m)=b$, giving $\tau_m-m/s=b/|s|+o(1)$ as $m\to-\infty$.
\end{proof}

Recall that $F_j=-k_j B_j$ by \eqref{eq:ch-BC}. Let $h_j=F_j'$ on $(0,\infty)$ and extend both $F_j$ and $h_j$ by zero to $(-\infty,0)$. Thus $h_+(x)=-\bm{\pi}f(x)$ and $h_i(x)=-k_i\ell_i f(-x)$ for $i=1,2$ and $x>0$. By \eqref{eq:fw-analytic} and \eqref{eq:P-sharp},
\begin{equation*}
X(t)=-\sum_j k_j\mathcal{H}_j[B_j](t,\sigma_j(t))+o(1).
\end{equation*}
With $p_j=\beta_j t$ and $G_{j,t}(y)=(4\pi\nu_j t)^{-1/2}e^{-y^2/(4\nu_j t)}$, we can write \eqref{eq:cole-def} as
\begin{equation*}
\mathcal{H}_j[B_j](t,z)=-\frac{\nu_j}{\alpha_j}\log\int_{\R} e^{-\frac{\alpha_j}{\nu_j}B_j(y)}G_{j,t}(y-p_j-z)\,dy.
\end{equation*}
Setting the center corrections to zero gives $\mathcal{P}_f(t)=-\sum_j k_j\mathcal{H}_j[B_j](t,0)$. Replacing each potential by $B_j(p_j)$ then gives the linear prediction $\mathcal{A}_f(t)=\sum_j F_j(p_j)$.

\begin{corollary}\label{cor:omit-center}
Under the assumptions of Theorem~\ref{thm:orbital-stability}, if each $B_j$ satisfies
\begin{equation}\label{eq:inc}
\sup_{r,s\ge 0,\,|r-s|\le 1}\bigl|B_j(r^2)-B_j(s^2)\bigr|<\infty,
\end{equation}
then $X(t)=\mathcal{P}_f(t)+o(1)$ as $t\to\infty$. If moreover
\begin{equation}\label{eq:small-inc}
\lim_{R\to\infty}\sup_{r,s\ge R,\,|r-s|\le 1}\bigl|B_j(r^2)-B_j(s^2)\bigr|=0,
\end{equation}
then $X(t)=\mathcal{A}_f(t)+o(1)$ as $t\to\infty$.
\end{corollary}

\begin{proof}
Fix $j$, put $y=p_j+\sqrt{t}\,z$, and factor out $e^{-\frac{\alpha_j}{\nu_j}B_j(p_j)}$ to write
\begin{equation*}
\mathcal{H}_j[B_j](t,\sigma_j(t))-\mathcal{H}_j[B_j](t,0)
=-\frac{\nu_j}{\alpha_j}\log
\frac{\int_{\R} e^{-\frac{\alpha_j}{\nu_j}\Delta_{j,t}(z)} g_j(z-\sigma_j(t)/\sqrt{t})\,dz}
{\int_{\R} e^{-\frac{\alpha_j}{\nu_j}\Delta_{j,t}(z)} g_j(z)\,dz},
\end{equation*}
where $\Delta_{j,t}(z)=B_j(p_j+\sqrt{t}\,z)-B_j(p_j)$ and $g_j(z)=(4\pi\nu_j)^{-1/2}e^{-z^2/(4\nu_j)}$. Let $C_j$ denote the supremum in \eqref{eq:inc}. If $y\ge 0$, then
\begin{equation*}
|\sqrt{y}-\sqrt{p_j}|=\frac{|y-p_j|}{\sqrt{y}+\sqrt{p_j}}\le \beta_j^{-1/2}|z|,
\end{equation*}
so telescoping in steps of length at most $1$ gives $|\Delta_{j,t}(z)|\le C_j(1+\beta_j^{-1/2}|z|)$. If $y<0$, then $B_j(y)=B_j(0)=0$ and $\sqrt{p_j}<\beta_j^{-1/2}|z|$, so telescoping from $0$ to $\sqrt{p_j}$ yields the same bound. Thus there exists $C>0$ such that $|\Delta_{j,t}(z)|\le C(1+|z|)$ for all $t\ge 1$ and $z\in\R$.

Since $f\in H^1(\R)$, we have $|B_j(x)|+|C_j(x)|=o(\sqrt{x})$ as $x\to\infty$, and hence $\lim_{t\to\infty}\sigma_j(t)/\sqrt{t}=0$. For all sufficiently large $t$, $|\sigma_j(t)/\sqrt{t}|\le 1$, so there exists $C'>0$ such that
\begin{equation*}
e^{-\frac{\alpha_j}{\nu_j}\Delta_{j,t}(z)}\bigl|g_j(z-\sigma_j(t)/\sqrt{t})-g_j(z)\bigr|
\le C'e^{-z^2/(8\nu_j)+C'|z|}\in L^1(\R),
\end{equation*}
while the left-hand side converges to $0$ pointwise as $t\to\infty$. By dominated convergence, the difference between the numerator and the denominator tends to $0$ as $t\to\infty$. Restricting the integration to $|z|\le 1$ gives the uniform lower bound
\begin{equation*}
\int_{\R} e^{-\frac{\alpha_j}{\nu_j}\Delta_{j,t}(z)} g_j(z)\,dz
\ge e^{-2C|\alpha_j|/\nu_j}\int_{-1}^1 g_j(z)\,dz>0.
\end{equation*}
Hence $\lim_{t\to\infty}\bigl(\mathcal{H}_j[B_j](t,\sigma_j(t))-\mathcal{H}_j[B_j](t,0)\bigr)=0$, which implies $X(t)=\mathcal{P}_f(t)+o(1)$ as $t\to\infty$.

Assume now that \eqref{eq:small-inc} holds. For any fixed $z\in\R$, both $\sqrt{p_j}$ and $\sqrt{p_j+\sqrt{t}\,z}$ diverge to $+\infty$ as $t\to\infty$ while satisfying $|\sqrt{p_j+\sqrt{t}\,z}-\sqrt{p_j}|\le\beta_j^{-1/2}|z|$, so \eqref{eq:small-inc} yields $\lim_{t\to\infty}\Delta_{j,t}(z)=0$. By dominated convergence with the integrable majorant $e^{C|\alpha_j|(1+|z|)/\nu_j}g_j(z)$, we obtain
\begin{equation*}
\lim_{t\to\infty}\int_{\R} e^{-\frac{\alpha_j}{\nu_j}\Delta_{j,t}(z)}g_j(z)\,dz
=\int_{\R} g_j(z)\,dz=1.
\end{equation*}
Therefore $\lim_{t\to\infty}\bigl(\mathcal{H}_j[B_j](t,0)-B_j(p_j)\bigr)=0$, and hence $X(t)=\mathcal{A}_f(t)+o(1)$ as $t\to\infty$.
\end{proof}

\begin{corollary}\label{cor:fixed-and-drift}
Under the assumptions of Theorem~\ref{thm:orbital-stability}, the following conclusions hold.
\begin{enumerate}[label=(\roman*)]
\item Suppose each improper integral $\int_0^\infty h_j(x)\,dx$ converges, possibly conditionally. Let $\alpha_*$ be their sum. Then $\lim_{t\to\infty} X(t)=\alpha_*$ and $\lim_{t\to\infty}\|\UU(t)-S_{st+\alpha_*}\|_{L^2\cap L^\infty}=0$. In particular, for $f\in L^1(\R)$ there is a unique $m\in\R$ such that
\begin{equation}\label{eq:mass-shift}
\mathcal{M}=\int_\R f(x)\,dx=-\alpha_* J+m r_o,
\qquad
\alpha_*=-\bm{\pi}\mathcal{M},
\end{equation}
with no smallness requirement on $m$ or $\|f\|_{L^1(\R)}$.

\item Writing $a_-=\max\{-a,0\}$, suppose that for some $\sigma\in\{1,-1\}$, each $(\sigma h_j)_-\in L^1(0,\infty)$. Then $X(t)$ has a finite limit as $t\to\infty$ if and only if $h_j\in L^1(0,\infty)$ for all $j$; otherwise $\lim_{t\to\infty}\sigma X(t)=+\infty$. Moreover, if $f=(0,w_0)^\top$ with $w_0\ge 0$ supported on $[0,\infty)$, then for every $0<\eta<\beta_+$,
\begin{equation}\label{eq:one-sided}
-\pi_2\int_0^{(\beta_+-\eta)t} w_0(x)\,dx - o(1)
\le X(t)
\le -\pi_2\int_0^{(\beta_++\eta)t} w_0(x)\,dx + o(1)
\qquad\text{as }t\to\infty.
\end{equation}

\item If $\lim_{x\to\infty}\sqrt{x}\,h_j(x)=0$ for each $j\in\{+,1,2\}$, then
\begin{equation}\label{eq:point-drift}
X(t)=\mathcal{A}_f(t)+o(1)=\sum_{j\in\{+,1,2\}}\int_0^{\beta_j t} h_j(x)\,dx + o(1)
\qquad\text{as }t\to\infty.
\end{equation}
\end{enumerate}
\end{corollary}

\begin{proof}
Set $a_j=\alpha_j/(\nu_j k_j)\neq 0$, fix $0<\eta_j<\beta_j$, and put $I_j=[(\beta_j-\eta_j)t,(\beta_j+\eta_j)t]$ and $J_j=[p_j-\sqrt{t},p_j+\sqrt{t}]$. By the Cauchy--Schwarz inequality, $|F_j(y)-F_j(x)|\le\|h_j\|_{L^2}|y-x|^{1/2}$ for all $x,y\in\R$. For sufficiently large $t$, we have $J_j\subset I_j$ and $|\sigma_j(t)|\le\sqrt{t}$, with $|F_j(x)-F_j(p_j)|\le Ct^{1/4}$ on $J_j$. On $\R\setminus I_j$, the variable $s=y-p_j$ satisfies $|s|\ge\eta_j t$ and $|s-\sigma_j(t)|\ge |s|/2$. Thus there exist constants $C,c,c_0>0$ such that
\begin{align*}
\int_{I_j} e^{a_j(F_j(x)-F_j(p_j))}G_{j,t}(x-p_j-\sigma_j(t))\,dx
&\ge e^{-Ct^{1/4}}\int_{J_j} G_{j,t}(x-p_j-\sigma_j(t))\,dx
\ge ce^{-Ct^{1/4}}, \\
\int_{\R\setminus I_j} e^{a_j(F_j(y)-F_j(p_j))}G_{j,t}(y-p_j-\sigma_j(t))\,dy
&\le \int_{|s|\ge\eta_j t} e^{C|s|^{1/2}}(4\pi\nu_j t)^{-1/2}e^{-s^2/(16\nu_j t)}\,ds
\le Ce^{-c_0 t},
\end{align*}
where the second estimate uses $C|s|^{1/2}\le s^2/(32\nu_j t)$ for $|s|\ge\eta_j t$ and large $t$. The ratio of the outer integral to the inner integral is therefore $O(e^{Ct^{1/4}-c_0 t})=o(1)$. Setting $Z_j=\int_{I_j} G_{j,t}(y-p_j-\sigma_j(t))\,dy$, we have $\lim_{t\to\infty} Z_j=1$. With the probability measure $d\mathrm{P}_j=Z_j^{-1}\mathbf{1}_{I_j}G_{j,t}(\cdot-p_j-\sigma_j(t))\,dy$, equation \eqref{eq:cole-def} gives
\begin{equation*}
-k_j\mathcal{H}_j[B_j](t,\sigma_j(t))
=a_j^{-1}\log\int_{I_j} e^{a_j F_j}\,d\mathrm{P}_j + o(1),
\end{equation*}
and the first term on the right-hand side lies in $[\min_{I_j} F_j,\max_{I_j} F_j]$ for either sign of $a_j$. Summing over $j$ via \eqref{eq:fw-analytic} yields
\begin{equation}\label{eq:squeeze}
\sum_{j\in\{+,1,2\}}\min_{I_j} F_j - o(1)
\le X(t)
\le \sum_{j\in\{+,1,2\}}\max_{I_j} F_j + o(1).
\end{equation}

For~\textup{(i)}, we have $\lim_{y\to\infty} F_j(y)=\int_0^\infty h_j(x)\,dx$ and $\lim_{t\to\infty}\inf I_j=+\infty$, so \eqref{eq:squeeze} gives $\lim_{t\to\infty} X(t)=\alpha_*$, and \eqref{eq:thm1-decay} yields $\lim_{t\to\infty}\|\UU(t)-S_{st+\alpha_*}\|_{L^2\cap L^\infty}=0$. If $f\in L^1(\R)$, the relation $k_1\ell_1+k_2\ell_2=\bm{\pi}$ implies $\alpha_*=-\bm{\pi}\mathcal{M}$. Expanding $\mathcal{M}$ in the basis $\{J,r_o\}$, where $\bm{\pi}J=1$ and $\bm{\pi}r_o=0$, yields \eqref{eq:mass-shift}.

For~\textup{(ii)}, write $\sigma F_j=P_j-N_j$ with $P_j(y)=\int_0^y(\sigma h_j)_+(x)\,dx$ and $N_j(y)=\int_0^y(\sigma h_j)_-(x)\,dx$. By assumption, $\lim_{y\to\infty} N_j(y)=N_j(\infty)<\infty$ for each $j$. If $h_j\in L^1(0,\infty)$ for all $j$, then each $P_j$ converges and part~\textup{(i)} applies. Otherwise, $\lim_{y\to\infty} P_{j_0}(y)=+\infty$ for some $j_0$, so $\lim_{t\to\infty}\min_{I_{j_0}}(\sigma F_{j_0})=+\infty$ while $\min_{I_j}(\sigma F_j)\ge -N_j(\infty)$ for all $j$. Multiplying \eqref{eq:squeeze} by $\sigma$ then gives $\lim_{t\to\infty}\sigma X(t)=+\infty$. When $f=(0,w_0)^\top$ with $w_0\ge 0$ supported on $[0,\infty)$, we have $F_1=F_2=0$ and $F_+(y)=-\pi_2\int_0^y w_0(x)\,dx$. Because $-\pi_2>0$, the function $F_+$ is nondecreasing, and \eqref{eq:squeeze} reduces to \eqref{eq:one-sided}.

For~\textup{(iii)}, let $R\le u\le v$ with $v-u\le 1$. Substituting $x=s^2$ gives
\begin{equation*}
|F_j(v^2)-F_j(u^2)|
=\biggl|\int_u^v 2s\,h_j(s^2)\,ds\biggr|
\le 2\sup_{x\ge R^2}\bigl|\sqrt{x}\,h_j(x)\bigr|.
\end{equation*}
Since the right-hand side vanishes as $R\to\infty$, condition \eqref{eq:small-inc} holds, and Corollary~\ref{cor:omit-center} yields \eqref{eq:point-drift}.
\end{proof}

Fix a smooth cutoff $0\le\chi_0\le 1$ with $\chi_0=0$ on $(-\infty,1]$ and $\chi_0=1$ on $[2,\infty)$, and take $v_0=V$. First, for $p>1/2$ and small $\varepsilon>0$, set $w_{0,p}(x)=\varepsilon\chi_0(x)(1+x)^{-p}$ for $x>0$ and $w_{0,p}(x)=0$ for $x\le 0$. Then $\|w_{0,p}\|_{H^1(\R)}=O(\varepsilon)$ and $\lim_{x\to\infty}\sqrt{x}\,w_{0,p}(x)=0$, so \eqref{eq:point-drift} gives, for a finite constant $C_p$,
\begin{equation*}
X(t)=
\begin{cases}
-\pi_2\int_0^\infty w_{0,p}(x)\,dx + o(1), & p>1,\\[2pt]
-\pi_2\varepsilon\log(1+\beta_+ t)+C_p+o(1), & p=1,\\[2pt]
\dfrac{-\pi_2\varepsilon}{1-p}(1+\beta_+ t)^{1-p}+C_p+o(1), & \tfrac{1}{2}<p<1.
\end{cases}
\end{equation*}
Second, define $w_0(x)=\varepsilon\chi_0(x)x^{-1}\sin x$ for $x>0$ and $w_0(x)=0$ for $x\le 0$. Then $\|w_0\|_{H^1(\R)}=O(\varepsilon)$ and $\int_0^\infty w_0(x)\,dx$ converges conditionally by integration by parts, yet
\begin{equation*}
\int_{n\pi}^{(n+1)\pi}\varepsilon x^{-1}|\sin x|\,dx \ge \frac{2\varepsilon}{(n+1)\pi}
\qquad\text{for }n\ge 1,
\end{equation*}
so $w_0\notin L^1(0,\infty)$. By Corollary~\ref{cor:fixed-and-drift}\textup{(i)}, arbitrarily small data in $H^1(\R)\setminus L^1(\R)$ yield a finite asymptotic shift.

\begin{corollary}\label{cor:integrable-change}
If $f,\widetilde f$ satisfy \eqref{eq:thm1-hyp} and $g=\widetilde f-f\in L^1(\R)$, then
\begin{equation*}
\lim_{t\to\infty}\bigl(X_{\widetilde f}(t)-X_f(t)\bigr)=-\bm{\pi}\int_\R g(x)\,dx.
\end{equation*}
In particular, the cluster interval of $X_{\widetilde f}$ is that of $X_f$ shifted by $-\bm{\pi}\int_\R g(x)\,dx$.
\end{corollary}

\begin{proof}
Since $g\in L^1(\R)$, the differences $\delta_j=\widetilde B_j-B_j$ converge as $x\to+\infty$ to the constants $\delta_+^\infty=\bm{\pi}\int_0^\infty g(x)\,dx$ and $\delta_i^\infty=\ell_i\int_{-\infty}^0 g(x)\,dx$ for $i=1,2$. Likewise, $\widetilde C_j-C_j$ converges at $+\infty$, so $\widetilde\sigma_j(t)-\sigma_j(t)=O(1)$. Split
\begin{equation*}
\mathcal{H}_j[\widetilde B_j](t,\widetilde\sigma_j(t))-\mathcal{H}_j[B_j](t,\sigma_j(t))
=\bigl(\mathcal{H}_j[\widetilde B_j]-\mathcal{H}_j[B_j+\delta_j^\infty]\bigr)(t,\widetilde\sigma_j(t))
+\delta_j^\infty+\mathcal{H}_j[B_j](t,\widetilde\sigma_j(t))-\mathcal{H}_j[B_j](t,\sigma_j(t)).
\end{equation*}
The first difference on the right-hand side is $o(1)$ as $t\to\infty$ by Lemma~\ref{lem:freeze-terminal}\textup{(c)}. The remaining difference is $o(1)$ by Lemma~\ref{lem:freeze-terminal}\textup{(a)}, since both centers are $o(\sqrt{t})$ and their difference is bounded. Summing via \eqref{eq:fw-analytic} and using $k_1\ell_1+k_2\ell_2=\bm{\pi}$ gives
\begin{equation*}
\lim_{t\to\infty}\bigl(X_{\widetilde f}(t)-X_f(t)\bigr)
=-\sum_{j\in\{+,1,2\}} k_j\delta_j^\infty
=-\bm{\pi}\int_\R g(x)\,dx. \qedhere
\end{equation*}
\end{proof}

\subsection{Effect of the outgoing component and superlevel sets}\label{subsec:outgoing-effect}

We show that the outgoing component $\ell_+^\perp f$ can alter the leading phase relative to $\mathcal{P}_f(t)$, and that neither identical incoming primitives nor identical deep superlevel sets fix the asymptotic phase. Recall $v_+^\natural=c'(v_+)/(4c_+^2)<0$.

\begin{proposition}\label{prop:outgoing-effect}
Fix a shock satisfying \eqref{eq:shock-cond} and $V_{\max}\ge v_-$. For any $b\in\{0,+\infty,-\infty\}$, there are arbitrarily small $H^1$ perturbations $f\notin L^1$ satisfying \eqref{eq:thm1-hyp} for which $\lim_{t\to\infty}\mathcal{P}_f(t)=b$, while $\liminf_{t\to\infty} X(t)=-\infty$ and $\limsup_{t\to\infty} X(t)=+\infty$. There are also such perturbations with the roles of $X$ and $\mathcal{P}_f$ reversed.
\end{proposition}

\begin{proof}
Set $a=19/40$, $b=9/20$, $c=3/4$ so that $c-b=3/10$, and set $a_j^*=\alpha_j/\beta_j^2$. Fix a nonnegative nonzero function $\chi\in C_c^\infty(-1,1)$, let $\chi_0$ be as above, put $T_n=2^{n^2}$ for $n\ge n_0$ sufficiently large, and fix a small parameter $\varepsilon>0$ and $\eta\in\{-1,0,1\}$. Define
\begin{equation*}
H(x)=\varepsilon\sum_{n\ge n_0} T_n^{c-b}\chi\Bigl(\frac{x-T_n}{T_n^c}\Bigr),
\qquad
H_i(t)=H(\beta_i t)\quad\text{for }i=1,2,
\qquad
h(t)=-\sum_{i=1}^2 k_i H_i(t),
\end{equation*}
together with $C_+(x)=\varepsilon\chi_0(x)x^a$ for $x>0$ and $L(t)=\eta\varepsilon\chi_0(t)\log(1+t)$. Since $T_{n+1}/T_n=2^{2n+1}$ tends to $+\infty$ and $\beta_1\neq\beta_2$, choosing $n_0$ sufficiently large makes all bumps in $H_1$ and $H_2$ pairwise disjoint and contained in $(2,\infty)$. For $\lambda\in\{0,1\}$, let
\begin{equation}\label{eq:scx-data}
\begin{aligned}
B_1&=B_2=H,
\qquad
Q(t)=a_+^* t h'(t)^2+\sum_{i=1}^2 k_i a_i^* t H_i'(t)^2, \\
D(t)&=\frac{v_+^\natural}{\beta_+}C_+(\beta_+ t)h'(t),
\qquad
B_+(\beta_+ t)=h(t)+Q(t)+\lambda D(t)-L(t).
\end{aligned}
\end{equation}
Set $f(-x)=(0,H'(x))^\top$ for $x>0$. Since $c_+>0$ and $\pi_2\neq 0$, the system $\bm{\pi}f=B_+'$ and $\ell_+^\perp f=C_+'$ is uniquely solvable on $(0,\infty)$, and the resulting perturbation $f$ vanishes near the origin.

On the support of the $n$-th bump, where $t\asymp T_n$, Leibniz's rule, disjointness, and $t^{-1}\le t^{-3/4}$ yield
\begin{equation*}
\begin{aligned}
|H_i^{(k)}(t)|+|h^{(k)}(t)| &\le C\varepsilon t^{3/10-3k/4} &&\text{for }k\le 3, \\
|Q^{(k)}(t)| &\le C\varepsilon^2 t^{1/10-3k/4},
\qquad
|D^{(k)}(t)| \le C\varepsilon^2 t^{1/40-3k/4} &&\text{for }k\le 2,
\end{aligned}
\end{equation*}
since $t(t^{-9/20})^2=t^{1/10}$ and $t^{19/40-9/20}=t^{1/40}$. Each bump has length $O(T_n^{3/4})$ and first and second derivatives bounded by $O(\varepsilon T_n^{-9/20})$ and $O(\varepsilon T_n^{-6/5})$, respectively, so it contributes $O\bigl(\varepsilon^2(T_n^{-3/20}+T_n^{-33/20})\bigr)$ to $\|f\|_{H^1(\R)}^2$. Because $a<1/2$, we have $\|C_+'\|_{H^1}+\|L'\|_{H^1}\le C\varepsilon$, and hence $\|f\|_{H^1(\R)}\le C\varepsilon$. On the other hand,
\begin{equation*}
\int_0^\infty |H'(x)|\,dx
=\varepsilon\sum_{n\ge n_0} T_n^{3/10}\int_{-1}^1 |\chi'(y)|\,dy
=\infty,
\end{equation*}
so $f\notin L^1(\R)$. Moreover, $v_0=V$ on $(-\infty,0]$, while on $[0,\infty)$ the estimate $\|f\|_{L^\infty}\le C\varepsilon$ ensures that $v_+/2\le v_0\le V(0)+C\varepsilon<v_-\le V_{\max}$ for all sufficiently small $\varepsilon$.

Put $\widetilde b_j(t)=B_j(\beta_j t)$. For any fixed $K>0$, we claim that uniformly for $|z|\le Kt^a$,
\begin{equation}\label{eq:scx-exp}
\mathcal{H}_j[B_j](t,z)=\widetilde b_j(t)+\frac{z}{\beta_j}\widetilde b_j'(t)-a_j^* t\,\widetilde b_j'(t)^2+o(1)
\qquad\text{as }t\to\infty.
\end{equation}
Set $p=\beta_j t$, $d=B_j'(p)=\widetilde b_j'(t)/\beta_j=O(t^{-9/20})$, and $s=y-p$. On the region $|s|\le p/2$, we have $\sup_{|u|\le p/2}|B_j''(p+u)|\le Ct^{-6/5}$, so $B_j(p+s)=B_j(p)+ds+E_j(s)$ with $|E_j(s)|\le\frac{1}{2}\sup_{|u|\le p/2}|B_j''(p+u)|\,s^2$. Completing the square yields
\begin{equation*}
-\frac{\alpha_j}{\nu_j}\bigl(B_j(p)+ds\bigr)-\frac{(s-z)^2}{4\nu_j t}
=-\frac{\alpha_j}{\nu_j}\bigl(B_j(p)+dz-\alpha_j t d^2\bigr)-\frac{(s-m)^2}{4\nu_j t},
\end{equation*}
with $m=z-2\alpha_j td=O(t^{11/20})$. Letting $r=\frac{|\alpha_j|}{2\nu_j}\sup_{|u|\le p/2}|B_j''(p+u)|\le Ct^{-6/5}$, we have $4\nu_j tr=O(t^{-1/5})$ and $rm^2=O(t^{-1/10})$. Therefore $S\sim\mathcal{N}(m,2\nu_j t)$ satisfies
\begin{equation*}
\mathbb{E}\bigl[e^{\pm rS^2}\bigr]
=(1\mp 4\nu_j tr)^{-1/2}\exp\biggl(\frac{\pm rm^2}{1\mp 4\nu_j tr}\biggr)
=1+o(1),
\end{equation*}
and, because $|m|\ll p/2$, also $\mathbb{P}(|S|>p/2)\le Ce^{-c_1 t}$ for some constants $C,c_1>0$. On the outer region $|s|>p/2$, we have
\begin{equation*}
|B_j(p+s)|+|B_j(p)|+|d||s|+|\alpha_j|td^2+|d||z|
\le C\bigl(t^{3/10}+|s|^{3/10}+t^{-9/20}|s|\bigr),
\end{equation*}
whereas $(s-z)^2/(4\nu_j t)\ge c_1 t+c_2 s^2/t$ for positive constants $c_1,c_2$. Hence the normalized tail integral is $O(e^{-c_1' t})$ for some $c_1'>0$. Taking $-\frac{\nu_j}{\alpha_j}\log$ establishes \eqref{eq:scx-exp}.

From \eqref{eq:scx-data}, we have $\widetilde b_+'=h'+O(t^{-13/20})$ and $t|\widetilde b_+'^2-h'^2|\le Ct^{-1/10}$, which tends to $0$ as $t\to\infty$. When we set $z=0$ in \eqref{eq:scx-exp} and sum via \eqref{eq:P-sharp}, the terms involving $h$ and $Q$ cancel:
\begin{equation}\label{eq:scx-old}
\begin{aligned}
\mathcal{P}_f(t)
&=-\bigl(h(t)+Q(t)+\lambda D(t)-L(t)\bigr)+a_+^* t h'(t)^2-\sum_{i=1}^2 k_i\bigl(H_i(t)-a_i^* t H_i'(t)^2\bigr)+o(1) \\
&=L(t)-\lambda D(t)+o(1).
\end{aligned}
\end{equation}
Since $\mathcal{A}_f=-Q-\lambda D+L=O(t^{1/10})$ and $B_j(\beta_j t)=O(t^{3/10})$, we obtain $\sigma_i(t)=O(t^{3/10})$ and $\sigma_+(t)=-v_+^\natural C_+(\beta_+ t)+O(t^{3/10})$, so $|\sigma_j(t)|\le Kt^a$ for some $K>0$. Substituting $z=\sigma_j(t)$ into \eqref{eq:scx-exp} gives
\begin{equation*}
|\sigma_i(t) H_i'(t)|\le Ct^{-3/20}=o(1),
\qquad
-\beta_+^{-1}\sigma_+(t)\widetilde b_+'(t)
=D(t)+O(t^{-3/20})+O(t^{-7/40})
=D(t)+o(1).
\end{equation*}
Combining these estimates with \eqref{eq:fw-analytic} and \eqref{eq:scx-old} yields $X(t)=L(t)+(1-\lambda)D(t)+o(1)$.

Pick $\xi_\pm\in(-1,1)$ with $\chi'(\xi_+)\chi'(\xi_-)<0$, and set $t_n^\pm=(T_n+\xi_\pm T_n^{3/4})/\beta_1$. For all sufficiently large $n$, the time $t_n^\pm$ lies solely in the support of the $n$-th bump of $H_1$, so
\begin{equation*}
h'(t_n^\pm)=-k_1\beta_1\varepsilon T_n^{-9/20}\chi'(\xi_\pm),
\qquad
C_+(\beta_+ t_n^\pm)=\varepsilon\Bigl(\frac{\beta_+}{\beta_1}\Bigr)^a T_n^{19/40}\bigl(1+o(1)\bigr).
\end{equation*}
Consequently,
\begin{equation*}
\lim_{n\to\infty}\frac{D(t_n^\pm)}{T_n^{1/40}}
=-v_+^\natural k_1\varepsilon^2\beta_1^{1-a}\beta_+^{a-1}\chi'(\xi_\pm).
\end{equation*}
Since $v_+^\natural<0$ and $k_1\neq 0$, these two limits are nonzero and have opposite signs. Because $L(t_n^\pm)=O(\log T_n)=o(T_n^{1/40})$, we conclude that $\limsup_{t\to\infty} D(t)=+\infty$ and $\liminf_{t\to\infty} D(t)=-\infty$. Choosing $\lambda\in\{0,1\}$ and $\eta\in\{0,1,-1\}$ completes the proof.
\end{proof}

\begin{corollary}\label{cor:identical-incoming}
Fix an admissible shock profile and any $V_{\max}\ge v_-$. For any $b\in\{0,+\infty,-\infty\}$, there exist arbitrarily small $f,\widetilde f\in H^1(\R)\setminus L^1(\R)$ satisfying \eqref{eq:thm1-hyp} with identical incoming primitives $B_+,B_1,B_2$ such that $\lim_{t\to\infty} X_{\widetilde f}(t)=b$, $\limsup_{t\to\infty} X_f(t)=+\infty$, and $\liminf_{t\to\infty} X_f(t)=-\infty$.
\end{corollary}

\begin{proof}
Take $f$ from Proposition~\ref{prop:outgoing-effect} with $\lambda=0$. Define $\widetilde f=f$ on $(-\infty,0]$, and on $(0,\infty)$ solve $\bm{\pi}\widetilde f=B_+'$ and $\ell_+^\perp\widetilde f=0$, so that $\widetilde C_+=0$. Then $\widetilde B_j=B_j$, both perturbations lie in $H^1(\R)\setminus L^1(\R)$ with arbitrarily small $H^1$ norms, and $\widetilde\sigma_j(t)=O(t^{3/10})$ implies $|\widetilde\sigma_j(t)\widetilde b_j'(t)|\le Ct^{-3/20}=o(1)$. Hence \eqref{eq:scx-exp} yields $X_{\widetilde f}(t)=\mathcal{P}_f(t)+o(1)=L(t)+o(1)$, whereas $X_f(t)=L(t)+D(t)+o(1)$. Choosing $\eta\in\{0,1,-1\}$ yields the conclusion.
\end{proof}

Next consider $S_j(r,u)=\log H_j(r+\rho_j u)-u^2$, whose maximum over $u\in\R$ is attained since $\log H_j(x)=o(x)$ as $x\to+\infty$ and $\log H_j(x)=0$ for $x<0$.

\begin{proposition}\label{prop:superlevel-sets}
Fix an admissible shock profile, $V_{\max}\ge v_-$, and $D>0$. There exist arbitrarily small $f^{\mathrm{a}},f^{\mathrm{b}}\in H^1(\R)\setminus L^1(\R)$ satisfying \eqref{eq:thm1-hyp} such that for all sufficiently large $r$ and each $j\in\{+,1,2\}$, the maximum $\max_{u\in\R} S_j(r,u)$ and every superlevel set $\{u\in\R:S_j(r,u)\ge\max_{v\in\R} S_j(r,v)-d\}$ for $0\le d\le D$ coincide for $f^{\mathrm{a}}$ and $f^{\mathrm{b}}$, while $\lim_{t\to\infty} X_{f^{\mathrm{a}}}(t)=0$ and $X_{f^{\mathrm{b}}}$ has distinct finite $\liminf$ and $\limsup$.
\end{proposition}

\begin{proof}
Set $R_m=\beta_+ 4^m$ for $m\ge m_{\min}$ large, choose a smooth cutoff $0\le\chi\le 1$ supported in $(-1,1)$ with $\chi=1$ on $[-1/2,1/2]$, and define
\begin{equation*}
U_0^\circ(x)=\sum_{m\ge m_{\min}}\chi\Bigl(\frac{x-R_m}{\sqrt{R_m}}\Bigr)\cos\Bigl(\frac{2\pi(x-R_m)}{R_m^{1/3}}\Bigr).
\end{equation*}
Put $\rho_0=1-e^{-D-4}\in(0,1)$, $B^{\mathrm{a}}=\log(1+\rho_0 U_0^\circ)$, and $B^{\mathrm{b}}=B^{\mathrm{a}}-\psi(B^{\mathrm{a}})$, where $\psi$ is smooth with $0\le\psi\le 1$, $\psi(s)=1$ for $s\le -D-3$, and $\psi(s)=0$ for $s\ge -D-2$. For $\iota\in\{\mathrm{a},\mathrm{b}\}$, set $f^\iota=0$ on $(-\infty,0]$ and solve $\bm{\pi}f^\iota=(B_+^\iota)'$ and $\ell_+^\perp f^\iota=(C_+^\iota)'$ on $(0,\infty)$, with $B_+^\iota=-(\nu_+/\alpha_+)B^\iota$ and $C_+^\iota=(\ell_+^\perp J-1/v_+^\natural)B_+^\iota$. Since $\mathcal{A}_{f^\iota}(t)=-B_+^\iota(\beta_+ t)$ and $D_-^0=0$, equation \eqref{eq:ch-sigma} gives $\sigma_+^\iota=0$ and $\sigma_i^\iota=-\mathcal{A}_{f^\iota}$ for $i=1,2$. On the left half-line we have $B_i^\iota=C_i^\iota=0$, so these center corrections leave both averages equal to one.

For $m_{\min}$ sufficiently large, the blocks are pairwise disjoint and $f^\iota$ vanishes near $0$. The $m$-th block has length $O(R_m^{1/2})$, and since $1+\rho_0 U_0^\circ\ge e^{-D-4}$, the derivatives $(B^\iota)'$ and $(B^\iota)''$ are bounded by $C_D R_m^{-1/3}$ and $C_D R_m^{-2/3}$, respectively. Hence
\begin{equation*}
\|f^\iota\|_{H^1(\R)}^2 \le C_D\sum_{m\ge m_{\min}}\bigl(R_m^{-1/6}+R_m^{-5/6}\bigr),
\end{equation*}
which is arbitrarily small for large $m_{\min}$. On $|x-R_m|\le\sqrt{R_m}/2$ there are at least $cR_m^{1/6}$ periods, each giving total variation at least $c_D$ to $B^\iota$, so $f^\iota\notin L^1(\R)$. Choosing $m_{\min}$ sufficiently large guarantees that Theorem~\ref{thm:orbital-stability} applies.

On the left, $S_i^\iota(r,u)=-u^2$. On the right, set $p=\beta_+ r^2$. Outside all blocks, $S_+^{\mathrm{a}}(r,0)=0$. If $p$ lies in the $m$-th block, where $R_m\asymp p$, pick a zero $x$ of $\cos\bigl(2\pi(x-R_m)/R_m^{1/3}\bigr)$ with $|x-p|\le CR_m^{1/3}$ and set $u=(\sqrt{x/\beta_+}-r)/\rho_+$. Then $B^{\mathrm{a}}(x)=0$ and
\begin{equation*}
|u|=\frac{|x-p|}{\rho_+\sqrt{\beta_+}(\sqrt{x}+\sqrt{p})}\le CR_m^{-1/6}\le Cr^{-1/3},
\end{equation*}
so $\max_{v\in\R} S_+^{\mathrm{a}}(r,v)\ge -Cr^{-2/3}$. Since $B^{\mathrm{b}}\le B^{\mathrm{a}}$ and the two functions differ only where $B^{\mathrm{a}}<-D-2$, every $u$ corresponding to a point in that region satisfies
\begin{equation*}
S_+^{\mathrm{b}}(r,u)\le S_+^{\mathrm{a}}(r,u)<-D-2<\max_{v\in\R} S_+^{\mathrm{a}}(r,v)-D
\end{equation*}
for all sufficiently large $r$. Therefore the maxima and the superlevel sets for $0\le d\le D$ coincide for large $r$.

Put $G_t^{+}(x)=G_{+,t}(x-\beta_+ t)$ and $\omega_+=\nu_+/\alpha_+=-C_{\mathrm{sh}}\theta_{\mathrm{sh}}<0$, so that
\begin{equation*}
X_{f^\iota}(t)=\omega_+\log\biggl(\int_\R G_t^{+}(x)e^{B^\iota(x)}\,dx\biggr)+o(1)
\qquad\text{as }t\to\infty.
\end{equation*}
Because $R_{m+1}=4R_m$, at most one block meets $|R_m-\beta_+ t|\le\beta_+ t/2$. Integrating the cosine by parts once gives
\begin{align*}
&\left|\int_\R G_t^{+}(x)\chi\Bigl(\frac{x-R_m}{\sqrt{R_m}}\Bigr)\cos\Bigl(\frac{2\pi(x-R_m)}{R_m^{1/3}}\Bigr)\,dx\right| \\
&\quad \le\frac{R_m^{1/3}}{2\pi}\int_\R\Bigl(|(G_t^+)'(x)|\chi+G_t^{+}(x) R_m^{-1/2}|\chi'|\Bigr)\,dx
\le Ct^{-1/6}=o(1),
\end{align*}
while all remaining blocks lie at distance at least $c\max\{t,R_m\}$ from $\beta_+ t$ and thus contribute $O(e^{-ct})$. Consequently, $\int_\R G_t^{+}(x)e^{B^{\mathrm{a}}(x)}\,dx=1+o(1)$ and $\lim_{t\to\infty} X_{f^{\mathrm{a}}}(t)=0$. At $t=4^m$, we have $\beta_+ t=R_m$. On $|x-R_m|\le\sqrt{R_m}/2$, we have $\chi=1$ and $\cos\bigl(2\pi(x-R_m)/R_m^{1/3}\bigr)$ spends a fixed fraction of each period where $1+\rho_0\cos\le e^{-D-3}$; this fraction is positive since $1-\rho_0=e^{-D-4}<e^{-D-3}$. On that set, $\psi(B^{\mathrm{a}})=1$ and $e^{B^{\mathrm{a}}}-e^{B^{\mathrm{b}}}\ge(1-e^{-1})e^{-D-4}>0$. Because $R_m^{1/2}$ is comparable to the standard deviation of $G_{4^m}^+$, it follows that
\begin{equation*}
\int_\R G_{4^m}^+(x)\bigl(e^{B^{\mathrm{a}}(x)}-e^{B^{\mathrm{b}}(x)}\bigr)\,dx \ge c_D > 0.
\end{equation*}
Since $\omega_+<0$, this lower bound yields $\liminf_{m\to\infty} X_{f^{\mathrm{b}}}(4^m)>0$. Along $t=2\cdot 4^m$, we have $\beta_+ t=2R_m$, so every block lies at distance at least $ct$ from $\beta_+ t$, whence $\lim_{m\to\infty} X_{f^{\mathrm{b}}}(2\cdot 4^m)=0$. Since $B^{\mathrm{b}}$ is bounded, $X_{f^{\mathrm{b}}}$ is bounded as well, and hence has distinct finite $\liminf$ and $\limsup$.
\end{proof}

\subsection{Prescribed phase and sustained growth}\label{subsec:sustained-growth}

We characterize which phase profiles and growth rates are attained with $v_0=V$.

\begin{proposition}\label{prop:prescribed-growth}
Fix a shock satisfying \eqref{eq:shock-cond} and $V_{\max}\ge v_-$.
\begin{enumerate}[label=(\roman*)]
\item Let $G:[1,\infty)\to\R$ be locally absolutely continuous with $G'\in H^1(1,\infty)$ and $\lim_{t\to\infty}\sqrt{t}\,G'(t)=0$. For every $\varepsilon_0>0$, there exists $f=(0,w_0)^\top$ supported on $[0,\infty)$ satisfying \eqref{eq:thm1-hyp} with $\|f\|_{H^1(\R)}<\varepsilon_0$ such that
\begin{equation}\label{eq:drift-real}
X(t)=G(t)+o(1),
\qquad
\|\UU(t)-S_{st+G(t)}\|_{L^2(\R)\cap L^\infty(\R)}=o(1)
\qquad\text{as }t\to\infty.
\end{equation}

\item Let $g:[1,\infty)\to[1,\infty)$ be nondecreasing with $\lim_{t\to\infty} g(t)=+\infty$. There exist $f$ satisfying \eqref{eq:thm1-hyp} and $t_0\ge 1$ with $X_f(t)\ge g(t)$ for all $t\ge t_0$ if and only if
\begin{equation}\label{eq:drift-iff}
\int_1^\infty \frac{g(t)^2}{t^2}\,dt<\infty.
\end{equation}
When \eqref{eq:drift-iff} holds, $f$ may be taken as $(0,w_0)^\top$ with $w_0\ge 0$ on $[0,\infty)$ and arbitrarily small in $H^1(\R)$; if also $g(2t)\le Cg(t)$ eventually, then $X_f(t)\le C'g(t)$ eventually. The same holds for $-X_f$ with $w_0\le 0$.
\end{enumerate}
\end{proposition}

\begin{proof}
For~\textup{(i)}, given any $\varepsilon>0$, choose $T(\varepsilon)\ge 1$ such that $|G'(s)|\le\varepsilon s^{-1/2}$ for all $s\ge T(\varepsilon)$. Integrating gives $|G(t)|\le |G(T(\varepsilon))|+2\varepsilon\sqrt{t}$, so $G(t)=o(\sqrt{t})$ as $t\to\infty$. Fix a smooth nondecreasing cutoff $\chi$ with $\chi=0$ on $(-\infty,1]$ and $\chi=1$ on $[2,\infty)$. For $R\ge 1$, set $G_R(s)=\chi(s/R)G(s)$ for $s>R$ and $G_R(s)=0$ for $s\le R$, and define
\begin{equation}\label{eq:drift-datum}
w_0(x)=\frac{1}{(-\pi_2)\beta_+}G_R'\Bigl(\frac{x}{\beta_+}\Bigr)\quad\text{for }x>0,
\qquad
w_0(x)=0\quad\text{for }x\le 0,
\qquad
f=(0,w_0)^\top.
\end{equation}
Put $a_R=\sup_{s\in[R,2R]}|G(s)|/\sqrt{s}$, so that $\lim_{R\to\infty} a_R=0$. Then
\begin{equation*}
\begin{aligned}
\|G_R'\|_{L^2(1,\infty)} &\le Ca_R+\|G'\|_{L^2(R,\infty)}, \\
\|G_R''\|_{L^2(1,\infty)} &\le CR^{-1}\bigl(a_R+\|G'\|_{L^2(R,2R)}\bigr)+\|G''\|_{L^2(R,\infty)},
\end{aligned}
\end{equation*}
and both right-hand sides vanish as $R\to\infty$. Hence $\lim_{R\to\infty}\|w_0\|_{H^1(\R)}=0$. Since $\delta^2\le\frac{1}{2}\|w_0\|_{L^2(\R)}^2$, choosing $R$ sufficiently large ensures that $\|f\|_{H^1(\R)}<\varepsilon_0$ and that Theorem~\ref{thm:orbital-stability} applies. Since $F_1=F_2=0$, $F_+(\beta_+ t)=G_R(t)=G(t)$ for $t\ge 2R$, and
\begin{equation*}
\lim_{x\to\infty}\sqrt{x}\,F_+'(x)
=\beta_+^{-1/2}\lim_{x\to\infty}\sqrt{\frac{x}{\beta_+}}\,G_R'\Bigl(\frac{x}{\beta_+}\Bigr)
=0,
\end{equation*}
estimates \eqref{eq:point-drift} and \eqref{eq:thm1-decay} yield \eqref{eq:drift-real}.

For necessity in~\textup{(ii)}, let $D(t)=\int_0^t|\dot X(s)|\,ds$. For $0<a<b<\infty$, integration by parts and Young's inequality give
\begin{equation*}
\begin{aligned}
\int_a^b\frac{D(t)^2}{t^2}\,dt
&=\frac{D(a)^2}{a}-\frac{D(b)^2}{b}+2\int_a^b\frac{D(t)}{t}|\dot X(t)|\,dt \\
&\le\frac{D(a)^2}{a}+\frac{1}{2}\int_a^b\frac{D(t)^2}{t^2}\,dt+2\int_a^b|\dot X(t)|^2\,dt,
\end{aligned}
\end{equation*}
whence
\begin{equation*}
\int_a^b\frac{D(t)^2}{t^2}\,dt \le \frac{2D(a)^2}{a}+4\int_a^b|\dot X(t)|^2\,dt.
\end{equation*}
By the Cauchy--Schwarz inequality, $D(a)^2/a\le\int_0^a|\dot X(s)|^2\,ds$, which vanishes as $a\to 0^+$. Letting $a\to 0^+$ and $b\to+\infty$ and applying \eqref{eq:thm1-bounds} gives $\int_0^\infty D(t)^2 t^{-2}\,dt\le 4C\delta^2<\infty$. Since $g(t)\le |X_f(0)|+D(t)$ on $[t_0,\infty)$ and $g$ is bounded on $[1,t_0]$, inequality \eqref{eq:drift-iff} follows.

For sufficiency in~\textup{(ii)}, monotonicity of $g$ implies
\begin{equation*}
\frac{g(s)^2}{2s}\le\int_s^{2s}\frac{g(y)^2}{y^2}\,dy,
\end{equation*}
whose right-hand side vanishes as $s\to\infty$ by \eqref{eq:drift-iff}, so $g(s)=o(\sqrt{s})$. Fix a nonnegative function $\rho_0\in C_c^\infty(1,2)$ with $\int_1^2\rho_0(z)\,dz=1$ and define
\begin{equation*}
H(s)=2\int_1^2\rho_0(z)g(sz)\,dz=\frac{2}{s}\int_s^{2s}\rho_0\Bigl(\frac{y}{s}\Bigr)g(y)\,dy
\qquad\text{for }s\ge 1.
\end{equation*}
Then $H$ is smooth and nondecreasing, satisfies $2g(s)\le H(s)\le 2g(2s)$, and obeys $|H^{(j)}(s)|\le C_j s^{-j}g(2s)$ for $j=1,2$. In particular, $\lim_{s\to\infty}\sqrt{s}\,|H'(s)|=0$, and since $s^{-2j}\le s^{-2}$ for $s\ge 1$, the substitution $y=2s$ yields
\begin{equation*}
\int_1^\infty|H^{(j)}(s)|^2\,ds \le 2C_j^2\int_2^\infty\frac{g(y)^2}{y^2}\,dy < \infty.
\end{equation*}
Applying part~\textup{(i)} to $G=H$ gives $w_0\ge 0$ and $X_f(t)=H(t)+o(1)\ge 2g(t)+o(1)$, so $X_f(t)\ge g(t)$ for all sufficiently large $t$. If in addition $g(2t)\le Cg(t)$ eventually, then $X_f(t)\le 2g(2t)+o(1)\le(2C+1)g(t)$ eventually. Taking $G=-H$ handles $-X_f$ with $w_0\le 0$.
\end{proof}

Proposition~\ref{prop:prescribed-growth}\textup{(i)} also shows that every nonempty closed interval in $\overline{\R}$ occurs as the set of subsequential limits of $X(t)$ for arbitrarily small nonintegrable data $f\in H^1(\R)\setminus L^1(\R)$. Indeed, fix $b,c\in\R$ with $b<c$ and $0<\vartheta<1/2$, and apply Proposition~\ref{prop:prescribed-growth}\textup{(i)} to the following choices of $G$. Taking $G(t)=b+t^{-1}\sin t$ gives convergence to the finite shift $b$, while taking $G(t)=\pm t^\vartheta$ produces drift to $\pm\infty$. Choosing $G(t)=\frac{b+c}{2}+\frac{c-b}{2}\sin(\log t)$ yields bounded oscillations with cluster interval $[b,c]$, whereas $G(t)=b+t^\vartheta\bigl(1+\sin(\log t)\bigr)$ and $G(t)=b-t^\vartheta\bigl(1+\sin(\log t)\bigr)$ yield the half-bounded cluster intervals $[b,+\infty]$ and $[-\infty,b]$, respectively. Finally, $G(t)=t^\vartheta\sin(\log t)$ gives unbounded oscillations with cluster interval $[-\infty,+\infty]$. In each case one checks directly that $G'\in H^1(1,\infty)\setminus L^1(1,\infty)$ and $\lim_{t\to\infty}\sqrt{t}\,G'(t)=0$, so \eqref{eq:drift-datum} lies in $H^1(\R)\setminus L^1(\R)$; for the last four profiles, evaluating along the sequences $t_n^\pm=\exp(2\pi n\pm\pi/2)$ confirms the stated lower and upper limits.

To illustrate the sharpness of \eqref{eq:drift-iff}, choose $t_p\ge e^{\max\{1,2p\}}$ such that $g(t_p)\ge 1$, and define $g(t)=\sqrt{t}/(\log t)^p$ for $t\ge t_p$ and $g(t)=g(t_p)$ on $[1,t_p]$. Substituting $z=\log t$ gives
\begin{equation*}
\int_{t_p}^\infty\frac{g(t)^2}{t^2}\,dt=\int_{\log t_p}^\infty z^{-2p}\,dz,
\end{equation*}
which converges if and only if $p>1/2$. Thus for $p\le 1/2$, no solution of Theorem~\ref{thm:orbital-stability} satisfies $X_f(t)\ge\sqrt{t}/(\log t)^p$ eventually. For $p>1/2$ and $t\ge t_p$,
\begin{align*}
|g'(t)| &= t^{-1/2}(\log t)^{-p}\Bigl(\frac{1}{2}-\frac{p}{\log t}\Bigr)\le C_p t^{-1/2}(\log t)^{-p}, \\
|g''(t)| &= t^{-3/2}(\log t)^{-p}\Bigl|-\frac{1}{4}+\frac{p(p+1)}{(\log t)^2}\Bigr|\le C_p t^{-3/2}(\log t)^{-p}.
\end{align*}
Modifying $g$ on $[1,\infty)$ below $t_p$ to follow its tangent line at $t_p$ yields a function $G$ with $G'\in H^1(1,\infty)$ and $\lim_{t\to\infty}\sqrt{t}\,G'(t)=0$, so Proposition~\ref{prop:prescribed-growth}\textup{(i)} produces arbitrarily small data with $X_f(t)=\sqrt{t}/(\log t)^p+o(1)$.

\appendix
\section{Auxiliary estimates and examples}\label{app:aux}

This appendix presents a narrow-layer example illustrating the large-perturbation regime of Theorem~\ref{thm:orbital-stability}, a uniform phase bound, and a transfer lemma from orbital estimates to the asymptotic phase formula.

Fix a smooth cutoff $0\le\varphi_0\le 1$ supported in $(-1,1)$ and equal to one on $[-1/2,1/2]$. For $0<\eps<v_+$, set $\ell_\eps=\eps^{\gamma-1/2}$, $v_0(x)=V(x)+\varphi_0(x/\ell_\eps)(\eps-V(x))$, and $u_0=U$. Then $\eps\le v_0\le V$ and $\inf_{\R} v_0=\eps$. Since $Q(v_0\mid V)\le C\eps^{1-\gamma}$ on the layer, we obtain
\begin{equation*}
\delta^2\le\Em(\UU_0\mid S)\le C\ell_\eps\eps^{1-\gamma}=C\sqrt{\eps},
\qquad
\|(v_0-V)_x\|_2\ge\frac{V(0)-\eps}{\sqrt{\ell_\eps}},
\end{equation*}
where the second bound follows by integrating $(v_0-V)_x$ over $[0,\ell_\eps]$ and applying the Cauchy--Schwarz inequality. In particular, this construction produces initial data with arbitrarily small energy $\delta$ yet arbitrarily large peak density $\eps^{-1}$ and initial gradient $\|(v_0-V)_x\|_2$. Moreover, the compression term in \eqref{eq:mech-exact} diverges as $\eps\to 0^+$: indeed, \eqref{eq:energy-lower} gives $\lim_{\eps\to 0^+}\|S_{\xi_0}-S\|_2=0$, so the translation bound in the proof of Lemma~\ref{lem:initial-calibration} implies $\lim_{\eps\to 0^+}\xi_0=0$, and \eqref{eq:cal-energy} yields $\lim_{\eps\to 0^+} X(0)=0$. On the region $|y+X(0)|\le\ell_\eps/2$, we have $-U'(y)\ge c>0$ and $R_p(0,y)\ge c\eps^{-\gamma}$ for sufficiently small $\eps$, whence
\begin{equation*}
-\int_\R U'(y)R_p(0,y)\,dy \ge c\ell_\eps\eps^{-\gamma} = c\eps^{-1/2}.
\end{equation*}
Adding the velocity spike $u_0-U=\eps^{-1}\varphi_0(x/\eps^3)$ further produces arbitrarily large velocity amplitude at a kinetic energy cost of only $\eps\|\varphi_0\|_2^2/2$.

\begin{lemma}\label{lem:uniform-amplitude}
Under the hypotheses of Theorem~\ref{thm:orbital-stability}, assume $M:=\|P_{f_{\xi_0}}\|_\infty<\infty$. Then there exists $C>0$, depending only on the fixed parameters of Theorem~\ref{thm:orbital-stability}, such that
\begin{equation*}
\sup_{T\ge 0}|X(T)-\xi_0|\le C(M+\delta).
\end{equation*}
If in addition $f\in L^1(\R)$, then the same bound holds for $|X(T)-\alpha_*|$ with $M$ unchanged and $\alpha_*$ from \eqref{eq:mass-shift}.
\end{lemma}

\begin{proof}
Set $\alpha_0:=X(0)-\xi_0$; Lemma~\ref{lem:initial-calibration} gives $|\alpha_0|\le C\delta$. A primitive of $W(0,x)=\UU_0(x+X(0))-S(x)$ is
\begin{equation*}
P_{\mathrm{rel}}(x)=P_{f_{\xi_0}}(x+\alpha_0)+\int_0^{\alpha_0}\bigl(S(x+r)-S_-\bigr)\,dr.
\end{equation*}
Since $|S(x+r)-S_-|\le|S_+-S_-|$, we have $\|P_{\mathrm{rel}}\|_\infty\le M+C\delta$, and because $K$ is a probability kernel, $\|B^0\|_\infty\le C(M+\delta)$.

Fix $T>0$ and use $b_{\mathrm{a}}=z+h_\perp n_x$ with $h_\perp$ from \eqref{eq:cancel-coeff}. For $d\in\{-1,1\}$, put $\omega=(\alpha+d)b_{\mathrm{a}}$, $\widehat c=\lambda-\epsilon a+\omega$, $E_d=\langle b_{\mathrm{a}}^2\rangle_d$, and $N_d=\langle n^2\rangle_d$, with the drift left untruncated. By \eqref{eq:phase-unif}, we have $a,b_{\mathrm{a}},A_x=O(\delta)$ uniformly and
\begin{equation*}
\int_0^T\bigl(\|\widehat c_x\|_2^2+\|A_x\|_2^6\bigr)\,dt \le C(\delta^2+\delta^6),
\end{equation*}
so all constants in Lemma~\ref{lem:adjoint} and \eqref{eq:bdry-decay} are independent of $T$, the initial derivatives, and $m_0^{-1}$.

Repeat the proof of Lemma~\ref{lem:transverse} on $[0,T]$ with $W_0=W_1=0$. By \eqref{eq:phase-unif}, the endpoint terms are $O(\delta^2)$, and combining \eqref{eq:phase-unif} with \eqref{eq:bdry-decay} shows that the boundary terms are also $O(\delta^2)$. The localized sources cost $O(\delta^2)$ by weighted Cauchy--Schwarz. The $\mathcal{J}_c$-part of $B_x\mathcal{V}$ satisfies $\|B_x\|_\infty\|\mathcal{J}_c\|_1\le C\delta^3$, the term $B\mathcal{J}_c$ is $O(\delta^3)$, and $\mathcal{R}_3$ is $O(\delta^4)$. Since $Z=O(\delta)$ by \eqref{eq:phase-unif}, we obtain
\begin{equation*}
N_d\le C\delta^2+C\langle|Z|^4\rangle_d\le C\delta^2+C\delta^2(E_d+N_d+\delta^2).
\end{equation*}
For sufficiently small $\delta$, absorbing $C\delta^2 N_d$ gives $N_d\le C\delta^2(1+E_d)$, with $C$ independent of $T$, the initial derivatives, $m_0^{-1}$, and any solution-specific $L^2_t H^1_x$ norm of $\mathcal{J}_c$.

In the calculation leading to \eqref{eq:mass-id1}, the terminal error and the two endpoint terms coming from $h_\perp n_x$ cost at most $C\delta$ by \eqref{eq:phase-unif} and $\int\phi\,dx=1$. The terms involving $P$, the localized sources, and the boundary trace cost at most $C\delta$ by \eqref{eq:adj-dual}--\eqref{eq:adj-wt}. For $\mathcal{J}_c$ and its derivative, we use $\|\phi\|_\infty\le C$ together with the last line of \eqref{eq:phase-unif}. Consequently,
\begin{equation*}
\biggl|M_j(T)+\int_0^\infty B^0(x)\phi(0,x)\,dx-\langle\mathcal{F}-\omega b_{\mathrm{a}}\rangle_d\biggr|\le C\delta.
\end{equation*}
Lemma~\ref{lem:adjoint} yields
\begin{equation*}
\biggl|\int_0^\infty B^0(x)\phi(0,x)\,dx\biggr|\le C\|B^0\|_\infty\le C(M+\delta).
\end{equation*}
Split $\mathcal{F}-\omega b_{\mathrm{a}}=-db_{\mathrm{a}}^2+\Lambda b_{\mathrm{a}}+\mathcal{R}$. Young's inequality and the uniform bounds then imply
\begin{equation*}
|\langle\Lambda b_{\mathrm{a}}\rangle_d|\le\frac{1}{4}E_d+C(N_d+\delta^2),
\qquad
\langle|\mathcal{R}|\rangle_d\le C(N_d+\delta^2)+C\delta(E_d+N_d+\delta^2).
\end{equation*}
Substituting $N_d\le C\delta^2(1+E_d)$ and shrinking $\delta$ so that the residual coefficient of $E_d$ is at most $1/4$, we obtain
\begin{equation*}
|M_j(T)+dE_d|\le C(M+\delta)+\frac{1}{2}E_d.
\end{equation*}
Taking $d=1$ gives $M_j(T)\le C(M+\delta)-\frac{1}{2}E_1\le C(M+\delta)$, while taking $d=-1$ gives $M_j(T)\ge -C(M+\delta)+\frac{1}{2}E_{-1}\ge -C(M+\delta)$. Thus $|M_j(T)|\le C(M+\delta)$ on each half-line family $j$. Summing via \eqref{eq:shift-sum} and adding $|\alpha_0|\le C\delta$ yields $|X(T)-\xi_0|\le C(M+\delta)$ for all $T\ge 0$.

If in addition $f\in L^1(\R)$, then $f_{\xi_0}\in L^1(\R)$, and \eqref{eq:translation-mass} gives
\begin{equation*}
|\alpha_*-\xi_0|
=\biggl|\bm{\pi}\cdot\int_{\R}f_{\xi_0}(y)\,dy\biggr|
\le|\bm{\pi}|\,\Bigl|\lim_{y\to+\infty}P_{f_{\xi_0}}(y)-\lim_{y\to-\infty}P_{f_{\xi_0}}(y)\Bigr|
\le 2|\bm{\pi}|M,
\end{equation*}
which completes the proof.
\end{proof}

\begin{lemma}\label{lem:orbital-transfer}
Let $\UU$ be a global strong solution of \eqref{eq:ns-system} with datum $\UU_0$, and set $f=\UU_0-S$. Let $X:[0,\infty)\to\R$ be locally absolutely continuous, $a:=\dot X$, and $W(t,y)=(z,w)^\top:=\UU(t,y+st+X(t))-S(y)$. Assume $W$ satisfies \eqref{eq:cons-form}, $W\in C_{\mathrm{loc}}([0,\infty);H^1(\R))$, $w\in L^2_{\mathrm{loc}}([0,\infty);H^2(\R))$, $V$ and $V+z$ stay in a compact interval $[m,M_v]\subset(0,\infty)$, and
\begin{equation}\label{eq:transfer-input}
\sup_{t\ge 0}\|W(t)\|_{H^1}<\infty,
\qquad
\int_0^\infty\bigl(\|W_y(t)\|_2^2+D_{\mathrm{loc}}(t)+|a(t)|^2\bigr)\,dt<\infty.
\end{equation}
Then \eqref{eq:phase-limit}, \eqref{eq:cluster-set}, and \eqref{eq:shock-position} hold. If $P_f$ is bounded on $\R$, then $X$ is bounded on $[0,\infty)$.
\end{lemma}

\begin{proof}
Lemma~\ref{lem:whole-line-decay} and \eqref{eq:transfer-input} imply $\lim_{t\to\infty}\|W(t)\|_2=0$. Combining this with $\sup_{t\ge 0}\|W(t)\|_{H^1}<\infty$ and the Gagliardo--Nirenberg inequality yields $\lim_{t\to\infty}\|W(t)\|_\infty=0$. For any $y\in\R$ and $r\in[-1,1]$, the Cauchy--Schwarz inequality gives $|W(t,y)|^2\le 2|W(t,r)|^2+2(1+|y|)\|W_y(t)\|_2^2$. Averaging over $r\in[-1,1]$ with the weight $|V'(r)|/\int_{-1}^1|V'(\zeta)|\,d\zeta$ yields
\begin{equation*}
|W(t,y)|^2\le C(1+|y|)\bigl(\|W_y(t)\|_2^2+D_{\mathrm{loc}}(t)\bigr).
\end{equation*}

Choose an even nonnegative function $K_0\in C_c^\infty(-1,1)$ of unit mass. For $R\ge 1$, set $K(y)=R^{-1}K_0(y/R)$ and $Z=(q,k)^\top=K*W$. Young's inequality gives
\begin{equation*}
\|\partial_y^j Z(t)\|_\infty\le\|\partial_y^j K\|_2\|W(t)\|_2\le C_j R^{-j-1/2}\|W(t)\|_2
\qquad\text{for all }j\ge 0.
\end{equation*}
By \eqref{eq:transfer-input}, enlarging $R$ makes $|q|\le m/2$ and makes all required derivatives uniformly small.

Take $\bar p,\bar b\in C_c^\infty(\R)$ agreeing with $p,b$ on $[m/2,2M_v]$. Writing $\epsilon_\pm=\pm 1$ and setting $v_*=v_\pm$ on $\{\epsilon_* y>0\}$, define $p_*(r):=\bar p(v_*+r)-\bar p(v_*)$, $b_*(r):=\bar b(v_*+r)$, and $F_*(Z):=(-sq-k,-sk+p_*(q))^\top$. Convolving \eqref{eq:cons-form} with $K$ yields \eqref{eq:hl-end} with $L=a(K*S')$, $J_{\ell,*}:=K*R_{\ell,*}$, and
\begin{align*}
R_{\ell,*}&:=p_*(z)-\bigl[p(V+z)-p(V)\bigr]+\bigl[b(V+z)-b_*(z)\bigr]w_y+\bigl[b(V+z)-b(V)\bigr]U',\\
J_{c,*}&:=p_*(q)-K*p_*(z)+K*\bigl[b_*(z)w_y\bigr]-b_*(q)k_y.
\end{align*}
Since $V,V+z\in[m,M_v]$ and both $V-v_*$ and $U'$ decay exponentially as $\epsilon_* y\to+\infty$ by \eqref{eq:profile-decay}, we have $|R_{\ell,*}(t,y)|\le Ce^{-\nu(\epsilon_* y)_+}\bigl(|z(t,y)|+|w_y(t,y)|\bigr)$. Together with the local bound above and $\supp K\subset[-R,R]$, this implies that for sufficiently small $\theta>0$ and all $j\ge 0$,
\begin{equation*}
\bigl\|e^{\theta|y|}\partial_y^j(J_{\ell,*},L)(t)\bigr\|_{L^2(\{\epsilon_* y>0\})}
\le C_{j,R}\bigl(\|W_y(t)\|_2+\sqrt{D_{\mathrm{loc}}(t)}+|a(t)|\bigr).
\end{equation*}

Set $E_R(t,y):=\int_{y-R}^{y+R}|W_y(t,r)|^2\,dr$. For $|r-y|\le R$, the Cauchy--Schwarz inequality and $\int_{\R}K=1$ yield $|z(t,r)-q(t,y)|\le(2RE_R(t,y))^{1/2}$. For $j\ge 1$, the cancellation $\int_{\R}\partial_y^j K=0$ gives
\begin{equation*}
|\partial_y^j Z(t,y)|
=\biggl|\int_{y-R}^{y+R}\partial_y^j K(y-\zeta)\bigl(W(t,\zeta)-W(t,y)\bigr)\,d\zeta\biggr|
\le C_{j,R}E_R(t,y)^{1/2}.
\end{equation*}
Expanding $p_*(z)$ around $q(t,y)$ cancels the zeroth- and first-order terms in $p_*(q)-K*p_*(z)$. Rewriting
\begin{equation*}
K*\bigl[b_*(z)w_y\bigr]-b_*(q)k_y
=\int_{y-R}^{y+R}K(y-\zeta)\bigl(b_*(z(t,\zeta))-b_*(q(t,y))\bigr)w_y(t,\zeta)\,d\zeta
\end{equation*}
allows us to apply the Cauchy--Schwarz inequality. Differentiating both terms and using $\sup_{t,y}E_R(t,y)\le\sup_{t\ge 0}\|W_y(t)\|_2^2<\infty$ yields $|\partial_y^j J_{c,*}(t,y)|\le C_{j,R}E_R(t,y)$ for all $j\ge 0$. By Fubini's theorem, $\int_{\R}E_R(t,y)\,dy=2R\|W_y(t)\|_2^2$, while $\sup_y E_R(t,y)\le\|W_y(t)\|_2^2$. Since $\|W_y\|_2^2\in L^1(0,\infty)\cap L^\infty(0,\infty)$ by \eqref{eq:transfer-input}, we obtain $\partial_y^j J_{c,*}\in L^1_{t,y}\cap L^2_{t,y}\cap L^1_t L^2_y$ with traces at $y=0$ in $L^1_t\cap L^2_t$. From \eqref{eq:hl-end} and \eqref{eq:transfer-input}, it follows that $Z_t\in L^2_t H^j_y$ for all $j\ge 0$, which recovers \eqref{eq:ch-budget}.

Choose $R$ large enough that $1/2\le y_x\le 3/2$ in \eqref{eq:corr-coord}. Since the Burgers solution obeys $\|w(t)\|_\infty\le\|D'\|_\infty\le C\|Z(0)\|_\infty$, enlarging $R$ if necessary ensures the smallness of $\omega$ and $A_x$ required after \eqref{eq:dual-drift}. Because $a\in L^2(0,\infty)$, truncating $a(t)$ introduces only an $L^1_t$ error, which is admissible in \eqref{eq:mass-id1}--\eqref{eq:mass-id2} and yields \eqref{eq:key-comp}. As $W(0)\in H^1(\R)$, identity \eqref{eq:translation-mass} gives $f\in H^1(\R)$. Lemmas~\ref{lem:freeze-terminal} and~\ref{lem:gaussian-averages} together with \eqref{eq:fw-equiv} imply \eqref{eq:phase-limit}, \eqref{eq:cluster-set}, and \eqref{eq:shock-position}. Finally, if $P_f$ is bounded on $\R$, then the initial channel primitives $B_j$ are bounded, so $|\mathcal{H}_j[B_j]|\le\|B_j\|_\infty<\infty$. Thus \eqref{eq:fw-analytic} bounds $X(t)$ for all sufficiently large $t$, and continuity extends this bound to $[0,\infty)$.
\end{proof}

For weak shocks satisfying \cite[Theorem~1.1, v1]{ZZ26}, reflect $x$, reverse $u$ to match our convention, and allow the wave strength to depend on the data; estimates~(3.28) and~(3.32) of \cite{ZZ26} then yield \eqref{eq:transfer-input}, so Lemma~\ref{lem:orbital-transfer} applies. On the other hand, the pair $\UU(t,x)=S(x-st)$ and $X(t)=te^{-t}$ satisfies \eqref{eq:transfer-input} with $X(0)=0$, $f=0$, and $\delta=M=0$, yet $\sup_{t\ge 0}|X(t)|=e^{-1}>0$. Therefore Lemma~\ref{lem:uniform-amplitude} genuinely requires the calibrated phase.

\section*{Acknowledgments}
Qian Yuan acknowledges partial support from the National Natural Science Foundation of China (grant no.~12522113) and the CAS Project for Young Scientists in Basic Research (grant no.~YSBR-031). The authors acknowledge the use of generative AI tools in developing and checking mathematical arguments and in drafting and revising the manuscript. All results and proofs have been carefully verified by the authors, who take full responsibility for the content of the paper.

\end{document}